\documentclass[11pt,reqno]{amsart}
\usepackage{etoolbox}
\makeatletter
\let\manuscript@tocwrite\@tocwrite
\def\manuscript@subsection{subsection}
\renewcommand{\@tocwrite}[2]{%
  \def\manuscript@sectiontype{#1}%
  \ifnum\@toclevel=\z@
    \ifx\manuscript@sectiontype\manuscript@subsection
    \else
      \manuscript@tocwrite{#1}{#2}%
    \fi
  \else
    \manuscript@tocwrite{#1}{#2}%
  \fi}
\makeatother
\usepackage{lmodern}
\usepackage[english]{babel}
\usepackage{amsmath,amssymb,amsfonts,amsthm}
\usepackage{mathtools,accents}
\usepackage{mathrsfs}
\usepackage{aliascnt}
\usepackage{braket}
\usepackage{bm}
\usepackage[a4paper,margin=3cm]{geometry}
\usepackage[citecolor=blue,colorlinks]{hyperref}
\usepackage{enumerate}
\usepackage{xcolor}
\usepackage{esint}
\usepackage{tikz}
\usetikzlibrary{arrows.meta}
\usepackage{float}
\usepackage{booktabs}

\everymath{\displaystyle}

\makeatletter
\g@addto@macro\@floatboxreset\centering
\makeatother

\makeatletter
\def\newaliasedtheorem#1[#2]#3{
  \newaliascnt{#1@alt}{#2}
  \newtheorem{#1}[#1@alt]{#3}
  \expandafter\newcommand\csname #1@altname\endcsname{#3}
}
\makeatother

\numberwithin{equation}{section}

\theoremstyle{plain}
\newtheorem{theorem}{Theorem}[section]
\newtheorem{lemma}[theorem]{Lemma}
\newtheorem{definition}[theorem]{Definition}
\newtheorem{example}[theorem]{Example}
\newtheorem{corollary}[theorem]{Corollary}

\newtheorem{question}[theorem]{Question}
\newtheorem{proposition}[theorem]{Proposition}

\theoremstyle{remark}
\newtheorem{remark}[theorem]{Remark}
\numberwithin{equation}{section}

\DeclareMathOperator{\Aut}{Aut}
\DeclareMathOperator{\Vol}{Vol}

\DeclareMathOperator{\diam}{diam}
\DeclareMathOperator{\reg}{reg}

\DeclareMathOperator{\Ric}{Ric}
\DeclareMathOperator{\Rm}{Rm}

\DeclareMathOperator{\supp}{supp}

\DeclareMathOperator{\loc}{loc}

\DeclareMathOperator{\tr}{tr}
\newcommand{\ddc}{\ii\partial\bar\partial}

\newcommand{\ii}{\ensuremath{\sqrt{-1}}}
\newcommand{\pp}{\bar\partial}

\newcommand{\p}{\partial}
\newcommand{\mb}{\omega_{(\beta)}}

\newcommand{\C}{\mathbb C}
\newcommand{\R}{\mathbb R}
\newcommand{\re}{\mathrm {Re}}

\newcommand{\mr}{\mathfrak r}

\DeclareMathOperator{\ord}{ord}
\DeclareMathOperator{\Null}{Null}

\newcommand{\labeledexceptionalgraph}[2]{%
\begin{tikzpicture}[baseline=(current bounding box.center),
 x=0.60cm,y=0.53cm,
 every node/.style={inner sep=1.5pt,font=\scriptsize}]
 \foreach \i/\x/\y/\b in {#1}{%
   \node (v\i) at (\x,\y) {$\b$};
   \ifdim\y pt>0pt
     \node[anchor=south,inner sep=1pt] at (v\i.north) {$C_{\i}$};
   \else
     \node[anchor=north,inner sep=1pt] at (v\i.south) {$C_{\i}$};
   \fi
 }
 \foreach \i/\j in {#2}\draw (v\i)--(v\j);
\end{tikzpicture}}

\begin{document}

\title{Noncollapsed cscK surfaces and $K$-stability via special test configurations}

\author{Junsheng Zhang}
\address{Courant Institute of Mathematical Sciences\\
  New York University, 251 Mercer St\\
  New York, NY 10012\\}
\curraddr{}
\email{jz7561@nyu.edu}
\author{Keshu Zhou}
\address{Department of Mathematics, University of California, Berkeley, CA 94720, USA} 
\email{keshu\_zhou@berkeley.edu}

\begin{abstract}
We develop a compactness theory for non-collapsed conical cscK surfaces. As an application, using the conical continuity method of Chen--Donaldson--Sun, we prove that for any polarized surface $(X,L)$ with $c_1(L)$ contained in the controlled cone, there exists a cscK metric in $c_1(L)$ if and only if it is K-polystable with respect to special test configurations. 
 \end{abstract}

 \maketitle

\tableofcontents
\clearpage

\section{Introduction}

The search for constant scalar curvature K\"ahler metrics,
abbreviated as cscK metrics, is a central part of Calabi's program
on canonical metrics in a fixed K\"ahler class \cite{Calabi1,Calabi2}.
The celebrated Yau--Tian--Donaldson (YTD) problem predicts their existence to the
algebraic stability of a polarized variety
\cite{yau1993,tian1997,donaldson2002}.

The YTD
conjecture for K\"ahler--Einstein metrics on Fano manifolds is established in \cite{CDSI,CDSII,CDSIII}.
In recent years, there have been great advances on the Yau--Tian--Donaldson conjecture for general polarizations in the framework of variational approach; see \cite{chen-cheng,chen-cheng21,li22,BJ25,darvaszhang,trusiani2026,trusiani2026b} and the references therein. In particular, the uniform version of the YTD conjecture for polarized manifolds is established in \cite{trusiani2026} and extended to the transcendental version in \cite{trusiani2026b} in the case of trivial automorphisms.

One memorable feature of Chen--Donaldson--Sun's proof is the direct establishment of the equivalence between K\"ahler--Einstein metrics and $K$-polystability via special test configurations, a fact that is established \textit{a posteriori} under the variational framework through the birational geometric input \cite{li-xu14,Liu-Xu-Zhuang22}. In fact, going beyond the Fano category, it has been expected for a long time that the uniform $K$-stability should be the optimal notion characterizing canonical metrics; cf. \cite{ACGTF08,hattori21,liu2026} chronologically.
It is thus natural to ask if under certain assumptions, $K$-polystability via special test configurations, or the ordinary $K$-polystability, would still be enough to characterize cscK metrics for some polarized manifolds. This is the main object studied in this series.

 Now let $X$ be a smooth projective surface. We call the set of ample
classes $L$ satisfying
\begin{equation}\label{eq-intro-controlled-cone}
 K_X^2-\frac{2}{3}\frac{(K_X\cdot L)^2}{L^2}>0,
 \qquad -K_X\cdot L>0
\end{equation}
the \emph{controlled cone}. Our main result is the following:

\begin{theorem}\label{thm--main theorem}
Let $(X,L)$ be a smooth polarized surface such that $c_1(L)$ belongs to the controlled cone. Then there exists a cscK metric in $c_1(L)$ if and
only if $(X,L)$ is $K$-polystable with respect to special test
configurations.
\end{theorem}

The upshot is that our criterion only requires $K$-polystability with respect to special test configurations for the existence direction. The converse direction here, i.e. the existence of cscK metrics implies the ordinary $K$-polystability (hence $K$-polystability with respect to special test configurations), is due to \cite{BDL20}. In a very recent work \cite{Li-Wang26}, the existence of cscK metric is identified with the ordinary $K$-polystability for polarizations in the controlled cone, which is based on their compactness theory of Calabi flow \cite{li-wang-zhengI,li-wang-zhengII,li-wang-zhengIII,li-wang-zhengIV} and the recent technique in \cite{trusiani2026}; see also \cite{hisamoto2026}. Our proof proceeds via the conical continuity method and relies on the compactness theory for non-collapsed conical cscK surfaces. In particular, it is independent of the recent advances in pluripotential theory in \cite{trusiani2026}.

\subsection{Stability and algebraic consequences}

\begin{definition}\label{def-intro-special-test-configuration}
    Let $(X,L)$ be a smooth polarized surface. A special test configuration for $(X,L)$ is a polarized flat family $\pi:(\mathcal X,\mathcal L)\to\mathbb C$ embedded in $\mathbb CP^{N}\times\mathbb C$, invariant under a $\mathbb C^*$-action on $\mathbb CP^{N}\times\mathbb C$ covering the standard action on $\mathbb C$, such that
    \begin{itemize}
        \item $(\mathcal X_1,\mathcal L_1)\simeq(X,rL)$ for some $r\in \mathbb N_{\geq 1}$;
        \item The central fiber $\mathcal X_0$ is a normal projective surface with log terminal singularities, i.e. a projective orbifold.
    \end{itemize}
\end{definition}

The notion of special test configurations is well-studied for Fano varieties with anti-canonical class. The definition here, however, is provisional for general polarizations, and deserves further study in the future. Given Definition~\ref{def-intro-special-test-configuration}, we define:
\begin{definition}
    A polarized surface $(X,L)$ is called $K$-semistable with respect to special test configurations, if for all special test configurations $(\mathcal X,\mathcal L)$, we have $\mathrm{Fut}(\mathcal X,\mathcal L)\geq 0$. It is called $K$-polystable with respect to special test configurations, if it is K-semistable with respect to
   them and the equality forces $(\mathcal X_0,\mathcal L_0)$ to be isomorphic to $(X,rL)$ as polarized varieties.
\end{definition}

Combining Theorem~\ref{thm--main theorem} with the recent breakthrough in \cite{trusiani2026}, we obtain the following algebro-geometric statement:
\begin{theorem}\label{thm--equivalence of stability conditions}
Let $(X,L)$ be a smooth polarized surface such that $c_1(L)$ belongs to the controlled cone. Then $(X,L)$ is $\Aut^\circ(X,L)$-uniformly K-stable if and only if $(X,L)$ is K-polystable with respect to special test configurations.
\end{theorem}

Combining Theorem~\ref{thm--main theorem} and Theorem~\ref{thm--equivalence of stability conditions} with results in \cite{ZZ26}, we obtain:
\begin{corollary}\label{cor--algebraic consequence of main theorem}
For polarized surfaces with polarizations in the controlled cone, the following hold:
\begin{enumerate}[(i)]
    \item $K$-stability with respect to special test configurations
    is Zariski open in smooth polarized families with discrete
    automorphism groups.
    \item Every such surface that is not $\Aut^\circ(X,L)$-uniformly
    $K$-stable admits a destabilizing test configuration with
    orbifold central fiber.
\end{enumerate}
\end{corollary}

It would be an interesting question to establish the above statement using purely algebraic techniques. We refer to Section~\ref{sec--discussion} for detailed discussions.

\subsection{Compactness of non-collapsed conical cscK surfaces}

In this subsection, we state the key new analytic ingredient in this paper, namely a compactness theory for non-collapsed conical cscK surfaces.

The setting is as follows. We consider data $(X,D,L,\omega)$, where $(X,L)$ is a smooth polarized surface,
\[
D=\sum_i(1-\beta_i)D_i,\quad \beta_i\in(0,1),
\]
is an effective $\mathbb R$-divisor with simple normal crossings support, and $\omega\in 2\pi c_1(L)$ is a conical cscK metric with cone angle $2\pi\beta_i$ along $D_i$. We then define the following non-collapsing class:
\begin{definition}\label{def--non-collapsing class}
Given $C_S,V,\Lambda>0$ and $\bar\beta\in (0,1]$.  We define the class of non-collapsed polarized conical cscK 
surfaces, denoted by $\mathcal K = \mathcal K(C_S,V,\Lambda,\bar{\beta})$, 
consisting of all such quadruples $(X,D,L,\omega)$ satisfying:
\begin{itemize}
    \item[(i)] $C_S(X,\omega) \leq C_S$; $\operatorname{Vol}(X,\omega)=  V$;  \(\displaystyle \int_X |\Rm|^2 \,\omega^2 \leq \Lambda\);
    \item[(ii)] $\beta_i\leq \bar \beta$ and  $\sum_i c_1(L)\cdot c_1(D_i)\leq \Lambda$.
\end{itemize}
\end{definition}

 Here $C_S(X,\omega)$ denotes the scale-invariant Sobolev constant; see, for example, \cite[Section~2.3]{ZZ26}. We refer to Section~\ref{sec-preliminaries} for the precise definitions of conical cscK metrics, mildly singular conical cscK metrics and basic estimates used below. In particular, a bound on the Sobolev constant yields a positive lower bound for the cone angles; see Lemma~\ref{lem-local non-collapsing}. The above bounds also control the number of components and of nodal points of $D$; see Lemma~\ref{lem:uniform-crossing-count}.

Now we can state the main results as follows. The first result handles weak compactness with limit cone angle smaller than $2\pi$, and should be regarded as the analogue of \cite[(1)(2) in Theorem 1]{CDSII}.
\begin{theorem}\label{intro-thm-compactness for angle<1}
  Let $(X_j,D_j,L_j,\omega_j)\in
\mathcal K(C_S,V,\Lambda,\bar\beta)$, where $\bar\beta<1$.
Then, after passing to a subsequence, there are a polarized
klt pair $(W,\Delta,L)$ and a mildly singular conical cscK metric $\omega_\infty\in2\pi c_1(L)$ such that:
\begin{itemize}
 \item[(1)] $(X_j,d_{\omega_j},\omega_j^2/2)$ converges to
 $(W,d_\omega,\omega_\infty^2/2)$ in the measured Gromov--Hausdorff sense.
 \item[(2)] There exists a finite set $S\subset W$ containing
 $W^{\mathrm{sing}}$ and $\mathrm{Sing}(\supp\Delta)$, such that the following hold.
\begin{itemize}
    \item For any $p\in W\setminus S$, there exists a sequence of points $p_j\in X_j$ converging to $p$ in the Gromov--Hausdorff sense and holomorphic charts, denoted by a polydisc $\mathbb P_1$ on a neighborhood of $B(p_j,\delta)$, such that under these local holomorphic coordinates, $D_j$ converges to $\Delta$ as analytic cycles, and $\omega_j$ converges to $\omega_\infty$ in $C^{\infty}_{\mathrm{loc}}(\mathbb P_1\setminus\supp\Delta)$.
 \item  For any compact subset $K\subset W\setminus S$, we can find a sequence of diffeomorphisms $\psi_j$ defined on a neighborhood of $K$ and lifted gauges $\hat\psi_j$ of $L_j$, such that $\psi_j^*J_j$ converges smoothly to $J_\infty$, $\hat\psi_j^*L_j$ converges smoothly to $L_\infty$ and $\psi_j^*\omega_j$ converges to $\omega_\infty$ in $C^{\infty}_{\mathrm{loc}}(K\setminus\supp\Delta)$.
 \end{itemize}
\end{itemize}
\end{theorem}

Our second result handles the weak compactness
as the cone angle tends to $2\pi$, and should be compared with
\cite[Theorems~2 and~3]{CDSIII}. In this case, the limit divisor disappears, so the limiting metric is a
smooth orbifold cscK metric.

\begin{theorem}\label{thm--intro-compactness at angle one}
Let $(X_j,D_j,L_j,\omega_j)\in K(C_S,V,\Lambda,1)$, where
$D_j=\sum_i(1-\beta_{j,i})D_{j,i}$ and
$\max_i(1-\beta_{j,i})\to0$.
Then, after passing to a subsequence, there exist a polarized
orbifold surface $(W,L_\infty)$, with $L_\infty$ an ample
$\mathbb Q$-line bundle, and a smooth orbifold cscK metric
$\omega_\infty\in2\pi c_1(L_\infty)$ such that:
\begin{itemize}
 \item[(1)] $(X_j,d_{\omega_j},\omega_j^2/2)$ converges to
 $(W,d_{\omega_\infty},\omega_\infty^2/2)$ in the measured Gromov--Hausdorff sense.
 \item[(2)] There exists a finite set $S\subset W$ containing
 $W^{\mathrm{sing}}$, and an
 effective Weil divisor $\Delta$ on $W$ such that the following hold.
\begin{itemize}
    \item For any $p\in W\setminus S$, there exists a sequence of points $p_j\in X_j$ converging to $p$ in the Gromov--Hausdorff sense and holomorphic charts $\mathbb P_1$ on a neighborhood of $B(p_j,\delta)$, such that under these local holomorphic coordinates, $D_j^{\mathrm{red}}$ converges to $\Delta$ as analytic cycles, and $\omega_j$ converges to $\omega_\infty$ both in $C^{\infty}_{\mathrm{loc}}(\mathbb P_1\setminus\supp\Delta)$ and $L^q(\mathbb P_1)$ for all finite $q$.
 \item  For any compact subset $K\subset W\setminus S$, we can find a sequence of diffeomorphisms $\psi_j$ defined on a neighborhood of $K$ and lifted gauges $\hat\psi_j$ of $L_j$, such that $\psi_j^*J_j$ converges smoothly to $J_\infty$, $\hat\psi_j^*L_j$ converges smoothly to $L_\infty$ and $\psi_j^*\omega_j$ converges to $\omega_\infty$ both in $C^{\infty}_{\mathrm{loc}}(K\setminus\supp\Delta)$ and $L^q(K)$ for any finite $q$.
 \end{itemize}
\end{itemize}
\end{theorem}

\

For our applications, we also need to gain regularity to continue deforming cone angle after invoking algebraic stability conditions. The following is analogous to \cite[Theorem 2]{CDSII}:
\begin{theorem}\label{thm-regularity after K-stability}
  Let $(W,\Delta,L)$ be a polarized klt pair and let
    $\omega\in2\pi c_1(L)$ be a mildly singular conical cscK metric.
    If $W$ is smooth near $p$ and $\operatorname{supp}\Delta$ has
    simple normal crossings there, then $\omega$ is conical near
    $p$ in the sense of
    Definition~\ref{def--conical cscK}.
\end{theorem}

\subsection{Continuity path deforming the cone angles}\label{subsec--intro continuity path}
Now we are prepared to set up the conical continuity path following \cite{CDSI,CDSII,CDSIII}.

Let $(X,L)$ be a polarized surface satisfying \eqref{eq-intro-controlled-cone}. Then $X$ is rational, so by Riemann--Roch theorem we know that $-K_X$ is big. Let $-K_X=P+N$ be its unique Zariski decomposition, where $P$ and $N$ are $\mathbb Q$-divisors. Since $X$ is rational and $-K_X$ is big, the positive part $P$ must be semiample \cite[Corollary~2.3.23]{lazarsfeld17}, and for $m$ sufficiently large and divisible the linear series $|mP|$ defines the anticanonical contraction $\pi:X\to Y$. We have the following existence result of a good divisor, which has its independent interest from an algebro-geometric viewpoint.

\begin{theorem}\label{thm:divisor-start}
    If $(X,L)$ is $K$-semistable with respect to special test configurations, then its anticanonical model $Y$ is klt. As a result, for a sufficiently large and divisible integer $m\geq 2$, a general member $H\in|mP|$ is smooth, disjoint from $\operatorname{supp}N$, and
\begin{equation}\label{eq:chosen-divisor}
 D:=N+\frac1mH=\sum_i a_iD_i\sim_{\mathbb Q}-K_X,
\end{equation}
has simple normal crossing support and satisfies $a_i\in (0,1)\cap \mathbb Q$.
\end{theorem}

We then fix a divisor $D$ satisfying \eqref{eq:chosen-divisor}. Consider the set
\begin{equation}\label{eq-continuity path}
\begin{split}
I = \bigl\{t \in [0,1] \,\big\vert\, 
&\text{there exists a conical cscK metric $\omega_{t}$ in the K\"ahler class }  \\
&2\pi c_1(L) \text{ on the log smooth klt pair } (X,(1-t)D) \bigr\},
\end{split}
\end{equation}
which is non-empty given the starting Ricci-flat conical metric \cite{EGZ09,GP16}.
 Using an implicit function theorem argument, we can show that the set $I$ is open; see also \cite{zheng2020-openness-preprint}. Therefore, the key is to establish the closedness of $I$ under the assumption of $K$-polystability of $(X,L)$  with respect to special test configurations.

A key observation in this paper is that, as long as the initial class $c_1(L)$ lies in the controlled cone, for each fixed $t_0>0$, any sequence $t_j\in I$ with $t_j\geq t_0$ gives a sequence $(X,(1-t_j)D,L,\omega_j)$ in a common non-collapsing class:

\begin{theorem}\label{intro--sob bound}
    There exist constants $C_S, V, \Lambda$ such that for any $\bar t\in (t_0, 1]$ and $t\in [t_0,\bar t]\cap I$, we have 
    \begin{equation}
        (X,(1-t)D,L,\omega_t)\in \mathcal{K}(C_S,V,\Lambda, 1-{\min_i a_i}(1-\bar t)).
    \end{equation}
\end{theorem}

Therefore, for any sequence  $t_j\in I$ with $t_j\geq t_0$ and $t_j\to t_\infty$, we can apply the weak compactness theory in the previous section to $(X,(1-t_j)D,L,\omega_{t_j})$ and extract a subsequence converging to a limit $(W,(1-t_\infty)\Delta,L_\infty,\omega_\infty)$, which admits a mildly singular conical cscK metric and would be the most natural candidate of the destabilizing object along the continuity path.

\subsection{Algebraic convergence and special test configurations}

Our goal is to realize the Riemannian geometric limit $(W,\omega_W)$ as the central fiber of a special test configuration, so the first step is to realize Gromov--Hausdorff convergence as algebraic convergence inside a common Hilbert scheme.

At this place, we use the key observation in \cite{ZZ26}, namely the identification between Riemannian convergence and algebraic convergence follows \textit{directly} from such an orbifold compactness theory, at least when we restrict to controlled cone, i.e.
\begin{theorem}\label{thm-convergence in a flat family}
    By possibly passing to some subsequence, there exists an integer $k_0$, such that there are embeddings $T_j:X\hookrightarrow\mathbb{CP}^N$ defined by $L^2$-orthonormal sections of the complete linear system $\vert k_0L\vert$, so that $T_j(X)$ converges to $T_\infty(W)$ in the Hilbert scheme and $T_j(D)$ converges to $T_\infty(\Delta)$ as algebraic cycles.
\end{theorem}

To construct a $\mathbb C^*$-equivariant degeneration, i.e. a test configuration, we need to further show that the automorphism group of the limit pair is reductive, a fundamental point emphasized in \cite{donaldson2010}. We also need the vanishing of Donaldson--Futaki invariant to utilize the stability condition. Thus we prove the following analogue of \cite[Theorem 4]{CDSIII}:
\begin{theorem}\label{thm-automorphism group and Futaki invariants}
    Given a polarized orbifold pair $(W,(1-\beta)\Delta,L)$, and suppose there is a mildly singular conical cscK metric $\omega\in 2\pi c_1(L)$. Then the automorphism group of $(W,(1-\beta)\Delta,L)$ is reductive, and the log Futaki invariant of the polarized pair is zero.
\end{theorem}

\subsection*{Acknowledgment}
We thank Song Sun for many helpful and stimulating discussions. We thank Chung-Ming Pan for the discussion of \cite{PTT23}, Kai Zheng for the discussions of conical cscK metrics, and Xuwen Zhu for the discussions of the regularity problem of Yamabe minimizers on edge spaces. We also thank Yuji Odaka for his interest and helpful comments on the draft. The second named author thanks Nan Li and Jikang Wang for discussion on metric geometry. Part of this work was carried out in the Institute for Advanced Study in Mathematics (IASM) at Zhejiang University, and we are grateful for its warm hospitality and stimulating research
environment. The second-named author was partially supported by the Shoshichi Kobayashi Memorial Fund at UC Berkeley.

\subsection*{History and AI disclosure}

The project started in summer 2025 as an immediate follow-up when the preliminary version of \cite{ZZ26} was available to us. A large portion of the paper was developed without the help of AI technology, including the following:
\begin{itemize}
    \item [(1)] The $\epsilon$-regularity theorem in Section~\ref{sec-epsilon regularity}.
    \item [(2)] The structure of tangent cones in Section~\ref{sec:tangent-cones} using disintegration formula and integral Ricci comparison, assuming Lemma~\ref{lemma--tangent cone-generic convexity}.
    \item [(3)] The orbifold structure and bounds on volume form in Section~\ref{sec-removable singularities}.
    \item [(4)] The key regularity lemma in Section~\ref{subsec:angle=one--convergence to limit regular point}, as well as the idea of using $L^p$-pseudolocality in \cite{ma-wang23} is due to the authors.
    \item [(5)] Derivation of Sobolev bounds in Section~\ref{sec-controlled cone} and running the continuity path from the Ricci--flat cone metric, when the divisor is a smooth plurianticanonical divisor. We also have the idea of using Zariski decomposition and using SNC divisors to general setting.
    \item [(6)] Algebraic convergence in Theorem~\ref{thm-convergence in a flat family}. This follows from our key observation in previous paper \cite{ZZ26}.
    \item[(7)] Computation of Donaldson--Futaki invariants in Theorem~\ref{thm-automorphism group and Futaki invariants}, using the convexity from pluripotential theory. 
    \item [(8)] Boundedness of holomorphic vector field in Lemma~\ref{lem--holo vector field is bounded}.
\end{itemize}
We nevertheless made substantial use of the recent AI technology for the following steps to complete our project:
\begin{itemize}
    \item [(1)] The use of $\infty$-superharmonic functions in Section~\ref{subsec--flat rigidity}, was suggested by LLM.
    \item [(2)] LLM suggested the current PDE proof of Proposition~\ref{prop:transverse-gradient-bound}, which greatly simplifies our original geometric proof using Donaldson--Sun's degree function, see Remark~\ref{rmk: original proof of upper bound on dw}.
    \item [(3)] The generic convexity in Lemma~\ref{lemma--tangent cone-generic convexity}.
    \item [(4)] We used an LLM to help fill in details of our initial draft for the case of cone angles tending to $2\pi$. After reviewing its output, we realized that the regularity statement follows directly from our Lemma~\ref{lem:angle-one-local-compactness} together with the argument in \cite{CDSIII}. The current proofs in Sections~\ref{subsec:angle=one--convergence to limit regular point} and~\ref{subsec:angle=one--orbifold regularity away from exceptional set} were developed mainly by the authors. The topological argument in Section~\ref{subsec:angle=1--no accumulation of orbifold points} is suggested by the LLM.
    \item [(5)] Both human authors and LLM were unable to figure out an induction proof for volume estimate when angle tends to $2\pi$. After struggling on volume estimate for a long time, the authors suggested to LLM the idea of avoiding the induction process by using analytic tools. After several rounds of interactions, AI suggested the key idea of using Lorentz space and derived the current proof in Section~\ref{sec-volume ratio upper bound}.
    \item [(6)] Based on our draft using smooth anticanonical divisors, AI suggested the use of $K$-semistability with respect to special test configurations and anticanonical models in Theorem~\ref{thm:divisor-start}, which generalizes our previous construction. The proofs in Section~\ref{sec:divisor} and Appendix~\ref{appendix:classification of weighted dual graph} are entirely based on the LLM's suggestion.
    \item [(7)] The proof of openness in Section~\ref{sec:snc-openness} and the calculation of the curvature tensor in Section~\ref{sec:curvature-energy} are carried out by AI based on human's request.
    \item [(8)] Given human input of Lemma~\ref{lem--holo vector field is bounded}, the integration by parts argument in Section~\ref{subsec--reductivity} is carried out by AI based on human's request.
\end{itemize}
We also use LLM for polishing the draft, re-organizing the paper and identifying potential gaps. We take full responsibility for the paper's content and correctness.

\part{Compactness of non-collapsed conical cscK surfaces}

We briefly explain the idea of proof. The proofs of Theorem~\ref{intro-thm-compactness for angle<1} and Theorem~\ref{thm--intro-compactness at angle one} fit into the standard framework of compactness theory in four-dimensional geometry using $L^2$-energy, dating back to \cite{uhlenbeck82a,uhlenbeck82b} for Yang--Mills connections and \cite{anderson89,BKN1989} for non-collapsed Einstein metrics. The key ingredients are
\begin{itemize}
    \item Regularity of generic regions. This usually requires an $\epsilon$-regularity theorem.
    \item A removable singularity theorem, which shows that singularities are isolated orbifold points.
    \item A uniform upper bound for the volume ratio. Establishing this bound is a new difficulty in the absence of Ricci curvature control, as discussed in \cite{tian-viaclovsky0,tian-viaclovsky1}. 
\end{itemize}

These are the fundamental points we need to address for conical cscK surfaces. Moreover, as pointed out in \cite{CDSII,CDSIII}, the compactness theory for conical metrics is completely different for limit angle$<2\pi$ and limit angle$=2\pi$, and thus needs to be developed independently.

\subsubsection*{Volume ratio upper bound}
% One may try to adapt the induction on scales argument of \cite{tian-viaclovsky1} to our conical setting. This presents
% two difficulties. First, the argument requires a volume growth bound for the noncompact blow-up limits, based on \cite{tian-viaclovsky0}. It seems highly technical to generalize \cite[Theorem~1.1]{tian-viaclovsky0} to our conical setting, since the blow-up limit also contains curvature concentration points where the conical geometry is rather delicate to understand. The second difficulty may be more essential than being technical, and goes back to the discussion in \cite{CDSIII}. In fact, the regularity when angle approaches $2\pi$ requires a uniform control on the collision of divisors. This is why in \cite{CDSIII}, in the end only the regularity of original limit space as well as its tangent cones, where one get a uniform upper bound on divisor volume for free, is analyzed. When one starts the induction process, it seems impossible to control the area of divisors when we go up scales.

We prove the uniform volume ratio upper bound by an argument without induction on scales in Section~\ref{sec-volume ratio upper bound}. The key ingredient is a Lorentz refinement of the Sobolev embedding, which gives an $L^{2,1}$ bound for the Ricci curvature. This improves the usual $L^2$ control at the critical exponent and makes the error terms in volume comparison summable over scales, yielding the sharp bound $\operatorname{Vol}(B(p,r))\leq Cr^4$.
Lorentz spaces have previously been used to study neck regions in geometric analysis; see \cite{LR01,LR02,riviere02}. To our knowledge, their use in establishing a volume ratio upper bound is new. In particular, our argument gives a new
proof of the volume estimate in \cite{tian-viaclovsky1}.

\subsubsection*{Compactness for limit angle less than $2\pi$}
When the limit angles are less than $2\pi$, collisions of divisor components satisfy a discrete angle relation, which restricts
the possible generic singularities; see \cite{CDSII}. Using this structure, we introduce a regularity scale for conical
metrics and prove an $\epsilon$-regularity theorem. The proof follows from the standard point selection and blow-up argument, so the key ingredient is a Liouville theorem for complete non-compact flat conical metrics; see Theorem~\ref{thm--liouville theorem}.

To establish the algebraicity of the Gromov--Hausdorff limit, we follow \cite{DS2} and prove a H\"ormander-type estimate. The main difficulty is the absence of a uniform Ricci lower bound, even on the regular locus of the limit. We overcome this by adapting Bando's argument for Hermitian--Yang--Mills
connections \cite{bando1991}. We solve Dirichlet problems for the Laplacian on an exhaustion of the regular locus, obtain uniform estimates, and use integration by parts to recover a solution of the $\bar\partial$-equation in the limit.
We also classify tangent cones near curvature concentration points, providing the geometric input for extending the complex
structure across the singularities. The volume ratio upper bound is used throughout this analysis.

\subsubsection*{Compactness for limit angle equal to $2\pi$}
When the cone angles approach $2\pi$, we follow the strategy of \cite{CDSIII} and use K\"ahler--Ricci flow smoothing to construct controlled holomorphic coordinates near regular points of the limit. Since K\"ahler--Ricci flow preserves the complex structure, such a holomorphic coordinate can be used to analyze the geometry of the original conical metric. 

Away from the finite set of curvature concentration points and limits of divisor crossings, we classify iterated tangent cones and show that the remaining singularities are isolated. The removable-singularity theorem of \cite{tian-viaclovsky1} then gives orbifold regularity there. A topological argument bounds the number of these orbifold points, so the singular set is finite globally. Applying the same removable-singularity theorem at the remaining exceptional points finishes the proof of the global orbifold structure of the limit.

\section{Preliminaries}\label{sec-preliminaries}

Conical K\"ahler metrics have been extensively studied from both analytic and geometric perspectives. For a necessarily incomplete list of references, see
\cite{donaldson2012-cone,jeffres-mazzeo-rubinstein16,CGP,GP16,
calamai-zheng15,zheng2019,zheng25} and the references therein. In this section, we review their basic geometry and collect the preliminary tools used later.

\subsection{Conical cscK metrics: definition and regularity}\label{subsec:definition of conical cscK metric}
We first recall the local setup in arbitrary dimensions. Let $X$ be
a complex manifold of dimension $n$, and let $D=\sum_{i=1}^N (1-\beta_i)D_i$
be an effective $\R$-divisor with simple normal crossing support, where $0<\beta_i<1$.
For any $p\in\operatorname{supp}D$, choose holomorphic coordinates
$(z_1,\ldots,z_n)$ centered at $p$ on a neighborhood $U$ such that $D_j\cap U=\{z_j=0\}$ for $1\leq j\leq k$.
We call such a chart an \emph{adapted chart}.
The model cone metric is
\begin{equation}\label{eq--model conic metric}
 \omega_{(\boldsymbol\beta)}
 :=\frac{\ii}{2}\left(
       \sum_{j=1}^k\frac{dz_j\wedge d\bar z_j}{|z_j|^{2(1-\beta_j)}}
       +\sum_{j=k+1}^n dz_j\wedge d\bar z_j\right).
\end{equation}

We denote by $C^{\alpha,\boldsymbol\beta}(U)$ the H\"older space
with respect to the model distance, extended to the divisor by
metric completion; see \cite{donaldson2012-cone,guo-song24}.
To describe the regularity of a metric, set
\[
 \vartheta_j=
 \begin{cases}
  |z_j|^{\beta_j-1}dz_j,&j\leq k,\\
  dz_j,&j>k,
 \end{cases}
 \qquad
 \omega=\frac{\ii}{2}\sum_{a,b=1}^ng_{a\bar b}
                         \vartheta_a\wedge\bar\vartheta_b.
\]

\begin{definition}\label{def--conical cscK}
Let $\omega$ be a K\"ahler metric on
$X\setminus\operatorname{supp}D$. We say that $\omega$ is a
\emph{conical K\"ahler metric} with angles $2\pi\beta_i$
along $D_i$ if for some $0<\alpha<1$, after possibly shrinking $U$ we have,
\[
 C^{-1}\omega_{(\boldsymbol\beta)}\leq\omega
       \leq C\omega_{(\boldsymbol\beta)},
 \qquad g_{a\bar b}\in C^{\alpha,\boldsymbol\beta}(U)
       \quad(1\leq a,b\leq n)
\]
for some $C\geq1$.
If, in addition, the scalar curvature $S_\omega$ is constant on
$X\setminus\operatorname{supp}D$, we call $\omega$ a
\emph{conical cscK metric} on the log smooth pair
$(X,\sum_i(1-\beta_i)D_i)$.
\end{definition}

Since the H\"older condition in Definition~\ref{def--conical cscK}
is preserved under decreasing the exponent, we will always choose
$\alpha$ so that
\[
 0<\alpha<\min\{1,\min_i(\beta_i^{-1}-1)\}.
\]
This is the range needed for the conical Schauder estimates below.

\begin{remark}\label{rem:snc-local-potentials}
For $\alpha$ as above, after
shrinking an adapted chart $U$, we have
\[
 \omega=\ddc\phi,\qquad
 \phi\in C^{2,\alpha,\boldsymbol\beta}(U),
\]
where the second order H\"older space is defined in \cite[Definition~2.2]{guo-song24}.
In fact, it is not hard to see that we can find a locally continuous psh potential. The asserted regularity
then follows from the model Schauder estimate
\cite[Corollary~1.4]{guo-song24}, since
$\Delta_{\omega_{(\boldsymbol\beta)}}\phi
=\sum_jg_{j\bar j}\in C^{\alpha,\boldsymbol\beta}$.
In particular, $\omega$ belongs to the metric class in
\cite[Definition~3.31]{guo-song24}.
\end{remark}

Now we globalize the discussion. We fix a smooth positive volume form $dV_0$ and a defining section $s_i$ for each
$D_i$. We also choose a
smooth Hermitian metric $h_i$ on $\mathcal O(D_i)$.

\begin{lemma}\label{lem:snc-local-geometry}
Let $\omega$ be a conical K\"ahler metric on an $n$-dimensional log smooth pair $(X,D)$. Then:
\begin{enumerate}
\item In every adapted chart, we have $g_{j\bar l}|_{D_j}=0$ for $1\leq j\leq k$ and $l\ne j$.
Moreover, at a point where $D_1,\ldots,D_k$ meet, the tangent cone is unique and is given by the model cone metric:
\[
 \C_{\beta_1}\times\cdots\times\C_{\beta_k}\times\C^{n-k}.
\]
\item The normalized volume density
\[
 F=\log\frac{\omega^n}{dV_0}
       +\sum_i(1-\beta_i)\log|s_i|_{h_i}^2
\]
belongs locally to $C^{\alpha,\boldsymbol\beta}$ across
$\operatorname{supp}D$. If $\omega$ is cscK, then
$F\in C^{2,\alpha,\boldsymbol\beta}$ after decreasing
$\alpha$ if necessary.
\end{enumerate}
\end{lemma}

\begin{proof}

The first item is obvious. For the second one, we choose an adapted chart and write 
\[
F=\log\det g+\psi
\] 
where $\psi$ is smooth. It follows that $F\in C^{\alpha,\boldsymbol\beta}$. If $\omega$ is cscK, let
$\theta$ be the smooth form determined by $dV_0$ and the $h_i$ that represents $2\pi(c_1(X)-[D])$. Away from the divisor we can write:
\[
 \Ric(\omega)=\theta-\ddc F,\qquad
 \Delta_\omega F=\operatorname{tr}_\omega\theta-S_\omega,
\]
where the right side belongs to $C^{\alpha,\boldsymbol\beta}$.
Since the divisor has zero $2$-capacity, we can extend the equation weakly across the divisor.
The conical Schauder estimate \cite[Theorem~1.6]{guo-song24}
then implies $F\in C^{2,\alpha,\boldsymbol\beta}$.
\end{proof}

\begin{remark}
The definition of conical cscK metrics in \cite[Definition~3.1]{zheng2019} uses a conical reference metric. However, it is not hard to see this is equivalent to our definition above.
\end{remark}

\begin{lemma}\label{lem-non-effective Ricci bound}
Let $\omega$ be a conical cscK metric on an $n$-dimensional pair
$(X,D)$. Then 
$$|\Ric(\omega)|_\omega\in L^\infty_{\mathrm{loc}}(X).$$
If $X$ is compact, then the scalar curvature is fixed by cohomological data:
\begin{equation}\label{eq:conical-scalar-cohomology}
 S_\omega=\frac{2n\pi\,c_{1,D}\cdot[\omega]^{n-1}}{[\omega]^n},
\end{equation}
where $c_{1,D}=c_1(X)-[D]$. If moreover $n=2$, then
\begin{equation}\label{eq:conical-ricci-square}
 \int_{X\setminus\operatorname{supp}D}\Ric(\omega)\wedge\Ric(\omega)
                                      =4\pi^2c_{1,D}^2.
\end{equation}
\end{lemma}
\begin{proof}
The argument is more or less standard. The local boundedness of Ricci curvature follows from Lemma~\ref{lem:snc-local-geometry}, using the identity
$\Ric(\omega)=\theta-\ddc F$.

Now suppose $X$ is compact. Then the closed current
$\theta-\ddc F$ represents $2\pi c_{1,D}$ and is equal to $\Ric(\omega)$ away from divisor. Since it has bounded local potential, we have
\[
\int_{X\setminus\operatorname{supp}D}\Ric(\omega)\wedge\omega^{n-1}
                 =2\pi c_{1,D}\cdot[\omega]^{n-1}.
\]
The pointwise identity $n\Ric(\omega)\wedge\omega^{n-1}=S_\omega\omega^n$
then proves \eqref{eq:conical-scalar-cohomology}. Applying the same
argument to $(\theta-\ddc F)^2$, we can similarly prove
\eqref{eq:conical-ricci-square} when $n=2$.
\end{proof}

\subsection{Basic uniform estimates}

We collect some uniform estimates used throughout the paper.

We first bound the number of crossing points for reference divisors:
\begin{lemma}\label{lem:uniform-crossing-count}
There exists a uniform constant $M=M(V,\Lambda)$, such that for every member of $\mathcal K$, we have bound on the number of singularities for divisors:
\[
 \#\operatorname{Sing}(D^{\mathrm{red}})
       =\sum_{i<j}D_i\cdot D_j\leq M.
\]
\end{lemma}
\begin{proof}
By the energy bound and cscK condition, we obtain the bound on scalar curvature
$|S_\omega|^2V\leq C\Lambda$. Thus by
\eqref{eq:conical-scalar-cohomology}, the intersection number is also controlled:
\[
 |K_X\cdot L|\leq\frac12|S_\omega|L^2+D\cdot L
                    \leq\frac12|S_\omega|L^2+\Lambda,
 \quad L^2=\frac{V}{2\pi^2}.
\]
It follows from the Matsusaka big theorem \cite{kollar-matsusaka} that we can find a fixed integer $k=k(V,\Lambda)$, such that $kL$ is very ample for any member in $\mathcal K$.

We then embed $X$ by $|kL|$ and choose a general projection to $\mathbb P^2$. Consider the image curves of divisors in $\mathbb P^2$. Their degrees are
$d_i=kL\cdot D_i$, so by B\'ezout's theorem we get estimate:
\[
 \sum_{i<j}D_i\cdot D_j\leq\sum_{i<j}d_id_j
       \leq\frac12\left(\sum_i d_i\right)^2
       \leq\frac12k^2\Lambda^2.
\]
\end{proof}

The following volume non-collapsing condition is standard:
\begin{lemma}\label{lem-local non-collapsing}
There are $\kappa=\kappa(C_S)>0$ and
$\mathfrak D=\mathfrak D(C_S,V)>0$ such that every member of
$\mathcal K$ satisfies
\[
 \operatorname{Vol}B(x,r)\geq\kappa r^4\quad(0<r\leq1),
 \qquad \operatorname{diam}(X,d_\omega)\leq\mathfrak D.
\]
In particular, the family $\mathcal K$ is Gromov--Hausdorff precompact. Moreover, we have a uniform lower bound on cone angles, i.e. $\beta_i\geq\kappa/\omega_4$ where
$\omega_4$ is the volume of the Euclidean unit ball.
\end{lemma}
\begin{proof}
The volume lower bound follows from the Sobolev inequality by
applying it to distance cutoffs and iterating over dyadic radii;
see \cite{Hebey2000}. The diameter upper bound follows from considering disjoint small balls along a minimizing geodesic realizing the diameter. Since the total volume is fixed, the family $\mathcal K$ is Gromov--Hausdorff precompact by Gromov's pre-compactness lemma. Finally, the volume density at a smooth point of
$D_i$ is $\beta_i$, so the lower bound follows from the non-collapsing estimate.
\end{proof}

We also need the following uniform $L^p$-Ricci estimate when energy is small:
\begin{proposition}\label{prop-uniform bounds in Ric L^p when energy is small}
For every finite $p\geq2$, there exist uniform constants
$\epsilon_p,C_p>0$ depending only on $p$ and $C_S$, such that for any $0<r\leq1$, if
\[
\int_{B(x,r)}|\Rm(g)|^2\,dV_g<\epsilon_p,
\]
then
\[
 \|\Ric(g)\|_{L^p(B(x,r/2))}
 \leq C_pr^{4/p-2}\|\Ric(g)\|_{L^2(B(x,r))}.
\]
\end{proposition}
\begin{proof}
By the cscK equation, we have the following elliptic inequality on regular set
\[
\Delta\vert\Ric\vert\geq-\vert\Rm\vert\vert\Ric\vert.
\]
Since by Lemma~\ref{lem-non-effective Ricci bound}, the Ricci curvature is locally bounded near singular set, we can thus extend it across the divisors by Lemma~\ref{lem-differential inequality across divisor}. The result then follows from Lemma~\ref{lemma-standard moser iteration}.
\end{proof}

A remark is in order:
\begin{remark}\label{rem--no Linfty bound on curvature when energy is small}
 In the conical setting, curvature estimates under small energy assumption differ significantly from those
in the smooth setting of \cite[Section~3]{tian-viaclovsky0}.
In fact, the full curvature is not even locally bounded near the divisor, which already occurs for Ricci-flat conical K\"ahler metrics. 

For an explicit example, fix an angle $\frac12<\beta<1$ and set
$h=1+z+\bar z$ on a small polydisc where $h>0$. Define
\[
 \Phi=\frac{(w+\bar w)^2}{2h}
       +\frac{|z|^{2\beta}}{\beta^2}
       +\frac{(z+\bar z)|z|^{2\beta}}{\beta(\beta+1)},
 \qquad \omega=\sqrt{-1}\partial\bar\partial\Phi.
\]
This is a specialization of the semiflat construction in
\cite[Section~3.3.1]{lott2020}.
The metric is conical with angle $2\pi\beta$ along $\{z=0\}$,
and $\det(g_{a\bar b})=|z|^{2\beta-2}$, so $\Ric(\omega)=0$. At $w=0$, the metric is diagonal with $g_{z\bar z}=h|z|^{2\beta-2}$ and $g_{w\bar w}=h^{-1}$.
The K\"ahler curvature formula then gives
\[
 R_{z\bar w z\bar w}=-\partial_z\partial_{\bar w}g_{z\bar w}
   +g^{a\bar b}(\partial_zg_{z\bar b})
                  (\partial_{\bar w}g_{a\bar w})=-\frac{3}{h^3}-\frac{\beta-1}{h^2z}.
\]
Thus, along $(z,w)=(r,0)$ with $r>0$,
\[
 \frac{R_{z\bar w z\bar w}}{g_{z\bar z}g_{w\bar w}}
 =\frac{1-\beta}{(1+2r)^2}r^{1-2\beta}
   -\frac{3}{(1+2r)^3}r^{2-2\beta}\longrightarrow+\infty.
\]

 Instead, one may hope to merely derive the $L^{\infty}$-bound on Ricci curvature when energy is small. However, as we have seen from the proof above, the Moser iteration for the weak elliptic inequality requires a uniform $L^{p>2}$-bound on $\vert \Rm\vert$. The latter requires a further integration by parts on elliptic equation for $\Rm$ \cite[Section~3]{tian-viaclovsky0}, which is very hard to justify given the highly bad behavior of $\nabla\Rm$. In the end the PDE estimate only helps to derive a uniform $L^{p>2}$-bound on Ricci curvature as in Proposition~\ref{prop-uniform bounds in Ric L^p when energy is small}, so we need more geometric input for our later development of compactness theory.
\end{remark}

\subsection{Mildly singular conical cscK metrics}\label{subsec-mildly-singular-cscK}
In this subsection, we introduce a more singular classes of conical cscK metrics, which are candidates for the Gromov--Hausdorff limits.

\begin{definition}\label{def-intro-polarized-orbifold-pair}
A \emph{polarized klt pair} $(W,\Delta,L)$ consists of a normal
projective surface $W$, an effective $\mathbb R$-divisor $\Delta$
such that $(W,\Delta)$ is klt, and an ample $\mathbb Q$-line bundle $L$.
\end{definition}

Let $(W,\Delta,L)$ be a polarized klt pair, and write
$\Delta=\sum_\ell a_\ell\Delta_\ell$ with $0<a_\ell<1$.
We fix a smooth \textit{orbifold} metric $\omega_0$ as a reference metric. Since $W$ is
$\mathbb Q$-factorial, choose $m$ so that every $m\Delta_\ell$
is Cartier, and let $s_\ell$ and $h_\ell$ be its defining section
and a smooth Hermitian metric.

\begin{definition}\label{def-intro-mildly-singular-cscK}
A \emph{mildly singular conical cscK metric} on $(W,\Delta,L)$ is a closed positive $(1,1)$-current $\omega\in2\pi c_1(L)$ with locally bounded potentials satisfying:
\begin{itemize}
 \item[(1)] There is a finite set $S\subset W$, with
 $W_0=W\setminus S\subset W^{\reg}$ and
 $\operatorname{supp}\Delta$ smooth on $W_0$, such that $\omega$
 is a local conical cscK metric on $(W_0,\Delta|_{W_0})$.
 \item[(2)] On $W_0\setminus\supp\Delta$, if we write
 \[
  \omega^2=e^f\prod_\ell|s_\ell|_{h_\ell}^{-2a_\ell/m}\omega_0^2.
 \]
 Then we have $f\in L^\infty(W)$.
 \item[(3)] $\displaystyle\int_{W_0\setminus\supp\Delta}|\Rm(g)|^2\,dV_g<\infty$.
 \item[(4)] The metric completion of $(W_0\setminus \supp(\Delta), \omega)$ is homeomorphic to $W$.
 \item[(5)] the Sobolev inequality holds on $W$.
 \item[(6)] There exists some $C>0$, such that
 \[
 C^{-1}r^4\leq\Vol_\omega(B_\omega(p,r))\leq Cr^4
 \]
 for every $p\in W$ and $0<r<\diam(W,\omega)$.
\end{itemize}
\end{definition}

We call $S$ the exceptional set. In our applications, $W$ arises as a Gromov--Hausdorff limit of conical cscK surfaces, and $S$ consists of limits of crossing points and curvature concentration
points. The term ``mildly singular'' refers to the (strong) conical regularity on $W\setminus S$, together with the two-sided volume bounds and finite curvature energy. Singular cscK metrics on normal K\"ahler varieties have also been studied from the pluripotential point of view; see \cite{PTT23}. In their formulation, the metric has bounded potentials and is a smooth cscK metric on the entire regular locus of the underlying variety. Our definition allows conical singularities along $\Delta$ away from the finite exceptional set $S$, and is naturally viewed as a logarithmic analogue of this notion, with additional geometric assumptions adapted to Gromov--Hausdorff compactness.

Note that we do not assert a uniform Ricci lower bound, even on the regular set. It is an interesting question whether such a bound holds on the regular set, or whether the whole space satisfies an $\operatorname{RCD}(K,4)$ condition for some $K\in\mathbb R$. As part of the partial regularity argument, we also classify the tangent cones at points of $S$.

\subsection{Smooth approximation of conical cscK metrics}
In this subsection, we collect some basic facts about smooth approximation of conical metrics following \cite{CDSI}.
 
Let $\omega$ be a fixed conical cscK
metric on a compact surface $(X,D)$. Denote by $X^\mathrm{reg}=X\setminus\supp D$. It is easy to see that the metric completion of $(X^\mathrm{reg},\omega)$ is homeomorphic to $X$, and we will denote the
induced distance by $d_\omega$.

We first prove the following strong geodesic convexity of regular set; see also
\cite{Datar14}.

\begin{theorem}\label{thm--geodesic convex}
Every minimizing geodesic with endpoints in $X^\mathrm{reg}$ is
contained in $X^\mathrm{reg}$.
\end{theorem}
\begin{proof}
By Lemma~\ref{lem-non-effective Ricci bound}, we can apply Honda--Sun's local characterization \cite[Theorem~1.1]{honda-sun26} to see that  $(X,d_\omega,d\mu_\omega)$ is an
$\operatorname{RCD}(-C_\omega,2n)$ space; see also \cite[Theorem~2.8 and Remark~3.5]{dBS}.

Now by Lemma~\ref{lem:snc-local-geometry}, the tangent cones are
unique and have finitely many isometry types. The result then follows from openness of $X^{\mathrm{reg}}$ and the general result in \cite[Theorem~1.2]{Deng25}.
\end{proof}

Following the pioneer work of \cite{CDSI}, we can approximate conical K\"ahler metric by smooth K\"ahler metric with Ricci bounded from below. 

\begin{theorem}\label{thm--smooth approximation}
Fix a smooth K\"ahler metric $\omega_0\in[\omega]$ and write
$\omega=\omega_0+\ddc\phi$. Then there exist smooth K\"ahler metrics
$\omega_j=\omega_0+\ddc\phi_j$ satisfying:
\begin{itemize}
\item[(1)] $\phi_j\to\phi$ uniformly on $X$, and
$\omega_j\to\omega$ in $C^{\infty}_{\loc}(X^\mathrm{reg})$;
\item[(2)] $\Ric(\omega_j)\geq-C_\omega\omega_j$, where
$C_\omega$ is independent of $j$;
\item[(3)] $d_{\omega_j}\to d_\omega$ uniformly on $X\times X$,
and the volume measures converge in total variation. Moreover,
for every $1\leq p<\infty$,
\begin{equation}\label{eq:prelim-approximation-Ricci-measures}
 |\Ric_-(\omega_j)|_{\omega_j}^p\,dV_{\omega_j}
 \longrightarrow |\Ric_-(\omega)|_\omega^p\,dV_\omega
 \quad\text{in total variation};
\end{equation}
\item[(4)] If $\Vol_\omega( B_\omega(x,r))\geq\kappa r^{2n}$ for all
$x\in X$ and $0<r\leq\frac12\diam(X,\omega)$, then, for all
sufficiently large $j$,
\[
 \Vol_{\omega_j}(B_{\omega_j}(x,r))
 \geq\frac{\kappa}{2^{2n+3}}r^{2n},
 \qquad x\in X,\quad
 0<r\leq\tfrac12\diam(X,\omega_j).
\]
\end{itemize}
\end{theorem}

\begin{proof}
  We use the approximation method of \cite{CDSI,Datar14}; see also
\cite{CGP,shen2016}. Write
\[
 \omega^n=e^F\prod_i|s_i|_{h_i}^{2\beta_i-2}\omega_0^n.
\]
By Lemma~\ref{lem-non-effective Ricci bound}, for $A$ sufficiently
large, the continuous function $\psi=A\phi-F$ satisfies
\[
 \Theta_A=\Ric(\omega_0)+A\omega_0
             -\sum_i(1-\beta_i)\Theta_{h_i}>0,\qquad
 \Theta_A+\ddc\psi\geq\omega_0.
\]
Using the standard regularization argument, we can construct smooth $\psi_j\to\psi$ uniformly on $X$ and smoothly on
compact subsets of $X^\mathrm{reg}$ with $\Theta_A+\ddc\psi_j\geq0$.
Let $\phi_j$ be the unique smooth solution of
\begin{equation}\label{eq:snc-smoothing-ma}
 (\omega_0+\ddc\phi_j)^n
 =e^{A\phi_j-\psi_j}
       \prod_i(|s_i|_{h_i}^2+j^{-1})^{\beta_i-1}\omega_0^n.
\end{equation}
The divisorial factors are uniformly in $L^q(X,\omega_0^n)$ for
some $q>1$. Since $\psi_j$ is uniformly bounded and
$\Theta_A+\ddc\psi_j\geq0$, 
by \cite[Lemma~2.1 and Proposition~2.1]{Datar14} we have:
\[
 \|\phi_j\|_{L^\infty}\leq C,\qquad
 \omega_j\geq c\omega_0,\qquad
 \Ric(\omega_j)\geq-A\omega_j-C\omega_0.
\]
Combining these with the stability estimate \cite{kolodziej2003}, we obtain (1) and (2).

The diameter bound and Gromov--Hausdorff convergence to
$(X,d_\omega)$ follow from the arguments in
\cite[Proposition~2.2 and Section~3]{Datar14}. The volume convergence follows from general Cheeger--Colding theory. For the Ricci $L^p$-convergence, we use the smooth convergence on $X^\mathrm{reg}$ and the uniform
bound for $|\Ric_-(\omega_j)|_{\omega_j}$.

For (4), the heuristic idea is that for $r$ large, we use volume convergence and non-collapsing condition for $(X,\omega)$, while for $r$ small we use the Bishop--Gromov comparison. 
To make this precise, we choose $r_\omega>0$ small such that the model space is almost Euclidean, i.e.
\[
 \frac{\omega_{2n}}{2}s^{2n}
 \leq\Vol(B_{-C_\omega}(0,s))
 \leq2\omega_{2n}s^{2n},\qquad 0<s\leq r_\omega.
\]
Here $B_{-C_\omega}(0,s)$ is the radius-$s$ ball in the
$2n$-dimensional space form of constant curvature $-C_\omega$.
By Item (2) and (3), we can choose $j$ large such that
\[
 \|d_{\omega_{j}}-d_{\omega}\|_{L^\infty}<r_\omega/2,
 \quad
 \|dV_{\omega_{j}}-dV_{\omega}\|
             <\tfrac12\kappa(r_\omega/2)^{2n}.
\]
Therefore for every $p\in X$, if $r_\omega\leq r\leq \frac{1}{2}\mathrm{diam}(X,\omega)$, we can use the inclusion
\[
B_{\omega}(p,r/2)\subset B_{\omega_{j}}(p,r),
\] 
so
\[
 \Vol(B_{\omega_{j}}(p,r))\geq\kappa(r/2)^{2n}
                 -\tfrac12\kappa(r_\omega/2)^{2n}
 \geq\frac{\kappa}{2^{2n+1}}r^{2n}.
\]
On the other hand, if $0<r<r_\omega$, we use the Bishop--Gromov comparison and the previous volume estimate at $r_\omega$ to get:
\[
 \Vol(B_{\omega_{j}}(p,r))
 \geq\Vol(B_{\omega_{j}}(p,r_\omega))
       \frac{\Vol(B_{-C_\omega}(0,r))}
            {\Vol(B_{-C_\omega}(0,r_\omega))}\geq\frac{\kappa}{2^{2n+3}}r^{2n}.
\]

\end{proof}

\section{Volume ratio upper bound}\label{sec-volume ratio upper bound}

In this section, we prove the following uniform volume estimate for conical cscK surfaces, generalizing the corresponding results for smooth cscK surfaces \cite[Theorem~1.3]{tian-viaclovsky1}. 

\begin{theorem}\label{thm:s5-volume}
There exists a uniform constant $v=v(C_S,V,\Lambda)$ such that, for any
$(X,D,L,\omega)\in\mathcal K(C_S,V,\Lambda,1)$, any $p\in X$, and any $r>0$,
\begin{equation}\label{eq:s5-main-volume}
                    \Vol(B_\omega(p,r))\leq vr^4.
\end{equation}
\end{theorem}

In contrast to \cite{tian-viaclovsky1} where the proof is based on induction on scales, our proof here is non-inductive, so in particular, this gives a new proof of their result. As we will also see, our proof here actually yields an effective bound in terms of $C_S,V,\Lambda$, thus strengthening the statement of \cite{tian-viaclovsky1}.

We recall the assumptions and the facts established so far:
\begin{itemize}
    \item There is a uniform Sobolev inequality on $X$;
    \item $\mathrm{Vol}(X,\omega)=V$ and $\int_X\vert\Rm\vert^2\leq\Lambda$;
    \item $\omega$ is a conical cscK metric along the divisor $D$.
     \item $X^{\mathrm{reg}}=X\setminus \supp(D)$ is geodesically convex by Theorem \ref{thm--geodesic convex};
    \item $D$ has zero $2$-capacity.
\end{itemize}
Throughout the section, we denote by $d$ the distance induced by $\omega$ and $\mu$ the Riemannian volume measure extended by zero across $D$. By rescaling, we also assume $\mu(X)=1$.

We briefly explain the proof. On balls with small curvature energy, the cscK equation gives an $L^p$-Ricci bound for $p>2$, so integral Ricci comparison yields a volume ratio upper bound. The difficulty is to control volume growth across all scales in the presence of curvature concentration. The key observation is that the cscK equation and the refined Kato inequality give a $W^{1,2}$-bound for $|\Ric|^{1/2}$. The refined Sobolev embedding then yields a uniform $L^{2,1}$-bound for Ricci
curvature. This provides the stronger summability needed to control these errors over all scales.

To apply the local Ricci estimates at each scale, we use a standard point selection argument to choose finitely many centers $q_i$ and radii $r_i$. The resulting weighted distance $d_*(x)=\min_i\{d(x,q_i)+r_i\}$ ensures that balls of radius $t/5$ centered in $\{t\leq d_*\leq2t\}$ have small curvature energy, for $t\leq1$. For $F(t)=\mu\{d_*<t\}$, local Ricci
estimates and radial comparison give
\[
 \left(\frac{F(T)}{T^4}\right)^{1/3}
 \leq CN^{1/3}
 +C\int_0^T b(t)\left(\frac{F(3t)}{3t}\right)^{1/3}\,dt,
 \qquad 0<T\leq1,
\]
where $N$ is the number of centers and $b(t)$ measures local
Ricci integrals at scale $t$. The Lorentz estimate gives
$\int_0^1 t b(t)\,dt\leq C\|\Ric\|_{L^{2,1}}$.
To close this inequality, we prove the covering estimate
\[
 F(3t)\leq C\bigl(F(t/2)+Nt^4\bigr),
\]
using local volume bounds and minimizing segments toward the centers. This replaces $F(3t)$ by
a smaller-scale volume and an explicit error term. The Lorentz estimate makes the coefficient in the resulting integral inequality uniformly integrable. Gronwall's inequality then gives $F(t)\leq Ct^4$,
from which the volume bound for arbitrary balls follows.

\subsection{Integral bounds for Ricci curvature and Lorentz spaces}
In this subsection, we derive several bounds on Ricci curvature, especially using Lorentz spaces.

The first result is quite standard, and follows from Proposition~\ref{prop-uniform bounds in Ric L^p when energy is small}, the integral Ricci volume comparison \cite[Lemma~2.3]{petersen-wei97} and the geodesic convexity of $X^{\mathrm{reg}}$.

\begin{lemma}\label{lem:s5-divisor}
 There exists $\epsilon=\epsilon(C_S)>0$ such that, if
$y\in X^\mathrm{reg}$, $0<h\leq1/8$, and
$\int_{B(y,8h)}|\Rm|^2\,d\mu<\epsilon$, then
\begin{equation}\label{eq:s5-small-ball-volume}
     \mu(B(y,4h))\leq C(C_S)h^4,
\end{equation}
\begin{equation}\label{eq:s5-L1-L3}
     \|\Ric\|_{L^3(B(y,h))}\leq C(C_S)h^{-8/3} \|\Ric\|_{L^1(B(y,2h))}.
\end{equation}
\end{lemma}

\

Now we introduce the Lorentz space $L^{p,q}(X,\mu)$, where $(X,\mu)$ is a measure space. We briefly collect the necessary background. For detailed discussion, we refer to \cite{grafakos08,SW71,tartar07}. Given any measurable function $f$, define the distribution function
\[
d_f(\lambda)\coloneqq\mu\{x\in X:\vert f(x)\vert>\lambda\},
\]
and its decreasing rearrangement
\[
f^*(t)\coloneqq\inf\{\lambda\geq 0:d_f(\lambda)\leq t\},\quad t>0.
\]
    For $1\leq p<\infty$, define
\[
\|f\|_{L^{p,q}}
=\begin{cases}
\displaystyle
\left(\int_0^\infty
[t^{1/p}f^*(t)]^q\,\frac{dt}{t}\right)^{1/q}=\left(p\int_0^\infty
\lambda^{q-1}d_f(\lambda)^{q/p}d\lambda\right)^{1/q},
&1\le q<\infty,\\[1.2em]
\displaystyle\sup_{t>0}t^{1/p}f^*(t),
&q=\infty.
\end{cases}
\]
Then \(L^{p,q}(X,\mu)\) consists of measurable functions for which this quantity is finite. The following is standard but is crucial for our conceptual understanding:
\begin{itemize}
        \item [(1)] For any $1\leq p<\infty$, we have \[
\|f\|_{L^{p,p}}=\|f\|_{L^p},
\qquad
\|f\|_{L^{p,\infty}}
=\sup_{\lambda>0}\lambda\,d_f(\lambda)^{1/p}.
\]
\item [(2)] For any $q_1\leq q_2$, we have embedding $L^{p,q_1}\subset L^{p,q_2}$.
    \end{itemize}

The introduction of Lorentz space provides us with a refinement of Sobolev embeddings:
\begin{proposition}\label{prop:volume estimate--Sobolev embedding for Lorentz space}
    Suppose Sobolev inequality holds\footnote{Of course we need to make sense of Sobolev space in a measure space $(X,\mu)$. We will not try to provide detailed definitions here, and hope that the proof itself justifies the necessary assumptions we need. In our practice, this will not matter at all.}, i.e.
    \[
    \Vert f\Vert^p_{L^q}\leq C_S\left(\Vert \nabla f\Vert^p_{L^p}+\Vert f\Vert^p_{L^p}\right).
    \]
    Then there exists a constant $C(p,q)$, such that
    \[
    \Vert f\Vert^p_{L^{q,p}}\leq C(p,q)C_S\left(\Vert \nabla f\Vert^p_{L^p}+\Vert f\Vert^p_{L^p}\right).
    \]
\end{proposition}
\begin{proof}
    This should be standard in the literature, say \cite{tartar07}. For the sake of completeness, we include a proof here.

    Define $u=\vert f\vert$ and consider the truncation
    \[
u_k=\min\{(u-2^k)_+,\,2^k\}\in W^{1,2},
\]
so we have
\[
|\nabla u_k|
\le \mathbf 1_{\{2^k<u<2^{k+1}\}}|\nabla f|
\quad\text{almost everywhere}.
\]
Since $u_k=2^k$ on $\{u>2^{k+1}\}$, we have
\[
\|u_k\|_{L^q}^{p}
\ge 2^{kp}d_u(2^{k+1})^{p/q}.
\]
Now we apply Sobolev inequality to $u_k$ and use the above estimate:
\[
2^{kp}d_u(2^{k+1})^{p/q}
\leq C_S\left(
\int_{\{2^k<u<2^{k+1}\}}|\nabla f|^pd\mu
+\int_Xu_k^pd\mu
\right).
\]
We then sum over $k$. For the gradient term on the right side, it is obvious that
\[
\sum_k\int_{\{2^k<u<2^{k+1}\}}|\nabla f|^pd\mu
\leq\int_X|\nabla f|^pd\mu.
\]
For the second term, note that we have the pointwise identity:
\[
\sum_{k\in\mathbb Z}u_k=u.
\]
Since $p\geq 1$ and all terms are nonnegative, by Minkowski inequality we have
\[
\sum_k u_k^p
\le\left(\sum_k u_k\right)^p
=u^p.
\]
Consequently,
\[
\sum_k\int_Mu_k^pd\mu\le\int_X|f|^pd\mu.
\]
It suffices to identify the Lorentz norm. Since $d_u$ is decreasing, splitting into dyadic intervals we get
\[
\begin{aligned}
\|f\|_{L^{q,p}}^p
&=q\sum_j\int_{2^j}^{2^{j+1}}
\lambda^{p-1}d_u(\lambda)^{p/q}d\lambda\\
&\le q\sum_jd_u(2^j)^{p/q}
\int_{2^j}^{2^{j+1}}\lambda^{p-1}d\lambda\\
&=\frac{q(2^p-1)}p
\sum_j2^{jp}d_u(2^j)^{p/q}\\
&=\frac{q\,2^p(2^p-1)}p
\sum_k2^{kp}d_u(2^{k+1})^{p/q}.
\end{aligned}
\]
The result then follows.
\end{proof}

\begin{corollary}\label{cor:volume estimate--L21 bound in terms of Sobolev bound}
    In our setting, we have 
    \[
    \Vert f^2\Vert_{L^{2,1}}\leq C\left(\Vert \nabla f\Vert^2_{L^2}+\Vert f\Vert^2_{L^2}\right),\quad f\in W^{1,2}(X,\mu).
    \]
\end{corollary}
\begin{proof}
    By Proposition~\ref{prop:volume estimate--Sobolev embedding for Lorentz space}, it suffices to show $\Vert f^2\Vert_{L^{2,1}}=\Vert f\Vert^2_{L^{4,2}}$. In fact, let $f^*$ be the decreasing rearrangement of $|f|$, so we have $(f^2)^*=(f^*)^2$. Hence
\[
\begin{aligned}
\|f^2\|_{L^{2,1}}
&=\int_0^\infty t^{1/2}(f^*(t))^2\frac{dt}{t}\\
&=\int_0^\infty\bigl(t^{1/4}f^*(t)\bigr)^2\frac{dt}{t}
=\|f\|_{L^{4,2}}^2.
\end{aligned}
\]
\end{proof}

The following result provides a key global integrability estimate for $|\Ric|$.
\begin{proposition}\label{prop:volume estimate-lorentz estimate for ricci}
The Ricci tensor satisfies
\begin{equation}\label{eq:s5-lorentz-ricci}
                  \|\Ric\|_{L^{2,1}}\leq C(C_S)(\Lambda+\Lambda^{1/2}).
\end{equation}
\end{proposition}

\begin{proof}
Consider $u_\delta=(|\Ric|^2+\delta^2)^{1/4}$ for $\delta>0$ small. By the cscK equation and the
refined Kato inequality in \cite[Theorem~3.1(ii)]{CGH2000}, we get the elliptic inequality on $X^\mathrm{reg}$:
\begin{equation}\label{eq:s5-regularized-ricci}
        \Delta u_\delta\geq -C|\Rm|u_\delta.
\end{equation}
Since $u_\delta$ is bounded, by Lemma~\ref{lem-differential inequality across divisor}
it extends weakly across $D$ and thus shows that $u_\delta\in W^{1,2}(X)$.
Now we test \eqref{eq:s5-regularized-ricci} with $u_\delta$. By standard argument and letting $\delta\to0$, we see that $|\Ric|^{1/2}\in W^{1,2}(X)$ with estimate:
\begin{equation}\label{eq:s5-square-root-energy}
\||\Ric|^{1/2}\|^2_{W^{1,2}}\leq C (\Lambda +\Lambda^{1/2}).
\end{equation}
The result now follows from Corollary~\ref{cor:volume estimate--L21 bound in terms of Sobolev bound}.

\end{proof}

We also need the following elementary lemma, which will be later applied to the Ricci curvature:
\begin{lemma}\label{lem:s5-summation}
Let $R_k=2^kR_*$ be a sequence of numbers, where $R_*>0$ is a fixed constant. Suppose there are finitely many
measurable sets $E_k$ satisfying $\mu(E_k)\leq B R_k^4$. If $f\geq0$,
then
\begin{equation}\label{eq:s5-product}
 \int_X f\cdot\left(\sum_kR_k^{-2}\mathbf1_{E_k}\right)\,d\mu
                       \leq\frac{16}{\sqrt{15}}\sqrt B\, \|f\|_{L^{2,1}}.
\end{equation}
\end{lemma}

\begin{proof}
For any measurable set $H$, summing two geometric series gives
\[
 \int_H\sum_kR_k^{-2}\mathbf1_{E_k}d\mu
 \leq\sum_k\min\{BR_k^2,R_k^{-2}\mu(H)\}
 \leq\frac{16}{\sqrt{15}}\sqrt B\mu(H)^{1/2}.
\]
Here the sum is split at $R_k^4=\mu(H)/B$.
Integrating over $H=\{f>s\}$ and using Tonelli's theorem, we finish the proof of \eqref{eq:s5-product}.
\end{proof}

\subsection{Choice of centers and a covering estimate}

In this subsection, we choose some normalized curvature concentration points and prove a covering estimate. 

We fix $\epsilon=\epsilon(C_S)$ as in Lemma~\ref{lem:s5-divisor}. The following point selection lemma is simple but important:

\begin{lemma}\label{lem:s5-centers}
There are points $q_1,\ldots,q_N\in X^\mathrm{reg}$ and corresponding radii $0<r_i\leq1$ with
$1\leq N\leq1+\Lambda/\epsilon$, such that the $1$-Lipschitz function
\begin{equation}\label{eq:s5-weighted-distance}
                   d_*(y)=\min_i\{d(y,q_i)+r_i\}
\end{equation}
 satisfies for any $ y\in X^\mathrm{reg}$, we have
\begin{equation}\label{eq:s5-selection}
 \int_{B(y,\min\{1,d_*(y)/5\})\cap X^\mathrm{reg}}|\Rm|^2d\mu<\epsilon.
\end{equation}
Moreover $d_*(q_i)=r_i$ for every $i$.
\end{lemma}

\begin{proof}
Consider all the balls centered in $X^\mathrm{reg}$ of radius at most one and energy
at least $\epsilon$. We may assume such a set is non-empty. Among all such balls, we repeatedly choose one ball with radius at most twice the infimum of radii and discard all the intersecting balls. The infimum is positive since the energy is finite and we work with a fixed space $X$. Since the chosen balls are disjoint, the process stops after at most $\Lambda/\epsilon$ steps and would thus exhaust the whole collection.

If $B(y,t)$ was discarded by $B(q_i,r_i)$, then we must have $r_i\leq2t$ and
$d(y,q_i)<t+r_i$. Hence
\[
                    d(y,q_i)+r_i<t+2r_i\leq5t.
\]
This proves \eqref{eq:s5-selection}. The remaining assertions follow from \eqref{eq:s5-weighted-distance}
and $d(q_i,q_j)\geq r_i+r_j$ for $i\ne j$.
\end{proof}

\

For any $T>0$, define:
\begin{equation}\label{eq:s5-F}
               U_T=\{d_*<T\},\quad F(T)=\mu(U_T).
\end{equation}
Notice that $F(T)=0$ if $T\leq\min_i r_i$.

We write
\begin{equation}\label{eq:s5-ricci-notation}
 \kappa=\max\{0,-\lambda_{\min}(\Ric)\},
\end{equation}
so we have $\Ric\geq-\kappa g$ on $X^\mathrm{reg}$. Moreover,
\begin{equation}\label{eq:s5-ricci-bound}
                       \kappa\leq|\Ric|\leq C|\Rm|.
\end{equation}

Now we fix $\delta=10^{-3}$ for the rest of the proof. For $k\leq0$, define
\[
R_k=2^k,\quad h_k=\delta R_k,
\]
and
\[
 b_k=R_k^{-4}\sup_{\substack{y\in X^\mathrm{reg}\\R_k\leq d_*(y)\leq4R_k}}
                         \int_{B(y,4h_k)}|\Ric|d\mu.
\]
It the set of such points is empty, we simply take the supremum to be zero. Define a function $b:(0,1]\to[0,\infty)$ by
\[
                 b(t)=b_k\qquad\text{if}\ R_k\leq t<2R_k,\quad0<t\leq1.
\]
Then all numbers $b_k$ are finite, since $|\Ric|\in L^1(X)$. On the other hand, they vanish
for sufficiently negative $k$ since $d_*\geq\min_i r_i>0$. 

Now we have:
\begin{lemma}\label{lem:s5-coefficient}
The function $b$ defined above satisfies
\begin{align}
 \int_0^1t b(t)\,dt
 &\leq C(C_S) \|\Ric\|_{L^{2,1}},
       \label{eq:s5-coefficient-integral}\\
 \left(\int_{\{t\leq d_*\leq2t\}}\kappa^3\,d\mu\right)^{1/3}
 &\leq C(C_S)b(t)F(3t)^{1/3},
        \qquad 0<t\leq1.\label{eq:s5-band-ricci}
\end{align}
\end{lemma}

\begin{proof}
If $y\in X^\mathrm{reg}$ and $R_k\leq d_*(y)\leq4R_k$, then we have $16h_k<\min\{1,d_*(y)/5\}$. Thus by \eqref{eq:s5-selection} and Lemma~\ref{lem:s5-divisor}, we obtain:
\begin{equation}\label{eq:s5-coefficient-local}
 \mu(B(y,4h_k))\leq C(C_S)R_k^4,\qquad
 \|\Ric\|_{L^3(B(y,2h_k))}\leq C(C_S)b_k h_k^{4/3}.
\end{equation}
For each $k$ with $b_k>0$, we choose a ball $E_k=B(y_k,4h_k)$, whose Ricci integral is at least half the defining supremum, so
\[
R_k^4b_k\leq2\int_{E_k}|\Ric|d\mu.
\]
If $b_k=0$, we simply take $E_k=\varnothing$. The volume bound in
\eqref{eq:s5-coefficient-local} and Lemma~\ref{lem:s5-summation} now yield
\begin{equation}\label{eq:s5-bk-sum}
 \begin{aligned}
 \int_0^1t b(t)\,dt
 &\leq\frac32\sum_{k\leq0}R_k^2b_k\\
 &\leq3\int_X|\Ric|\left(\sum_{k\leq0}R_k^{-2}\mathbf1_{E_k}\right)\,d\mu
 \leq C(C_S) \|\Ric\|_{L^{2,1}}.
 \end{aligned}
\end{equation}
This proves \eqref{eq:s5-coefficient-integral}.

For the second estimate, fix $t\in[R_k,2R_k)\cap(0,1]$ and set $h=\delta t$.
We choose a maximal $h$-separated set $\{z_j\}$ in
$\{t\leq d_*\leq2t\}\cap X^\mathrm{reg}$, so $\{B(z_i,h)\}$ covers this set.
Since $d_*$ is $1$-Lipschitz, the disjoint balls $\{B(z_i,h/3)\}$ lie in
$U_{3t}$. It follows from Lemma~\ref{lem-local non-collapsing} that
\[
                       \#\{z_j\}\,h^4\leq C(C_S)F(3t).
\]
Note that each $z_j$ satisfies $R_k\leq d_*(z_j)\leq4R_k$, and
$h_k\leq h<2h_k$. Hence \eqref{eq:s5-coefficient-local} implies that
\[
             \int_{B(z_j,h)}\kappa^3\,d\mu
                         \leq C(C_S)b_k^3h^4.
\]
Summing over the covering balls and using the fact that $b(t)=b_k$, we obtain
 \eqref{eq:s5-band-ricci}.
\end{proof}

Define the cells:
\begin{equation}\label{eq:s5-cells}
 C_i=\left\{y:\begin{array}{l}
 d(y,q_i)+r_i=d_*(y),\\
 d(y,q_i)+r_i<d(y,q_j)+r_j\text{ for every }j<i
 \end{array}\right\}.
\end{equation}
Obviously, these are disjoint Borel sets covering $X$ with $q_i\in C_i$.

We claim that $C_i$ is star-shaped. If $y\in C_i$ and $z$ lies on a minimizing segment from $q_i$ to $y$, then
\[
 d(z,q_i)+r_i
 =d(y,q_i)+r_i-d(z,y)
 \leq d(y,q_j)+r_j-d(z,y)
 \leq d(z,q_j)+r_j.
\]
Since the first inequality is strict for $j<i$, we must have $z\in C_i$ and
$d_*(z)=d(z,q_i)+r_i$. The claim now follows.

\begin{proposition}\label{prop:s5-covering}
For any $0<R\leq1$, we have:
\begin{equation}\label{eq:s5-covering}
            F(3R)\leq C(C_S)\bigl(F(R/2)+NR^4\bigr).
\end{equation}
\end{proposition}

\begin{proof}
Let $h=\delta R$ and consider
$A_R=\{R/4\leq d_*\leq3R\}\cap X^\mathrm{reg}$. At every point $z\in A_R$, we have
\[
    8h<R/20\leq\min\{1,d_*(z)/5\}.
\]
Thus by Lemma~\ref{lem:s5-divisor}, Lemma~\ref{lem:s5-centers}
and Lemma~\ref{lem-local non-collapsing}, we have bounds:
\begin{equation}\label{eq:s5-covering-local}
 \mu(B(z,4h))\leq C(C_S)h^4,\qquad
 \mu(B(z,h/3))\geq c(C_S)h^4.
\end{equation}

We now choose a maximal $h$-separated set $\mathcal V\subset A_R$ and join vertices at distance at most $3h$ to define a graph $G$. The $h$-balls centered at points in $\mathcal{V}$ cover $A_R$ and its
$h/3$-balls are disjoint. The latter balls centered at neighbors of
$z$ lie in $B(z,4h)$, so \eqref{eq:s5-covering-local} bounds the
degree of $G$ by $C(C_S)$.

If for some $i=1,\cdots, N$, $r_i\in [\frac{R}{4},3R]$, we choose a point $z_i\in \mathcal{V}$ such that $d(z_i,q_i)<h$.
Let \[
    S:=\{z\in \mathcal{V}\mid d_*(z)\leq \frac{R}{4}+h\}\cup \{z_i\mid i=1,\cdots, N\}.
\]
Then by \eqref{eq:s5-covering-local}, we obtain that 
\[
    \# S\leq Ch^{-4}F(R/2)+N.
\]

We claim that every vertex $z\in\mathcal V$ can be joined to a vertex of $S$ by a path in $G$ consisting of at most
$\lceil 3/\delta\rceil+2$ edges.
In fact, for any $z\in\mathcal V\cap C_i$, we have 
\[
d(q_i, z)<d_*(z)\leq 3R.
\] 
Consider the segment from $q_i$ to $z$ that starts at $d_*=R/4$ if $r_i<R/4$, and at $q_i$ otherwise.
This segment lies in $A_R$ and has length at most $3R$.
We can subdivide it by intervals of length at most $h$ and choose nearby
vertices to get a path of at most $\lceil3/\delta\rceil+2$ edges from
one of the counted vertices to $z$. Using the degree bound of the graph $G$, we now get:
\[
                \#\mathcal V\leq C(C_S)\bigl(h^{-4}F(R/2)+N\bigr).
\]
Note that up to the null divisor, $U_{3R}$ is covered by $U_{R/4}$ and the
$h$-balls centered in $\mathcal V$. We can thus sum their upper volume bounds
in \eqref{eq:s5-covering-local} to derive \eqref{eq:s5-covering}.
\end{proof}

\subsection{Proof of Theorem~\ref{thm:s5-volume}}

In this subsection, we prove Theorem~\ref{thm:s5-volume}.

By convexity, we use geodesic polar coordinates at each center $q_i$.
For $t>r_i$, let $\Omega_i(t)$ be the directions at $q_i$ such that $t-r_i$ is before touching the cut point and the divisor $D$, and whose
endpoints at that radius belong to $C_i$. Denote by $J_i(r,\theta)$ the polar volume density. Since $C_i$ is star-shaped, we have inclusions:
\begin{equation}\label{eq:s5-angular-inclusion}
        \Omega_i(t)\subset\Omega_i(\tau), \quad r_i<\tau<t.
\end{equation}
Define
\begin{align}
 L(t)&=\sum_{i:r_i<t}\int_{\Omega_i(t)}J_i(t-r_i,\theta)\,d\theta,
                                                       \label{eq:s5-L}\\
 Q(t)&=\sum_{i:r_i<t}\int_{\Omega_i(t)}
     \kappa\bigl(\exp_{q_i}((t-r_i)\theta)\bigr)^3
                         J_i(t-r_i,\theta)\,d\theta.\label{eq:s5-Q}
\end{align}
By the disjointness of the cells, we have:
\begin{equation}\label{eq:s5-polar-identities}
 F(T)=\int_0^T L(t)\,dt,\qquad
 \int_t^{2t}Q(u)\,du
             =\int_{\{t\leq d_*\leq2t\}}\kappa^3\,d\mu.
\end{equation}

The following follows from the standard $L^p$-Ricci comparison estimate:
\begin{proposition}\label{prop:s5-polar-bound}
Denote by $\omega_4$ the volume ratio of the Euclidean four-balls.
Then for every $T>0$, we have estimate:
\begin{equation}\label{eq:s5-polar-bound}
 \left(\frac{F(T)}{T^4}\right)^{1/3}
       \leq(N\omega_4)^{1/3}
                         +\frac{1}{3\cdot4^{1/3}}\int_0^TQ(t)^{1/3}\,dt.
\end{equation}
\end{proposition}

\begin{proof}
Before touching the cut point, for $j_i=J_i^{1/3}$ we have ODE inequality:
\[
             j_i''\leq\frac{\kappa}{3}j_i,\qquad
                         j_i(0)=0,\quad j_i'(0)=1.
\]
Integrating twice and using \eqref{eq:s5-angular-inclusion}, we have:
\[
 L(t)^{1/3}\leq(N|S^3|)^{1/3}t
                         +\frac13\int_0^t(t-\tau)Q(\tau)^{1/3}\,d\tau.
\]
For any $t\leq T$, we divide this by $t$ and bound the last integral by $\int_0^TQ(\tau)^{1/3}d\tau$. Then we integrate against $t^3dt$ from $0$ to $T$. Since $|S^3|=4\omega_4$, this proves
\eqref{eq:s5-polar-bound}.
\end{proof}

We are now ready for the proof of Theorem~\ref{thm:s5-volume}:
\begin{proof}[Proof of Theorem~\ref{thm:s5-volume}]
For $0<T\leq1$, 
we claim that
\begin{equation}\label{eq:s5-volterra}
\left (\frac{F(T)}{T^4}\right)^{1/3}\leq C N^{1/3}
            +C(C_S)\int_0^T t b(t)\bigl(\left(\frac{F(t)}{t^4}\right)^{1/3}+N^{1/3}\bigr)\,dt.
\end{equation}
To see this, we first use Tonelli's theorem and H\"older's inequalities, so:
\begin{align*}
 (\log2)\int_0^TQ(u)^{1/3}\,du
 &\leq\int_0^T\frac{dt}{t}\int_t^{2t}Q(u)^{1/3}\,du\\
 &\leq\int_0^T t^{-1/3}
                  \left(\int_t^{2t}Q(u)\,du\right)^{1/3}\,dt.
\end{align*}
Using \eqref{eq:s5-polar-identities}, Lemma~\ref{lem:s5-coefficient} and Proposition~\ref{prop:s5-covering}, we obtain
\begin{align*}
 \int_0^TQ(u)^{1/3}\,du
 &\leq C(C_S)\int_0^T t^{-1/3}b(t)F(3t)^{1/3}\,dt\\
 &\leq C(C_S)\int_0^T t^{-1/3}b(t)
                    \bigl(F(t)^{1/3}+N^{1/3}t^{4/3}\bigr)\,dt.
\end{align*}
Together with Proposition~\ref{prop:s5-polar-bound}, this proves
\eqref{eq:s5-volterra}.

Now by the Gronwall inequality and
\eqref{eq:s5-coefficient-integral}, we see:
\[
\left (\frac{F(T)}{T^4}\right)^{1/3}\leq C\exp\left(C(C_S)\int_0^T t b(t)\,dt\right)
       \leq C\exp\bigl(C(C_S) \|\Ric\|_{L^{2,1}}\bigr).
\]
Consequently by \eqref{eq:s5-lorentz-ricci},
\begin{equation}\label{eq:s5-F-final}
 F(T)\leq C(C_S)N\exp\bigl(C(C_S)(\Lambda+\Lambda^{1/2})\bigr)T^4\leq CT^4,  \quad0<T\leq1.
\end{equation}

It remains to estimate the volume of an arbitrary metric ball. We may assume $x\in X^\mathrm{reg}$ and $0<r\leq1/100$. If $d_*(x)\geq40r$, then
$4r<\min\{1,d_*(x)/5\}$, so $B(x,4r)$ has energy below $\epsilon$. This is the regular case, so Lemma~\ref{lem:s5-divisor} implies that
$\mu(B(x,r))\leq C(C_S)r^4$. On the other hand, if $d_*(x)<40r$, since $d_*$ is $1$-Lipschitz, we must have $B(x,r)\subset U_{41r}$. Now we can apply 
\eqref{eq:s5-F-final}. This finishes the proof.
\end{proof}

The following two corollaries are immediate:
\begin{corollary}\label{cor:volume estimate--diameter lower bound}
    There exists a uniform constant $\mathfrak D_0>0$ depending only on $C_S, V$ and $\Lambda$, such that for any $(X,\omega)\in\mathcal K$, we have
    \[
    \mathrm{diam}(X,\omega)\geq \mathfrak D_0.
    \]
\end{corollary}

\begin{corollary}\label{thm:s5-growth}
Let $(X_j,\omega_j)\in\mathcal K$ be an arbitrary sequence. For  any sequence of scales $\lambda_j\geq 1$ and points $x_j\in X_j$, by passing to a subsequence, the following limit
\[
 (X_j,\lambda_jd_{\omega_j},x_j,\lambda_j^4d\mu_{\omega_j})
                    \longrightarrow(Z,d_Z,z,\mu_Z)
\]
exists in the pointed measured Gromov--Hausdorff sense. Moreover, we have estimate:
\begin{equation}\label{eq:s5-limit-growth}
        \mu_Z(B_{d_Z}(z,R))\leq vR^4,\quad \forall R>0,
\end{equation}
where $v$ is the constant in Theorem~\ref{thm:s5-volume}.
\end{corollary}

\section{An $\epsilon$-regularity theorem for limit angle$<2\pi$}\label{sec-epsilon regularity}
In this section, we prove an $\epsilon$-regularity theorem when the limit angle is smaller than $2\pi$.

For the existence theory of
K\"ahler--Einstein metrics on Fano manifolds
\cite{CDSI,CDSII,CDSIII}, the use of $L^2$-energy, thus an $\epsilon$-regularity theorem is not necessary. In fact, given the uniform lower bound on Ricci curvature, Cheeger--Colding theory and global H\"ormander $L^2$-estimates establish the algebraic structure of the Gromov--Hausdorff limit via the method of \cite{DS1}. Moreover the pluripotential notion of a \emph{weak} conical Kähler–Einstein metric accommodates much more general degenerations of divisors and bypasses certain delicate analytic steps (for instance, in the proof of Matsushima’s theorem).

In our cscK setting, although each metric has bounded Ricci curvature on the complement of the divisor, no uniform lower bound for the Ricci curvature is available along degenerating sequences, so Cheeger--Colding theory cannot be applied. Our argument instead relies crucially on a uniform $L^2$ bound on the full curvature tensor. With this energy control, a uniform Sobolev inequality, and cone angles bounded away from $2\pi$, our goal is to control the local geometry when energy is small: the complex geometry is standard and the divisors can only collide in a controlled way. 

To make this precise, we introduce the notion of a regularity scale and establish a uniform positive lower bound for it by a contradiction argument based on blow-up analysis. Along the way, we prove local compactness results for conical cscK metrics whose regularity scales are uniformly bounded below.

\subsection{Definition of regularity scale and statement of main theorem}

We first introduce the notion of regularity scale. 

The setting is as follows. For $K,\epsilon>0$ and $\gamma\in(0,1)$, let $\mathcal S(K,\epsilon,\gamma)$ denote the class of pointed conical cscK surfaces $(X,D=\sum_l(1-\beta_l)D_l,\omega,p)$, such that the induced metric space $(X,d_\omega)$ is complete and the following conditions hold:
\begin{enumerate}
\item(Bounded cone angle)
 All the cone angles $\beta_l$ are bounded above by $\gamma$.
\item(Uniform Sobolev inequality) For all $B(q, r)\subset B(p, 1)$ and compactly supported Lipschitz function $f$ in $B(q, r)$, it holds that
    \begin{equation}\label{eqn:uniform Sobolev}
\|f\|_{L^{4}(B(q,r))}\leq K \|\nabla f\|_{L^2(B(q, r))}
\end{equation}

\item(Uniform energy bound in all scales) 
\begin{equation} \int_{B(p,1)}|\Rm_\omega|^2\omega^2\leq \epsilon. 
\end{equation}	

\item(Disjointness of divisor components) The irreducible components of $D\cap B(p,1)$ are disjoint.

\end{enumerate}

From the definition, it is clear that if $(X, \omega, p)$ is in $\mathcal S( K, \epsilon, \gamma)$, so is $(X, \lambda\omega, p)$ for all $\lambda \geq 1$.

\

We define the \emph{regularity scale} as follows.
\begin{definition}[Regularity scale]
	Suppose we are given  a conical cscK metric $(X, D, \omega, p)$. For $A, \sigma>0$ we define the $(A, \sigma)$-regularity scale at $p$, denoted by $\mr_{A, \sigma}(p)$, to be the supremum of  $r>0$ such that if we rescale the metric $\omega$ by $r^{-2}$, then we have holomorphic coordinates $(z_1, z_2)$ centered at $p$ and defined on the polydisk $\mathbb P_1=\{|z_\alpha|<1, \alpha=1, 2\}$, such that the following hold
\begin{itemize}
\item Write $D|_U=\sum_{l=1}^N(1-\beta_l)D_l$, then
$\sum_{l=1}^N (1-\beta_l)\leq1-\sigma;$
    \item Each $D_l$ is a graph defined by the equation $z_1=f_l(z_2)$, where  $f_l$ is a holomorphic function  of $z_2$, such that    $$\sup_B|f_l-c_l|\leq \frac{1}{100}$$
  for some  constant $c_l$ with $|c_l|\leq 1$;
    \item Denote $\omega_0=\frac{\sqrt{-1}}{2}\sum_{\alpha=1}^2 dz_\alpha\wedge d\bar z_\alpha, $
    then on $\mathbb P\setminus D$ we have \begin{equation}\omega\geq A^{-1} \omega_0.	
 \end{equation}
 
    \item Denote 
     $F=\prod_{l=1}^N|z_1-f_l(z_2)|^{2\beta_l-2}$ and write 
    \begin{equation}\omega^2=e^{\rho} F \omega_0^2,
    \end{equation} 
    then we have  
    \begin{equation}\sup_{\mathbb P\setminus D}|\rho|\leq 100.	
    \end{equation}

\end{itemize}

\end{definition}

    The definition is designed to describe the situation when the holomorphic geometry of the ambient space is fixed, but we allow the touching of different components of $D$. In other words, we do not impose a lower bound of $|f_l-f_{l'}|$ for $l\neq l'$.

Notice that for $A$ large and $\sigma$ small, for $r$ sufficiently small, by the definition of conical cscK metrics the above properties are satisfied, hence $\mr_{A, \sigma}(p)$ is a well-defined positive number. It is also clear that $\mr_{A, \sigma}(p)$ increases if we rescale up the metric $\omega$.

Our main result in this section is the following: 
\begin{theorem}[Uniform bound on the regularity scale]\label{thm--epsilon regularity for angle<1}
	Given $K>0$ and $\gamma\in (0, 1)$, there exist $A>0$, $\sigma>0$, $\epsilon_*>0$ and $\delta_*>0$ such that for every $(X, D, \omega, p)\in \mathcal S (K, \epsilon_*, \gamma)$,  we have $$\mr_{A, \sigma}(p)\geq \delta_*.$$
\end{theorem}

\subsection{Flat rigidity}\label{subsec--flat rigidity}

In this subsection, we prove two results on the rigidity of flat conical metrics, which are key ingredients of the proof of Theorem \ref{thm--epsilon regularity for angle<1}.

\subsubsection{Local rigidity}

We start with the following \textit{local} flat rigidity:
\begin{proposition}\label{prop--local flat rigidity}
Suppose $D=\{z=0\}$ is the smooth divisor in $\mathbb P_1$ and $\omega$ is a smooth K\"ahler metric on $\mathbb P_1\setminus D$. Suppose
 \begin{itemize}
        \item $\omega^2=e^f\vert z\vert^{2\beta-2}\omega_0^2$ for $f\in L^{\infty}(\mathbb P_1)$;
        \item $\omega\geq C^{-1}\omega_0$ on $\mathbb P_1$;
        \item $\omega$ is flat on $B\setminus D$.
    \end{itemize}
Then there exists a local holomorphic coordinate $\{z_1, z_2\}$ centered at $0$ in which $\omega$ is given by the model metric $\mb$ in \eqref{eq--model conic metric}.
\end{proposition}
\begin{proof}
    The key fact is that the local topology is well-understood. This allows us to take the universal cover
    \begin{equation}
        \pi:\mathcal H\times\Delta\to\Delta^*\times\Delta,\ (\zeta,w)\mapsto(e^{\zeta},w),
    \end{equation}
    where $\mathcal H=\{\zeta:\mathrm{Re}(\zeta)<0\}$ and the covering action is 
    \begin{equation}
        T(\zeta,w)=(\zeta+2\pi\sqrt{-1},w).
    \end{equation}

By flatness, we can construct a parallel holomorphic coframe such that
\[
 \pi^*\omega=\frac{\ii}{2}\sum_{j=1}^2\theta_j\wedge\bar\theta_j,
 \qquad d\theta_j=0.
\]
Diagonalizing the unitary monodromy, we may write downstairs as:
\[
 \theta_j=z^{\alpha_j}(a_j\,dz+b_j\,dw),\qquad 0\leq\alpha_j<1,
\]
where $a_j,b_j$ are single-valued holomorphic functions away from $D$.
Using the volume form bound and the metric lower bounds, it is not hard to see that:
\begin{equation}\label{equa:local flat rigidity, rough growth estimate for aj, bj}
 |a_j|+|b_j|\leq C|z|^{\beta-1-\alpha_j}.
\end{equation}
Thus $a_j,b_j$ have at most simple poles along $D$. 

On the other hand, by closedness of $\theta_j$ we have:
\[
 \alpha_j b_j+z\partial_zb_j=z\partial_wa_j.
\]
Comparing the coefficients of $z^{-1}$ for both sides, we see that $b_j$ is holomorphic across
$D$. If both $\alpha_j$ were positive, then we can compute that $\sum_j|\theta_j(\partial_w)|^2\to0$ along $D$, contradicting the
lower metric bound. Thus we may assume
$\alpha_2=0$. By \eqref{equa:local flat rigidity, rough growth estimate for aj, bj}, it follows that $a_2$ must be holomorphic
as well. Consequently, we can write $\theta_2=df$ for a holomorphic function $f$.

If we write $\theta_1,\theta_2$ in terms of the standard basis $dz,dw$, then by the above discussion, the determinant has the form $z^{\alpha_1}h$ with $h$ meromorphic. The volume form bound implies that its absolute value is comparable to $|z|^{\beta-1}$, so $\beta-1-\alpha_1$ must be an integer. Since
$0<\beta<1$ and $0\leq\alpha_1<1$, we must have $\alpha_1=\beta$.

Now consider $A=za_1$, which is holomorphic, and define
\[
 k(z,w)=\int_0^1t^{\beta-1}A(tz,w)dt.
\]
It follows that $\theta_1=d(z^\beta k)$ and $k(0,w)=A(0,w)/\beta$.
Moreover, the volume bound at $z=0$ yields
$b_2(0,0)A(0,0)\ne0$.
It follows that after shrinking the polydisk, we can choose a holomorphic root and set
\[
 z_1=z(\beta k)^{1/\beta},\qquad z_2=f-f(0,0).
\]
By construction, their Jacobian at the origin is nonzero, and
$\theta_1=z_1^{\beta-1}dz_1$, $\theta_2=dz_2$.
These coordinates give precisely the model metric \eqref{eq--model conic metric}.
\end{proof}

\subsubsection{Global rigidity}\label{subsubsec--global rigidity}
We then prove the following \textit{global} flat rigidity, which can also be regarded as a Liouville theorem for flat conical metric:
\begin{theorem}\label{thm--liouville theorem}
    Let $(Z,d_Z)$ be a complete non-compact metric space. Suppose $Z$ is a smooth complex surface endowed with a smooth but possibly disconnected divisor $D$. Assume there exists a smooth K\"ahler metric $\omega$ on $\mathcal R=Z\setminus D$ such that the following holds: 
    \begin{itemize}
    \item $\omega$ is flat on $\mathcal R$;
        \item At each $p\in D$, the metric $\omega$ is locally isometric to the flat model $\mathbb C\times\mathbb C_\beta$. The cone angle might be different along different components of $D$, but only takes values in a finite subset of $(0,2\pi)$. In particular, it is bounded away from $0$ and $2\pi$;
        \item The metric completion of $(\mathcal R,\omega)$ is $(Z,d_Z)$;
        \item $Z$ has Euclidean volume growth, i.e. there exists $\kappa>0$, such that for a fixed point $o\in Z$ and any $r>0$, we have
        \begin{equation}
            \mathrm{Vol}(B(o,r))\geq\kappa r^4.
        \end{equation}
    \end{itemize}
    Then $Z$ is isometric to $\mathbb C\times\mathbb C_{\beta_1,\cdots,\beta_l}$, where the first factor is the smooth flat Euclidean plane, while the second factor is the flat conical metric on $\mathbb C$ along finitely many points $\{p_i\}$ with corresponding angle $2\pi\beta_i$.
\end{theorem}

Before starting the proof, we briefly explain its underlying idea. As we have seen in the proof of local rigidity, there is a well-defined horizontal direction near a neighborhood of the divisor. The holonomy around a small meridian of the divisor preserves this horizontal vector. Therefore, the most natural idea is to parallel extend this horizontal vector to the whole regular set of $Z$. Suppose this works, then the global parallel vector field would produce the desired splitting. 

However, it is unclear at first glance why the monodromy along different components of divisor commutes. To overcome this issue, we observe that the minimal existence time for normal geodesics along a divisor component is a positive $\infty$-superharmonic function. The Liouville theorem for such functions then guarantees a uniform existence time along a divisor component. Building on this one can conclude the desired statement for monodromy.

We begin by proving several preliminary results.

\begin{lemma}\label{lem--blow-up flat limit space is an CBB(0)}
    Under the assumption of Theorem \ref{thm--liouville theorem}, the metric space $(Z,d_Z)$ is an Alexandrov space with non-negative curvature, i.e. a $\mathrm{CBB}(0)$ space.
\end{lemma}
\begin{proof}
    This follows from the locality of $\mathrm{CBB}(\kappa)$ condition, see \cite{alexander-kapovitch-petrunin24}.
\end{proof}

\begin{lemma}\label{lem--each compoment of divisor in flat space is the Euclidean plane}
    Under the assumption of Theorem \ref{thm--liouville theorem}, each component of $D$ must be biholomorphic to $\mathbb C$, whose induced K\"ahler metric is the standard Euclidean metric.
\end{lemma}
\begin{proof}
    The proof is an adaptation of \cite{wan11} to our Alexandrov setting, i.e. a complete non-compact Riemannian manifold with non-negative curvature and Euclidean volume growth cannot have any closed geodesic. The key ingredient is the Toponogov's comparsion, which applies to our space by Lemma \ref{lem--blow-up flat limit space is an CBB(0)}.

By our assumption on local flat model, we know that $D_i$ inherits a smooth flat K\"ahler metric. The induced metric is complete, since any $d_{D_i}$-Cauchy sequence must be $d_Z$-Cauchy, and $D_i$ is locally closed in $Z$. It follows that $D_i$ can only be a flat torus, a flat cylinder and flat Euclidean plane.

    To rule out the first two cases, we observe that they all admit closed geodesic. Let $c(s):\mathbb R/L\mathbb R\to Z$ be such a closed geodesic. The local flat model guarantees that $c(s)$ is a local geodesic in $Z$. We then claim that any rays starting from $q=c(0)$ must be orthogonal to $c$.

To see this, let $\gamma$ be a geodesic ray starting from $q$ with initial direction $u\in\Sigma_q Z$. Let $b_\gamma(t)$ be the Busemann function associated to $\gamma$, i.e.
\begin{equation}
    b_\gamma(x)\coloneqq\lim_{T\to\infty}\big(d(x,\gamma(T))-T\big).
\end{equation}
It's well-known that $b_\gamma$ is concave on a $\mathrm{CBB}(0)$-space; cf. \cite[4.2]{shiohama93}. Therefore $b_\gamma$ is locally concave along $c$ while being periodic. It follows that $b_\gamma\circ c$ must be identically constant. 

Now we study the variation of $b_\gamma\circ c$. Suppose $c(s)$ has initial direction $v_+\in\Sigma_q Z$, and denote by $\alpha=\angle(v_+,u)$. For $s>0$, by Toponogov's hinge comparison we have
\begin{equation}
    d(c(s),\gamma(T))\leq\sqrt{T^2+s^2-2Ts\cos\alpha}.
\end{equation}
We keep $s$ fixed and let $T\to\infty$, so we get
\begin{equation}
    b_\gamma(c(s))-b_\gamma(q)\leq -s\cos\alpha.
\end{equation}
It follows that
\begin{equation}
    \angle(v_+,u)\geq\frac{\pi}{2}.
\end{equation}
Let $v_-\in\Sigma_q Z$ be the initial direction of $c(-s)$ at $q$, then the same argument yields
\begin{equation}
    \angle(v_-,u)\geq\frac{\pi}{2}.
\end{equation}
Since $c(s)$ is a local geodesic at $q$, we conclude that
\begin{equation}
    \angle(v_+,u)=\angle(v_-,u)=\frac{\pi}{2}.
\end{equation}
From the local flat model we conclude that the set $A_q$ of ray directions has zero $\mathcal H^3$-measure in $\Sigma_q Z$. However, results in \cite{shioya94} say that the measure of ideal boundary is less than or equal to the mass of ray directions, i.e.
\begin{equation}
    \mathcal H^3(Z(\infty))\leq\mathcal H^3(A_q)=0.
\end{equation}
The tangent cone at infinity is a cone over $Z(\infty)$, so this contradicts the volume non-collapsing condition.
\end{proof}

Put $Z^{\circ}=Z\setminus D$. Our next goal is to show that there exists a flat complex plane \textit{immersed} into the regular set $Z^{\circ}$. For this purpose, we need a Liouville theorem for non-negative $\infty$-superharmonic functions, which follows from the Harnack inequality in \cite{evans93,LM95}; see also \cite[Theorem 1 and Remark 3]{bhattacharya01} for an elementary proof. 

Let's review the background from PDE theory. The $\infty$-harmonic operator for $C^2$-functions in a domain $\Omega\subset\mathbb R^n$ is defined as follows:
\[
\Delta_\infty u=\sum_{i,j}\frac{\partial u}{\partial x_i}\frac{\partial u}{\partial x_j}\frac{\partial^2 u}{\partial x_i\partial x_j}.
\]
\begin{definition}
    Let $u$ be a function on $\Omega\subset\mathbb R^n$ and $z\in\Omega$. A $C^2$-function $\varphi$ is called to touch $u$ from below at $z$, if $\varphi(z)=u(z)$ and $\varphi\leq u$ in a neighborhood of $z$.
\end{definition}
\begin{definition}
    A function $u$ defined on $\Omega$ is called an $\infty$-superharmonic function at $z$, if $u$ is lower semicontinuous at $z$, and for all $\varphi\in C^2$ that touches $u$ from below at $z$, we have $-\Delta_\infty\varphi\geq 0$.
\end{definition}
Then we have:
\begin{theorem}[\cite{evans93,LM95,bhattacharya01}]\label{thm--liouville theorem for infinity-superharmonic function}
    Suppose $u$ is a non-negative $\infty$-superharmonic function on $\mathbb R^n$. Then $u$ must be a constant.
\end{theorem}

Based on this, we can now prove:
\begin{proposition}\label{prop--existence of complex regular plane}
    There exists a holomorphic map $F_0:(\mathbb C,\omega_0)\hookrightarrow(Z^{\circ},\omega)$, which is a totally geodesic immersion.
\end{proposition}
\begin{proof}
    Let $D_0$ be a connected component of $D$. By the local flat model, the normal exponential map is well-defined on the normal bundle of $D_0$. Moreover, since $\omega$ is a smooth flat metric on $Z^{\circ}$, any normal geodesic starting from $D_0$ can be continued unless it hits somewhere on $D$. Therefore we define a function on $D_0$ as follows. For a given point $z\in D_0$, let $\theta\in\mathbb R/2\pi\beta\mathbb Z$ be an angle in the circle of normal directions. Let $T(z,\theta)$ be the first hitting time of normal geodesic starting from $z$ with angle $\theta$. Then set
    \[
    \tau(z)\coloneqq\inf_{\theta\in\mathbb R/2\pi\beta\mathbb Z} T(z,\theta).
    \]
    It is easy to see that $\tau\in(0,\infty]$.

    \noindent\textbf{Claim 1}. The function $\tau$ is lower semicontinuous on $D_0$.
\begin{proof}[Proof of Claim 1]
Fix $z_0\in D_0$ and $0<R<S<\tau(z_0)$. Choose a product-cone neighborhood $U\times \Delta_\rho$ of $z_0$, in which the divisor is $U\times\{0\}$ and the normal geodesics are $\gamma_{z,\theta}(t)=(z,t,\theta)$
for $0<t<\rho$. For a fixed $0<\varepsilon<\min\{R,\rho\}$, their positions and velocities at time $\varepsilon$ lie in the smooth locus
and depend continuously on $(z,\theta)$.
Since all normal geodesics from $z_0$ remain regular through time $S$, continuous dependence for the geodesic equation and compactness of the direction circle give the same conclusion for all sufficiently nearby $z$. Thus $\tau(z)\geq S>R$ near $z_0$, proving the claim.
\end{proof}
    \noindent\textbf{Claim 2}. The function $\tau$ admits an affine upper barrier at every finite point, i.e. for every $z_0\in D_0\cong\mathbb C$ with $\tau(z_0)<\infty$, there exists a neighborhood $U$ of $z_0$ and $a,b\in\mathbb C$, such that
    \[
    \tau(z)\leq\vert az+b\vert,\forall z\in U\quad\text{and}\quad \tau(z_0)=\vert az_0+b\vert.
    \]
\begin{proof}[Proof of Claim 2]
    Suppose $L\coloneqq \tau(z_0)<\infty$. Let $\theta_0$ be the direction realizing this value and $\gamma$ be the corresponding normal geodesic. Denote by $q=\gamma(L)\in D_1\subset D$ be the endpoint of this geodesic, and $D_1$ is a connected component of $D$.

    Now we choose a flat coordinate $(z,w)$ in a small \textit{angular sector} containing initial part of $\gamma$, i.e.
    \[
    g=\vert dz\vert^2+\vert dw\vert^2
    \]
    with $D_0=\{w=0\}$. We then develop this flat coordinate along $\gamma$. Clearly for any $t_*<L$, the developing map is well-defined along $\gamma([0,t_*])$. Our goal is to extend this across the endpoint.
    To see this, we work with a neighborhood of $q\in D_1$. Using the local flat model we can choose a local coordinate near $q$
    \[
(u,r,\theta),\qquad
g=|du|^2+dr^2+r^2d\theta^2,
\qquad D_1=\{r=0\},
\]
where $\theta\in\mathbb R/2\pi\beta'$ for a possibly different cone angle. Then using the geodesic equation under this coordinate and the fact that $\gamma$ reaches $D_1$ in the end, it is not hard to see that the geodesic $\gamma$ must satisfy
\[
\theta(t)=\theta_*,\qquad
r(t)=a(L-t),\quad a>0.
\]
As a result, we conclude the fact that the end part of $\gamma$ can fit into a small angular sector that contains the end point $q$. We may now choose a flat coordinate in this sector, say
\[
H(u,r,\theta)=(u,re^{i\theta}),
\]
which extends continuously across $D_1$.

Now we match two different flat coordinates. One is given by developing along $\gamma$ the flat coordinate near $z_0$, denoted by $F$, and the other is given by $H$ near $q$. By our construction, they overlap in a connected neighborhood of $\gamma(t_*)$. Therefore we can find an affine unitary transform $R$ such that
\[
F=R\circ H.
\]
Hence $\tilde F=R\circ H$ extends the flat coordinate $F$ all the way down to $D_1$, where in this new coordinate $D_1$ is mapped into an affine complex line
\[
P=R\bigl(\mathbb C\times\{0\}\bigr).
\]
The end point $q$ has coordinate $q_{\mathrm{dev}}=(z_0,L\nu)$ for $\vert\nu\vert=1$.

The incoming vertical velocity $(0,\nu)$ cannot be tangent to $P$: otherwise the geodesic $\gamma$, expressed as a straight line in the flat coordinate ending at $q_{\mathrm{dev}}\in P$ would lie in $P$ near its endpoint, contradicting the regularity of the terminal tail. It follows that we can write
\[
P=\{w=az+b\}.
\]
In particular, 
\[
az_0+b=L\nu.
\]
For $z$ nearby $z_0$, consider the Euclidean segment
\[
\sigma_z(t)=\bigl(z,t(az+b)\bigr),\quad 0\le t\le1.
\]
It's not hard to see that these nearby segments lift through the chosen chart, i.e. there exists a normal geodesic $\tilde\sigma_z$ in $Z$ whose developed coordinate is $\sigma_z$. It follows that
\[
\tau(z)\leq\mathrm{Length}(\tilde\sigma_z)=\vert az+b\vert,\quad \tau(z_0)=L=\vert az_0+b\vert.
\]
\end{proof}

    As a corollary of \textbf{Claim 1} and \textbf{Claim 2}, $\tau_M\coloneqq\min\{\tau,M\}$ is a non-negative $\infty$-superharmonic function for every $M>0$. To see this, we fix $z_0\in\mathbb C$. Suppose we have $\tau(z_0)>M$, then by lower-semicontinuity of $\tau$, by possibly shrinking the neighborhood we may assume $\tau_M=M$. The conclusion is immediate in this case. Note that this in particular includes the case when $\tau(z_0)=\infty$. Suppose then $\tau(z_0)\leq M<\infty$. Let $\varphi$ be an arbitrary $C^2$-function defined in a neighborhood of $z_0$ that touches $\tau_M$ from below, i.e. $\varphi\leq\tau_M$ near $z_0$ and $\varphi(z_0)=\tau_M(z_0)=\tau(z_0)>0$. By \textbf{Claim 2}, there exist $a,b\in\mathbb C$ such that
    \[
    \tau_M\leq \tau\leq h\coloneqq\vert az+b\vert,\quad h(z_0)=\tau(z_0)=\tau_M(z_0)>0.
    \]
    In particular, $h$ is smooth near $z_0$, and $h-\varphi$ has a local minimum at $z_0$. It follows that
    \[
    \nabla\varphi(z_0)=\nabla h(z_0)\eqqcolon v,\quad D^2\varphi(z_0)\leq D^2h(z_0).
    \]
    Hence
    \[
    \Delta_\infty\varphi(z_0)=v^T D^2\varphi(z_0)v\leq v^TD^2 h(z_0)v=\Delta_\infty h(z_0)=0,
    \]
    i.e. $\tau_M$ is an $\infty$-superharmonic function.
    
    Therefore, $\tau_M$ is a constant function for every $M>0$ by Theorem \ref{thm--liouville theorem for infinity-superharmonic function}. By taking $M\to\infty$ we conclude that $\tau$ is also a constant. By Lemma \ref{lem--each compoment of divisor in flat space is the Euclidean plane}, $D_0\cong\mathbb C$ is simply-connected, so its normal bundle is trivial. We may fix one normal vector $w$ and translate $D_0$ via normal exponential map. By our discussion above, the minimum existence time for any normal geodesic is uniformly positive, so we get a holomorphically immersed plane which is totally geodesic. Note that we do not claim embeddingness at this moment.
\end{proof}

We define:
\begin{definition}
    A complete regular plane is a holomorphic totally geodesic immersion $F:\mathbb C\to Z^{\circ}$ such that $F^*g=\vert dz\vert^2$.
\end{definition}

Therefore, Proposition \ref{prop--existence of complex regular plane} guarantees the existence of at least one complex regular plane. We then investigate properties of an \textit{arbitrary} complex regular plane.
\begin{proposition}\label{prop--distance between divisor and complete regular plane remains a constant}
    Let $F:\mathbb C\to Z^{\circ}$ be a complete regular plane, and $D_1\subset D$ be any connected component of $D$. Then 
    \[
    u(z)\coloneqq d(F(z),D_1)
    \]
    is a positive constant.
\end{proposition}

\begin{proof}
    Since $D_1$ is closed, the function $u$ must be positive. It is also clear that $u$ is finite and $1$-Lipschitz.

    Fix $z_0\in\mathbb C$ and denote by $x=F(z_0)$. Let $\gamma$ be a minimizing segment realizing $u(z_0)$, and denote by $q\in D_1$ its end point. It's not hard to see the interior of $\gamma$ is contained in $Z^{\circ}$, and it is normal to $D_1$ at $q$.

     Similar to the proof of Proposition~\ref{prop--existence of complex regular plane}, we choose a flat coordinate near $x$ and consider the developing map along the geodesic $\gamma$. The proof there shows that terminal divisor disk $P$, i.e. the image of $D_1$ under developing map, must be affine, so without loss of generality we assume the developed coordinate is $(\zeta,\eta)$ with
     \[
     P=\{\eta=0\}.
     \]
     Now we go back to a neighborhood of $x$. Since $F$ is a holomorphic totally geodesic immersion, in flat coordinate we can write
    \[
    \tilde F(z)=(cz+d,az+b).
    \]
    The function $h(z)=\vert az+b\vert$ is the Euclidean distance between $\tilde F(z)$ and $P$ under the developed coordinate. We claim that $h(z)$ is an upper support of $u(z)$ near $z_0$.

    On one hand, the developed $\gamma$ is a straight line, and must be perpendicular to $P$, so
    \[
    q_{\mathrm{dev}}=(cz_0+d,0).
    \]
    It follows that
    \[
    u(z_0)=\mathrm{Length}(\gamma)=\vert az_0+b\vert=h(z_0).
    \]
    On the other hand, consider the nearby endpoint
    \[
    q_z=(cz_0+d,0)\in P
    \]
    and the perturbed straight line
    \[
\sigma_z(t)
=\bigl(cz+d,\;(1-t)(az+b)\bigr),
\quad 0\le t\le1.
\]
It's not hard to see such a segment lifts to $Z$, so we get
\[
u(z)\leq\mathrm{Length}(\sigma_z)=\vert az+b\vert=h(z)
\]
for $z$ sufficiently close to $z_0$. It follows from argument in the proof of Proposition~\ref{prop--existence of complex regular plane} that $u$ must be a constant.
\end{proof}
\begin{remark}
     If a positive constant $c$ has an upper support $\vert az+b\vert$ with equality at a point, then we must have $a=0$. Therefore it follows that the tangent line of $F$ is parallel to the tangent line of $D_1$ under parallel transport along the minimizing geodesic $\gamma$.
\end{remark}

\begin{corollary}\label{cor--every complete regular plane has a uniform positive distance to the divisor}
    Every complete regular plane has a uniform positive distance to the full divisor $D$, i.e.
    \[
    d(F(z),D)\equiv\delta_F>0.
    \]
    Note that at this moment, we allow the possibility that $D$ has infinitely many components.
\end{corollary}
\begin{proof}
    For each connected component $D_i\subset D$, Proposition~\ref{prop--distance between divisor and complete regular plane remains a constant} implies that
    \[
    d(F(z),D_i)\equiv \delta_{D_i}.
    \]
    Therefore
    \[
    d(F(z),D)=\inf_{i}\delta_{D_i}=d(F(0),D).
    \]
    The latter is positive, since $D$ is closed. Note that this does not require finiteness of components of $D$.
\end{proof}

Now we are ready to prove the global rigidity theorem:
\begin{proof}[Proof of Theorem \ref{thm--liouville theorem}]
    As mentioned above, the idea is to start with a horizontal vector $v$ near a connected component of $D$ and try to parallel extend $v$ to the whole $Z^{\circ}$. The key obstruction is the potential non-commutative monodromy along meridians around different components of $D$, which will be eliminated by using Corollary \ref{cor--every complete regular plane has a uniform positive distance to the divisor}. The proof will be divided into several steps.

    \noindent\textbf{Step 1}. Along any chosen path in $Z^{\circ}$, the transported tangent plane remains the tangent plane of a complete regular plane.
    
    By Proposition \ref{prop--existence of complex regular plane}, we can choose a complete regular plane $F_0:(\mathbb C,\omega_0)\hookrightarrow(Z^{\circ},\omega)$, which is constructed by a small normal translation of $D_0\subset D$. We also fix a horizontal vector $ 0\neq v\in dF_0(T_0\mathbb C)$. For any path $\gamma$ contained in $Z^{\circ}$, we write $P_\gamma$ for the parallel transport along $\gamma$. We also denote by $x=\gamma(0)$ and $y=\gamma(1)$.

    For any given $t\in[0,1]$, suppose there already exists a complete regular plane $F_t$ passing through $\gamma(t)$. Then by Corollary \ref{cor--every complete regular plane has a uniform positive distance to the divisor}, there exists a positive $\delta_{F_t}$, such that the normal exponential map
    \[
    \Psi_{F_t}:\mathbb C\times B_{\mathbb C}(0,\delta_{F_t})\to Z^{\circ}
    \]
    is well-defined and satisfies
    \[
    \Psi_{F_t}^*g=\vert dz\vert^2+\vert dw\vert^2.
    \]
    In particular, each slice $z\mapsto \Psi_{F_t}(z,w)$ is another complete regular plane.

    On the other hand, the distance gap $\delta_{F_t}$ is \textit{uniform} in $t$. This uses the stronger claim in Corollary \ref{cor--every complete regular plane has a uniform positive distance to the divisor} that the distance from $F_t(z)$ to $D$ is a \textit{constant} function in $z$, i.e.
    \[
    \delta_{F_t}=d(\gamma(t),D)\geq\min_{t\in[0,1]}\{d(\gamma(t),D)\}>0.
    \]
    Since $\gamma$ is parametrized by a compact interval, we can parallel extend $F_0$ to complete regular planes $F_t$ through every point $\gamma(t)$ in the curve. In particular, we conclude that $T_y F_1=P_\gamma (T_x F_0)$ and $P_\gamma v\in T_y F_1$. Note that the argument works for \textit{any} chosen curve in $Z^{\circ}$, including paths winding around divisor components.

    \noindent\textbf{Step 2}. Suppose the end point $y=\gamma(1)$ is sufficiently near another component $D_1$, then the transported plane $F_1$ must be horizontal there. As a result, the holonomy along a small meridian based on $y$ must fix $P_\gamma v$.

    By Proposition \ref{prop--distance between divisor and complete regular plane remains a constant}, the distance
    \[
    u_{F_1}\coloneqq d(F_1(z),D_1)\equiv \delta_{F_1}>0.
    \]
    We then choose a local flat coordinate $(w_1,w_2)$ near $D_1$ containing $y$, such that $\vert w_1\vert$ measures the distance to the divisor $D_1$. Since $F_1$ is a holomorphic totally geodesic immersion, it must be affine and we can write
    \[
    w_1(F_1(z))=az+b.
    \]
    It follows that $\vert az+b\vert$ is locally a constant, so $a$ must be zero. Therefore the tangent plane of $F_1$ must be parallel to $D_1$.

    In particular, given any small meridian $\mu_{D_1}$ around $D_1$ near $y$, its holonomy fixes every horizontal vector. Since by \textbf{Step 2} we know $P_\gamma v$ is horizontal, it follows that
    \[
    P_{\mu_{D_1}}P_\gamma v=P_\gamma v. 
    \]
    Equivalently, we have
    \[
    P_{\gamma^{-1}}P_{\mu_{D_1}} P_\gamma v=v,
    \]
    i.e. the parallel transport along every conjugate meridian fixes the original vector $v$.

    \noindent\textbf{Step 3}. The universal cover admits a metric splitting.

    Let $\pi:\widetilde Z\to Z$ be the universal covering map. Since $\pi$ is a local biholomorphism, the local geometry of $\tilde Z$ is the same as $Z$ mentioned above. In particular, there is a smooth divisor $\tilde D$ in $\tilde Z$, and a smooth flat K\"ahler metric $\omega_{\tilde Z}$ on $\tilde Z\setminus\tilde D$. The metric completion of $\omega_{\tilde Z}$ is given by $\tilde Z$, so in particular it is complete.

    By standard argument, we see that $\pi(B_{\tilde Z}(\tilde p,r))=B_{Z}(p,r)$ for any $r>0$. Using the area formula for Lipschitz maps we then get
    \[
        \begin{aligned}
            \mathrm{Vol}(B_{\tilde Z}(\tilde p,r))&=\int_Z\#(B_{\tilde Z}(\tilde p,r)\cap\pi^{-1}(y))d\mu_Z(y)\\
            &\geq\mathrm{Vol}(B_Z(p,r))\geq\kappa r^4,
        \end{aligned}
        \]
        i.e. $\widetilde Z$ also has Euclidean volume growth. Therefore, all the discussion above applies equally to $\widetilde Z$.

        Since $\pi_1(\widetilde Z)=\{1\}$, by Van Kampen's theorem, the fundamental group of $(\widetilde Z)^{\circ}$ is normally generated by small meridians along different components of $\tilde D$. Therefore by \textbf{Step 3}, the monodromy on $(\widetilde Z)^{\circ}$ fixes the horizontal vector $v$ we start with, so there are global parallel orthonormal real holomorphic vector fields $V, JV$ on $(\widetilde Z)^{\circ}$, which are horizontal near divisor. We may assume $\vert V\vert_g=\vert JV\vert_g\equiv 1$.

        Now define
        \[
        \alpha_1=V^{\#},\quad \alpha_2=(JV)^{\#}.
        \]
        Using the local model it is not hard to see they extend across the divisor as closed $1$-forms. By simply-connectedness of $\widetilde Z$, we can integrate them to get two global functions $f_1,f_2$ on $\widetilde Z$. Denote by $f=f_1+\ii f_2:\widetilde Z\to\mathbb C$, and it's easy to see that $f$ is holomorphic.

        Both $V$ and $JV$ have complete flows. In fact, let $\gamma$ be any integral curve of one vector field. Since it has unit length, we must have
        \[
        d(\gamma(s),\gamma(t))\leq\vert s-t\vert.
        \]
        Therefore if the maximal existence time $T$ is finite, the sequence $\{\gamma(t)\}_{t\to T^-}$ would be Cauchy. The completeness of $\widetilde Z$ implies that the limit exists, and the local flat model guarantees the continuation of the integral curve.

        On the other hand, two vector fields commute:
        \[
        [V,JV]=\nabla_{V}(JV)-\nabla_{JV}V=0,
 \]
 since they are all parallel. This defines an isometric action
 \[
\Phi:\mathbb C\times \widetilde Z\longrightarrow \widetilde Z,
\]
and it is not hard to see that
\begin{equation}\label{equa--relation between f and Phi}
    f(\Phi_a(p))=f(p)+a.
\end{equation}
Set
\[
\Sigma=f^{-1}(0).
\]
By \eqref{equa--relation between f and Phi}, we know that $\Phi_{-f(p)}(p)\in\Sigma$ for any $p$, so in particular $\Sigma$ is non-empty. Moreover, since $df\neq 0$ everywhere, the inverse image $\Sigma$ is a smooth complex curve.

Now consider
\[
\Theta:\mathbb C\times\Sigma\longrightarrow \widetilde Z,
\qquad
\Theta(a,p)=\Phi_a(p).
\]
By \eqref{equa--relation between f and Phi} we can construct an explicit holomorphic inverse
\[
\Theta^{-1}(p)=(f(p),\Phi_{-f(p)}(p)).
\]
Hence $\Theta$ is a global biholomorphism. In particular, since $\widetilde Z$ is connected, the factor $\Sigma$ is also connected. Using the description of $V$ and $JV$, one can easily check that
\[
\Theta^*g=\vert da\vert^2+g_\Sigma
\]
holds on the regular set.

\noindent\textbf{Step 4}.
 Identify $\Sigma$ with $\mathbb C_{\beta_1,\cdots,\beta_l}$. 

The splitting shows that $\Sigma$ is complete and simply connected. Moreover, the volume growth of $\widetilde Z$ and Bishop--Gromov comparison give
\[
cR^2\leq \mathrm{Area}(B_\Sigma(o,R))\leq \pi R^2,\qquad R>0.
\]
Thus $\Sigma$ is noncompact. The upper bound allows us to construct a sequence of logarithmic cutoffs, such that $\eta_j$ is supported on $B_\Sigma(o,2j)$, $\eta_j\equiv 1$ on $B_\Sigma(o,j)$ and $\int\vert\nabla \eta_j\vert^2\to 0$. The usual integration-by-parts argument then shows that every bounded harmonic function on $\Sigma$ must be constant. By the uniformization theorem, we conclude that $\Sigma\cong\mathbb C$.

It remains to prove that the cone set is finite. Suppose not, so we can choose a sequence of cone points $p_j$ with $r_j=d_\Sigma(o,p_j)\to\infty$. Consider the rescaled metric $g_j=r_j^{-2}g_\Sigma$. Since $\Sigma$ is a non-collapsed Alexandrov space, its asymptotic-cone exists uniquely as a metric cone. The non-collapsing condition implies that the singular set is of codimension two, so it must be the flat cone $\mathbb C_\alpha$ with $\alpha>0$. 

By passing to a subsequence, we can assume
\[
p_j\longrightarrow p_\infty\in\mathbb C_\alpha,\quad d(0,p_\infty)=1.
\]
In particular, $p_\infty$ is a regular point in $\mathbb C_\alpha$, so has Euclidean volume ratio. On the other hand, it arises as a limit of cone points, where the local volume ratio is upper bounded by $\beta_j\leq\gamma<1$, contradiction! Thus $\Sigma$ is a flat conical metric on $\mathbb C$ with finitely many cone points, as required.

\noindent\textbf{Step 5}. Classify isometries of $\mathbb C\times\mathbb C_{\beta_1,\cdots,\beta_l}$ and conclude that $\widetilde Z=Z$.

Finally, we rule out the necessity of passing to the universal cover. The key is to use the Euclidean volume growth condition.

Since $\widetilde Z\cong\mathbb C\times\mathbb C_{\beta_1,\cdots,\beta_l}$, we know the regular set is convex. It follows that we have volume ratio upper bound
\[
\mathrm{Vol}\big( B_{\widetilde Z}(o,R)\big)\leq\frac{\pi^2}{2}R^4.
\]
Then a classical technique from \cite{li86} and \cite{anderson90} shows that the deck group $\Gamma$ must be finite. In fact, let 
\[
F=\{\gamma_1,\cdots,\gamma_m\}\subset\Gamma
\]
be any finite subset of $\Gamma$. Set 
\[
D_F\coloneqq\max_{\gamma\in F}d(\tilde o,\gamma\tilde o).
\]
For each $x\in B_Z(o,R)$, choose a lift $\tilde x\in B_{\tilde Z}(\tilde o, R)$. Then its translation satisfies
\[
d(\tilde o,\gamma_i\tilde x)\leq d(\tilde o,\gamma_i\tilde o)+d(\gamma_i\tilde o,\gamma_i\tilde x)<R+D_F.
\]
Therefore every such $x$ has at least $m$ lifts in $B_{\tilde Z}(\tilde o, R+D_F)$. It follows that
\[
m\mathrm{Vol}(B_Z(o,R))\leq\mathrm{Vol}(B_{\tilde Z}(o,R+D_F)).
\]
By taking $R\to\infty$, we obtain an upper bound
\[
m\leq\frac{\pi^2}{2\kappa}.
\]
Since $F$ is arbitrary, $\Gamma$ must be finite.

Without loss of generality, we may assume $l\geq 1$. Every isometry must preserve the parallel vector fields, so must be a product
\[
\gamma(z,w)=(a_\gamma z+b_\gamma,\psi_\gamma(w)),\quad \vert a_\gamma\vert=1.
\]
Since $\psi_\gamma$ is a biholomorphism of $\mathbb C$, we must have
\[
\psi_\gamma(w)=c_\gamma w+d_\gamma.
\]
Note that every $\psi_\gamma$ permutes the finite cone set, so it must fix the affine barycenter
\[
w_*=\frac{1}{l}\sum_jp_j.
\]
If $a_\gamma\neq 1$, then $\gamma$ must contain a fixed point
\[
(\frac{b_\gamma}{1-a_\gamma},w_*),
\]
contradicting freeness of the action. Therefore every deck transformation $\gamma$ has $a_\gamma=1$. On the other hand, if $b_\gamma=0$, then $(0,w_*)$ is a fixed point, so $\gamma$ has to be the identity. As a consequence, every non-trivial deck transformation must translate the first factor by a non-zero number $b_\gamma$, so cannot be finite order. It follows that $\Gamma=\{\mathrm{id}\}$.
\end{proof}

\subsection{Compactness within the regularity scale}\label{subsec--compactness within the regularity scale}

The proof of Theorem~\ref{thm--epsilon regularity for angle<1} proceeds by contradiction and is
based on a standard blow-up analysis, an idea going back to \cite{anderson90}. Therefore, we need to first study compactness of conical cscK metrics within the regularity scale. 

Suppose that we are given a sequence $(X_j, D_j, \omega_j, p_j)\in \mathcal S( K, \epsilon, \gamma)$ with $$\mr_{A, \sigma}(p_j)\geq  1.$$ By definition we may work with a fixed polydisk $\mathbb P_1$ under the holomorphic coordinates $(z_1, z_2)$, and we have uniform bounds
\begin{equation} \label{eqn3-4}
C^{-1}\omega_0\leq \omega_j	\leq C F_j\omega_0.
\end{equation}
On the other hand, by the key upper gap of cone angle, we also have a uniform bound on the number of colliding sheets $$N_j<(1-\gamma)^{-1}.$$ 
 Therefore, by passing to a subsequence we may assume $N_j$ is fixed and  the $\R$-divisor $D_j$ converges in the Hausdorff sense (with respect to $\omega_0$) to a $\R$-divisor $$D_\infty=\sum_{l=1}^{N_\infty}(1-\beta_{\infty, l})D_{\infty, l}. $$
 Notice that in this process different components of $D_j$ may come together, so $N_\infty$ may be strictly smaller than $N_j$.  Each $D_{\infty, l}$ is again a graph, so is in particular smooth. By assumption we also have 
 $$\sum_{l=1}^{N_\infty} (1-\beta_{\infty, l})\leq 1-\sigma.$$
 
 The following observation is elementary but important for us:
 \begin{lemma}\label{lem:locally smooth}
For $l\neq l'$, $D_{\infty,l}$ and $D_{\infty, l'}$ do not intersect. 
\end{lemma}

 \begin{proof}
Suppose $D_{\infty,l}$ and $D_{\infty, l'}$ are given by the graph of functions $f_{l}$ and $f_{l'}$ respectively. By definition for $j$ large there are corresponding functions $f_{j,l}$ and $f_{j, l'}$ which converge to $f_l$ and $f_{l'}$ respectively.  If $D_{\infty,l}$ and $D_{\infty, l'}$ intersect, then $f_l-f_{l'}$ has an isolated zero, and it follows from Rouch\'e's theorem that for $j$ large $f_{j, l}-f_{j,l'}$ must also have a zero, contradicting the fact that $D_j$ is smooth. \end{proof}

 Then we have the following smooth convergence away from divisors:
 
 \begin{lemma}\label{lem--generic convergence under regularity scale for angle<1}
     By passing to a subsequence  we may assume that $\omega_j$ converges to a positive closed current $\omega_\infty$ on $\mathbb P$. Moreover, the convergence is $C^\infty_{\loc}$ on
$\mathbb P\setminus\supp D_\infty$.
 \end{lemma}
 \begin{proof}
The proof is standard. Choose $p_0>1$ such that
$p_0(1-\sigma)<1$, so we have a uniform integrability of
$|w-a|^{-2p_0(1-\sigma)}$ on bounded disks. Then by H\"older's inequality in the transverse variable, we get:
\[
 \sup_j\int_{\mathbb P}F_j^{p_0}\,\omega_0^2<\infty.
\]
As a result, if we regard $\omega_j$ as positive closed currents, by \eqref{eqn3-4} their coefficients are uniformly bounded
in $L^{p_0}(\mathbb P,\omega_0^2)$. By weak compactness of current, we may extract a subsequence converging to a positive closed current
$\omega_\infty\geq C^{-1}\omega_0$.

For any $U\Subset\mathbb P\setminus\supp D_\infty$, by \eqref{eqn3-4} we have $C^2$-estimate:
\[
C_U^{-1}\omega_0\leq\omega_j\leq C_U\omega_0
\]
for all sufficiently large $j$. The $C^{\infty}_{\mathrm{loc}}$-convergence then follows from the elliptic cscK equation.

\end{proof}

 Since each $\omega_j$ is cscK, by the Lemma~\ref{lem--generic convergence under regularity scale for angle<1} we see that $\omega_\infty$ is a cscK metric away from $D_\infty$. Globally we have:
  \begin{equation}
      \omega_\infty^2=e^{\rho_\infty}F_\infty \omega_0^2
  \end{equation}
  for a bounded function $\rho_\infty$ which is smooth away from $D_\infty$.

Next we compare the distance under the given holomorphic chart:
\begin{lemma}[Bi-H\"older equivalence]\label{lem-distance biholder bound under regularity scale}
	By possibly shrinking $U$, there are constants $C>0$ independent of $j$, such that for all $j$ large we have:
	\begin{equation} \label{eqn:uniform biholder}
    C^{-1}d_{\omega_0}\leq d_{\omega_j}\leq Cd_{\omega_0}^{\sigma}.	
	\end{equation}

\end{lemma}
\begin{proof} 
Denote by $d_{\omega_j,\mathbb P}$ the intrinsic length distance on $\mathbb P\setminus D_j$, extended across $D_j$ by completion, i.e. the infimum is taken over curves staying in $\mathbb P$. We first derive \eqref{eqn:uniform biholder} for $d_{\omega_j,\mathbb P}$, i.e.
\begin{equation} \label{eqn:uniform biholder for local intrinsic metric}
    C^{-1}d_{\omega_0}\leq d_{\omega_j,\mathbb P}\leq Cd_{\omega_0}^{\sigma}.	
	\end{equation}
Using \eqref{eqn3-4}, it suffices to show that 
\begin{equation}
    d_j\leq C d_{\omega_0}^{\sigma},
\end{equation}where $d_j$ denotes the intrinsic distance on $\mathbb P$ induced by $F_j\omega_0$. Given two points $p_i=(w_i, z_i)\in \mathbb P$. Let $p_{1,2}=(w_1, z_2)$ There are two cases:
\begin{itemize}
    \item $d_j(p_{1,2},p_2)\geq \frac{1}{2}d_j(p_1,p_2)$. Then it is enough to show that $d_j(p_{1,2},p_2)\leq Cd_{\omega_0}^{\alpha}(p_{1,2},p_2)$. So it is reduced to the one dimensional case. For the one dimensional case, it is basically reduced to the following problem: 
    \begin{equation}\label{eq--one dimensional distance}
      \sup_{r\in (0,1)}\left( r^{-\sigma} \sup_{p_i\in \mathbb C}\int_0^r\prod_{i=1}^N|s-p_i|^{\beta_i-1}ds\right)\leq C,
    \end{equation}where $\sum_{i=1}^N(1-\beta_i)\leq 1-\sigma.$ The left-hand-side of \eqref{eq--one dimensional distance} can be bounded by $N\cdot\sup_{r\in (0,1)}\left( r^{-\sigma} \sup_{p\in \mathbb C}\int_0^r|s-p|^{\sigma-1}ds\right)$. Then this follows from a direct computation. 
    \item $d_j(p_{1,2},p_1)\geq \frac{1}{2}d_j(p_1,p_2)$. Let $\gamma$ denote the segment joining the points $p_{1,2}$ and $p_1$ then we know that 
    \begin{equation}
        r:=\mathrm{length}(\gamma)= d_{\omega_0}(p_{1,2}, p_1)
    \end{equation}In this case, we need an average argument and we are going to show that 
    \begin{equation}
        \frac{1}{r^2}\int_{|w-w_1|\leq r}\int_{\gamma}\prod|w-f_l(\underline z)|^{\beta_l-1} ds \ii d w\wedge d \bar w\leq C r^{\sigma}
    \end{equation}Indeed this follows from the Fubini theorem and \eqref{eq--one dimensional distance}. Therefore there exists $w'\in \mathbb C$ with $|w'-w_1|\leq r$ and  points $p'=(w', \underline z_2)$ and $q'=(w',\underline z_1)$ such that 
    \begin{equation}
        d_j(p',q')\leq C r^{\sigma}.
    \end{equation}Then we obtain 
    \begin{equation}
        d_j(p_{1,2},p_1)\leq d_j(p_{1,2}, p')+d_j(p',q')+d_j(q', p_1)\leq C r^{\sigma},
    \end{equation}where the last inequality uses the estimates from the previous case.
\end{itemize}
    By \eqref{eqn:uniform biholder for local intrinsic metric},
by possibly shrinking $U$ we may assume its $d_{\omega_j,\mathbb P}$-diameter is less than $$\tfrac12\sqrt c\,\operatorname{dist}_{g_0}(\overline U,\partial\mathbb P).$$ Since $\omega_j\geq c\omega_0$, almost minimizing curves with endpoints in
$\overline U$ stay in a fixed compact subset of $\mathbb P$. Thus the ambient and intrinsic distances agree on $U$.

\end{proof}

\begin{lemma}\label{lem:local-metric-identification}
On a smaller polydisc $U\Subset\mathbb P$, the distances $d_{\omega_j}$ converge uniformly to $d_{\omega_\infty}$ on $\overline U\times\overline U$.
\end{lemma}
\begin{proof}

For any fixed path, by smooth convergence away from $D_\infty$ and the estimate \eqref{eqn:uniform biholder} at the endpoints, it is not hard to see that
\[
\limsup_j d_{\omega_j}\leq d_{\omega_\infty}.
\]

Conversely, we fix a constant $g_0$-unit holomorphic covector $\ell$ and denote by $h_j=|\ell|_{\omega_j}^2$ and $h=|\ell|_{\omega_\infty}^2$. By the metric lower bound, all $h_j$ are uniformly bounded and converge to $h$ away from $D_\infty$. 

By Bochner's formula, we have $\Delta_{g_j}h_j\geq-C|\Ric(g_j)|$ on regular set, which also weakly extends across $D_j$ by Lemma~\ref{lem-differential inequality across divisor}. On a Euclidean ball $B_{2r}\Subset\mathbb P$, we apply Moser iteration, say Remark~\ref{rem-moser-inhomogeneous}, to $(h_j-\sup_{B_{2r}}h)_+$ on metric balls of radius $\sqrt c\,r$ centered in $B_r$:
\[
\sup_{B_r}h_j\leq\sup_{B_{2r}}h
  +Cr^{-2}\|h_j-h\|_{L^2(B_{2r},dV_{g_j})}+Cr^{2-4/p},
\quad p>2.
\]
Let $j\to\infty$ and then $r\to0$, using the continuity of $h$ we obtain:
\begin{equation}\label{eq:local-inverse-metric-comparison}
g_j^{-1}\leq g_\infty^{-1}+o(1)g_0^{-1}.
\end{equation}

Now fix $y,z\in\overline U$. We then choose a subsequence realizing the limit $\liminf_j d_{\omega_j}(y,z)$. Since $g_j\geq cg_0$, we can take limit of the sequence of almost minimizing curves from $y$ to $z$. Denote by $\gamma$ the limit curve. On a ball where such curves appear, by \eqref{eq:local-inverse-metric-comparison} we have lower bound $g_j\geq g_\varepsilon:=(g^{-1}+\epsilon g_0^{-1})^{-1}$ for fixed $\epsilon>0$ and all large $j$. It follows that:
\[
d_{\omega_\infty}(y,z)\leq L_g(\gamma)
  =\sup_{\varepsilon>0}L_{g_\varepsilon}(\gamma)
  \leq\liminf_j d_{\omega_j}(y,z),
\]
where the middle equality follows from the local cone model. 
\end{proof}

We also have volume convergence under regularity scale:
\begin{lemma}[Volume convergence]\label{lem--volume convergence under regularity scale for angle<1}
    For every compact measurable subset $Q$, we have volume convergence:
\begin{equation}\label{eqn:volume convergence}
\lim_{j\to\infty}\int_Q\omega_j^2=\int_Q\omega_\infty^2.
\end{equation}
\end{lemma}
\begin{proof}
    This follows from the fact that the volume densities are uniformly bounded in $L^{p_0}$ for some
$p_0>1$ and converge smoothly away from $D_\infty$.

\end{proof}

The following regularity theorem for limit metric will be proved later in Section \ref{subsec-regularity of limit under regularity scale for angle<1}, thus completing the convergence theory under regularity scale. 
 \begin{theorem}[Regularity theorem]\label{thm--regularity of limit space under regularity scale for angle<1}
 	$\omega_\infty$ is a conical cscK metric.  
 \end{theorem}

Note that the proof of $\epsilon$-regularity theorem does not require the full strength of Theorem~\ref{thm--regularity of limit space under regularity scale for angle<1}. In fact, Proposition \ref{prop--local flat rigidity} can be regarded as a special case of Theorem~\ref{thm--regularity of limit space under regularity scale for angle<1}, and would be sufficient for the proof of Theorem~\ref{thm--epsilon regularity for angle<1}. Since the proof of $\epsilon$-regularity is more in the spirit of this Section, we choose to first finish the proof of Theorem~\ref{thm--epsilon regularity for angle<1} in Section~\ref{subsec--epsilon regularity for angle<1} and postpone the proof of Theorem~\ref{thm--regularity of limit space under regularity scale for angle<1} to Section~\ref{subsec-regularity of limit under regularity scale for angle<1}.

 \

\subsection{Proof of Theorem \ref{thm--epsilon regularity for angle<1}}\label{subsec--epsilon regularity for angle<1}

We are now ready to prove the $\epsilon$-regularity theorem. Let $\kappa=\kappa(K)>0$ be the volume non-collapsing constant given by the uniform Sobolev bound.
We also fix $\sigma<\kappa/(2\pi^2)$ and $A$ sufficiently large, to be
chosen below. Suppose the conclusion fails, then we can find a sequence $(X_j,D_j,\omega_j,p_j)\in\mathcal S(K,j^{-1},\gamma)$ with
$\mr_{A,\sigma}(p_j)\to0$.

\noindent\textbf{Step 1}. Take a flat blow-up limit.

By Perelman's point selection argument, we can choose $q_j$ such that
\[
\frac{r_j}{b_j}\to 0,\qquad \mr_{A,\sigma}\geq r_j/4\ \text{on}\ B(q_j,b_j/2)
\]
where $r_j=\mr_{A,\sigma}(q_j)$ and $b_j=1/2-d(p_j,q_j)$. We then consider the rescaled metric $r_j^{-2}g_j$, so by abusing notation we have:
\[
 \mr_{A,\sigma}(p_j)=1,\qquad
 \mr_{A,\sigma}\geq\tfrac14\text{ on }B(p_j,R_j),\qquad
 R_j=\frac{b_j}{2r_j}\to\infty.
\]

By the distance bound in Lemma~\ref{lem-distance biholder bound under regularity scale} and the gluing lemma in
\cite[Lemmas~5 and~7]{CDSIII}, the blow-up limit $Z$ would be a smooth complex surface. The divisors also converge as analytic cycles, and by Lemma~\ref{lem:locally smooth} the limit divisor is smooth. Moreover, by discussion in Section~\ref{subsec--compactness within the regularity scale}, the metric converges smoothly away from divisors, and is thus generically flat by our contradiction assumption. As a result, by Proposition~\ref{prop--local flat rigidity} the limit metric is locally the model flat metric. 

 By Lemma~\ref{lem--volume convergence under regularity scale for angle<1} and the uniform non-collapsing condition, we know that
\[
\Vol(B(p,R))\geq\kappa R^4,\quad\forall R>0.
\]
Hence by Theorem~\ref{thm--liouville theorem}, it must be the standard model:
\begin{equation}\label{eq:flat-product-global}
     Z=\mathbb C\times\mathbb C_{\beta_1,\ldots,\beta_l}.
\end{equation}

\noindent\textbf{Step 2}. Transfer a larger holomorphic chart.

Since the complex structure converges smoothly, we can apply $\bar\partial$-estimates to perturb the global holomorphic coordinate, so that we can embed a holomorphic coordinate ball $\mathbb P_{10}$ into $X_j$. 

We claim that the divisors are again graphic on this larger holomorphic chart. To see this, we consider the projection to the $z$-coordinate and restrict it to $\pi_j:D_j\vert_{\mathbb P_{10}}\to B_{10}\subset\mathbb C$. Since the local convergence to $D_\infty$ is graphic in the original coordinate, it is not hard to see that $\pi_j$ is a proper unramified map with constant degree\footnote{Note that at this step, we use the crucial fact that the convergence of $D_j$ is locally graphic. To see its role, consider the convergence $\{z^2=\epsilon w^3\}$ as $\epsilon\to 0$, where the limit is a flat line with multiplicity, but the convergence before limit cannot be improved to graphic convergence.}. Since $B_{10}\subset\mathbb C$ is simply-connected, $\pi_j$ is a disjoint union of biholomorphisms. Their inverse gives the desired graphic equation of $D_j$ on the larger chart $\mathbb P_9$.

\noindent\textbf{Step 3}. Recover the metric bounds, thus deriving contradiction.

We choose $R>2$ sufficiently large to be determined below. Rescaling the product coordinates
in \eqref{eq:flat-product-global} and centering them at $p$, we have
\[
 R^{-2}\omega_Z=\frac{\ii}{2}
       \left(dz\wedge d\bar z+F_\infty\,dw\wedge d\bar w\right),
 \quad F_\infty=\prod_k|w-c_k|^{-2(1-\beta_k)},\quad |c_k|<1.
\]
Denote by $\widehat\omega_j=R^{-2}\omega_j$ in these coordinates.

We write
\[
 \widehat\omega_j^2=e^{\rho_j}F_j\omega_0^2,
 \qquad F_j=\prod_k|w-f_{j,k}(z)|^{-2(1-\beta_{j,k})}.
\]
By definition of regularity scale, we then have estimate on $\mathbb P_8$:
\[
 \widehat\omega_j\geq B^{-1}\omega_0,\qquad |\rho_j|\leq B.
\]
Here $B$ is uniform on $j$, but may depend on the initial choice $A$, thus being not universal. To derive contradiction, we need to improve this bound to be universal.

Using the distance comparison in Lemma~\ref{lem-distance biholder bound under regularity scale} and Proposition~\ref{prop-uniform bounds in Ric L^p when energy is small}, we have:
\[
 \|\Ric_{\widehat\omega_j}\|_{L^4(\mathbb P_7)}\to0,
 \quad S(\widehat\omega_j)\to0.
\]

On the other hand, for any of coordinate $u=z,w$, the limiting product metric satisfies $|du|\leq C_0$
on $\mathbb P_8$ for some universal constant $C_0$ independent of $A$. Consider
$v_j=(|du|_{\widehat\omega_j}-C_0)_+$, so using the rough metric bounds and the smooth convergence away from the divisor, it is not hard to see that:
\[
 \|v_j\|_{L^2(\mathbb P_7,\widehat\omega_j^2)}
 +\|\rho_j\|_{L^2(\mathbb P_7,\widehat\omega_j^2)}\to 0.
\]
By the Bochner formula and the cscK equation, we have the weak inequality:
\[
 \Delta_{\widehat\omega_j}v_j\geq-CB|\Ric_{\widehat\omega_j}|,
 \quad
 \Delta_{\widehat\omega_j}\rho_j=-S(\widehat\omega_j).
\]
Thus by Moser iteration, say Remark~\ref{rem-moser-inhomogeneous}, we then have improved bound:
\[
 \sup_{\mathbb P_6}v_j+\sup_{\mathbb P_6}|\rho_j|\to 0.
\]
It follows that $\widehat\omega_j\geq C^{-1}\omega_0$ on $\mathbb P_6$ for some universal $C$ independent of $A$. Now we can choose $A>C$ at the beginning. For large $j$, the rescaled chart on $\mathbb P_1$ satisfies all the regularity-scale conditions for $\widehat\omega_j$, so $\mr_{A,\sigma}(p_j)\geq R>1$ for
$\omega_j$, contradicting our choice of $p_j$.

\subsection{Regularity of limit space under regularity scale}\label{subsec-regularity of limit under regularity scale for angle<1}
Now we come to the proof of Theorem \ref{thm--regularity of limit space under regularity scale for angle<1}. 

Since the result is local, without loss of generality we may work on the polydisk $\mathbb P_{10}$ and assume that the limit $\R$-divisor $D_\infty$ has only one component so is of the form $(1-\beta)D$. Suppose also that $D$ is defined by the equation $\{w=0\}$. For simplicity of notation we denote $\omega=\omega_\infty$, and it suffices to prove that  $\omega$ is conical at the origin. 

Notice that we have 
\begin{equation}\label{eqn:gradient bound on holo coordinates in the limit}
\sup_{\mathbb P_{10}} |dz_\alpha|\leq C, \alpha=1,2.
\end{equation}
Denote by $\mb$ the model cone metric. Then it follows that 
\begin{equation}\label{eqn:volume form equality}
    \omega^2=e^{\rho}\mb^2,
\end{equation}
for a bounded function $\rho$. It follows that we have 
\begin{equation}\label{eqn:rough equivalence bound}
    C^{-1}\omega_0\leq \omega\leq C |w|^{2\beta-2}\omega_0.
\end{equation}
On the other hand, by Proposition \ref{prop-uniform bounds in Ric L^p when energy is small} and smooth convergence away from $D$, we also have
\[
 \int_{\mathbb P_9\setminus D}|\Ric_\omega|^p\omega^2<\infty,\quad \forall p>0.
\]
The Sobolev inequality also passes to the limit for functions supported away from $D$. 

\begin{lemma}\label{lem:bounded potential}
On $\mathbb P_8$ we can write
\[
 \omega=\sqrt{-1}\partial\bar\partial\phi
\]
for a bounded continuous plurisubharmonic function $\phi$.
\end{lemma}
\begin{proof}
By the $\partial\bar\partial$-lemma for closed $(1,1)$-current \cite[Chapter III, Proposition 1.19]{Demailly}, we can choose a local potential $\phi$ of $\omega$ on $\mathbb P_9$, which is smooth on $\mathbb P_9\setminus D$. Denote by $\mu$ its distribution Laplacian with respect to Euclidean metric. Since $\phi$ is psh, $\mu$ is a positive degree zero distribution, i.e. a Radon measure. Moreover, on $\mathbb P_9\setminus D$ it has density function
\begin{equation}\label{equa:dmu as density function away from divisor}
d\mu=4(g_{z\bar z}+g_{w\bar w})d\mu_{\omega_0}.
\end{equation}

By the proof of Lemma~\ref{lem--generic convergence under regularity scale for angle<1}, we know that $\omega$ has $L^{p_0}$-coefficients for some $p_0>1$. It follows that $\mu(D)=0$, so \eqref{equa:dmu as density function away from divisor} holds globally on $\mathbb P_9$. By \eqref{eqn:rough equivalence bound}, we can then conclude that:
\[
 0\leq\mu\leq C|w|^{2\beta-2}dV_0,\quad
 \mu(B_{\omega_0}(x,r))\leq Cr^{2+2\beta}.
\]

Now we use the Euclidean Green function. We decompose $B_{\omega_0}(x,r)$ into dyadic annuli with radii $2^{-j}r$, so
\begin{equation}
\begin{aligned}\label{equa:kernel estimate for dmu}
\int_{B_{\omega_0}(x,r)}\frac{d\mu(y)}{|x-y|^2}
&\leq \sum_{j=0}^\infty
  (2^{-j-1}r)^{-2}\,\mu(B_{\omega_0}(x,2^{-j}r))\\
&\leq C r^{2\beta}\sum_{j=0}^\infty 2^{-2\beta j}
\leq C_\beta r^{2\beta}.
\end{aligned}
\end{equation}
Let $\chi$ be a compactly supported cut-off that is equal to one near $\overline{\mathbb P}_8$, and consider $u=\Gamma*(\chi\mu)$, where $\Gamma$ is the Green function considered above. Then we claim that $u$ must be continuous. 

To see this, we define
\[
u_r(x)=-\frac{1}{4\pi^2}\int_{\mathbb P_9}
\frac{\chi d\mu(y)}{\max\{|x-y|,r\}^{2}}.
\]
Since the truncated kernel is bounded and continuous, its potential $u_r$ is continuous. The estimate \eqref{equa:kernel estimate for dmu} then implies that
\[
\sup_{x\in\mathbb P_8}|u(x)-u_r(x)|\leq C_\beta r^{2\beta}\to 0,\quad \text{as}\ r\to 0.
\]
Thus $u$ is continuous.

Finally, by our construction we know that $\Delta_{\omega_0}(\phi-u)=0$ in the distribution sense wherever $\chi=1$. By Weyl’s lemma, $\phi-u$ admits a smooth harmonic representative $h$. Since $\phi$ is psh, we know that $\phi=u+h$ holds everywhere. It follows that $\phi$ is continuous.

\end{proof}

Up to a constant, we may now assume $0\leq\phi\leq C$ on a slightly smaller polydisk. We write
\[
 \omega=\sqrt{-1}g_{i\bar j}dz_i\wedge d\bar z_j,
 \quad (z_1,z_2)=(w,z).
\]

\begin{lemma}\label{lem:limit-divisor-capacity}
The divisor $D$ has zero $2$-capacity with respect to $\omega$ on every smaller polydisk.
\end{lemma}
\begin{proof}
This follows from a similar argument in \cite[Proposition~15]{CDSII}, using a Chern--Levine--Nirenberg argument and the boundedness of potential established in Lemma~\ref{lem:bounded potential}. We include a short proof here.

For a nonnegative cutoff function $\chi(z)$ supported in the tangential $z$-disk and equal to one on a smaller disk, for any $w\neq0$ we can integrate by parts to get uniform bound:
\begin{equation}\label{eq--tangential slice bound}
 \int\chi(z)g_{z\bar z}(w,z)\,dA(z)
 =\int\phi(w,z)\chi_{z\bar z}(z)\,dA(z)\leq C.
\end{equation}

Now let $\eta_\epsilon(w)$ be a logarithmic cut-off function that is zero for $|w|\leq\epsilon^2$ and one for $|w|\geq\epsilon$. Then by \eqref{eq--tangential slice bound} we have:
\[
 \begin{split}
 \int|d\eta_\epsilon|_\omega^2\omega^2
 &\leq C\int_{\epsilon^2<|w|<\epsilon}
   |\eta_\epsilon'(w)|^2
   \left(\int g_{z\bar z}(w,z)dA(z)\right)dA(w)\\
 &\leq\frac{C}{|\log\epsilon|}\to0,\quad\text{as}\ \epsilon\to 0,
 \end{split}
\]
i.e. $D$ has zero $2$-capacity.
\end{proof}

We next bound the tangential coefficient. Together with the volume form bound, this would imply the desired transverse estimate.

\begin{proposition}\label{prop:transverse-gradient-bound}
There exists $C>0$ such that on $\mathbb P_2\setminus D$,
\begin{equation}\label{eqn:precise bound on dz}
 |dw|_\omega\leq C|w|^{1-\beta}.
\end{equation}
\end{proposition}
\begin{proof}
Denote by $u=g_{z\bar z}=\phi_{z\bar z}$. Then we claim that $u\in L^s_{\mathrm{loc}}(\mathbb P_8)$ for any $s\in(1,(1-\beta)^{-1})$.

To see this, let $V'$ be a smaller $z$-disk and choose a nonnegative cutoff $\chi(z)=1$ on $V'$. Then for each fixed $w\neq0$, by \eqref{eq--tangential slice bound} we have uniform bound:
\[
\int_{V'}u(w,z)dA(z)
\leq \|\phi\|_\infty\int|\chi_{z\bar z}|dA.
\]
Now the rough metric bound \eqref{eqn:rough equivalence bound} implies that $u\leq C|w|^{2\beta-2}$, and the volume form bound implies that $\omega^2\le C|w|^{2\beta-2}dA(w)dA(z)$. Hence on $U=\{|w|<R\}\times V'$, we have:
\[
\begin{aligned}
\int_U u^s\omega^2
&\leq C_s\int_{|w|<R}
\underbrace{|w|^{(2\beta-2)(s-1)}}_{\text{from }u^{s-1}}
\underbrace{|w|^{2\beta-2}}_{\text{from }\omega^2}
\left(\int_{V'}u(w,z)\,dA(z)\right)dA(w)\\
&\leq C_s\int_{|w|<R}|w|^{(2\beta-2)s}dA(w)
=2\pi C_s\int_0^R r^{1-2(1-\beta)s}dr.
\end{aligned}
\]
The last integral is finite precisely when $s<1/(1-\beta)$.

Now we use an old idea in the proof of \cite[Theorem~6.7]{bedford-taylor76}. Consider the circle average of radius $h$ in the tangential $z$-variable with $w$ fixed, i.e.
\[
(M_h f)(w,z)=\frac{1}{2\pi}\int_0^{2\pi}f(w,z+he^{i\theta})\,d\theta.
\]
Here we may assume $h$ is small enough so that the circle stays inside the given coordinate chart. Define $u_h=(M_h\phi-\phi)/h^2$. By Green's formula, we then have
$u_h=K_h*_zu$, where
\[
 K_h(\zeta)=\frac{2}{\pi h^2}\log\frac{h}{|\zeta|}
             \mathbf 1_{\{0<|\zeta|<h\}}
\]
is the truncated Green function. Here $*_z$ denotes convolution in $z$-coordinate with respect to Euclidean
area $dA$. In particular, $u_h$ is bounded,
continuous, and smooth away from $D$. Moreover, since $u=g_{z\bar z}\geq C^{-1}$ by \eqref{eqn:rough equivalence bound}, we also have a uniform lower bound $u_h\geq C^{-1}$ for all $h$ small.

Recall that for positive Hermitian matrices $A,B$, the function $\log\det$ is concave, i.e.
\[
 \log\det B-\log\det A\leq\operatorname{tr}\bigl(A^{-1}(B-A)\bigr).
\]
Denote by $g=(g_{a\bar b})$. For any $w\neq 0$, we apply this inequality with
$A=g(w,z)$ and $B=g(w,z+he^{\ii\theta})$ and then average in $\theta$.
Since
\[
\log\det g=\rho+(2\beta-2)\log|w|+\mathrm{const.},
\]
whose last
two terms are unchanged by tangential averaging, we obtain the weak inequality away from $D$:
\[
 \Delta_\omega u_h
 \geq\frac{M_h\rho-\rho}{h^2}
 =K_h*_z\rho_{z\bar z}
 \geq-C K_h*_z(|\Ric_\omega|u)=:-H_h.
\]
By shrinking the domain $U'\Subset U$, by H\"older's inequality we get:
\begin{equation}\label{eq--tangential-average-norms}
  \|H_h\|_{L^r(U')}\leq C\|\Ric_\omega\|_{L^p(U)}\|u\|_{L^s(U)},\quad \frac1r=\frac1p+\frac1s.
 \end{equation}

Since $r>1$, using the proof of Lemma~\ref{lem-differential inequality across divisor} and Lemma~\ref{lem:limit-divisor-capacity}, we see that $u_h\in W^{1,2}_{\loc}$. Using Lemma~\ref{lem:limit-divisor-capacity} again, we can extend the inequality across $D$.

We now improve the integrability of $H_h$. Write $s=1+\sigma$. Then we test the weak inequality with $\chi^2u_h^{\sigma/2}$, where $\chi$ is a cut-off function supported in $U'$ and equals one on $U''\Subset U'$.
By Sobolev inequality, we have:
\[
 \|u_h\|_{L^{2+\sigma}(U'')}^{1+\sigma/2}
 \leq C\left(\int_{U'}u_h^{1+\sigma/2}\omega^2
       +\int_{U'}H_hu_h^{\sigma/2}\omega^2\right)\leq C,
\]
where the last bound is uniform in $h$ by
\eqref{eq--tangential-average-norms} and H\"older's inequality.
Let $h\to0$, by Fatou's lemma we then get $u\in L^{2+\sigma}(U'')$.
Now we can apply \eqref{eq--tangential-average-norms} again on smaller polydisks, so we obtain a uniform $L^r$ bound for $H_h$ for $r>2$. It follows from Moser iteration, say Remark~\ref{rem-moser-inhomogeneous}, that
\[
\sup_{\mathbb P_2}u_h\leq C.
\]

Since $u_h\to u$ smoothly away from $D$, we can conclude that $u=g_{z\bar z}\leq C$. It follows immediately from the volume form bound that:
\[
 |dw|_\omega^2\leq C\frac{g_{z\bar z}}{\det(g_{a\bar b})}
 \leq C|w|^{2-2\beta}.
\]
\end{proof}

\begin{remark}\label{rmk: original proof of upper bound on dw}
    We sketch the idea of our original proof. We can take blow-up limit under the given holomorphic coordinate to obtain a flat limit with a smooth divisor $\{W=0\}$. By our assumption on volume form bound and metric lower bound, we can use the flat rigidity in Proposition~\ref{prop--local flat rigidity} to see that the blow-up limit is the model metric $\mb$.

    On the other hand, consider the rescaled limit of local holomorphic function $w$. According to the three-circle inequality in \cite{DS2}, the local vanishing order is well-defined. The rough metric bound \eqref{eqn:rough equivalence bound} shows that the degree of $w$ is finite; in fact we can estimate its upper bound. On the other hand, the homogeneous limit of $w$ must vanish along the limit divisor by construction, so $\deg_{\omega}(w)=\beta^{-1}$. This gives a rough growth bound on $d w$. Applying this uniformly along the divisor, we can justify the integration by parts for elliptic inequality 
    \[
    \Delta\vert d(w^{\beta})\vert\geq 0
    \]
    across divisor, so Moser iteration implies that it is bounded.
\end{remark}

It follows that the limit metric $\omega$ is quasi-isometric to the model cone metric:
\begin{proposition}\label{prop-quasi-isometric}
   There exists $C>0$ such that on $\mathbb P_{\frac18}\setminus D$, the following holds 
    \begin{equation}\label{eqn:quasi isometry}
        C^{-1}\mb\leq \omega\leq C\mb.
    \end{equation}
\end{proposition}
\begin{proof}
By \eqref{eqn:gradient bound on holo coordinates in the limit}
and Proposition~\ref{prop:transverse-gradient-bound}, we have:
\[
 \operatorname{tr}_{\omega}\mb
 \leq C\big(|w|^{2\beta-2}|dw|_\omega^2+|dz|_\omega^2\big)
 \leq C,
\]
so $\mb\leq C\omega$. The volume-form bound \eqref{eqn:volume form equality} then gives the converse direction. 
\end{proof}

Now it remains to prove a H\"older estimate for $\omega$. The following result is sufficient for our purpose.

\begin{lemma}\label{lem--holder estimate on omega}
Suppose $\omega$ satisfies the following on $\mathbb P_2$:
\begin{enumerate}
    \item $C^{-1}\mb \leq \omega \leq C\mb$;
    
    \item $\omega$ has constant scalar curvature on $\mathbb P_2\setminus\{z_1=0\}$;

    \item $\displaystyle \int_{\mathbb P_2} |\Ric_{\omega}|^p < \infty$ for some $p>2$.
\end{enumerate}
Then $\omega$ is a conical cscK metric on $\mathbb P_1$.
\end{lemma}
\begin{proof}The proof follows along the same lines as in \cite[Section~3.2]{CDSII} and \cite{chen-wang17}. Since $\omega$ has constant scalar curvature, we know that
     \[
    \left\{
    \begin{aligned}
        \omega^{2} &= e^{F}\mb^{2},\\
        \Delta_{\omega} F &= \mathrm{const}.
    \end{aligned}
    \right.
    \]
    By \eqref{eqn:quasi isometry}, the function $F$ is bounded. Then, by the Moser
iteration for linear equations (see \cite[Section~5.2]{calamai-zheng15}), we obtain
\(
F \in C^{0,\alpha,\beta}.
\) 
Similarly, as a consequence of \eqref{eqn:quasi isometry}, the K\"ahler metric
$\omega$ admits K\"ahler potentials that are H\"older continuous.

For $\epsilon>0$ let $T_\epsilon: \mathbb{C}^2 \rightarrow \mathbb{C}^2$ be the linear map $\left.T_\epsilon(z_1, z_2)=(\epsilon^{1 / \beta} z_1, \epsilon z_2\right)$ and 
$$
\omega_{\epsilon}=\epsilon^{-2} T_\epsilon^*(\omega) .
$$
The scaling behavior of the model $\omega_{(\beta)}$ implies that we still have uniform upper and lower bounds 
\begin{equation}\label{eq--quasi-isometric-after scaling}
    C^{-1} \omega_{(\beta)} \leq \omega_{\epsilon} \leq C \omega_{(\beta)},
\end{equation} 
so after taking a subsequence, we get $C^{\infty}$ convergence on compact subsets of $\{z_1 \neq 0\}$ to a limit $\omega_{\infty}$. The H\"older continuity of $F$, implies that after a rescaling, we have  
\begin{equation}
\omega_{\infty}^2=\mb^2.
\end{equation} Then by the same argument as in the proof of \cite[Theorem~1.6]{chen-wang17} and using the Liouville theorem \cite[Theorem~1.11]{chen-wang17}, we know that there is a linear transformation $L$ on $\mathbb C^2$ which preserves $\{z_1=0\}$ such that 
\begin{equation}
    \omega_{\infty}=L^*\mb.
\end{equation}In the following, with out loss of generality, we may assume $L$ is just the identity map. Then the uniform quasi-isometric property \eqref{eq--quasi-isometric-after scaling} and the $C^{\infty}_{loc}$ away from $\{z_1=0\}$ implies that 
\begin{equation}\label{eq--L^2 convergence}
    \lim_{\epsilon\rightarrow 0}\|\omega_{\epsilon}-\mb\|_{L^2(\mathbb P_2)}=0.
\end{equation}Then we need to improve the convergence to pointwise convergence using the assumption that $\Ric_{\omega}$ is in $L^p$. The Chern-Lu inequality implies that there exists a dimensional constant $C$ such that on $\{z_1\neq 0\}$, we have
\begin{equation}
    \Delta_{\omega_{\epsilon}}\log(\tr_{\omega_{\epsilon}}\mb)\geq -C|\Ric_{\omega_{\epsilon}}|.
\end{equation}Then the Moser iteration implies that 
\begin{equation}\label{eq--upper bound}
    \sup_{\mathbb P_1}\log(\tr_{\omega_{\epsilon}}(\mb))\leq C\left( \|\log(\tr_{\omega_{\epsilon}}\mb)\|_{L^2(\mathbb P_2)}+\|\Ric_{\omega_\epsilon}\|_{L^p(\mathbb P_2)}\right).
\end{equation}
Since we have positive lower bound for $\tr_{\omega_{\epsilon}}\mb$, then by \eqref{eq--L^2 convergence}, we know that 
\[
\|\log\left(\frac{\tr_{\omega_{\epsilon}}\mb}{2}\right)\|_{L^2}\rightarrow 0,\quad\text{as}\ \epsilon\to 0.
\]
Moreover since we have assumed the Ricci curvature of $\omega$ is $L^p$, we know that 
\begin{equation}
    \|\Ric_{\omega_\epsilon}\|_{L^p(\mathbb P_2)}\rightarrow 0 \text{ as } \epsilon\rightarrow 0.
\end{equation}
Then combining \eqref{eq--upper bound} and the continuity of the volume form ratio $F$, we obtain that 
\begin{equation}
    \|\omega_{\epsilon}-\mb\|_{L^{\infty}(\mathbb P_1)}\rightarrow 0 \text{ as } \epsilon\rightarrow 0.
\end{equation}Then the H\"older estimate of $\omega$ follows the same argument as that in \cite{CDSII}, i.e.,  $\omega$ is conical in the sense of
Definition~\ref{def--conical cscK}.. 
\end{proof}
 \begin{remark}
 In our application, we indeed know that the tangent cone of $\omega$ is $\mathbb{C}^2_{\beta}$, so the weaker Liouville theorem stated in \cite[Proposition~25]{CDSII} is sufficient. 
 \end{remark}

The following generic regularity is now at hand:

\begin{corollary}\label{cor:compactness-away-from-concentration}
Let $(X_j,D_j,L_j,\omega_j)\in \mathcal K(C_S,V,\Lambda,\bar\beta)$, where $\bar\beta<1$. After passing to a subsequence,
\[
 (X_j,d_{\omega_j},\omega_j^2/2)\longrightarrow(W,d,\mu)
\]
in the measured Gromov--Hausdorff sense.
Then there exists a finite set $S\subset W$
such that $W_0=W\setminus S$ is a smooth complex surface carrying an effective $\mathbb R$-divisor $\Delta_0$ with smooth support and a conical cscK metric $\omega$ for the pair $(W_0,\Delta_0)$. The convergence on $W_0$ can also be improved as stated in Theorem~\ref{intro-thm-compactness for angle<1}.
\end{corollary}
\begin{proof}
By Lemma~\ref{lem-local non-collapsing}, by passing to a subsequence, we can take a measured
Gromov--Hausdorff limit $W$. We may also assume there is a weak limit $\nu$ of measures $|\Rm_{\omega_j}|^2\omega_j^2$. By Lemma~\ref{lem:uniform-crossing-count}, the number of normal crossing points is uniformly bounded, so we can also take a limit set $P$ of the crossing points.

Let $\epsilon_0$ be the threshold in
Theorem~\ref{thm--epsilon regularity for angle<1}, and consider the set of curvature singularities
\[
S_{\mathrm{en}}=\{x:\nu(\{x\})\geq\epsilon_0\}.
\]
Then we define the exceptional set
\[
S=S_{\mathrm{en}}\cup P,
\] 
which is finite. Away from $S$, we can choose small balls avoid all the normal crossing points, which also have energy below the threshold $\epsilon_0$ for large $j$. It follows from Theorem~\ref{thm--epsilon regularity for angle<1} that there is a uniform lower bound on regularity scale, so our discussion in Section~\ref{subsec--compactness within the regularity scale} applies. More precisely, the distance bound in Lemma~\ref{lem-distance biholder bound under regularity scale} implies that $W_0$ is a smooth complex surface by the gluing lemma in \cite[Lemmas~5 and~7]{CDSIII}. The limit metric is smooth by Theorem~\ref{thm--regularity of limit space under regularity scale for angle<1}. The compatibility with Gromov--Hausdorff convergence follows from Lemma~\ref{lem:local-metric-identification}.
\end{proof}

\section{Structure of tangent cones}\label{sec:tangent-cones}
\label{subsec:tangent-cones}

In this section, we study the structure of limit space near the exceptional set $S$ by classifying the structure of tangent cones.

We first recall our assumptions. Let $W$ be a compact Gromov--Hausdorff limit obtained in Corollary \ref{cor:compactness-away-from-concentration} and $\Delta_0$ be the limit effective $\mathbb R$-divisor on $W_0=W\setminus S$. Its cone angles belong to a fixed finite set and are uniformly bounded above by $2\pi\bar\beta<2\pi$.

The limit metric $\omega$ has finite volume and $L^2$-energy, i.e.
\begin{equation}\label{eq--curvature bound in sec 6}
 \int_{W_0\setminus\supp\Delta_0}\omega^2
 +\int_{W_0\setminus\supp\Delta_0}|\Rm_\omega|^2\omega^2
 <\infty.
\end{equation}
Moreover, it satisfies the Sobolev inequality
\begin{equation}\label{eq--sob in sec 6}
 \|u\|_{L^4}\leq C_S\bigl(\|\nabla u\|_{L^2}+\|u\|_{L^2}\bigr)
\end{equation}
for $u\in C_c^\infty(W_0\setminus\supp\Delta_0)$. By Lemma~\ref{lem-local non-collapsing} and Theorem~\ref{thm:s5-volume}, we have the following volume ratio estimate on $W$:
\begin{equation}\label{eq-volume ratio in sec 6}
                 cr^4\leq\operatorname{Vol}(B(p,r))\leq Cr^4.
\end{equation}
In particular, by the volume bound \eqref{eq-volume ratio in sec 6}, it is easy to see that the Sobolev inequality \eqref{eq--sob in sec 6} extends to all of $W$.

Now we fix a point $q\in S$. By volume ratio bounds \eqref{eq-volume ratio in sec 6}, for any sequence $r_j\to 0$, by passing to a subsequence we can extract a Gromov--Hausdorff limit of $(W,r_j^{-1}d,q)$, i.e. a tangent cone $(Z,d_Z,o)$ at $q$. The main result in this section is the following:

\begin{theorem}\label{thm--structrue of tangent cones at curvature singularity}
Every tangent cone $Z$ of $W$ at $q$ is a metric cone
$C(Y)$ over a compact connected length space $Y$. Moreover, the following holds
\begin{itemize}
    \item $C(Y)$ admits the structure of a normal affine surface that is biholomorphic to $\mathbb C^2/\Gamma$, where
$\Gamma\subset U(2)$ is finite and acts freely on
$\mathbb C^2\setminus\{0\}$.
\item There exists a Weil divisor $\Delta_Z\subset Z$ invariant under cone scaling, such that the cone metric $\omega_Z$ is flat and smooth on $Z\setminus(\supp\Delta_Z\cup\{o\})$. Moreover, the support of $\Delta_Z\setminus\{0\}$ is smooth, and $\omega_Z$ is conical along components of $\Delta_Z\setminus\{0\}$.
\end{itemize}
\end{theorem}

As an application, we obtain the following discreteness of holomorphic spectra:
\begin{corollary}\label{cor:s61-holomorphic-spectrum}
The degrees of nonzero homogeneous holomorphic functions on all possible tangent cones form a discrete subset of $[0,\infty)$, and each
space of homogeneous functions of a fixed degree is finite-dimensional.
\end{corollary}

We briefly explain the idea of the proof. It is clear that the metric cone property follows from a local (almost) volume monotonicity centered at $q$. The main difficulty here, however, lies in the fact that neither $W$ arises as a non-collapsed Ricci limit space, nor satisfies the global RCD condition. To overcome this, we re-investigate the proof of Bishop--Gromov comparison. The volume comparison holds once we can establish the one-dimensional Laplacian comparison along any minimizing geodesic $\gamma:[0,\ell]\to W$ with $\gamma(0)=q$ and $\gamma(\ell)\in W_0\setminus\supp\Delta_0$. Since the curvature singular set $S$ is isolated, and the metric on the generic region $W_0=W\setminus S$ is strongly conical, it is natural to expect that in a neighborhood of $q$, the open segment $\gamma\vert_{(0,\ell]}$ should completely avoid singular set. Moreover, the classical trick of Calabi in the study of cut locus should allow us to derive the Laplacian estimate by using approximating segments $\gamma_\epsilon\coloneqq\gamma\vert_{[\epsilon,\ell]}$.

There are two more technical issues we need to address. The first is due to the lack of Ricci lower bound even on regular set. For this, we observe that the refined Kato's inequality allows us to prove the $L^p$-integrability of Ricci curvature for any $p>0$, so the classical $L^p$-Ricci comparison theory in \cite{petersen-wei97} can be adapted here. Secondly, to obtain the volume comparison by integrating the one-dimensional Laplacian comparison, one need a reasonable polar coordinate system in our singular setting. At this place we use the disintegration formula from metric geometry and RCD theory, which should be regarded as a polar coordinate for metric spaces. The proof is inspired by \cite{CNR25,CM20}.

The section is organized as follows. We first
establish $L^p$-integrability of the Ricci curvature for every
$1\leq p<\infty$ in Section~\ref{subsec--tangent cone-ricci integrability}. We then establish strong geodesic convexity of the regular
set away from $S$ and use it to prove local almost volume monotonicity in Section~\ref{subsec--tangent cone-convexity and comparison}. Finally, we establish
the metric cone structure and identify the complex structure of
each tangent cone in Section~\ref{subsec--tangent cone-proof of theorem}.

\subsection{Ricci integrability}\label{subsec--tangent cone-ricci integrability}

In this subsection, we establish the $L^p$-integrability of Ricci curvature for every finite $p$.
\begin{lemma}\label{lem--tangent cone-ricci Lp integrability}
For every $1\leq p<\infty$, the Ricci curvature satisfies
\[
    \int_W|\Ric|^p\,dV_g<\infty.
\]
\end{lemma}
\begin{proof}
The proof is standard. It suffices to work with a neighborhood of curvature singularities. Fix $q\in S$ and choose $R>0$ with
$B(q,2R)\cap S=\{q\}$. The cscK equation shows that there is a refined Kato inequality for Ricci curvature
\cite[Theorem~3.1(ii)]{CGH2000}:
\[
|d|\Ric||^2\leq\frac23|\nabla\Ric|^2.
\]
It follows from the regularity on $W_0$ that the following holds on $B(q,2R)\setminus\{q\}$:
\[
 \Delta\vert\Ric\vert^{\frac12}\geq -C|\Rm|\vert\Ric\vert^{\frac12}.
\]
Since $\vert\Ric\vert^{\frac12}\in L^4$, by Lemma~\ref{lem-sibner's lemma} we know that $\vert\Ric\vert\in W^{1,2}(B(q,R))$. As a result, the weak inequality 
\[
\Delta\vert\Ric\vert\geq-\vert\Rm\vert\vert\Ric\vert
\]
extends across $q$ to $B(q,R)$. Since $\vert\Rm\vert\in L^2(W)$, the result then follows from Lemma~\ref{lemma-standard moser iteration}.

\end{proof}

\subsection{Generic strong convexity and almost volume monotonicity}\label{subsec--tangent cone-convexity and comparison}
The goal of this subsection is to establish the local almost volume monotonicity.

We first prove that away from $S$, the metric regular set is strongly convex.
\begin{lemma}\label{lemma--tangent cone-generic convexity}
Let $\gamma:[0,\ell]\to W$ be a minimizing geodesic with
$\gamma((0,\ell))\subset W_0$. If $\gamma((0,\ell))$ meets
$W_0\setminus\supp(\Delta_0)$, then
$\gamma((0,\ell))\subset W_0\setminus\supp(\Delta_0)$.
\end{lemma}
\begin{proof}
Consider the set $I=\{t\in(0,\ell):\gamma(t)\in
W_0\setminus\supp(\Delta_0)\}$, which is nonempty by our assumption. Obviously, it is also open, so it suffices to prove $I$ is closed.

For any sequence $t_j\in I$ that converges to $t_\infty\in(0,\ell)$, denote by $p=\gamma(t_\infty)$. Assume by contradiction that $p\in\supp\Delta_0$, so we can choose a coordinate ball $U\ni p\in\supp\Delta_0$ compactly
contained in a local conical chart. Note that by our assumption, $\supp\Delta_0\cap U$ is smooth, so by choosing $U$ small we can assume the local conical geometry is standard. By regularity from Theorem~\ref{thm--regularity of limit space under regularity scale for angle<1} and Lemma~\ref{lem:snc-local-geometry}, we know that the Ricci curvature of regular set is locally bounded. In particular, this gives $\Ric_g\geq Kg$
on $U$. 

Now choose a smooth cutoff $0< \chi\leq1$ on $U$, equal to
one near $p$ and zero on $\partial U$. Consider
\[
\widehat g=\chi^{-2}g,\quad d\widehat\mu=\chi^{-2}dV_g.
\]

Since $\omega\geq C^{-1}\omega_0$ on $U$, we know that  $|d\chi|_g+|\Delta_g\chi|\leq C$. Thus
$|d\log\chi|_{\widehat g}=|d\chi|_g$ is bounded, and it defines an exhaustion function on $U$. By standard argument, we know that $(U,d_{\widehat g})$ is proper and complete. Our goal is to show $(U,d_{\widehat g},d\widehat\mu)$ is a $\mathrm{RCD}(-C,5)$-space. By \cite{honda-sun26}, there are three properties we need to prove. 

We first study its Bakry--\'Emery Ricci curvature on regular set. We may write $w=-\log\chi$, so $d\widehat\mu=e^{-2w}dV_{\widehat g}$. Since
\[
\begin{aligned}
&\Ric_{\widehat g}
=\operatorname{Ric}_g-2\operatorname{Hess}_g w
+2\,dw\otimes dw
-\bigl(\Delta_gw+2|dw|_g^2\bigr)g,\\
&\operatorname{Hess}_{\widehat g}(2w)
=2\operatorname{Hess}_g w
-4\,dw\otimes dw+2|dw|_g^2g,
\end{aligned}
\]
we know that:
\begin{align*}
 \Ric^{\widehat g}_{5,2w}
 &=\Ric_g-(\Delta_gw)g-6\,dw\otimes dw\\
 &\geq\bigl(K\chi^2+\chi\Delta_g\chi-7|d\chi|_g^2\bigr)
             \widehat g\geq-C\widehat g
\end{align*}
holds on regular set.

Next we prove the uniform PI condition. The key observation is that $\chi$ is nearly constant on a sufficiently small $\widehat g$-ball, even when $\chi$ itself is very small. To see this, we use the gradient estimate:
\[
|d\log\chi|_{\widehat g}=|d\chi|_g\leq L.
\]
Consequently, on any $\widehat g$-metric ball $B_{\widehat g}(x,s)$ we have comparison:
\[
e^{-Ls}\chi(x)\leq\chi\leq e^{Ls}\chi(x).
\]
Thus by choosing a sufficiently small $s_0>0$, we can find a uniform constant $C>0$, such that we have comparisons
\begin{equation}\label{equa--generic convexity-metric ball comparison}
B_g(x,C^{-1}as)\subset B_{\widehat g}(x,s)
\subset B_g(x,Cas),\quad 0<s\leq s_0,
\end{equation}
and
\begin{equation}\label{equa--generic convexity-measure comparison}
\widehat\mu\bigl(B_{\widehat g}(x,s)\bigr)
\sim a^{-2}(as)^4=a^2s^4,
\end{equation}
where $a=\chi(x)>0$. Using these comparisons, it is not hard to see the $g$-Poincar\'e inequality transfers to $\widehat g$-metric balls. More importantly, as one can check, the scale factor $a$ is canceled right away, due to our choice of scalings, so the $\widehat g$-Poincar\'e inequality is uniform.

Finally we prove the QL condition. It is not hard to see that the weighted Laplacian is given by
\[
\Delta_{\widehat g,2w}=\chi^2\Delta_g.
\]
In particular, a weighted harmonic function is $g$-harmonic, so standard elliptic estimate holds on $g$-metric balls.

Suppose now $u$ is a weighted harmonic function on $B_{\widehat g}(x,s)$ and let $y\in B_{\widehat g}(x,s/2)$ be an arbitrary point. Consider
\[
r=C^{-1}s\chi(y)
\]
for $0<s\leq s_0$. By \eqref{equa--generic convexity-metric ball comparison}, we may assume $B_g(y,2r)\subset B_{\widehat g}(x,s)$. Thus
\[
\begin{aligned}
|du|_{\widehat g}(y)
&=\chi(y)|du|_g(y)\\
&\leq \frac{C\chi(y)}{r}
       \fint_{B_g(y,2r)}|u|\,dV_g\\
&\leq \frac{C}{s}
       \fint_{\widehat B(x,s)}|u|\,d\widehat\mu.
\end{aligned}
\]
Here the first inequality uses the elliptic estimate for $g$, since the local conical geometry on the small domain $U$ is standard, while the second inequality uses again the measure comparison \eqref{equa--generic convexity-measure comparison}.

Now by \cite{honda-sun26}, we know that $(U,d_{\widehat g},\widehat\mu)$ is a $\mathrm{RCD}(-C,5)$-space. Since $\widehat g\geq g$ and $\chi=1$ near $p$, by possibly shrinking the ball, we know that any $g$-minimizing segments near $p$ must also be locally $\widehat g$-minimizing.
By \cite[Theorem~1.2]{Deng25}, their tangent cones vary continuously
along the interior of geodesic near $p$, contradicting to our assumption. Therefore $I$ is
closed, and hence $I=(0,\ell)$.
\end{proof}

We are now ready to prove the local almost volume monotonicity. The proof requires familiarity with the disintegration formula, so we refer the reader to \cite[Section 3]{CM20} for the basics of this topic. We will also follow the same notation there.
\begin{proposition}\label{prop--tangent cone-almost volume monotonicity}
For every $q\in S$, there exists $C,R_0>0$, such that for all $0<r<R<R_0$, we have the following almost monotonicity of volume ratios
\[
\left(\frac{V(R)}{R^4}\right)^{1/7}
 -\left(\frac{V(r)}{r^4}\right)^{1/7}
 \leq C\left(R^4\int_{B(q,R)}\kappa^4\,dV_g\right)^{1/7}.
\]
As a result, the volume density
\[
    \Theta(q)=\lim_{r\downarrow0}
        \frac{\operatorname{Vol}(B(q,r))}{r^4}\in(0,\infty)
\]
exists.
\end{proposition}
\begin{proof}
We choose $R_0>0$ such that
$B(q,R_0)\cap S=\{q\}$. Denote by
\[
 \kappa=\max\{0,-\lambda_{\min}(\Ric)\}.
\]
By Proposition~\ref{prop-uniform bounds in Ric L^p when energy is small}, we know that
\[
\int_{B(q,R_0)}\kappa^4dV_g<\infty.
\]

As explained in the beginning of the section, the idea is to derive one-dimensional Laplacian estimates along radial minimizing geodesics and then invoke the disintegration formula from metric geometry. Consider the $1$-Lipschitz function $u=\min\{d(\cdot,q),R_0\}$. By \cite[Theorem 3.4]{CM20}, the volume measure $\mathfrak m=d\mu_{\omega}$ admits the disintegration formula
\[
\mathfrak m\llcorner_{T_u^{\mathrm{nb}}}=\int_Q\mathfrak m_\alpha d\mathfrak q(\alpha),
\]
where $\mathfrak q$ is a Borel probability measure over $Q$ such that $\mathfrak Q_\#(\mathfrak m\llcorner_{T_u^{\mathrm{nb}}})\ll\mathfrak q$, and $\mathfrak m_\alpha$ is concentrated on the equivalence class $X_\alpha\coloneqq \mathfrak Q^{-1}(\alpha)$ for $\mathfrak q$-a.e. $\alpha\in Q$. For all the terminologies and notations used here, we refer to \cite[Section 3]{CM20}.

\noindent\textbf{Claim 1}: Denote by $\mathcal R=W_0\setminus\operatorname{supp}\Delta_0$. Then for any $x\in\mathcal R\cap B(q,R_0)$, if $u$ is differentiable at $x$, then $x\in T_u^{\mathrm{nb}}$. Consequently, the nonbranching set has full measure on $B(q,R_0)$, i.e. $\mathfrak m(B(q,R_0)\setminus T_u^{\mathrm{nb}})=0$.

To see this, we first prove that the minimizing geodesic from $q$ to $x$ is unique. Let
\[
\gamma:[0,r_x]\longrightarrow W
\]
be any such unit-speed geodesic. By Lemma~\ref{lemma--tangent cone-generic convexity}, we know that $\gamma((0,r_x])\subset\mathcal R$.
Along this geodesic, we have the identity $u(\gamma(t))=t$. Thus by our assumption, we can differentiate at $x$ to get
\[
du_x\bigl(\dot\gamma(r_x)\bigr)=1.
\]
Since $|du_x|_g\leq1$ and $|\dot\gamma(r_x)|_g=1$, we must have
\[
\dot\gamma(r_x)=\nabla u(x).
\]
By uniqueness of geodesic equation on $\mathcal R$, all minimizing geodesics from $q$ to $x$ should coincide on $(0,r_x]$, hence on $[0,r_x]$. We will denote by $\gamma$ this unique geodesic.

We next consider all the inward-related points. If $y\in\Gamma_u(x)$, then
\[
u(y)\leq u(x)<R_0,
\]
so $u(y)=d(q,y)$. Consequently,
\[
d(q,y)+d(y,x)=u(y)+u(x)-u(y)=d(q,x).
\]
It follows that $y$ lies on the unique minimizing geodesic $\gamma$. Thus if $y_1,y_2\in\Gamma_u(x)$, then we must have $(y_1,y_2)\in R_u$, i.e. there is no forward branching set.

Finally we consider all the outward-related points. For any $z\in\Gamma_u^{-1}(x)$, by definition we have
\[
d(x,z)=u(z)-u(x).
\]
Thus by triangle inequality, we obtain
\[
d(q,z)
\leq d(q,x)+d(x,z)
=u(z)
\leq d(q,z),
\]
hence
\begin{equation}\label{equa--tangent cone-outward related point distance}
d(q,z)=u(z)\leq R_0.
\end{equation}
In particular, $z\in B(q,R_0)$. This is why we choose the truncated distance function, namely an outward-related point cannot lie beyond the radius $R_0$.

By \eqref{equa--tangent cone-outward related point distance}, we can continue $\gamma$ to obtain a minimizing geodesic $\gamma_z$ from $q$ to $z$. Moreover, its interior lies in $B(q,R_0)\setminus\{q\}\subset W_0$, and it passes through the regular point $x$. By Lemma~\ref{lemma--tangent cone-generic convexity}, its interior must entirely lie in $\mathcal R$. Note that we allow the possibility that $z\notin\mathcal R$.

In particular, if $z_1,z_2\in\Gamma_u^{-1}(x)$ and $d(q,z_1)\leq d(q,z_2)$, such constructed radial geodesics $\gamma_{z_1},\gamma_{z_2}$ must agree up to $z_1$, as there is no branching happening on the regular set $\mathcal R$. Hence
\[
d(z_1,z_2)
=d(q,z_2)-d(q,z_1)
=u(z_2)-u(z_1),
\]
so $(z_1,z_2)\in R_u$.

\noindent\textbf{Claim 2}: For $\mathfrak q$-a.e. $\alpha\in Q$, the conditional measure is absolutely continuous with respect to $\mathcal H^1\llcorner X_\alpha$, i.e. there exists $h_\alpha\in L^1(\mathcal H^1\llcorner X_\alpha)$, such that
\[
\mathfrak m_\alpha=h_\alpha\mathcal H^1\llcorner X_\alpha.
\]
Moreover, $h_\alpha$ is locally Lipschitz. 

We use the argument in \cite[Corollary 3.7]{CM20}. The general idea is that the curvature-dimension condition automatically yields the regularity of density functions. Although we do not have a global Ricci lower bound in any sense, the regularity of density is a local problem, so we can simply work with a small ball in $\mathcal R$ to prove such a statement.

More precisely, we choose a countable basis of sufficiently small smooth convex domain $U_j\subset\subset\mathcal R$ with boundary, so we can find non-uniform constants $C_j$ such that
\[
\Ric_g\geq-C_jg\quad \text{on}\ \overline{U}_j.
\]
Therefore each space $(\overline{U}_j,d,\mathfrak m\llcorner_{\overline{U}_j})$ is a $\mathrm{CD}(-C_j,4)$-space. By \cite[Theorem 3.6]{CM20}, the localization $u\vert_{\overline{U}_j}$ admits absolutely continuous conditional measures for $\mathfrak q_j$-a.e. $\alpha\in Q$. We then need to compare the restricted conditional measure $m_\alpha\llcorner_{\overline{U}_j}$ with the conditional measure of the restricted function $u\vert_{\overline{U}_j}$.

Fix one domain $U=U_j$. The convexity of $U$ guaranties that the equivalence relation defined by $u\vert_{U}$ is the same as the restriction of $R_u$. It also implies that $X_\alpha\cap U$ is an interval. On the other hand, although the restriction may forget the branching set outside $U$, we can try to make comparison on
\[
E\coloneqq U\cap T_u^{\mathrm{nb}},
\]
since $\mathfrak m(U\setminus E)=0$ by our \textbf{Claim 1}. Any point in $E$ belongs to the local non-branching set defined by $u\vert_{U}$.

Let $\pi:T_u^{\mathrm{nb}}\to Q$ be the global quotient map. The induced quotient measure for $\mathfrak m\llcorner_U$ is
\[
\rho\coloneqq\pi_\#(\mathfrak m\llcorner_U),
\]
so for any measurable set $A\subset Q$, we have
\[
\begin{aligned}
    \rho(A)&=\mathfrak m(U\cap\pi^{-1}(A))\\
    &=\int_A\mathfrak m_\alpha(U)d\mathfrak q(\alpha).
\end{aligned}
\]
Thus if we denote by $w(\alpha)\coloneqq\mathfrak m_\alpha(U)$, then we can write the above as
\[
d\rho=wd\mathfrak q.
\]
On $\{w>0\}$, we define the normalized conditional measure
\[
\mu_\alpha^{U}\coloneqq\frac{\mathfrak m_\alpha\llcorner_U}{w(\alpha)},
\]
so
\[
\mathfrak m\llcorner_U=\int_{Q\cap\{w>0\}}\mu_\alpha^Ud\rho(\alpha).
\]
By the uniqueness of disintegration formula, we conclude that for $\rho$-a.e. $\alpha$, the measure $\mu_\alpha^U$ is the conditional measure for $u\vert_U$. Since for $\rho$-a.e. $\alpha$, $\mu_\alpha^U$ is absolutely continuous with respect to $\mathcal H^1$, the same also holds for $\mathfrak m_\alpha\llcorner_U$. Since $\{U_j\}$ is countable, the conclusion holds for $\mathfrak q$-a.e. $\alpha\in Q$. The local Lipschitz continuity also follows from this argument, since on each $U_j$ it admits a local Lipschitz representative.

\noindent\textbf{Claim 3}: For $\mathfrak q$-a.e. $\alpha\in Q$, $\log h_\alpha$ is locally semiconcave. Denote by $m_\alpha\coloneqq (\log h_\alpha)^{\prime}$ and let 
\[
\gamma_\alpha:I_\alpha\coloneqq (0,\ell_\alpha)\to \left(W_0\setminus\supp\Delta_0\right)\cap B(q,R_0)
\] 
be the minimizing geodesic corresponding to $X_\alpha$. Then we have ODE comparison, i.e. for every nonnegative 
\(\varphi\in C_c^\infty(I_\alpha)\), 
\[
-\int m_\alpha\varphi'dt
+\frac13\int m_\alpha^2\varphi dt
\leq
\int\kappa(\gamma_\alpha(t))\varphi(t)dt.
\]

Since $\mathfrak m(B(q,R_0)\setminus\mathcal R)=0$, we know that for $\mathfrak q$-a.e. $\alpha\in Q$, the geodesic $\gamma_\alpha$ meets $\mathcal R$. Thus by Lemma~\ref{lemma--tangent cone-generic convexity}, its interior entirely lies in $\mathcal R$. Denote by $I_{\alpha,j}=\gamma_\alpha^{-1}(U_j)$. Since $h_\alpha$ is a $\mathrm{CD}(-C_j,4)$-density, by \cite[Appendix A]{CNR25} it satisfies the weak inequality on $I_{\alpha,j}$:
\[
m_\alpha'+\frac{1}{3}m_\alpha^2\leq C_j.
\]
Moreover, $\log h_\alpha$ is locally semiconcave and $m_\alpha$ belongs to $\mathrm{BV}_{\mathrm{loc}}$. Since the interior of $\gamma_\alpha$ is entirely contained in $\mathcal R$, by shrinking $U_j$ (note that we choose a countable basis) and using continuity of $\kappa$ on $\mathcal R$, we can replace $C_j$ with the pointwise bound
\[
m_\alpha'+\frac{1}{3}m_\alpha^2\leq\kappa.
\]

Now we are ready to prove the volume monotonicity. We omit the index $\alpha$ and fix one good ray $\gamma:(0,\ell)\to W_0\setminus\supp\Delta_0$ constructed in previous claims. Our goal now is to derive the following pointwise bound for almost every $b\in(0,\ell)$:
\[
\psi(b)^7h(b)\leq C\int_0^b\kappa^4hdt.
\]
Given this, it is standard to obtain the desired volume monotonicity; see \cite{petersen-wei97} for smooth setting and \cite{CNR25} for singular setting.

Since $q$ is a singular point, we need to first estimate on $(a,\ell)$ for every sufficiently $a>0$. Recall that $m=(\log h)'$ and satisfies
\[
h'=mh,\quad m'+\frac13m^2\leq\kappa.
\]
Define
\[
\psi_a(t)\coloneqq\left(m(t)-\frac{3}{t-a}\right)_+,\quad t\in(a,\ell).
\]
Because $\log h$ is locally semiconcave, $m$ is locally bounded above near $a$. Therefore we can find some $\delta>0$ small, such that
\[
\psi_a\equiv 0\quad\text{on}\ (a,a+\delta).
\]
On the set where $\psi_a>0$, we have
\[
\begin{aligned}
    \psi_a'&=m'+\frac{3}{(t-a)^2}\\
    &\leq\kappa-\frac{1}{3}(\psi_a+\frac{3}{t-a})^2+\frac{3}{(t-a)^2}\\
    &=\kappa-\frac{1}{3}\psi_a^2-\frac{2}{t-a}\psi_a.
\end{aligned}
\]
Multiplying both sides by $7\psi_a^6h$, we get
\[
\begin{aligned}
(\psi_a^7h)'
&=7\psi_a^6\psi_a'h+\psi_a^7h'\\
&\leq
7\kappa\psi_a^6h
-\frac73\psi_a^8h
-\frac{14}{t-a}\psi_a^7h
+\psi_a^7mh\\
&=
7\kappa\psi_a^6h
-\frac43\psi_a^8h
-\frac{11}{t-a}\psi_a^7h.
\end{aligned}
\]
Integrating this, we see that for almost every $b\in(a,\ell)$, we have
\begin{equation}\label{equa--tangent cone-estimate for psi a and h}
\begin{aligned}
\psi_a(b)^7h(b)
+\frac43\int_a^b\psi_a^8hdt
+11\int_a^b\frac{\psi_a^7h}{t-a}dt
\leq
7\int_a^b k\psi_a^6hdt.
\end{aligned}
\end{equation}
By H\"older's inequality, the right side can be estimated as:
\[
\int_a^b \kappa\psi_a^6hdt
\leq
\left(\int_a^b \kappa^4h\,dt\right)^{1/4}
\left(\int_a^b\psi_a^8h\,dt\right)^{3/4}.
\]
Thus by discarding the third term in left side of \eqref{equa--tangent cone-estimate for psi a and h}, we get
\begin{equation}\label{equa--tangent cone-estimate of psi a and h 2}
\psi_a(b)^7h(b)+\frac{4}{3}\int_a^b\psi_a^8hdt\leq 7\left(\int_a^b \kappa^4hdt\right)^{1/4}
\left(\int_a^b\psi_a^8hdt\right)^{3/4}.
\end{equation}
In particular, we have:
\[
\frac{4}{3}\int_a^b\psi_a^8hdt\leq 7\left(\int_a^b \kappa^4hdt\right)^{1/4}
\left(\int_a^b\psi_a^8hdt\right)^{3/4}.
\]
It follows that
\[
\int_a^b\psi_a^8hdt\leq (\frac{21}{4})^4\left(\int_a^b \kappa^4hdt\right).
\]
Going back to \eqref{equa--tangent cone-estimate of psi a and h 2}, we get the pointwise bound
\[
\psi_a(b)^7h(b)\leq C\int_a^b\kappa^4hdt.
\]
Now we choose a sequence of numbers $a_j$ decreasing to $0$, so
\[
\psi_{a_j}(t)\nearrow\psi(t)\coloneqq(m(t)-\frac{3}{t})_+.
\]
By monotone convergence theorem, we have for almost every $b\in(0,\ell)$,
\[
\psi(b)^7h(b)\leq C\int_0^b\kappa^4hdt.
\]
This proves the desired estimate.

\end{proof}

\subsection{Proof of Theorem~\ref{thm--structrue of tangent cones at curvature singularity}}\label{subsec--tangent cone-proof of theorem}

We need the following lemma:
\begin{lemma}\label{lemma--tangent cone-pseudoconvex-boundary imply connectedness of boundary}
A connected relatively compact domain with smooth strictly
pseudoconvex boundary in a K\"ahler surface has connected boundary.
\end{lemma}
\begin{proof}
If the boundary were disconnected, solve the harmonic Dirichlet
problem with value one on one component and zero on the others.
By \cite[Lemma~1.1]{weber25}, every boundary component would be
Levi-flat, contradicting strict pseudoconvexity.
\end{proof}

Now we prove our main result:
\begin{proof}[Proof of Theorem~\ref{thm--structrue of tangent cones at curvature singularity}]
Fix $q\in S$. The volume ratio bound \eqref{eq-volume ratio in sec 6} implies that for any sequence $r_j\to 0$, by passing to a subsequence we can extract a Gromov--Hausdorff limit:
\[
        (W,r_j^{-1}d,q)\longrightarrow(Z,d_Z,o),\quad r_j\to0.
\]

By $\epsilon$-regularity in Theorem~\ref{thm--epsilon regularity for angle<1}, we know that $Z\setminus\{o\}$ is a smooth complex surface and there is a smooth divisor $\Delta_Z\subset Z\setminus\{o\}$. Moreover, the metric is strongly conical along components of $\Delta_Z$. Since $W$ has finite $L^2$-energy, the metric $\omega_Z$ must be flat on the regular set of $Z$. 

By Proposition~\ref{prop--tangent cone-almost volume monotonicity}, we also know that $Z$ is a volume cone. It is now standard to see $Z$ must be a metric cone, see \cite[Lemma 5.13]{BKN1989}. The idea is that the generic flatness together with convexity in Lemma~\ref{lemma--tangent cone-generic convexity} implies a Laplacian comparison for the radial distance function $r=d(\cdot,o)$. The Bochner formula and the volume cone property forces the inequality to be an equality, so by elliptic regularity and Bochner formula again we arrive at
\[
\nabla^2(r^2)=2g_Z.
\]
It follows from the standard argument that we can choose a diffeomorphism $F:(0,\infty)\times Y\to Z\setminus\{o\}$, such that
\[
    F^*g=dt^2+t^2g_Y.
\]

Next we prove the connectedness of $Y$. Suppose instead that $Y$ has
$m\geq2$ components. Denote by $A=\{1/2<r<2\}$. Then by $\epsilon$-regularity in Theorem~\ref{thm--epsilon regularity for angle<1} and a diagonal sequence argument, we can find a sequence of points $q_j\in X_j$ and embeddings $\Phi_j$ near $\bar A$, such that
\[
 \Phi_j^*J_j\to\ J_Z\quad\text{in }C^\infty,
 \qquad
 \sup_{y\in\overline A}|\widetilde d_j(q_j,\Phi_j(y))-r(y)|
                                      \to 0.
\]
Here $\tilde d_j=r_j^{-1}d_j$.

Since $(Z,\omega_Z)$ is a K\"ahler cone, the function $f=r^2$ is a continuous strictly plurisubharmonic near
$\bar A$. By Richberg
approximation \cite[Chapter~I, Theorem~5.21]{Demailly}, we may approximate $f$ by a smooth strictly psh function $\psi$ with
$|\psi-r^2|<1/10$. By Sard's theorem, we choose a regular value $c\in(3/2,5/2)$.

For any $j$ large, we can pull back to get $\psi_j=\psi\circ\Phi_j^{-1}$, which remains strictly
psh. Let $\Omega_j$ be the component containing
$q_j$ of
\[
 B_{\widetilde d_j}(q_j,1)\cup\Phi_j\bigl(\{y\in A:\psi(y)<c\}\bigr).
\]
Then $\Omega_j$ is relatively compact with smooth strictly pseudoconvex boundary contained in $\Phi_j(\{\psi=c\})$. In each component of $A$, a radial path from $r=3/4$ to $r=7/4$ starts inside the ball and ends outside $\overline\Omega_j$. Therefore it must cross $\partial\Omega_j$. It follows that this boundary meets all $m$ disjoint annular components, hence being disconnected. Since $X_j$ is a smooth K\"ahler surface, this contradicts Lemma~\ref{lemma--tangent cone-pseudoconvex-boundary imply connectedness of boundary}.

Finally we identify the complex structure. The link $Y$ has finite fundamental group. To see this, we can use the local flat model and the singular version of the Bonnet-Myers' theorem, say \cite{BGP92}. By passing to a finite cover, we obtain a new K\"ahler cone. According to \cite[Proposition~1.3]{deborbon17} and \cite[Theorem 1.7]{panov09}, the lifted K\"ahler cone is biholomorphic to $\mathbb C^2$ endowed with a flat K\"ahler cone metric. Moreover, we can choose holomorphic coordinate such that the radial dilations are
\begin{equation}\label{eq:s61-weighted-dilations}
 \delta_t(z_1,z_2)=(t^{a_1}z_1,t^{a_2}z_2),\quad a_1,a_2>0.
\end{equation}
To descend to $Z$, we need to linearize the deck transformations. The following argument is more or less standard in the literature.

The deck group $\Gamma$ commutes with $\delta_t$. Moreover, by Hartogs' theorem, each deck action extends to a biholomorphism of $\mathbb C^2$ fixing the origin. Consider
\[
H(z)=\frac1{|\Gamma|}\sum_{\gamma\in\Gamma}         D\gamma(0)^{-1}\gamma(z).
\]
Then $DH(0)=I$, $H\circ\gamma=D\gamma(0)\circ H$, and
$H\circ\delta_t=\delta_t\circ H$. Thus $H$ conjugates $\Gamma$ to a linear action on $\mathbb C^2$. By averaging a Hermitian inner product on each
weight space, we may assume $\Gamma\subset U(2)$ while preserving
\eqref{eq:s61-weighted-dilations}. It follows that $Z\cong\mathbb C^2/\Gamma$ with the required normal affine surface structure.
\end{proof}

\begin{proof}[Proof of Corollary~\ref{cor:s61-holomorphic-spectrum}]
The key is to use the discreteness of limit cone angle provided by our $\epsilon$-regularity theorem and the explicit classification by \cite{deborbon17}.

The angles belong to the finite set
\[
 \mathcal B=\left\{1-\sum_i m_i(1-\beta_i):
 m_i\in\mathbb Z_{\geq0},\quad \beta_i\leq \bar \beta,\quad
 \sum_i m_i(1-\beta_i)<1\right\}.
\] Moreover the uniform volume non-collapsing implies that
\[
\Theta(Z)=\frac{\mathrm{Vol}(B_Z(o,1))}{\mathrm{Vol}(B_{\mathbb R^4}(O,1))}\geq \kappa
\]
for any tangent cone $Z$. Let $\tilde Z$ be the universal cover, so 
\[
\Theta(\tilde Z)=\vert\Gamma\vert\Theta(Z)\geq\kappa.
\]

Now we use the classification in \cite{deborbon17}. For product cones $\mathbb C_{\beta_1}\times\mathbb C_{\beta_2}$, the weights are given by
\[
(a,b)=(\beta_1^{-1},\beta_2^{-1}),\quad \beta_i\in\mathcal B,
\]
thus being finite.

For non-product cones, i.e. the regular and quasi-regular cases in \cite{deborbon17}, the weights are given by
\[
(a,b)=(\frac{p}{c},\frac{q}{c}),\qquad 1\leq p\leq q,\quad (p,q)=1, \quad c>0.
\]
Suppose the divisors are given by
\[
C_j=\{z^q=\lambda_jw^p\},
\]
and the K\"ahler cone metric has angles $2\pi\beta_j$ along $C_j$ and angle $2\pi\eta_z,2\pi\eta_w$ along the coordinate axis. 

Denote by
\[
A=\sum(1-\beta_j)\geq 1-\bar \beta
\]
Then as discussed in \cite{deborbon17}, we have the following constraints
\begin{equation}\label{equa--tangent cone-c in terms of p q A}
2c=p\eta_z+q\eta_w-pqA,
\end{equation}
\begin{equation}\label{equa--tangent cone--Troyanov inequality}
0<
\frac{\eta_z}{q}+\frac{\eta_w}{p}-A
<
2\min\left\{\beta_1,\ldots,\beta_k,
                \frac{\eta_z}{q},\frac{\eta_w}{p}\right\}.
\end{equation}
Since $A\geq 1-\bar\beta$, \eqref{equa--tangent cone--Troyanov inequality} implies 
\[
1-\bar\beta\leq A<\frac{\eta_z}{q}+\frac{\eta_w}{p}\leq\frac{1}{q}+\frac{1}{p}\leq\frac{2}{p},
\]
thus
\[
p<\frac{2}{1-\bar\beta}.
\]
Now we choose $\eta_z/q$ in the right side of \eqref{equa--tangent cone--Troyanov inequality}, so by \eqref{equa--tangent cone-c in terms of p q A} we get
\[
c<p\eta_z\leq p.
\]

The volume density can be computed using these invariants
\[
\Theta(\tilde Z)=\frac{c^2}{pq},
\]
so
\[
\kappa\leq\frac{c^2}{pq}<\frac{p}{q}.
\]
As a result, 
\[
q<\frac{p}{\kappa}<\frac{2}{\kappa(1-\bar\beta)}.
\]
Hence only finitely many weights appear.

\end{proof}

\begin{corollary}\label{cor:limit-metric-completion}
Let $d$ be the Gromov--Hausdorff limit distance on $W$, and
put $\mathcal R=W_0\setminus\supp\Delta_0$. Then
\[
 d(x,y)=\inf_{\substack{\gamma:[0,1]\to\mathcal R\\
                       \gamma(0)=x,\ \gamma(1)=y}}
                           L_\omega(\gamma),
 \qquad x,y\in\mathcal R.
\]
In particular, $(W,d)$ is the metric completion of
$(\mathcal R,\omega)$.
\end{corollary}
\begin{proof}
By generic convexity in Lemma~\ref{lemma--tangent cone-generic convexity}, it suffices to handle minimizing geodesics passing through $S$ in its interior. By Theorem~\ref{thm--structrue of tangent cones at curvature singularity}, the local link is connected. Moreover, using the volume ratio upper bound \eqref{eq-volume ratio in sec 6}, one can see any two points in $\partial B(q,r_j)$ can be connected by a curve in $A_q(r_j/2,2r_j)$ of length bounded by $Cr_j$ for a fixed sequence $r_j\to 0$. By Lemma~\ref{lemma--tangent cone-generic convexity}, we can arrange them entirely contained in the regular set. Thus we can slightly perturb any minimizing geodesics passing through $S$ with length error as small as we want, and the result follows.

\end{proof}

\section{Structure of limit space near curvature singularities}\label{sec-removable singularities}

We continue on our study of the limit $W$ and keep the notation in Corollary~\ref{cor:compactness-away-from-concentration}.
Based on the knowledge of tangent cones described in Section~\ref{sec:tangent-cones},
we complete the proofs of
Theorems~\ref{intro-thm-compactness for angle<1}
and~\ref{thm-regularity after K-stability}.

\subsection{Orbifold structure}
In this subsection, we prove Theorems~\ref{intro-thm-compactness for angle<1}. Without loss of generality we assume $\overline\Delta_0\cap S\neq\varnothing$, otherwise this would be covered by standard theory.

We begin by collecting several Bochner--Weitzenb\"ock formulas that will be used
later; see
\cite[Remarks~1.4.8 and~1.4.16]{ma-marinescu}. Our primary interest is in sections of $\Omega^{0,1}\otimes L$, where $L$
is a holomorphic line bundle endowed with a Hermitian metric $h$. For such
sections, we have:
\begin{equation}
\label{eq--bochner-formula for 0,1}
\Delta_{\bar\partial}
= (\nabla^{0,1})^* \nabla^{0,1}
+ \Ric
+ \ii\,\Theta_h,
\end{equation}
and
\begin{equation}
\label{eq--bochner-formula-1,0}
(\nabla^{1,0})^* \nabla^{1,0}
= (\nabla^{0,1})^* \nabla^{0,1}
+ \Ric
+ \tr_{\omega}(\ii\,\Theta_h).
\end{equation}
In particular, we have
\begin{equation}\label{eq-- 1,0-nabla and 0,1 nabla}
    \Delta_{\bar\partial}=(\nabla^{1,0})^* \nabla^{1,0}+\ii\Theta_h-\tr_{\omega}(\ii\Theta_h)
\end{equation}and 
\begin{equation}\label{eq--bochner formula for full nabla}
    \Delta_{\bar\partial}=\frac{1}{2}\nabla^* \nabla+\ii\,\Theta_h+\frac{1}{2}\Ric-\frac{1}{2}\tr_{\omega}(\ii\,\Theta_h).
\end{equation}

The idea of proof goes back to \cite{DS2}, namely we use H\"ormander's $L^2$-estimate to endow the metric limit with a complex analytic structure. However, the difficulty arises from the lack of Ricci lower bound even on regular set. To overcome this, we adapt Bando's argument \cite{bando1991} to establish H\"ormander's $L^2$-estimate on $(X_{\infty}, L_{\infty})$. The crux of the argument is to exploit the positivity of the gradient term in the Bochner--Kodaira identity. This allows us to first solve the Laplacian equation on exhaustion domains, and then use an integration by parts argument to show that, upon passing to the limit, we obtain a solution to the $ \bar{\partial}$-equation.

We begin with the case where there are no conical singularities along divisors.
Compared with the existing results in the literature, the main feature of the
following theorem is that it does not require any pointwise lower bound on the
Ricci curvature of the ambient K\"ahler metric.
\begin{theorem}\label{thm--baby hormander}
Let
$U$ denote a smooth K\"ahler surface. Let $(L,h)$ be a smooth Hermitian holomorphic line
bundle over $U$ such that $\omega=\ii\Theta_h$ be a K\"ahler form on
$U$. Suppose that:
\begin{itemize}
    \item $\Vol(U,\omega)<\infty$, $\diam(U,\omega)<\infty$,
    $\displaystyle \int_{U} |\Rm_{\omega}|^2\,\omega^2 < \infty$;
    \item  the metric completion of $(U, d_\omega)$, which we denote by $\overline{U}$, satisfies
that $\overline{U}\setminus U=\{p_1,\cdots,p_N\}$ consists of only finitely many points and
    moreover 
    \[
    \Vol(B_r(p_i))\leq Cr^4;
    \]
    \item $(U,\omega)$ supports a Sobolev inequality, that is, there exists a constant $C>0$ such that for any
    compactly supported Lipschitz function $f$ on $U$,
    \[
   \|f\|_{L^4}
    \leq C (\|\nabla f\|_{L^2}+\|f\|_{L^2}).
    \]
\end{itemize}
Then for every $m\in \mathbb N_{\geq 0}$, there exists a constant $k_0=k_0(m)$, $C_0=C_0(m)$ depending only on the above data, such that
for any integer $k\ge k_0$ and any $\bar\partial$-closed $ K_U^{m}\otimes L^k$-valued $(0,1)$-form
$\rho$ with compact support in $U$, there exists a solution $u$ to the
equation
\[
\bar\partial u=\rho, \text{ with }
\|u\|_{L^2}\leq \frac{C_0}{k^{1/2}} \|\rho\|_{L^2}.
\]
\end{theorem}

\begin{remark}
    \begin{itemize}
        \item [(1)] As we will see below, the proof actually relies on smallness of energy near singular points, so \textit{cannot} be applied uniformly for a sequence of degenerating metrics, say in the setting of \cite{ZZ26}.
        \item [(2)] It is not hard to see that this also yields a new proof of the removable singularity theorem for smooth orbifold cscK surfaces without using Uhlenbeck's broken Hodge gauge technique as in \cite{tian-viaclovsky1}.
    \end{itemize}
\end{remark}

Let $ U_{\varepsilon} \Subset U $ be an exhaustion of $U$ by smooth compact domains with boundary. We are going to solve the Dirichlet problem for $\Delta_{\pp}$ on $U_{\epsilon}$ with uniform estimate independent of $\epsilon$ and then let $\epsilon\rightarrow 0$ to get a global solution of $\Delta_{\pp}$. Finally, we verify that the limit solves the $\pp$-equation from the solution of the Laplacian equation. 

\begin{lemma}\label{lem--elliptic estimate}
Fix $ m \in \mathbb{N}_{\geq 0} $. There exist constants $k_0$ and $c_0>0$ independent of $ \varepsilon $, such that for all $ k\geq k_0$ and all smooth sections
\[
s \in \Gamma\big(U_\varepsilon,\, \Omega^{0,1} \otimes K_U^{m} \otimes L^k\big)
\]
vanishing on $\partial U_\varepsilon$, the following estimates hold:
\begin{equation}
    \langle \Delta_{\bar\partial} s, s \rangle \geq c_0 \left(k\langle s,s\rangle + \langle \nabla s, \nabla s \rangle\right). 
\end{equation}
\end{lemma}
\begin{proof}
    Let $\chi$ be a cut-off function on $\overline{U}$, which equals one in a neighborhood of $\overline{U}\setminus U$ and equals 0 otherwise such that 
    \begin{equation}\label{eq-support of cut-off have small volume}
        \Vol(\supp(\chi))\leq \frac{1}{(2C)^4}, \text{ and } \left(\int_{\supp \chi} |\Ric|^2\right)^{\frac{1}{2}}\leq \frac{1}{ 100(m+1)C}
\end{equation}where $C$ denotes the Sobolev constant in the assumption of the theorem.

    Using \eqref{eq--bochner-formula for 0,1} and \eqref{eq-- 1,0-nabla and 0,1 nabla} and integration by part using the assumption that $s$ vanishing on $\p U_{\epsilon}$, we obtain that 
    \[
    \begin{aligned}
         \langle \Delta_{\pp}s,s\rangle &\geq\|\nabla^{0,1} s\|_{L^2}^2+(1-m)\int_{U_{\epsilon}}\Ric(s,s)+k\|s\|_{L^2}^2\\
         &\geq \frac{1}{2}\| \nabla^{0,1}(\chi s)\|_{L^2}^2-\int_{U_\epsilon}|\nabla^{0,1} \chi|^2|s|^2+(1-m)\int_{U_{\epsilon}}\Ric(s,s)+k\|s\|_{L^2}^2\\
         &\geq \frac{1}{4}\|\nabla(\chi s)\|_{L^2}^2-m\int_{U_{\epsilon}}\Ric(\chi s,\chi s)-\frac{m}{2}\int_{U_{\epsilon}}S_\omega|\chi s|^2-\int_{U_\epsilon}|\nabla^{0,1} \chi|^2|s|^2\\
         &\quad +(1-m)\int_{U_{\epsilon}}(1-\chi^2)\Ric(s,s)+k\int_{U_\epsilon}(1-\chi^2)|s|^2.
    \end{aligned}
    \]
    Since we have assumed the Sobolev inequality holds, by Cauchy-Schwarz and  \eqref{eq-support of cut-off have small volume}, we know that 
    \[
      m\left|\int_{U_{\epsilon}}\Ric(\chi s,\chi s)  \right |\leq \frac{1}{100 C}\|\chi s\|_{L^4}\leq \frac{1}{16} \|\nabla (\chi s)\|_{L^2}.
    \]
    Therefore we obtain that there exists $k_0=k_0(m)$ such that for $k\geq k_0$\footnote{This is where we use the generic regularity, i.e. the Ricci is uniformly bounded away from a fixed neighborhood of curvature singularity. It's also important that the Bochner formula here only involves Ricci curvature.}, 
    \begin{equation}\label{eq-lower bound of laplacian 1}
           \langle \Delta_{\pp}s,s\rangle\geq \frac{1}{8}\|\nabla(\chi s)\|_{L^2}^2+\frac{k}{2}\int_{U_\epsilon}(1-\chi^2)|s|^2-\int_{U_\epsilon}|\nabla^{0,1}\chi|^2|s|^2.
    \end{equation}
Moreover we have the inequality
\[
       \langle \Delta_{\pp}s,s\rangle \geq(1-m)\int_{U_{\epsilon}}\Ric(s,s)+k\|s\|_{L^2}^2,
\]
we know that 
\begin{equation}\label{eq--lower bound of lapacian2}
\begin{aligned}
      \langle \Delta_{\pp}s,s\rangle \geq & -m \|\Ric\|_{L^2(\supp \chi)}\|\chi s\|_{L^4}+k\|s\|_{L^2}^2\\& - 2m\|\Ric\|_{L^{\infty}(\supp(1-\chi))}\int(1-\chi)^2|s|^2+|\chi s|^2.
\end{aligned}
\end{equation}
Combining \eqref{eq-lower bound of laplacian 1} and \eqref{eq--lower bound of lapacian2}, we obtain that for $k\geq k_0(m)$,
\begin{equation}\label{eq--bounds near cut-off region}
    \langle \Delta_{\pp} s,s\rangle\geq \frac{1}{32}\|\nabla(\chi s)\|_{L^2}^2+\frac{k}{2}\|s\|_{L^2}^2
\end{equation}
Then applying \eqref{eq--bochner formula for full nabla} to $(1-\chi)s$, we can easily obtain that there exists a constant $C_1$, depends only on $m$ and $\chi$, independent of $k$ such that 
\begin{equation}\label{eq--bounds outside cut-off region}
      \langle \Delta_{\pp} s,s\rangle\geq \frac{1}{2}\|\nabla((1-\chi) s)\|_{L^2}^2-C_1\|s\|_{L^2}^2
\end{equation}Then the desired estimate follows from \eqref{eq--bounds near cut-off region} and \eqref{eq--bounds outside cut-off region}.
\end{proof}

By Lemma~\ref{lem--elliptic estimate} and standard theory for elliptic operators \cite[Theorem 1.6.2]{schwarz06}, we can solve Dirichlet problem on $\overline{U_\epsilon}$(recall that $\omega$ is smooth on $\overline{U_\epsilon}$). Then let $\epsilon\rightarrow 0$, we obtain a solution of the Laplacian equation on $U$ with estimate:
\begin{equation}\label{eq--global solution to Laplace}
    \Delta_{\pp} s=\rho \text{ with } k\|s\|_{L^2}+k^{1/2}\|\nabla s\|_{L^2}\leq C \|\rho\|_{L^2}
\end{equation}Then Theorem \ref{thm--baby hormander} follows from \eqref{eq--global solution to Laplace} and the following lemma by choosing 
\begin{equation}
    u=\pp^* s.
\end{equation}

\begin{lemma}\label{lem-dbar-star term vanish}
    Let $s$ be a solution to \eqref{eq--global solution to Laplace}, then we have 
    \begin{equation}
        \pp^*\pp s=0.
    \end{equation}
\end{lemma}
\begin{proof}
    Since we have $\Delta_{\pp}s=\rho$ and $\rho$ is $\pp$-closed, we obtain that 
    \[
        \Delta_{\pp}\pp s=0.
    \]
    Therefore we have 
    \[
        \begin{aligned}
            \Delta |s|&\geq -C |\Ric||s|-|\rho|\\
            \Delta|\pp s|&\geq -C |\Rm||\pp s|.
\end{aligned}
    \]
    Clearly $\overline{U}\setminus U$ has zero 2-capacity. Then by Lemma~\ref{lemma-standard moser iteration}, we know that $s\in L^p$ for any $p>1$.  
    Then let $\eta_{\delta}$ be a sequence of cut-off functions on $ U$ such that $\eta_{\delta}=1$ outside $\bigcup B_{2\delta}(p_i)$ and $\eta_\delta=0$ on $\bigcup B_\delta(p_i)$. By the assumption on the volume ratio, we know that for any $0<p_0<4$,
    \begin{equation}\label{eq-better integrability of cut-off functions}
        \int_U|\nabla \eta_{\delta}|^{p_0}\rightarrow 0 \text { as } \delta\rightarrow 0.
    \end{equation}
    Using the equation $\Delta_{\pp}s=\rho$ and the Bochner formula \eqref{eq--bochner-formula for 0,1}, we obtain that
\begin{equation}\label{eq--improved integrability of derivative 1}
    \begin{aligned}
       \int|\nabla^{0,1}(\eta_\delta(1-\eta_r) s)|^2&\leq C(\int|\Ric|^2)^{\frac12}(\int|\eta_\delta(1-\eta_r) s|^4)^{\frac12}\\
       &+ C((\int|\eta_{\delta}(1-\eta_r)\rho|^2)^{\frac12}+1)(\int|\eta_\delta(1-\eta_r) s|^2)^{\frac12}\\
       &+C\int|\nabla (\eta_{\delta}(1-\eta_r))|^2|s|^2
    \end{aligned}
\end{equation}
Then for $r\ll 1$, using Sobolev inequality, we can control the first term on the right hand side. Moreover using the integrability of $\nabla \eta_\delta$ and $s$, we let $\delta\rightarrow 0$ and obtain that  
\begin{equation}\label{eq--improved integrability of derivative 2}
    \int_{\bigcup B_r(p_i)}|\pp s|^2\leq C(\int|(1-\eta_r)s|^2)^{\frac12}+\frac{1}{r^2}\int_{\bigcup B_{2r}(p_i)}|s|^2.
\end{equation}
Since $s\in L^p$ for any $p>0$, using H\"older inequality, we can get that there exist $\delta, \delta'>0$ such that 
\[
    \int_{\bigcup B_r(p_i)}|\pp s|^{1+\delta}\leq Cr^{2+\delta'}.
\]
Then by Lemma~\ref{lem-sibner's lemma}, we obtain that $\pp s\in L^p$ for any $p>0$. Then we have 
    \[
        0=\langle \pp\pp^*\pp
        s, \eta_{\delta}^2\pp s\rangle\geq \|\eta_\delta \pp^*\pp s\|_{L^2}^2-2\int_U|\p \eta_{\delta}|\cdot |\pp s|\cdot |\eta_\delta\pp^*\pp s|.
    \]
    Choose $2<p_0<4$, then
    \[
        \|\eta_\delta \pp^*\pp s\|_{L^2}\leq 2 \left(\int_U|\nabla \eta_{\delta}|^{p_0}\right)^{\frac{1}{p_0}}\left(\int_U|\pp s|^{\frac{2p_0}{p_0-2}}\right)^{\frac{p_0-2}{2p_0}}\to 0 \text{ as } \delta\to 0,
    \]
    which implies $\pp^*\pp s=0$ on $U$.
\end{proof}

We next consider the case where $\omega$ is a conical Kähler metric, which is the main focus of this paper.

\begin{theorem}\label{thm-hormander}
    Let $U$ be a smooth K\"ahler surface and $\omega\in c_1(L)$ be a conical cscK metric on the log smooth klt pair $(X,D)$. Suppose that 
    \begin{itemize}
    \item $\Vol(U,\omega)<\infty$, $\diam(U,\omega)<\infty$,
    $\displaystyle \int_{U} |\Rm_{\omega}|^2\,\omega^2 < \infty$;
    \item  The metric completion $\overline U$ of $(U,d_\omega)$ adds a finite set $S=\overline U\setminus U$. For each $p\in S$,  $\Vol_\omega(B(p,r))\leq Cr^4$ for all sufficiently small $r>0$.
    \item $(U,\omega)$ supports a Sobolev inequality, that is, there exists a constant $C>0$ such that for any
    compactly supported Lipschitz function $f$ on $U$,
    \[
   \|f\|_{L^4}
    \leq C (\|\nabla f\|_{L^2}+\|f\|_{L^2}).
    \]
\end{itemize}
Then there are $k_0,C_0>0$ such that, for every integer $k\geq k_0$ and every $\bar\partial$-closed $L^k$-valued $(0,1)$-form $\rho\in L^2$ with compact support in $U\setminus \supp D$, there is a
section $u$ on $U$ satisfying
\[
 \bar\partial u=\rho,\qquad
 \|u\|_{L^2}\leq C_0 k^{-1/2}\|\rho\|_{L^2}.
\]
\end{theorem}
\begin{proof}
   Since $\omega$ has locally bounded Ricci curvature by Lemma \ref{lem-non-effective Ricci bound}, the same conclusion as in Lemma \ref{lem--elliptic estimate} holds for smooth sections compactly supported on $U\setminus \supp(D)$. Then as before we get 
   \[
         \Delta_{\pp} s=\rho \text{ with } k\|s\|_{L^2}+k^{1/2}\|\nabla s\|_{L^2}\leq C \|\rho\|_{L^2}.
   \]
Let $u=\bar\partial^*s$. The estimate for $\nabla s$ gives the
required $L^2$-bound for $u$. On $U^\circ$ we have
$\Delta_{\bar\partial}u=\bar\partial^*\rho$ in distributions.
To test this equation with $u$ itself, we need its global weak form.

\smallskip
\noindent\textbf{Claim.} The section $u$ belongs to
$W^{1,2}_0(U^\circ,L^k)$ and satisfies
\[
 \langle\rho-\bar\partial u,\bar\partial b\rangle=0
 \quad\text{for every } b\in W^{1,2}_0(U^\circ,L^k).
\]

  Granted this, we take $b=u$ in the claim, so $\rho- \bar\partial u$ orthogonal to $\bar\partial u$. To pair it with $\rho$, choose $\eta\in C_c^\infty(U^\circ)$ equal to one near $\supp\rho$. Then the interior elliptic regularity implies that $s\in W^{2,2}_{\mathrm{loc}}(U^\circ)$,
so $\eta\bar\partial s$ is an admissible test for $\bar\partial\rho=0$.
Hence
\[
 \|\rho-\bar\partial u\|_{L^2}^2
 =\langle\rho-\bar\partial u,\rho\rangle
 =\langle\bar\partial^*(\eta\bar\partial s),\rho\rangle=0.
\]
On the other hand, near $\supp D$ where $\rho=0$, the section $u$ is holomorphic away from the
divisor and locally $L^2$ under a smooth reference volume form.
It therefore extends holomorphically across the divisor.

\

\noindent\emph{Proof of the Claim.} 
It suffices to show that
$u\in W^{1,2}_0(U^\circ,L^k)$, since the weak identity then follows
from the distributional equation.

We first show that $\nabla u$ is locally in $L^2$ near a smooth point of $\supp D$. We fix an adapted ball $B$ that is disjoint
from $\supp\rho$ and a holomorphic frame $e$ of $L^k$. We also take a smaller ball $B'\Subset B$ and choose a cutoff $\eta=1$ on $B'$. Define $v=\langle u,e\rangle_{h^k}$. Then it suffices to prove that for every smooth one-form $\xi$ compactly supported in $B\setminus D$, we have estimate:
\begin{equation}\label{equa:hormander, bound on v, xi}
\big|\langle \eta v,d^*\xi\rangle\big|
\le C_\eta\|u\|_{L^2(B)}\|\xi\|_{L^2(B)}.
\end{equation}
In fact, the left side is exactly how the distributional derivative $d(\eta v)$ acts on $\xi$. Since \eqref{equa:hormander, bound on v, xi} bounds this action by the $L^2$-norm of $\xi$, the Riesz representation theorem gives
\[
d(\eta v)\in L^2,\qquad
\|dv\|_{L^2(B'\setminus D)}\le C_\eta\|u\|_{L^2(B)}.
\]
Since the connection form is locally bounded in the given local frame, we now have $|\nabla u|\leq C(|dv|+|u|)$. This proves that $\nabla u\in L^2$.

To prove \eqref{equa:hormander, bound on v, xi}, we solve the auxiliary equation $\Delta_{\bar \partial}b=d^*\xi$ with Dirichlet boundary-value problem for $b\in W^{1,2}_0(B)$. By standard theory, we know that $\|b\|_{W^{1,2}}\leq C\|\xi\|_2$. Define $a=\eta b e$ and we test the equation for $s$ with $\bar\partial a$, so
\[
0=\langle\bar\partial s,\bar\partial^2a\rangle
  +\langle\bar\partial^*s,\bar\partial^*\bar\partial a\rangle
  =\langle u,\Delta_{\bar\partial}a\rangle.
\]
Note that the test is legitimate across $D$, since $b$ is harmonic near $D$ for each fixed $\xi$, and by Donaldson’s Schauder estimate we know that $db$ is bounded there. 

Now subtract this zero pairing:
\[
\langle\eta v,d^*\xi\rangle
=\big\langle u,\eta(d^*\xi)e-\Delta_{\bar\partial}(\eta b e)\big\rangle.
\]
The leading term in $\Delta_{\bar\partial}(\eta b e)$ is $\eta(\Delta_{\bar\partial } b)e=\eta(d^*\xi)e$, so it cancels. The remaining terms involve only $b$ and $db$ with bounded coefficients. Their $L^2$-norm is at most $C_\eta\|\xi\|_2$, which proves \eqref{equa:hormander, bound on v, xi}.

Now we approach the exceptional set. Near $S$, by Lemma~\ref{lem--tangent cone-ricci Lp integrability} we know that $\Ric\in L^q$ for some $q>2$. Since $s\in W^{1,2}_0$ and
$\rho=0$ there, by Bochner's formula we have weak inequality
\[
\Delta_\omega|s|\geq-C|\Ric||s|.
\] 
It follows from Moser iteration that $|s|$ is bounded near $S$.

For any $p\in S$, we choose a cut-off function $\eta$ such that $\eta=1$ on $B(p,r)$,
$\supp\eta\subset B(p,2r)$ and $|d\eta|\leq 2/r$. Then we test with $\eta^2s$, so
\[
 \int_{B(p,r)}|u|^2\,\omega^2
 \leq Cr^{-2}\int_{B(p,2r)}|s|^2\,\omega^2\leq C_s r^2
\]
by the volume bound. Let $\chi_r$ be a cut-off function that vanishes on $B(S,r)$ and equals one
outside $B(S,2r)$ with $|d\chi_r|\leq 2/r$. Since $S$ is finite, $\|u\,d\chi_r\|_{L^2}$ is bounded. Thus for any small
$r$ with $\chi_r=1$ near $\supp\rho$, we can test with $\chi_r^2u$ to get:
\[
 \|\bar\partial(\chi_r u)\|_{L^2}^2
 =\operatorname{Re}\langle\rho,\bar\partial u\rangle
      +\|u\,\bar\partial\chi_r\|_{L^2}^2\leq C .
\]
The identity $2\Delta_{\bar\partial}=\nabla^*\nabla-2k$ on sections now allows us to bound $\chi_r u$ in $W^{1,2}_0(U^\circ,L^k)$. Since
$\chi_r u\to u$ in $L^2$, weak compactness proves the claim.
\end{proof}

\begin{proposition}\label{prop--normal complex analyticity of GH limit}
    $W$ is a normal complex analytic space. Moreover it is an orbifold and $\Delta_0$ extends to $W$ as an $\mathbb R$-Cartier divisor. 
\end{proposition}
\begin{proof}
    Using Theorem \ref{thm-hormander}, we can now construct \textit{global} $L^2$ holomorphic sections of $L^k$. We first derive boundedness of $\vert s\vert$ as well as $\vert\nabla s\vert$ on $W$.

Note that we have weak differential inequality $\Delta\vert s\vert\geq -2\vert s\vert$ on $W\setminus S$. Since $s$ is holomorphic, there is a refined Kato's inequality, so by Lemma~\ref{lem-sibner's lemma} we conclude that $\vert s\vert\in W^{1,2}$. Thus the inequality holds weakly across $S$, so standard Moser iteration implies that $\vert s\vert\in L^{\infty}$.

For local gradient estimate of holomorphic sections, first note that 
as a consequence of 
\[
    \Delta |u|^2=|\nabla u|^2-2k|u|^2,
\]
we know that for a holomorphic section $u$, we have $|\nabla u|\in L^2$. Then argument follows from the same argument as that in \cite[Lemma 2.7]{hallgren-szekelyhidi26}. We use refined Kato's inequality for gradient of holomorphic sections, i.e. for $u\in H^0(W_0,L^k)$ we have 
    \begin{equation}\label{eq--improved kato for nablau}
        |\nabla^{1,0}|\nabla u|^2|^2\leq |\nabla u|^2\left(|\nabla^{1,0}\nabla u|^2+2k|u||\nabla^{1,0}\nabla u|+k^2|u|^2\right).
    \end{equation}
    Then we use Cauchy's inequality to get that for any $\gamma>0$,
\begin{equation}\label{eq--lapacian}
    \begin{aligned}
         \Delta |\nabla u|^{\beta} =& \frac{\beta}{2} \left( |\nabla u|^{\beta-2}\Delta |\nabla u|^2 -  \frac{2-\beta}{2} |\nabla u|^{\beta-4}|\nabla^{1,0} |\nabla u|^2|^2  \right) \\
\geq & \frac{\beta}{2}\left( 1-\frac{2-\beta}{2}(1+\gamma)  \right) |\nabla^{1,0} \nabla u|^2 |\nabla u|^{\beta -2} - \frac{\beta}{2}|\Ric||\nabla u|^{\beta} \\  & -4k|\nabla u|^{\beta}+\frac{\beta}{2}k^2\left(2- \frac{2-\beta}{2}(1+\gamma^{-1})\right) |u|^2 |\nabla u|^{\beta-2}.
    \end{aligned}
\end{equation}
For any choice of $\beta \in \left(\frac{2}{3},1\right)$, we have
$\frac{2-\beta}{2+\beta} < \frac{\beta}{2-\beta}$.
Thus, if we set
\[
\gamma := \frac{1}{2}\left(\frac{2-\beta}{2+\beta} + \frac{\beta}{2-\beta}\right),
\]
then the coefficients of the first and last terms in \eqref{eq--lapacian} are both positive. Therefore we obtain that there exists $C_{\beta}<\infty$ such that for $v:= |\nabla u|^{\beta}$, 
\begin{equation}\label{eq--bound on lapv}
        \Delta v \geq -\beta|\Ric|v-4kv.
\end{equation}
We know that $v\in L^{2/\beta}\cap L^{\infty}_{\loc}(W_0)$. Then by Lemma~\ref{lem-sibner's lemma}, we know that $v$ is globally bounded and hence we obtain the gradient estimate for $u$. Then we can conclude that $W$ admits the structure of a normal analytic space by the argument in \cite{DS2}.

Let $p \in S$ be a curvature singularity. 
By Theorem~\ref{thm--structrue of tangent cones at curvature singularity}, we know that the tangent cone at $p$ is biholomorphic to $\mathbb{C}^2/\Gamma$. 
By the $\epsilon$-regularity result in Section~\ref{sec-epsilon regularity}, 
for $r$ sufficiently small, the annulus $A_p(r,2r)$ has the same topology as the corresponding annulus in the tangent cone, 
and hence in particular has finite fundamental group. Therefore, there exists a basis of open neighborhoods $\{U_i\}$ of $p$ such that 
$\pi_1(U_i \setminus \{p\}) \simeq \Gamma$. 
By \cite{mumford1961} and \cite[Theorem~7.4.18]{ishii}, it follows that $W$ has a quotient singularity at $p$, i.e. it is an orbifold.

Finally, by the Remmert--Stein extension theorem \cite[p.~181]{grauert-remmert-coherent} applied to $W$, and using the fact that isolated points are analytic, we conclude that $\Delta_0$ extends to $W$ as a Weil divisor. Since $W$ is $\mathbb{Q}$-factorial, it follows that $\Delta$ is an $\mathbb{R}$-Cartier divisor.
\end{proof}

\begin{proposition}\label{prop--extension of line bundle and kahler current across exceptional set}
    $L$ extends to $W$ as an ample $\mathbb Q$-line bundle and $\omega$ extends as a K\"ahler current with bounded potential in the class $2\pi c_1(L)$.
\end{proposition}
\begin{proof}
    By Theorem~\ref{thm-hormander}, we know that for some $k\in \mathbb N_{>0}$, $L^k$ admits a holomorphic section $s$ on $W^0$. As in the previous proof, we know that $\mathrm{Div}(s)$ extends to $W$ as a Weil divisor, which is $\mathbb Q$-Cartier since $W$ is $\mathbb Q$-factorial. Therefore, we know that $L$ extends to $W$ as a $\mathbb{Q}$-line bundle. As shown in the proof of the previous proposition, we have gradient estimates for holomorphic sections of $L^k$. Then, by the argument in \cite{DS1,DS2}, for $k$ sufficiently large, the space of holomorphic sections $H^0(W, L^k)$ defines an embedding of $W$ into $\mathbb{P}^N$. In particular, this implies that $L$ is an ample $\mathbb{Q}$-line bundle.

  Note that, in particular, for each point $p \in W$, we obtain a holomorphic section $s$ of $L^k$ and a neighborhood $U_p$ of $p$ such that for any $x \in U_p \cap W^0$,
\[
    C^{-1} \leq |s|_{h^k}(x) \leq C.
\]
Locally we have
\[
    \omega = -\frac{1}{k}\,\ii \partial \bar{\partial} \log |s|_{h^k}^2.
\]
It follows that $\omega$ extends to a positive $(1,1)$-current with bounded potential. Since holomorphic functions satisfy gradient estimates with respect to $\omega$ (using the same refined Kato's inequality argument), we conclude that $\omega$ is in fact a K\"ahler current on $W$, i.e., it is bounded below by a smooth K\"ahler form on $W$.
\end{proof}

\subsection{Bounds on volume form}

Let $\omega_0$ be a smooth \textit{orbifold} metric on $W$. By discussion in previous subsection, we know that $\omega\geq C^{-1}\omega_0$. Write $\Delta=\sum_\ell(1-\beta_\ell)\Delta_\ell$, where $2\pi\beta_\ell$ is the cone angle along $\Delta_\ell$. Choose $m$ such that every $m\Delta_\ell$ is Cartier, and let
$s_\ell$ be its defining section and $h_\ell$ a smooth Hermitian metric. Write
\[
\omega^2=e^f\prod_\ell|s_\ell|_{h_\ell}^{(2\beta_\ell-2)/m}\omega_0^2.
\]
The main result in this subsection is the following boundedness of volume form:
\begin{theorem}\label{thm--volume ratio bound}
We have $f\in L^\infty(W)$. Consequently, $(W,\Delta)$ is klt.
\end{theorem}

This is a local question near $p\in S$. Therefore we may choose a local orbifold chart so that $\omega_0$ flat. Let $f_\ell$ be the local defining equation of $m\Delta_\ell$. Now we can rewrite:
\[
 \omega^2=e^f\prod_\ell|f_\ell|^{(2\beta_\ell-2)/m}\omega_0^2.
\]

The proof is divided into several steps.
    
\noindent\textbf{Step 1.} Distance bi-H\"older bound.

Let $C(Y)$ be a tangent cone. Since by Corollary~\ref{cor:s61-holomorphic-spectrum} the holomorphic spectrum is discrete, the whole Donaldson--Sun package can be applied here. In particular, the tangent cone is unique. 

For our purpose, we need the metric information of the local holomorphic functions. Using the degree function, it is proved in \cite{DS2} that there exist holomorphic embeddings
\begin{equation}
    F_\infty:(\mathcal C,o)\hookrightarrow(\mathbb C^N,0), F_j:(B_j,p))\hookrightarrow(\mathbb C^N,0)
\end{equation}
satisfying
\begin{equation}
    F_j=(\Lambda+\tau_j)\circ F_{j-1}\vert_{B_j}
\end{equation}
for the matrix $\Lambda$ and $\tau_j$ with
\begin{equation}
    \Lambda(z_1,\cdots,z_N)=(2^{d_1}z_1,\cdots,2^{d_N}z_N)
\end{equation}
and $\tau_j\to 0$. Moreover, $F_j$ converges to $F_\infty$ in the Gromov-Hausdorff sense.

Our main goal is to derive the following:
\begin{proposition}\label{prop-distance bi-Holder bound when proving volume bound}
    There exists $\gamma\in(0,1)$ and $C>0$, such that for any $x,y\in B_\omega(p,1)$, we have
    \begin{equation}
       d_\omega(x,y)\leq C\Vert F_1(x)-F_1(y)\Vert^{\gamma}.
    \end{equation}
\end{proposition}
\begin{proof}
    We argue by contradiction. Suppose the result fails, then we can pick up pairs of points $x_j,y_j\in B_\omega(p,1)$, such that 
    \begin{equation}\label{equa-contradiction hypothesis in distance bi-holder bound}
        d_\omega(x_j,y_j)>j\Vert F_1(x_j)-F_1(y_j)\Vert^{\gamma},
    \end{equation}
    where $\gamma\in(0,1)$ is a constant to be determined below. By passing to some subsequence, we may assume $\lim x_j$ and $\lim y_j$ exists. By hypothesis \eqref{equa-contradiction hypothesis in distance bi-holder bound}, we know that $\Vert F_1(x_j)-F_1(y_j)\Vert\to 0$. Thus $d_\omega(x_j,y_j)\to 0$, since $F_1$ is an embedding. Denote by $q=\lim x_j=\lim y_j$.

    \begin{itemize}
        \item Case 1: $q\neq p$.

        Denote by $r=d_\omega(p,q)$. Then in a definite neighborhood of $q$ comparable to $r$, there is a holomorphic chart centered at $q$. Let $\widehat\omega_0$ be the Euclidean metric on this ball given by regularity scale, then by Lemma \ref{lem-distance biholder bound under regularity scale}, there exists $C>0$ and $\sigma>0$ independent of $r$ such that
        \begin{equation}
            d_{r^{-2}\omega}\leq Cd_{\widehat{\omega_0}}^{\sigma}.
        \end{equation}
        On the other hand, since $q$ is an analytically regular point and $F_1$ is a holomorphic embedding, we may assume
        \begin{equation}
            \Vert F_1(x_j)-F_1(y_j)\Vert\sim d_{\widehat{\omega_0}}(x_j,y_j).
        \end{equation}
        Therefore we get there exists constant $C=C(r)$ such that
        \begin{equation}
            \begin{aligned}
                  \Vert F_1(x_j)-F_1(y_j)\Vert^{\sigma}&\geq C^{-1}d_{\widehat{\omega_0}}^{\sigma}(x_j,y_j)\\
                &\geq C^{-1}r^{-1}d_\omega(x_j,y_j)\\
                &\geq C^{-1}r^{-1}j\Vert F_1(x_j)-F_1(y_j)\Vert^{\gamma}.
            \end{aligned}
        \end{equation}
        Thus 
        \begin{equation}
           \Vert F_1(x_j)-F_1(y_j)\Vert^{\sigma-\gamma}\geq C^{-1}r^{-1}j.
        \end{equation}
        If we require $\gamma<\sigma$, then we arrive at the contradiction to the fact that $\Vert F_1(x_j)-F_1(y_j)\Vert\to 0$.
        \item Case 2: $q=p$.

        Denote by $r_j=d_\omega(p,x_j)$ and $s_j=d_\omega(p,y_j)$. Note that $r_j,s_j\to 0$ as $j\to\infty$. WLOG we may assume $s_j\leq r_j$. Moreover, by passing to some subsequence, we may assume $\lim r_j^{-1}d_\omega(x_j,y_j)$ exists as a finite number.
        \begin{itemize}
            \item Case 2.1: $\lim r_j^{-1}d_\omega(x_j,y_j)>0$.

We blow up by $r_j^{-2}\omega$, so $K^{-1}\leq d_{\omega_j}(x_j,y_j)\leq K$ for some $K>0$. Thus by passing to some subsequence, we may assume $x_j\to\tilde x_\infty$ and $y_j\to\tilde y_\infty$ with $d_{C(Y)}(\tilde x_\infty,\tilde y_\infty)\geq K^{-1}$. WLOG we may also assume $2^{-j-1}\leq r_j\leq 2^{-j}$.

By our hypothesis \eqref{equa-contradiction hypothesis in distance bi-holder bound}, we have
\begin{equation}
    \Vert F_1(x_j)-F_1(y_j)\Vert\leq Cr_j^{\frac{1}{\gamma}}d^{\frac{1}{\gamma}}_{\omega_j}(x_j,y_j).
\end{equation}
Thus according to our discussion above(since $\tau_j\to 0$), we have
\begin{equation}
    \begin{aligned}
        \Vert F_j(x_j)-F_j(y_j)\Vert&\leq(2\Vert\Lambda\Vert)^j\Vert F_1(x_j)-F_1(y_j)\Vert\\
        &\leq C(j^{-1}r_j)^{\frac{1}{\gamma}}r_j^{-d}d^{\frac{1}{\gamma}}_{\omega_j}(x_j,y_j)
    \end{aligned}
    \end{equation}
for some $d>0$ depending on the weight. 
 
By taking $\gamma<d^{-1}$, we see that $\Vert F_j(x_j)-F_j(y_j)\Vert\to 0$, thus $F_\infty(\tilde x_\infty)=F_\infty(\tilde y_\infty)$. This contradicts the fact that $F_\infty$ is an embedding and $d_{C(Y)}(\tilde x_\infty,\tilde y_\infty)>0$.

            \item Case 2.2: $\lim r_j^{-1}d_\omega(x_j,y_j)=0$.

            This is similar to Case 1. Again we blow up via $\omega_j\coloneqq r_j^{-2}\omega$. Using the same argument and by choosing $\gamma$ small, we have
            \begin{equation}
                \Vert F_j(x_j)-F_j(y_j)\Vert
        \leq o(1)d^{\frac{1}{\gamma}}_{\omega_j}(x_j,y_j).
            \end{equation}
           
            Since $x_j,y_j$ converges to the same point in $C(Y)\setminus O$, we may assume there is a local holomorphic coordinate near that limit point. Denote by $\widehat{\omega}_0$ the Euclidean metric under that local coordinate, so by Lemma \ref{lem-distance biholder bound under regularity scale}, we have
            \begin{equation}
                d_{\omega_j}(x_j,y_j)\leq Cd_{\widehat\omega_0}^{\sigma}(x_j,y_j),
            \end{equation}
            so we get
            \begin{equation}
                \Vert F_j(x_j)-F_j(y_j)\Vert\leq o(1)d_{\widehat\omega_0}^{\frac{\sigma}{\gamma}}(x_j,y_j).
            \end{equation}
            However, $F_j$ uniformly converges to an embedding in a neighborhood, so 
            \begin{equation}
                \Vert F_j(x_j)-F_j(y_j)\Vert\sim d_{\widehat{\omega}_0}(x_j,y_j)
            \end{equation}
            for all $j$ large. By choosing $\gamma<\sigma$, we again arrive at a contradiction.
        \end{itemize}
    \end{itemize}
\end{proof}

\begin{corollary}\label{cor-distance biholder bound when proving volume form bound}
    We may pass to universal cover and denote by $\omega_0$ the flat Euclidean metric. Then there exists $\gamma_0\in(0,1)$ and $C>0$, such that
    \begin{equation}
        C^{-1}d_{\omega_0}\leq d_\omega\leq Cd_{\omega_0}^{\gamma_0}
    \end{equation}
\end{corollary}
\begin{proof}
    The lower bound follows from estimate $\omega\geq C^{-1}\omega_0$. The upper bound follows from Proposition~\ref{prop-distance bi-Holder bound when proving volume bound} and the comparison to orbifold metric, say see \cite[Proposition~5.7]{GPP25}.
\end{proof}

\noindent\textbf{Step 2.} $f$ is bounded from below.

Since $\omega$ has bounded local potential, so by adding some multiple of local potential, we may assume $\Delta_{\omega}f=0$. We write $f_-=\max\{-f,0\}$, so $f_-\in W^{1,2}_{loc}(B_1(p)\setminus\{p\})$ and $\Delta_{\omega}f_-\geq 0$ holds weakly on $B_1(p)\setminus\{p\}$. By Lemma~\ref{lem-sibner's lemma}, it suffices to show that $f_-\in L^{p>2}$.

Note that $\omega\geq C^{-1}\omega_0$, so we have a rough lower bound $f\geq A\log\vert F\vert$, so $f_-\leq -A\log\vert F\vert$. Note that by gradient estimate of holomorphic sections in Proposition~\ref{prop--normal complex analyticity of GH limit}, the gradient of the local potential of $\omega$ is bounded. Thus by Corollary \ref{cor:limit-metric-completion}, $\omega$ has locally $d_\omega$-Lipschitz potential. It follows from Corollary \ref{cor-distance biholder bound when proving volume form bound} that $\omega$ has a $\omega_0$-H\"older continuous local potential. Now we apply results in \cite{DNS10}, so $\omega^2$ satisfies the Skoda integrability property. Apply this to $\log\vert F\vert$, we obtain some $\epsilon>0$, such that $\int\vert F\vert^{-\epsilon}\omega^2<\infty$. As a result, $f_-\in L^p$ for any $p\geq 1$. The conclusion then follows.

\noindent\textbf{Step 3.} Rough upper bound on $f$. 
Let $p$ be a curvature singularity and $r=d_{\omega}(\cdot,p)$. We prove that:
\begin{proposition}\label{prop-rough bound on volume form}
    For any $\epsilon>0$, we have $f=o(r^{-\epsilon})$ in a neighborhood of $p$.
\end{proposition}

\noindent\textit{Proof of Proposition~\ref{prop-rough bound on volume form}}:
Recall that we assume $\Delta_\omega f=0$. Since $f$ is bounded from below, by adding some constant we may assume that $f\geq 1$.

We argue by contradiction. Suppose there exists $\epsilon_0>0$, such that
\[
\limsup_{r\to 0}r^{\epsilon_0}\sup_{\partial B_r(p)}f>0,
\]
then we can find $r_j\to 0^+$, such that $\sup_{\partial B_{r_j}(p)}f\geq Ar_j^{-\epsilon_0}$ for some $A>0$. We work with the rescaled annuli $(A_j\coloneqq A_p(2^{-1}r_j,2r_j),r_j^{-2}\omega)$. It's easy to see that the regularity scale is bounded from below on $A_j$, uniform in $j$. Therefore we can cover $A_j$ by finitely number of balls, where Harnack inequality holds by Lemma~\ref{lem:angle-one-log-gradient}. By volume ratio upper bound and volume non-collapsing condition, the number of such balles is uniformly bounded in $j$. Therefore we can conclude that
\[
\inf_{A_j} f\geq Cr_j^{-\epsilon_0}.
\]
Now we estimate the volume. By definition we have
\begin{equation}
    \begin{aligned}
        \mathrm{Vol}_{\omega}(B_{\omega}(p,r_j))&=\int_{B_{\omega}(r_j)}e^f\vert F\vert^{\frac{2\beta-2}{m}}\omega_0^2\\
        &\geq C^{-1}\int_{B_{\omega(r_j)}}e^f\omega_0^2\geq C^{-1}e^{Cr_j^{-\epsilon_0}}\int_{A_j}\omega_0^2.
    \end{aligned}
    \end{equation}
The $\omega_0$-volume of $A_j$ can be lower bounded as follows. We take an arbitrary point $q\in\partial B_{r_j}(p)$, so by triangle inequality we see that $B_{\omega}(q,2^{-1}r_j)\subset A_j$. By Proposition~\ref{prop-distance bi-Holder bound when proving volume bound}\footnote{This is the step where we need a bi-H\"older bound for every pair of points, not just the radial comparison. The annuli will not be mutually contained if we just have radial bi-H\"older control.}, we know that $B_{\omega_0}(q,(2C)^{-\frac{1}{\gamma}}r_j^{\frac{1}{\gamma}})\subset B_{\omega}(q,2^{-1}r_j)$. Since the $\omega_0$-volume ratio is strictly positive, i.e. $\inf_{x\in B_{\omega}(p,1),r\leq\frac12} r^{-4}\mathrm{Vol}_{\omega_0}(B_{\omega_0}(x,r))>0$, we get
\begin{equation}
    \int_{A_j}\omega_0^2\geq C^{-1}r_j^{\frac{4}{\gamma}}.
\end{equation}
Thus we arrive at a contradiction to the fact that $\mathrm{Vol}_{\omega}(B_{\omega}(p,r_j))\to 0$ as $j\to\infty$.
\qed

\noindent\textbf{Step 4}. $f$ is bounded.

By Proposition~\ref{prop-rough bound on volume form} and standard Moser iteration, we know that $\vert\nabla f\vert_{\omega}=o(r^{-1-\epsilon})$ for any $\epsilon>0$. Therefore $f\in W^{1,2}$, so $\Delta_{\omega}f=0$ holds weakly on $W$. In fact here we only need $\vert\nabla ^kf\vert_\omega=O(r^{-k-\epsilon})$ for $k=0,1$. Nevertheless, by Moser iteration, we conclude that $f\in L^{\infty}(W)$.

\

\begin{remark}
    Here we give an alternative proof of Theorem~\ref{thm--volume ratio bound} based on AI's suggestion. As before, we take an orbifold chart
$\pi\colon B\to U=B/\Gamma$ centered at $p$ with $B\subset\C^2$ and
$\Gamma\subset U(2)$ acting freely away from $0$. We write $\omega=\ii\partial\bar\partial\phi$ on $B$ for a $\Gamma$--invariant $\phi$ with $1\leq\phi\leq C$.

Set $h=f+\tfrac12S_\omega\phi$. Then we have
\[
   \ii\partial\bar\partial h=-\Ric(\omega)+\tfrac12 S_\omega\omega,\qquad
   \Delta_\omega h=0.
\]
In particular, $\ii\partial\bar\partial h\in L^2(\omega)$ by
\eqref{eq--curvature bound in sec 6}.
We show that $dh\in L^2(\omega)$ near $p$. Define $u=\chi h$, where
$\chi\in C_c^\infty(B)$ is a radial cut-off and equals one near $0$. On $\supp d\chi$,
by Remark~\ref{rem:snc-local-potentials} and Lemma~\ref{lem:snc-local-geometry}(2)
we have bound on $h$ and $|dh|_\omega$, so $\ii\partial\bar\partial u\in L^2(\omega)$.

Consider $\psi=\log|z|+\sum_\ell\log|f_\ell|$. By subtracting a constant we may assume $\psi\leq0$. For $t>0$, the bounded plurisubharmonic function
$v_t=\max\{\phi+t\psi,0\}$ vanishes near $B\setminus B^\circ$ and
satisfies $\ii\partial\bar\partial v_t\geq\omega$ on $\{\psi>-1/t\}$.
Thus integrating by parts twice we get:
\[
\begin{aligned}
   \int_{\{\psi>-1/t\}}\ii\partial u\wedge\bar\partial u\wedge\omega
   &\leq\int_{B^\circ}\ii\partial u\wedge\bar\partial u
                           \wedge\ii\partial\bar\partial v_t\\
   &=-\int_{B^\circ}v_t(\ii\partial\bar\partial u)^2
    \leq C\int_{B^\circ}|\ii\partial\bar\partial u|_\omega^2\,\omega^2 .
\end{aligned}
\]
Letting $t\to 0$, we get $du\in L^2(\omega)$.

 Apply the local Sobolev inequality \eqref{eq--sob in sec 6}
on $U$ to $\min\{|u|,k\}$. By taking $U$ small enough to absorb the $L^2$
term and letting $k\to\infty$, we see that $u\in L^4$. Since $u=h$ near $p$, we have:
\[
   \int_{B_r(p)}|h|^2\,\omega^2
       \leq Cr^2\|h\|_{L^4(B_r(p))}^2=o(r^2).
\]
Now we apply Lemma~\ref{lem-sibner's lemma} to the subharmonic function $|h|$, so $h\in L^\infty$ near $p$.
Since $\phi$ is bounded, so is $f$.

\end{remark}

\subsection{Regularity along divisors with simple normal crossings}

In this subsection, we prove Theorem~\ref{thm-regularity after K-stability}.

Let $p\in S$ be a smooth point of $W$ where $\supp\Delta$
has simple normal crossings. Therefore we can choose an adapted polydisk $U$
with $U\cap S=\{p\}$ and $p=0$, so that
\[
 \Delta|_U=\sum_{i=1}^k(1-\beta_i)\{z_i=0\},
 \quad 0\leq k\leq2,\quad 0<\beta_i<1.
\]
 For the model product metric
$\omega_{(\boldsymbol\beta)}$, set
\[
    F=\log\frac{\omega^2}{\omega_{(\boldsymbol\beta)}^2}.
\]
By the definition of a mildly singular metric, we know that $F$ is bounded. Moreover, by cscK equation we have $\Delta_\omega F=-S_\omega$ on $U\setminus(\supp\Delta\cup\{0\})$. The proof of
Lemma~\ref{lem--tangent cone-ricci Lp integrability} also
applies to mildly singular metrics, so $|\Ric|\in L^q_{\loc}(U)$
for every finite $q$.

We choose a local branch $\zeta_i=z_i^{\beta_i}$, and it is obvious that $u_i=|d\zeta_i|_\omega$ is single-valued. Then we have:
\begin{lemma}\label{lem:crossing-gradient-bound}
On a smaller polydisk,
\[
 u_1+u_2+|dF|_\omega\leq C.
\]
\end{lemma}
\begin{proof}
We first observe that all three functions are in $L^2$. In fact, the functions $|\zeta_i|$ are bounded and subharmonic, while
$F$ is bounded with a constant Laplacian. Thus all the weak inequalities extend across $D$ by Lemma~\ref{lem-differential inequality across divisor}, so standard argument implies:
\[
         u_i,\ |dF|_g\in L^2_{\loc}(U).
\]

We next use the same gradient argument for all three functions.
For a real function $v$ with constant Laplacian, it is not hard to see that in dimension four we have:
\[
 |\nabla^2v|_g^2
 \geq\frac76\bigl|d|dv|_g\bigr|_g^2
                                      -C|\Delta_\omega v|^2.
\]
We can apply this to the real part of each holomorphic
branch $\zeta_i$ and to $F$. Combined with the Bochner's formula, for
$w=(1+|dF|_g^2)^{1/2}$ or $w=(1+u_i^2)^{1/2}$, we have inequality:
\[
 w\Delta_\omega w
 \geq\frac16|\partial w|_\omega^2
                    -C(|\Ric|+S_\omega^2)w^2.
\]
Thus we choose $5/6<a<1$, so:
\[
 \Delta_\omega w^a\geq-C(|\Ric|+S_\omega^2)w^a,
 \quad w^a\in L^{2/a}_{\loc}(U),\quad 2/a>2.
\]
Since $|\Ric|+S_\omega^2\in L^q$ for $q>2$, the result then follows from Lemma~\ref{lem-sibner's lemma}.
\end{proof}

\begin{proof}[Proof of Theorem~\ref{thm-regularity after K-stability}]
By Lemma~\ref{lem:crossing-gradient-bound}, we know that $\tr_\omega\omega_{(\boldsymbol\beta)}$ is bounded. Since $F$ is bounded, it follows that
\begin{equation}\label{equa:proof of strong regularity when divisor is snc, uniform C2 estimate}
 C^{-1}\omega_{(\boldsymbol\beta)}\leq\omega\leq C\omega_{(\boldsymbol\beta)}.
\end{equation}
In particular, $\omega$ has a continuous local potential and $F$ is
Lipschitz in the model distance. We then follow the blow-up argument of
Chen--Donaldson--Sun \cite[Proposition~26]{CDSII}, which is also the generalization of Lemma~\ref{lem--holder estimate on omega} to snc setting.

As in Lemma~\ref{lem--holder estimate on omega}, we first approximation by a flat product metric. Define $\omega_r=r^{-2}\delta_r^*\omega$, where
\[
\delta_r(z)=(r^{1/\beta_1}z_1,r^{1/\beta_2}z_2).
\]
The same argument in Lemma~\ref{lem--generic convergence under regularity scale for angle<1} implies that we can have smooth subsequential convergence
on compact subsets of $(\C^*)^k\times\C^{2-k}$, and there is a flat limit $\omega_*$ with volume form $\omega_{(\boldsymbol\beta)}^2$. We claim that it must be the model metric $\omega_{(\boldsymbol\beta)}$. To see this, consider the single-valued functions
$|d\zeta_i|_{\omega_*}^2$, which are plurisubharmonic by Bochner
formula and generic flatness. Moreover, they are bounded by \eqref{equa:proof of strong regularity when divisor is snc, uniform C2 estimate}. We can then extend them as psh function on $\C^2$, so they must be constant by Liouville's theorem. It follows that $\nabla^{\omega_*}d\zeta_i=0$ by using Bochner formula again. Since the holonomy around $z_1=0$
acts on the two forms by distinct eigenvalues $e^{2\pi\ii\beta_1}$ and $1$, they must be orthogonal. Thus $\omega_*$ is a product metric in the
given coordinates. Denote by $B_s=B_{\omega_*}(0,s)$.

Note that the trace $\tr_{\omega_r}\omega_*$ converges to $2$ in
$L^2(B_2,dV_{\omega_r})$ by \eqref{equa:proof of strong regularity when divisor is snc, uniform C2 estimate} and smooth convergence
away from divisors. By Bochner's formula, we have
\[
    \Delta_{\omega_r}(\tr_{\omega_r}\omega_*)\geq-C|\Ric(\omega_r)|.
\]
 Since $\|\Ric(\omega_r)\|_{L^q(B_2)}=O(r^{2-4/q})$ for $q>2$,
by the mean-value estimate we have:
\[
 \sup_{B_1}(\tr_{\omega_r}\omega_*-2)_+=o(1).
\]
Since $\omega_*^2/\omega_r^2=e^{F(0)-F\circ\delta_r}\to1$ uniformly, we obtain for every $\epsilon>0$ and all sufficiently small $r$, we have almost equivalence:
\begin{equation}\label{equa:almost equivalence in snc setting}
              (1-\varepsilon)\omega_*\leq\omega_r
                           \leq(1+\varepsilon)\omega_*\quad\text{on }B_1 .
\end{equation}
Until now the proof is exactly the same as \cite[Proposition~26]{CDSII} and Lemma~\ref{lem--holder estimate on omega}.

Then we show the metric coefficients are H\"older continuous. We write $\omega_r=\omega_*+\ddc u$ on $B_1$. Recall that $\vartheta_j$ are $j$-th $(1,0)$-coframe, i.e.
\[
\vartheta_j=
\begin{cases}
|z_j|^{\beta_j-1}\,dz_j,&j\leq k,\\
dz_j,&j>k.
\end{cases}
\]
Let $\theta_j=\arg z_j$ for $j\leq k$ and $\theta_j=0$ otherwise, and we consider the unitary polar coframe $(e^{-\ii\theta_j}\vartheta_j)_j$. Denote by $H(v)$ the complex
Hessian in the polar coframe. Since we are in complex dimension two, we have:
\[
 \Delta_{\omega_*}u+\det H(u)
 =\frac{\omega_r^2}{\omega_*^2}-1=e^{F\circ\delta_r-F(0)}-1 .
\]

The absorption argument in \cite[Proposition~26]{CDSII} breaks down here. Instead, we will first approximate the genuine solution by solving auxiliary Dirichlet problem, and then apply the absorption argument for the truncated equation. By passing to limit, we can obtain the required regularity for $u$.

For a Hermitian $2\times2$ matrix $M$ with operator norm $|M|$, define
\[
 N(M)=
 \begin{cases}
  \det M, & |M|\leq\epsilon,\\
  \det(\epsilon M/|M|), & |M|>\epsilon.
 \end{cases}
\]
By \eqref{equa:almost equivalence in snc setting}, we have $|H(u)|\leq\varepsilon$, so $N(H(u))=\det H(u)$. 

We choose a Lipschitz cutoff
$\chi$ that is supported in $B_{1/2}$ and equals to one on $B_{1/4}$.
Now we define $u_0=0$ and choose $u_{m+1}-u\in W^{1,2}_0(B_1)$ by solving the Dirichlet boundary-valued problem:
\[
 \Delta_{\omega_*}(u_{m+1}-u)
   =\chi\bigl(N(H(u))-N(H(u_m))\bigr).
\]
Define
\[
E_m\coloneqq\Vert H(u_m)-H(u)\Vert_{L^2(B_{1/2})},
\]
so our goal is to show $E(u_m)\to 0$ as $m\to \infty$.

To see this, we use the fact that $\mathrm{Lip}(N)\leq 4\epsilon$, which follows from our choice of truncation. Since $0\le\chi\leq1$ and $\operatorname{supp}\chi\subset B_{1/2}$, we have
\[
\|\chi\bigl(N(H(u))-N(H(u_m))\bigr)\|_{L^2(B_1)}
\leq 4\epsilon\|H(u)-H(u_m)\|_{L^2(B_{1/2})}
=4\epsilon E_m.
\]
By the interior $L^2$-Hessian estimate in \cite[Proposition~2.5]{deborbon-edwards21} applied to $u_{m+1}-u$, we have:
\[
E_{m+1}\leq C\bigl(\|\chi\bigl(N(H(u))-N(H(u_m))\bigr)\|_{L^2(B_1)}
                      +\|u_{m+1}-u\|_{L^2(B_1)}\bigr).
\]
On the other hand, since $-\Delta_{\omega_*}>0$ on $B_1$, the zero boundary-value condition controls the second term:
\[
\begin{aligned}
    0<\lambda_1\|u_{m+1}-u\|_2^2
&\leq -\int_{B_1}(u_{m+1}-u)\Delta_{\omega_*}(u_{m+1}-u)dV_*\\
&\leq \|u_{m+1}-u\|_2\|\|\chi\bigl(N(H(u))-N(H(u_m))\bigr)\|_2.
\end{aligned}
\]
It follows that $E_{m+1}\leq 4C\epsilon E_m$ for some different constant $C>0$. By choosing $\epsilon$ small, we have $E_{m+1}\leq\frac12 E_m$ for all $m$, so $E_m\to 0$ as $m\to\infty$.

We next write the equation as:
\[
\Delta_{\omega_*}u_{m+1}=G-\chi N(H(u_m)),\quad
G=\chi\left(\frac{\omega_r^2}{\omega_*^2}-1\right)
 +(1-\chi)\Delta_{\omega_*}u.
\]
Near the crossing point, $G$ is just the normalized volume density minus one, which is $\omega_*$-Lipschitz by Lemma~\ref{lem:crossing-gradient-bound} and \eqref{equa:proof of strong regularity when divisor is snc, uniform C2 estimate}. On the other hand, on the annulus where $1-\chi$ can be nonzero, by our assumption $u$ already has conical regularity. Thus $G\in C^{\alpha,\boldsymbol\beta}(B_{3/4})$ for a sufficiently small fixed $\alpha>0$.

Denote by $M_m=\|H(u_m)\|_{C^{\alpha,\boldsymbol\beta}(B_{1/2})}$. Since $N(0)=0$, $\operatorname{Lip}(N)\leq 4\epsilon$ and $\chi$ is supported inside $B_{1/2}$, we have:
\[
\|\chi N(H(u_m))\|_{C^{\alpha,\boldsymbol\beta}(B_{3/4})}
\leq C\epsilon M_m.
\]
By Schauder estimate in \cite{guo-song24} applied to $u_{m+1}$, we now have: 
\[
M_{m+1}\le C_0+C_1\epsilon M_m,
\]
where $C_0$ is independent of $m$. We may assume $C_1\epsilon\le\tfrac12$. Since $H(u_0)=0$, we can induct to see $M_m\leq 2C_0$ for every $m$.

By passing to a subsequence, we may assume $H(u_{m_j})$ converges locally uniformly on $B_{1/2}$ to a limit, which must be $H(u)$ by the fact that $E_m\to 0$. Since $M_m$ is uniformly bounded, by passing to limit we obtain the Hölder extension of $H(u)$ across the crossing with the same exponent $\alpha$. This finishes the proof.

\end{proof}

\section{Compactness as the cone angle tends to $2\pi$}
\label{subsec:angle-one-compactness}

In this section, we study the compactness when cone angle tends to $2\pi$ and prove Theorem~\ref{thm--intro-compactness at angle one}. Let
$(X_j,D_j,L_j,\omega_j)$ be a sequence in
Definition~\ref{def--non-collapsing class}, where
\[
 D_j=\sum_l (1-\beta_{j,l})D_{j,l},\quad
 \max_l(1-\beta_{j,l})\to 0\ \text{as}\ j\to\infty
\]
Denote by $d_j$ the $\omega_j$-distance on $X_j$ and $\mu_j$ the volume measure of $X_j$. By Gromov's pre-compactness, by passing to a subsequence we may assume $(X_j,d_{\omega_j},\mu_j)$ converges to a compact metric measure space $(W,d_W,\mu_W)$ in the measured Gromov--Hausdorff sense. The goal is to study the structure of this limit space:

We briefly explain the idea of the proof. Similarly to the discussion in Section~\ref{sec-epsilon regularity}, we define the set $S_0$ to be the union of curvature singularities and the limit set of nodal points. By Corollary~\ref{cor:volume estimate--diameter lower bound}, the Gromov--Hausdorff limit $W$ is not equal to $S_0$, so we can work with the open set $W\setminus S_0$ for the regularity problem.

We first study the structure of regular set in $W\setminus S_0$. Following \cite{CDSIII}, this is defined to be the set with almost Euclidean volume ratio, so using the pseudolocality of K\"ahler--Ricci flow smoothing we can produce a controlled holomorphic chart for approximating balls. There are two new features involved in our cscK setting. First, as explained in Remark~\ref{rem--no Linfty bound on curvature when energy is small}, there is no uniform Ricci lower bound for the approximating sequence. We are thus forced to work with spaces with uniform $L^p$-Ricci lower bound, using the observation in Theorem~\ref{thm--smooth approximation} and the pseudolocality for $L^p$-Ricci in \cite{ma-wang23}. Second, the proof of regularity of limit space in \cite{CDSIII} relies on the almost Einstein structure of the approximating sequence, so is not directly available in our setting. We nevertheless observe that one can \textit{directly} take limit of conical metrics under the constructed holomorphic chart and apply removable singularity theorem from \cite{zeng16} to get smoothness of limit space. In particular, the regular set is open.

Next we need to deal with singular set of $W\setminus S_0$. Since $W\setminus S_0$ avoids the curvature concentration, each point is actually a locally $L^p$-Ricci limit space. Due the locality nature of Cheeger--Colding theory as pointed out in \cite[Section~7]{honda-sun26}, the same discussion now applies to all iterated tangent cones in $W\setminus S_0$ using the argument in \cite{CDSIII}. It follows that the singular set is locally isolated in $W\setminus S_0$, i.e. no (real) codimension two singular set appears. Using the standard removable singularity theorem in \cite{tian-viaclovsky1}, it is easy to see that singular points in $W\setminus S_0$ are orbifold points. Adding them to $S_0$, we get the whole exceptional set $S$ on $W$.

It remains to rule out potential accumulation of orbifolds points near $S_0$. The argument is essentially topological. We use the fact that each non-trivial orbifold point should enclose a weak symplectic filling of $\mathbb S^3/\Gamma$, whose number can be controlled by the ambient topology. The boundedness of $(X_j,L_j)$ thus rules out such pathological behavior.

The section is organized as follows. In Section~\ref{subsec:angle=one--convergence to limit regular point}, we study regular set of $W\setminus S_0$ using K\"ahler--Ricci flow smoothing. In Section~\ref{subsec:angle=one--orbifold regularity away from exceptional set}, we prove that all singular points in $W\setminus S_0$ are isolated orbifold points. In Section~\ref{subsec:angle=1--no accumulation of orbifold points}, we rule out the orbifold points concentration and thereby complete the proof.

\subsection{K\"ahler--Ricci flow smoothing and local regularity}\label{subsec:angle=one--convergence to limit regular point}

In this subsection, we study the geometry near regular points in the Gromov--Hausdorff limit $W$.

We first understand the \textit{local} convergence under a controlled holomorphic chart. The construction is inspired by \cite[Section 3.2]{CDSIII}. The key new observation is that once the controlled holomorphic coordinate in \cite[Section 3.2]{CDSIII} is available from Ricci flow theory, we can directly take limit of conical metrics away from divisor, and the limit regularity follows from results in \cite{zeng16}; cf. Lemma~\ref{lem:angle-one-local-compactness}. This avoids the use of almost static flows there, which is not available for our cscK setting.

Recall that we denote by $\mathbb P_a=\{z\in\mathbb C^2:|z_1|,|z_2|<a\}$
the polydisk in $\mathbb C^2$ and $\omega_0$ the smooth Euclidean metric.
Suppose there is a sequence of conical cscK metrics $\omega_j$ defined on $\mathbb P_2$ with conical singularities along smooth divisors $D_j=\sum_l (1-\beta_{j,l})D_{j,l}$. Assume the local Sobolev inequality holds uniformly for all $j$.

We impose the following condition:
\begin{itemize}
    \item $\max_l (1-\beta_{j,l})\to0$;
    \item $\int_{\mathbb P_2}\vert\Rm_{g_j}\vert^2 d\mu_{g_j}\leq\epsilon_0$;
    \item There exist uniform constants $\theta, A>0$, such that $\omega_j\geq\theta \omega_0$ and $\|\omega_j\|_{L^q(\mathbb P_2,d\mu_0)}\leq A$ for a fixed $q>4$;
    \item There exits a uniform constant $M>0$, such that $\int_{\supp D_j\cap\mathbb P_2}\omega_j\leq M$
\end{itemize}

Then we have:
\begin{lemma}\label{lem:angle-one-local-compactness}
By passing to a subsequence, there exist effective divisors
$D_{\infty,l}$ and a smooth cscK metric $\omega_\infty$ on $\mathbb P_1$
such that the following hold:
\begin{itemize}
 \item[(1)] $D_{j,l}$ converges to $D_{\infty,l}$ as analytic cycles;
 \item[(2)]  $\omega_j$ converges to $\omega_\infty$ both in $C^{\infty}_{\mathrm{loc}}(\mathbb P_1\setminus D_\infty)$ and $L^p(\mathbb P_1)$ for every
 $1< p<\infty$.
\end{itemize}
\end{lemma}

\begin{proof}
By the metric lower bound $\omega_j\geq\theta\omega_0$ and the area upper bound on $D_{j,l}$, we know that the Euclidean area of $D_{j,l}$ is uniformly bounded. Thus by Bishop's theorem \cite{bishop64}, by passing to a subsequence we may assume the defining function $F_{j,l}$ of $D_{j,l}$ converges in $C^{\infty}_{\mathrm{loc}}(\mathbb P_2)$ to a non-trivial limit $F_{\infty,l}$. The set of limit functions $\{F_{\infty,l}\}$ defines an effective divisor $D_\infty$. On the other hand, by standard theory \cite{tian-viaclovsky0}, the smallness of energy implies that the curvature is uniformly bounded in any compact set away from $D_\infty$. By elliptic regularity, by passing to a subsequence we can assume $\omega_j$ converges in $C^{\infty}_{\mathrm{loc}}(\mathbb P_2\setminus\supp D_\infty)$ to a smooth cscK metric $\omega_\infty$.

Now we write
\[
    \omega_j^2=e^{\rho_j}F_j\omega_0^2,
\]
where 
\[
F_j=\prod_l\vert F_j\vert^{2\beta_{j,l}-2}.
\]
Note that $\rho_j$ is locally bounded, thus satisfying 
\[
\Delta_{\omega_j}\rho_j=\mathrm{const}
\]
globally on $\mathbb P_1$. Our goal is to derive a uniform $L^{\infty}$-bound of $\rho_j$ on $\mathbb P_{\frac14}$. By uniform Sobolev inequality and Moser iteration, it suffices to show that $\Vert\rho_j\Vert_{L^2_{\omega_j}(\mathbb P_{\frac12})}$ is uniformly bounded in $j$.

To see this, we use the uniform $L^q$-bound on $\omega_j$. Note that
\[
    \rho_j=\log(\frac{\omega_j^2}{\omega_0^2})+\sum_l(1-\beta_{j,l})\log\vert F_{j,l}\vert^2,
\]
so it suffices to bound $L^2$-norm on both terms.

For the first term, we use the pointwise bound
\[
  \vert \log(\frac{\omega_j^2}{\omega_0^2})\vert\leq C+2\vert\log(\mathrm{tr}_{\omega_0}(\omega_j))\vert,
         \]
         and thus
         \[
             \begin{aligned}
                 \int\vert\log(\frac{\omega_j^2}{\omega_0^2})\vert\omega_j^2&\leq\int\vert\log(\frac{\omega_j^2}{\omega_0^2})\vert(\mathrm{tr}_{\omega_0}\omega_j)^2\omega_0^2\\
                 &\leq C\int(1+\vert\log(\mathrm{tr}_{\omega_0}(\omega_j))\vert)(\mathrm{tr}_{\omega_0}\omega_j)^2\omega_0^2\\
                 &\leq C(\theta)\int(\mathrm{tr}_{\omega_0}\omega_j)^{2+\epsilon}\omega_0^2.
             \end{aligned}
         \]
         The last inequality uses $\omega_j\geq\theta\omega_0$. It follows that this term is uniformly bounded in $j$, since we have assumed $\Vert \omega_j\Vert_{L^q(\omega_0)}$ is uniformly bounded for a fixed $q>4$.

         For the second term, note that
         \[
             \begin{aligned}
                 \int\vert\log(\vert F_{j,l}\vert^2)\vert^2\omega_j^2&\leq\int\vert\log(\vert F_{j,l}\vert^2)\vert^2(\mathrm{tr}_{\omega_0}\omega_j)^2\omega_0^2\\
                 &\leq C\int\vert F_{j,l}\vert^{-\epsilon}(\mathrm{tr}_{\omega_0}\omega_j)^2\omega_0^2\\
                 &\leq C\left(\int\vert F_{j,l}\vert^{-2\epsilon}\omega_0^2\right)^{\frac12}\left(\int(\mathrm{tr}_{\omega_0}\omega_j)^4\omega_0^2\right)^{\frac12}.
             \end{aligned}
             \]
             Since $F_{j,l}$ converges uniformly to a non-zero holomorphic function $F_{\infty,l}$, by choosing $\epsilon$ small we may assume the first factor is uniformly bounded \cite{demailly-kollar}. The second factor is again uniformly bounded due to $L^p$-bound. The claim then follows.

The uniform boundedness of $\rho_j$ implies the rough metric bound
\[
\theta\omega_0\leq\omega_j\leq C F\omega_0.
\]
Since $\beta_{j,l}\to 1$, by passing to limit we get the following estimate on $\mathbb P_{3/2}\setminus D_\infty$:
\begin{equation}\label{equa-C2 estimate for limit under regularity scale, angle=1}
    C^{-1}\omega_0\leq\omega_\infty\leq C\omega_0.
\end{equation}
We claim that $\omega_\infty$ has bounded potential. Granted this, by result of \cite{zeng16} we immediately see that $\omega_\infty$ is a smooth cscK metric on $\mathbb P_{3/2}$.

To see this, note that by uniform volume bound of $\omega_j$ we have
\[
\int_{\mathbb P_{3/2}\setminus D_\infty}\omega_\infty^2<\infty.
\] 
Since we also have $\omega_\infty\geq \theta\omega_0$, $\omega_\infty$ must have finite mass, hence its zero extension defines a global closed positive $(1,1)$-current. Because $\omega_0$ does not charge pluripolar set, the estimate \eqref{equa-C2 estimate for limit under regularity scale, angle=1} holds globally on $\mathbb P_{3/2}$ in the sense of currents. By $dd^c$-lemma for currents, we may write $\omega_\infty=\ii\partial\pp\varphi_\infty$ on $\mathbb P_{3/2}$, which is smooth on $\mathbb P_{3/2}\setminus D_\infty$. If we write $\omega_0=\ii\partial\pp\varphi_0$ for a smooth potential, then $C\varphi_0-\varphi_\infty$ is a psh function on $\mathbb P_{3/2}$. By restricting $C\varphi_0-\varphi_\infty$ to transversal slices of $D_\infty$, the mean inequality implies that $C\varphi_0-\varphi_\infty$ is bounded from above by its value outside an $\epsilon$-neighborhood of $D_\infty$, hence it is globally bounded. It follows that $\varphi_\infty$ is bounded from below.

\end{proof}

\

Now the goal is to actually construct such holomorphic coordinate charts near a regular point in $W$. We need a few preparations from Ricci flow theory. To simplify notation, we fix a member $(X,D,L,\omega)$ of the original sequence, and let
$\omega_k$ be the sequence of smooth approximations in
Theorem~\ref{thm--smooth approximation}. The following uniform existence time is standard:

\begin{lemma}\label{lem--uniform maximal existing time for Kahler Ricci flow smoothing}
We have
\[
 T_{\max}=\sup\{t>0:[\omega]-2\pi t c_1(X)
                         \text{ is a K\"ahler class}\}\geq\frac13.
\]

\end{lemma}
\begin{proof}
The cohomological characterization of the maximal existence time is proved in \cite{tian-zhang06}. Based on this, there are several ways to estimate the lower bound. For instance, we may use \cite[Theorem~2.3]{demailly96} to see that $K_X+3L$ is nef, so $T_{\max}\geq \frac13$.

\end{proof}

We also need the following pseudolocality and distance
distortion estimates in \cite[Theorems~3.4 and~5.3]{ma-wang23}. Let $(M,g)$ be a smooth closed Riemannian $4$-manifold and suppose that $\{g(t)\}_{t\in[0,1/3]}$ is a solution of Ricci flow. Then we have:

\begin{theorem}[Pseudolocality and distance distortion]
\label{thm:angle=one--pseudolocality and distance distortion}
For every sufficiently small $\epsilon>0$, there exists
$\eta=\eta(\epsilon)>0$ such that the following holds.
Suppose for $p\in X$, $\delta>0$ with $2\eta^2\delta^2<\frac13$ we have
\[
\begin{aligned}
 &\mathrm{Vol}(B_g(p,\delta))>(1-\eta/2)\omega_4\delta^4,\\
 &\delta^{12}\int_{ B_g(p,\delta)}|\Ric_-(g)|^8\,d\mu_g
 <\tfrac14\omega_4\eta^{16}.
\end{aligned}
\]
Then
\begin{equation}\label{eq:angle-one-flow-local-curvature}
 t|\Rm_{g(t)}|(y)\leq\epsilon,\qquad
 \operatorname{inj}_{g(t)}(y)\geq\epsilon^{-1}\sqrt t
\end{equation}
for $0<t\leq\eta^2\delta^2$ and $y\in B_{g_t}(p,\epsilon^{-1}\sqrt t)$. Moreover, we have distance distortion estimate:
\begin{equation}\label{eq:angle-one-flow-local-distance}
 \left|\log\frac{d_t(p,x)}{d(p,x)}\right|
 \leq\Psi(\eta)
 \left(1+\log^+\frac{\sqrt t}{d(p,x)}\right)
\end{equation}
for $0<t<\eta^4\delta^2$ and $0<d(p,x)<\eta\delta$, where
$\Psi(\eta)\to0$ as $\eta\to0$.
\end{theorem}

The main result in this subsection is as follows, as an analog of \cite[Theorem~3]{CDSIII}:
\begin{proposition}
\label{prop:angle-one-density-regularity}
There exists a universal constant $\zeta_0>0$ such that the set $\mathcal R$
of points $p\in W\setminus S_0$ satisfying
\begin{equation}\label{eq:angle-one-almost-maximal-density}
 \liminf_{r\to 0}
       \frac{\mu_W(B_{d_W}(p,r))}{\omega_4r^4}>1-\zeta_0
\end{equation}
is open and carries a structure of smooth complex surface admitting a smooth cscK metric $\omega_W$. Moreover, there exists $\delta>0$, such that for any $p_j\in X_j$ converging to $p$, we can find holomorphic chart on $B_{g_j}(p_j,\delta)$, such that the metric converges as in Lemma~\ref{lem:angle-one-local-compactness}, which is compatible with the Gromov--Hausdorff convergence.
\end{proposition}

\begin{proof}
The idea is to construct controlled holomorphic charts studied in Lemma~\ref{lem:angle-one-local-compactness}. Let $\epsilon$ be a \textit{fixed} small number to be determined below, and $\eta$ be the corresponding constant given by Theorem~\ref{thm:angle=one--pseudolocality and distance distortion}. Set $\zeta_0=\eta/4$, and fix a sequence $p_j\in X_j$ converging to $p$ in Gromov--Hausdorff sense. 

Since $p\notin S_0$, by Proposition~\ref{prop-uniform bounds in Ric L^p when energy is small} we can choose $\delta$ small such that there is a uniform $L^8$-bound for Ricci curvature on $B_{g_j}(p_j,2\delta)$, i.e.
\[
\begin{aligned}
    \int_{B_{g_j}(p_j,2\delta)}\vert\Ric(g_j)\vert^8d\mu_j&\leq C\delta^{-6}\left(\int_{B_{g_j}(p_j,4\delta)}\vert\Rm(g_j)\vert^2d\mu_j\right)^4\\
    &\leq C\sup_{j}\Vert\Rm_{g_j}\Vert_{L^2(B_{g_j}(p_j,4\delta))}^8\delta^{-6}=\Psi(\delta)\delta^{-6},
\end{aligned}
\]
where $g_j$ is the conical cscK metric. By Item~(3) in Theorem~\ref{thm--smooth approximation}, we can choose smooth approximation $g_j'$ of $g_j$, such that
\[
d_{GH}((X_j,d_{g_j}),(X_j,d_{g_j'}))\leq j^{-1}
\]
and
\[
\int_{B_{g_j'}(p_j,\delta)}\vert\Ric_-({g_j'})\vert^8 d\mu_{g_j'}\leq\Psi(\delta)\delta^{-6}.
\]
Since we already fix $\eta$, by the volume density assumption \eqref{eq:angle-one-almost-maximal-density} and Lemma~\ref{lem--uniform maximal existing time for Kahler Ricci flow smoothing}, we can apply Theorem~\ref{thm:angle=one--pseudolocality and distance distortion} to
Ricci flow smoothing of $g_j'$ on ball of radius $\delta$ for all large $j$ by choosing $\delta\leq\delta(\eta)$. We will denote by $g_j(\cdot,t)$ the Ricci flow solution starting from $g_j'$, and we hope this notation will not be confused with the conical cscK metric $g_j$.

\noindent\textbf{Step 1}. Construction of holomorphic charts.

Denote by $t_0=\eta^4\delta^2/4$ and $r_0=\sqrt{t_0}$. Consider the rescaled flow
\[
\tilde g_j(\cdot,s)\coloneqq r_0^{-2}g_j(\cdot,t_0s),
\]
so by Theorem~\ref{thm:angle=one--pseudolocality and distance distortion}, we have
\[
\vert\Rm(\tilde g_j(x,s))\vert\leq\epsilon s^{-1}\leq 2\epsilon,\quad\mathrm{inj}_{\tilde g_j(s)}(x)\geq\epsilon^{-1}\sqrt{s}.
\]
for $s\in[1/2,1]$ and $x\in B_{\tilde g_j(s)}(p_j,\epsilon^{-1}\sqrt{s})$. Thus by choosing $\epsilon$ small, we can actually derive uniform estimate on a neighborhood as large as we want.

Choose a unitary identification of $(T_{p_j}X_j,\tilde g_j(1),J_j(p_j))$ with $(\mathbb C^2,g_0,J_0)$. By the injectivity radius lower bound, the exponential map of $\tilde g_j(1)$ at $p_j$ is an embedding on $B_{g_0}(0,32)$, i.e.
\[
\Psi_j\coloneqq\exp_{\tilde g_j(1),p_j}: B_{g_0}(0,32)\to X_j
\]
is an embedding. By local Shi's estimate applied to $\tilde g_j(\cdot,s)$ on $[1/2,1]$, we obtain
\[
\sup_{B_{\tilde g_j(1)}}\vert\nabla^k\Rm(\tilde g_j(1))\vert\leq C_k\epsilon,
\]
where $C_k$ depends only on $k$, thus being uniform in $j$. It follows from the standard argument that we have estimate
\begin{equation}\label{equa--angle to 1-estimate of exponential map under ricci flow}
\Vert\Psi_j^*\tilde g_j(1)-g_0\Vert_{C^k(B_{g_0}(0,32))}\leq C_k\epsilon.
\end{equation}
Since $J_j$ is $\tilde g_j(1)$-parallel and $\Psi_j^* J_j(0)=J_0$, it is easy to see that \eqref{equa--angle to 1-estimate of exponential map under ricci flow} implies the closeness of complex structures, i.e.
\[
\Vert\Psi_j^* J_j-J_0\Vert_{C^k(B_{g_0}(0,32))}\leq C_k\epsilon.
\]
Here we use the crucial fact that K\"ahler--Ricci flow preserves the complex structure. Using a quantitative version of the Newlander--Nirenberg theorem, we can perturb $\Psi_j^*J_j$ to get holomorphic maps
\[
F_j:(B_{g_0}(0,20),\Psi^* J_j)\to\mathbb C^2,\quad F_j(0)=0
\]
such that
\begin{equation}\label{equa--angle to 1-estimate of Fj}
\Vert F_j-\mathrm{Id}\Vert_{C^1}=\Psi(\epsilon).
\end{equation}
Consequently, 
\[
\Phi_j\coloneqq\Psi_j\circ F_j^{-1}:\mathbb P_9\to X_j
\]
is a sequence of holomorphic embeddings. By estimate \eqref{equa--angle to 1-estimate of exponential map under ricci flow} and \eqref{equa--angle to 1-estimate of Fj}, we also have
\begin{equation}\label{equa--angle to 1-estimate of smoothing metric under constructed coordinate}
\frac{1}{2}g_0\leq\Phi_j^*\tilde g_j(1)\leq 2g_0.
\end{equation}

\noindent\textbf{Step 2}. Distance comparison.

Here we want to compare the holomorphic coordinate ball with the original $g_j$-metric ball using the distance distortion estimate \eqref{eq:angle-one-flow-local-distance}.

Our goal is to derive the following ball comparisons. Denote by $\alpha=\Psi(\eta)$ appearing in estimate \eqref{eq:angle-one-flow-local-distance}, then there exists $C>0$ depending only on $\alpha$, such that for any $0<r\leq 1$, we have comparisons:
\begin{equation}\label{equa:angle=1--ball comparison under ricci flow smoothing}
B_{d_j}(p_j, C^{-1}r_0 r^{\frac{1}{1-\alpha}})\subset\Phi_j(\mathbb P_r)\subset B_{d_j}(p_j, Cr_0 r^{\frac{1}{1+\alpha}}).
\end{equation}
In particular, for fixed $r=1$, by choosing $\eta$ small enough we can arrange
\[
B_{d_j}(p_j,r_0/4)\subset\Phi_j(\mathbb P_1)\subset B_{d_j}(p_j,3r_0).
\]

Recall that we denote by $d_j$ the distance induced by the conical metric $g_j$. Now denote by $d_j'$ the distance induced by $g_j'$, so by our choice of $g'_j$ we can assume
\[
\sup_{x,y\in X_j}\vert d_j'(x,y)-d_j(x,y)\vert\to 0,\quad \text{as}\ j\to\infty.
\]
The initial distance of the rescaled flow $\tilde g_j(t)$ is $r_0^{-1}d_j'$. We may also denote by $\tilde d_{j}$ the distance induced by $\tilde g_j(1)$.

We first derive the following comparison:
\begin{equation}\label{equa:angle=1--ball comparison for tilde g_j(1)}
B_{\tilde d_{j}}\left(p_j,\frac r{\sqrt2}\right)
\subset \Phi_j(\mathbb P_r)
\subset B_{\tilde d_{j}}(p_j,2r).
\end{equation}
To see this, we use the metric bound \eqref{equa--angle to 1-estimate of smoothing metric under constructed coordinate}. For any $z\in\mathbb P_r$, simply consider the coordinate radial curve $\{\gamma_z(s)=\Phi_j(sz)\}_{0\leq s\leq 1}$ to see the second inclusion. For the first inclusion, suppose $x\in X_j\setminus\Phi_j(\mathbb P_r)$. Let $\gamma$ be any \textit{ambient} piecewise smooth curve from $p_j$ to $x$ and $\tau$ be its first exit time from $\Phi_j(\mathbb P_r)$. Since the chart $\Phi_j$ is defined on $\mathbb P_8$, we have a curve
\[
z=\Phi_j^{-1}\circ\gamma:[0,\tau]\to\bar{\mathbb P}_r
\]
with $z(0)=0$ and $z(\tau)\in\partial\mathbb P_r$. Thus the length of $\gamma$ is bounded from below by the length of $z$, which is at least $\frac{r}{\sqrt{2}}$.

Now by the distance distorsion estimate \eqref{eq:angle-one-flow-local-distance}, we have
\begin{equation}\label{equa:angle=1--ball comparison using distance distorsion estimate}
\begin{cases}
e^{-\alpha}\left(r_0^{-1}d_j'(p_j,x)\right)^{1+\alpha}\leq\tilde d_j(p_j,x)\leq e^\alpha \left(r_0^{-1}d_j'(p_j,x)\right)^{1-\alpha},
&0< d_j'(p_j,x)\leq r_0,\\
e^{-\alpha}\left(r_0^{-1}d_j'(p_j,x)\right)\leq \tilde d_j(p_j,x)\leq e^\alpha \left(r_0^{-1}d_j'(p_j,x)\right),
&r_0\leq d_j'(p_j,x)<2/\eta r_0.
\end{cases}
\end{equation}
It follows that if we choose 
\[
c_0=\left(\frac{e^{-\alpha}}{\sqrt{2}}\right)^{\frac{1}{1-\alpha}},\quad C_0=2e^{\alpha}
\]
then using \eqref{equa:angle=1--ball comparison for tilde g_j(1)} and \eqref{equa:angle=1--ball comparison using distance distorsion estimate} it is not hard to see
\[
B_{d_j'}\left(p_j,c_0r_0r^{1/(1-\alpha)}\right)
\subset \Phi_{j}(\mathbb P_r)
\subset
B_{d_j'}\left(p_j,C_0r_0r^{1/(1+\alpha)}\right).
\]
Since $\Vert d_j'-d_j\Vert_{L^{\infty}}\to 0$ as $j\to\infty$, for $j$ large we can assume
\[
B_{d_j}\left(p_j,\frac{c_0}{2}r_0r^{1/(1-\alpha)}\right)
\subset\Phi_j(\mathbb P_r)
\subset
B_{d_j}\left(p_j,2C_0r_0r^{1/(1+\alpha)}\right).
\]
This proves the desired estimate \eqref{equa:angle=1--ball comparison under ricci flow smoothing}.

Applying the same argument to different centers, it is not hard to prove the following bi-H\"older estimate:
\begin{equation}\label{equa:angle=1--distance bi Holder bound under ricci flow smoothing}
    C^{-1}r_0|z-w|^{\frac1{1-\alpha}}
\leq d_j\bigl(\Phi_j(z),\Phi_j(w)\bigr)
\leq Cr_0|z-w|^{\frac1{1+\alpha}},
\quad\forall z,w\in\mathbb P_1,
\end{equation}

\noindent\textbf{Step 3}. A uniform lower bound for conical metrics, i.e. there exists $\theta>0$ independent of $j$, such that $\omega_j\geq\theta\omega_0$. Here $\omega_0$ denotes the Euclidean metric under the holomorphic coordinate constructed in \textbf{Step 1}.

It suffices to show that gradient of coordinate function is uniformly bounded in $j$. Since the coordinate functions are holomorphic and uniformly bounded, direct cut-off and integration by parts for $\Delta_{\omega_j}z^\alpha=0$ shows that $\Vert \partial z^{\alpha}\Vert_{L^2}$ is uniformly bounded in $j$. By Bochner's formula, we have elliptic inequality
\[
 \Delta_{\omega_j}|\partial z^\alpha|_{\omega_j}^2
       \geq-\vert\Ric(g_j)\vert_{g_j}|\partial z^\alpha|_{\omega_j}^2.
\]
Since their gradients are locally bounded for each conical metric, by Lemma~\ref{lem-differential inequality across divisor} it extends weakly across $D_j$. By Proposition~\ref{prop-uniform bounds in Ric L^p when energy is small}, there is a uniform $L^4$-bound on Ricci curvature. The result then follows from the standard Moser iteration.

Note that there is one subtle point regarding which balls we refer to. The Moser iteration is carried out on metric balls, while we need uniform estimates on holomorphic coordinate ball with definite radius. This is where we use the distance comparison \eqref{equa:angle=1--ball comparison under ricci flow smoothing} in \textbf{Step 2}. Since we only need to switch between two radii finitely many times, the bi-H\"older estimate does not break down. However, to simplify presentation, in the argument above we omit the actual balls we refer to, and this will also be the case in next step.

\noindent\textbf{Step 4}. A uniform $L^q$-bound for conical metrics for some $q>4$.

The argument is similar to Lemma~\ref{lem:angle-one-local-compactness}. Recall that we write $D_j=\sum_l(1-\beta_{j,l})D_{j,l}$. Since the total volume of $D_{j,l}$ on $X_j$ is uniformly bounded, by \textbf{Step 3} we can choose defining functions $f_{j,l}$ on $\mathbb P_8$ of $D_{j,l}$ converging to a non-trivial limit $f_{\infty,l}$. Denote by
\[
 F_j=\prod_l|f_{j,l}|^{2(\beta_{j,l}-1)},\quad
 \omega_j^2=e^{\rho_j}F_j\omega_0^2.
\]
As in Lemma~\ref{lem:angle-one-local-compactness}, $F_j$ has a uniform local $L^q(d\mu_0)$ bound
for every fixed finite $q$ and all $j$ large. The cscK condition is now written as
\[
\Delta_{\omega_j}\rho_j=\underline S_j, \quad \vert\underline S_j\vert\leq C.
\]
Since $\rho_j$ is locally bounded, this extends weakly across $D_j$, so the same argument in \textbf{Step 3} implies that $\vert\partial\rho_j\vert_{\omega_j}$ is uniformly bounded in $j$.

Now we consider the function $u_j=e^{-\rho_j}$. By straightforward calculation, we get
\begin{align*}
 \Delta_{\omega_j}u_j
   &=u_j\bigl(\underline S_j+|\partial\rho_j|_{\omega_j}^2\bigr)
   \geq-Cu_j,\\
 \int u_j\,d\mu_j&=\int F_j\,d\mu_0\leq C.
\end{align*}
Thus by Moser iteration, we get a uniform lower bound $\rho_j\geq-C$ by possibly shrinking the ball. By the Harnack inequality in Lemma~\ref{lem:angle-one-log-gradient}, we then obtain an upper bound on $\rho_j$. Therefore we have a rough metric upper bound:
\[
 C^{-1} \omega_0\leq \omega_j\leq C F_j\omega_0.
\]
In particular, the initial conical metrics have uniform
$L^q(d\mu_0)$ bounds for every fixed finite $q$.

By \textbf{Step 3} and \textbf{Step 4}, we can now apply Lemma~\ref{lem:angle-one-local-compactness} to see the smoothness of limit cscK metric near $p$. In particular, the regular set is open, and the local convergence under holomorphic chart is compatible with Gromov--Hausdorff convergence. Moreover, the global complex structure on $\mathcal R$ can be defined by gluing local holomorphic charts using \cite[Lemma~5]{CDSIII} and the distance bound \eqref{equa:angle=1--distance bi Holder bound under ricci flow smoothing} in \textbf{Step 2}.

\end{proof}

\subsection{Orbifold regularity away from $S_0$}
\label{subsec:angle=one--orbifold regularity away from exceptional set}

In this subsection, we show that singularities of $W\setminus S_0$ are (locally) isolated orbifold points.

We first study iterated tangent cones at points in $W\setminus S_0$. The following can be regarded as a rescaled version of Proposition~\ref{prop:angle-one-density-regularity}.
\begin{proposition}\label{prop:angle=1--iterated tangent cone and local regularity}
    Iterated tangent cones at $x\in W\setminus S_0$ exist and are metric cones. Moreover, the regular set is open and admits a smooth flat K\"ahler metric. The local convergence can be improved under holomorphic coordinate as in Lemma~\ref{lem:angle-one-local-compactness}.
\end{proposition}
\begin{proof}
    The key observation is that any point $x\in W\setminus S_0$ is a locally $L^p$-Ricci limit space. Due to the local nature of Cheeger--Colding theory as pointed out in \cite[Section~7]{honda-sun26}, we conclude that all iterated tangent cones exist and are metric cones by the $L^p$-version of Cheeger--Colding theory.

    The openness of regular set and the improved convergence can be derived using the same argument in \cite[Section~3.2]{CDSIII}, as a non-compact version of Proposition~\ref{prop:angle-one-density-regularity}. The key ingredient is the pseudolocality of Ricci flow, adapted to $L^p$-Ricci version in Theorem~\ref{thm:angle=one--pseudolocality and distance distortion}.
\end{proof}

\begin{corollary}\label{cor:angle=1--structure of tangnent cones away from exceptional set}
    All iterated tangent cones take the form $\mathbb C^2$ or $\mathbb C^2/\Gamma$ for some finite group $\Gamma\subset U(2)$ acting freely on $S^3\subset\mathbb C^2$. Moreover, we have uniform bound $|\Gamma|\leq\omega_4/\kappa$. As a result, the singular set of $W\setminus S_0$ is isolated.
\end{corollary}
\begin{proof} 
The codimension one tangent cone is easy to rule out, using Cheeger--Colding theory. In fact, if an iterated tangent were the half-space $\mathbb R^3\times[0,\infty)$, then using Proposition~\ref{prop:angle=1--iterated tangent cone and local regularity} we can construct coordinate charts on the approximating manifolds over a full
neighborhood of the interior point $(0,1)$. The mod-two degree argument in \cite[proof of Theorem~6.2]{cheeger-colding97} then gives a contradiction. Thus it suffices to rule out tangent cones of the form $\mathbb C\times\mathbb C_\gamma$ for some $0<\gamma<1$. This follows from the local holomorphic chart constructed in  Proposition~\ref{prop:angle=1--iterated tangent cone and local regularity} and the argument in \cite[Corollary~1]{CDSIII}. The uniform bound on local orbifold group follows from Colding's volume convergence and the uniform volume non-collapsing before limits. The isolatedness of singular set follows from Proposition~\ref{prop:angle-one-density-regularity}.
\end{proof}

The following is a direct consequence of the standard removable singularity theorem in \cite{tian-viaclovsky1}.
\begin{lemma}\label{lem:angle=1--orbifold regularity for isolated singularity}
Let $x\in W$ be a point such that in a punctured neighborhood $U\setminus\{x\}$, the limit metric $\omega_W$ is smooth and is compatible with $d_W$ and $\mu_W$. Then the metric and complex structure
extend across $x$ as a smooth orbifold cscK metric.
\end{lemma}

\begin{proof}
The multi-fold regularity follows from \cite{tian-viaclovsky1}. To see the uniqueness of local branch, we can invoke the argument in Theorem~\ref{thm--structrue of tangent cones at curvature singularity}.

\end{proof}

Combining Lemma~\ref{lem:angle=1--orbifold regularity for isolated singularity} with Corollary~\ref{cor:angle=1--structure of tangnent cones away from exceptional set}, we get:

\begin{proposition}\label{prop:angle=1-orbifold regularity away from exceptional set}
The generic region of limit space $W\setminus S_0$ is a smooth cscK orbifold surface with isolated
singularities. On its regular part $\mathcal R$, we can choose local holomorphic charts such that the convergence is as in
Lemma~\ref{lem:angle-one-local-compactness}.
\end{proposition}

\subsection{Finiteness of the singular set and completion of the proof}\label{subsec:angle=1--no accumulation of orbifold points}

By Proposition~\ref{prop:angle=1-orbifold regularity away from exceptional set} and Lemma~\ref{lem:angle=1--orbifold regularity for isolated singularity}, it remains to exclude the accumulation of quotient singularities approaching $S_0$. 

The argument is essentially topological and should have several ways of proceeding. We present the following argument using contact topology. The key observation is that each finite collection of such points gives disjoint weakly symplectic fillings in $X_j$, whose size can be bounded by the topology of $X_j$.

We start by reviewing some background. Let $Y$ be a closed oriented three-manifold endowed with a positive contact structure, i.e. 
\[
\xi=\ker\alpha,\quad \alpha\wedge d\alpha>0,
\]
where $\xi$ is an oriented plane field and $\alpha$ is a global $1$-form.
\begin{definition}
    A compact symplectic four-manifold with boundary $(B,\omega)$ is a \emph{weak symplectic filling} of $(Y,\xi)$ if it satisfies:
    \begin{itemize}
        \item $\partial B=Y$, with the boundary orientation induced by $\omega^2$;
        \item $\omega|_\xi>0$, meaning that $\omega$ is a positive area form on each contact plane, oriented by $d\alpha$.
    \end{itemize}
\end{definition}
It is easy to see that if $B\subset X$ is a strictly pseudoconvex domain inside a complex surface, then its boundary $Y$ admits a positive contact structure:
\[
\xi=TY\cap J(TY).
\]
Moreover, if $X$ is K\"ahler, then any smooth reference K\"ahler form $\omega_0$ on $X$ makes $(B,\omega_0\vert_B)$ a weak symplectic filling of $(Y,\xi)$.

Now for a closed connected oriented four-manifold $X$, define
\[
 \mathcal T_N(X)=b_1(X)+b_2(X)
+\log_2|\operatorname{Tor}H_2(X;\mathbb Z)|+\sum_{\substack{p\text{ prime}\\p\leq\sqrt N}}
                    \dim_{\mathbb F_p}H_2(X;\mathbb F_p).
\]
Suppose we have a collection $\{\Omega_i\}_{1\leq i\leq l}$ of pairwise disjoint compact connected smooth domains in $X$ with smooth boundaries
$Y_i=\mathbb S^3/\Gamma_i$, where $\Gamma_i\subset U(2)$ acts
freely and $2\leq|\Gamma_i|\leq N$. The following controls the size of the collection in terms of the topology of the ambient space:

\begin{lemma}\label{lem:angle-one-filling-count}
If each $\Omega_i$ weakly symplectically fills a positive contact
structure on $Y_i$, then $l\leq\mathcal T_N(X)$.
\end{lemma}

\begin{proof}
We divide the proof into three steps, where we utilize three homology groups in a different way.

\noindent\textbf{Step 1}. Rational homology.

Since each $Y_i$ is a rational homology sphere, using Mayer--Vietoris sequence for the union of the domains and its complement we obtain an injection:
\[
 \bigoplus_iH_k(\Omega_i;\mathbb Q)
       \hookrightarrow H_k(X;\mathbb Q),\qquad k=1,2.
\]
It follows that at most $b_1(X)+b_2(X)$ domains can have positive first or second Betti number. On the other hand, using the fact that $\partial\Omega_i$ is connected, Poincar\'e duality implies that
$b_3(\Omega_i)=b_1(\Omega_i)$. Therefore, throwing away such domains with positive $b_i$, every remaining domain would be a rational homology ball.

\noindent\textbf{Step 2}. Integral torsion.

It suffices to consider rational homology balls now. Since $H_2(Y_i;\mathbb Z)=0$, the Mayer--Vietoris sequence implies
\[
 \bigoplus_iH_2(\Omega_i;\mathbb Z)
       \hookrightarrow H_2(X;\mathbb Z).
\]
For a rational homology ball $B$, we know that $H_2(B;\mathbb Z)$ is finite. Therefore the number of such rational homology balls with nonzero integral second homology
must be bounded by $\log_2|\operatorname{Tor}H_2(X;\mathbb Z)|$.

\noindent\textbf{Step 3}. Homology with finite coefficients.

Finally, it suffices to consider rational balls with vanishing $H_2(B;\mathbb Z)$. The proof is similar to \cite[Lemma 2.14]{evans-smith18}. Let $B$ be such a rational ball. Then by the spherical-filling classification in \cite[Theorem~1.20 and Remark~2.10]{etnyre-ozbagci-tosun25}, the boundary must be contactomorphic to a standard contact lens space, say
\[
\partial B\cong L(r,q).
\]
Recall that we assume $H_2(B;\mathbb Z)=0$. By Poincar\'e duality, we also have
\[
H_3(B;\mathbb Z)\cong H^1(B,\partial B;\mathbb Z).
\]
Now consider the long exact sequence for pair $(B,\partial B)$:
\[
H^0(B;\mathbb Z)\longrightarrow H^0(\partial B;\mathbb Z)
\longrightarrow H^1(B,\partial B;\mathbb Z)
\longrightarrow H^1(B;\mathbb Z).
\]
Since $B$ and $\partial B$ are connected, the first map is the isomorphism $\mathbb Z\to\mathbb Z$. The fact that $B$ is a rational homology ball implies that $H_1(B;\mathbb Z)$ is finite, thus 
\[
H^1(B;\mathbb Z)
=\operatorname{Hom}(H_1(B;\mathbb Z),\mathbb Z)=0.
\]
It follows that we also have $H_3(B;\mathbb Z)=0$.

Denote by $A=H_1(B;\mathbb Z)$ and $m=\vert A\vert<\infty$. Using long exact sequence for the pair, Poincaré duality, and the universal coefficients theorem, we obtain:
\[
0\longrightarrow
\underbrace{H_2(B,\partial B;\mathbb Z)}_{\cong\,\operatorname{Ext}(A,\mathbb Z)}
\longrightarrow \mathbb Z/r
\longrightarrow A
\longrightarrow0.
\]
Since $A$ is finite,
\[
|\operatorname{Ext}(A,\mathbb Z)|=|A|=m,
\]
so in particular $r=m^2$. As a result, $A$ is a quotient of the cyclic group $\mathbb Z/r$, hence $A\cong\mathbb Z/m$. The natural boundary map $H_1(\partial B;\mathbb Z)\to H_1(B;\mathbb Z)$ is thus the reduction modulo $m$.

Now we use the natural Bockstein identification:
\[
\beta_M:H_2(M;\mathbb F_p)\cong H_1(M;\mathbb Z)[p]
\quad\text{if }H_2(M;\mathbb Z)=0,
\]
where $G[p]=\{a\in G:pa=0\}$. To see this, we use the exact sequence for coefficients:
\[
0\longrightarrow\mathbb Z
\xrightarrow{\times p}\mathbb Z
\longrightarrow\mathbb F_p\longrightarrow0.
\]
The associated long exact sequence thus contains:
\[
H_2(M;\mathbb Z)\longrightarrow H_2(M;\mathbb F_p)
\xrightarrow{\beta_M}H_1(M;\mathbb Z)
\xrightarrow{\times p}H_1(M;\mathbb Z).
\]
The connecting map \(\beta_M\) is the Bockstein homomorphism. Therefore, if $H_2(M;\mathbb Z)=0$, its image must be identified with the $p$-torsion.

Moreover, the Bockstein homomorphism is natural. We apply it to the natural inclusion $Y=\partial B\hookrightarrow B$, so under these identifications, the map
\[
H_2(Y;\mathbb F_p)\longrightarrow H_2(B;\mathbb F_p)
\]
is exactly the restriction of
\[
H_1(Y;\mathbb Z)=\mathbb Z/m^2
\longrightarrow H_1(B;\mathbb Z)=\mathbb Z/m
\]
to the subgroups killed by $p$.

Choose $p\vert m$. Then the source subgroup is generated by $m^2/p$, whose image is
\[
\frac{m^2}{p}=m\frac mp\equiv0\pmod m.
\]
Therefore the induced map on $H_2(-;\mathbb F_p)$ is zero. It follows that for all such $B$ with $p\vert m(B)$, the Mayer--Vietoris sequence gives the natural injection:
\[
 \bigoplus_{B\text{ assigned to }p}H_2(B;\mathbb F_p)
       \hookrightarrow H_2(X;\mathbb F_p).
\]
Since $H_2(B;\mathbb F_p)\cong\mathbb F_p$, their number is at most
$\dim_{\mathbb F_p}H_2(X;\mathbb F_p)$. By elementary number theory, it suffices to consider primes with $p\leq\sqrt N$. The proof is now completed.

\end{proof}

Let $Q$ be the set of nontrivial orbifold points in $W\setminus S_0$. We also choose $N=\lfloor\omega_4/\kappa\rfloor$, where $\kappa$ is the volume non-collapsing constant. In particular, for any $x\in Q$, the order of local orbifold group is bounded above by $N$.

By Matsusaka big theorem \cite{kollar-matsusaka}, $(X_j,L_j)$ is contained in a bounded family, thus having only finitely
many diffeomorphism types. As a result,
\[
\sup_j\mathcal T_N(X_j)\leq C(V,\Lambda,C_S).
\]

Now it is easy to obtain the finiteness of singular set:
\begin{proposition}
\label{prop:angle-one-finite-quotients}
We have $\#Q\leq C(V,\Lambda,C_S)$. In particular, it is a finite set.
\end{proposition}

\begin{proof}
By Proposition~\ref{prop:angle=1-orbifold regularity away from exceptional set}, we know that for any arbitrary finite collection of points $\{x_i\}_{i=1}^l\subset Q$,
we can find pairwise disjoint compact connected domains $\Omega_{i,j}\subset X_j$ with strictly pseudoconvex boundaries. Then any smooth K\"ahler form on $X_j$ restricts to a weakly
symplectic filling, so by Lemma~\ref{lem:angle-one-filling-count} we must have $l\leq\mathcal T_N(X_j)\leq C(V,\Lambda,C_S)$. Since the collection is chosen arbitrarily, it follows that $\#Q\leq C(V,\Lambda,C_S)$.
\end{proof}

\part{Applications to $K$-stability}

\section{$K$-semistability and the anticanonical model}\label{sec:divisor}
In this section, we prove Theorem~\ref{thm:divisor-start}, which will be a direct consequence of the following result:
\begin{theorem}
    Suppose $(X,L)$ is a smooth polarized surface satisfying \eqref{eq-intro-controlled-cone} and $Y$ be its anticanonical model. If $Y$ is not klt, then $(X,L)$ admits a special test configuration with negative Donaldson--Futaki invariant.
\end{theorem}

We briefly explain the idea of the proof. Suppose $Y$ is not klt, and we consider the minimal resolution of $Y$ and the weighted tree formed by exceptional divisors over a non-klt point. The controlled cone condition \eqref{eq-intro-controlled-cone} and the surface geometry provide a strong restriction on the size and weights of the tree, so we are able to show that $X$ is the minimal resolution of $Y$ and then fully classify the weighted tree.

Given the explicit classification, we can find the unique branching curve $C_1$ in this tree, i.e. the unique component that meets three other exceptional curves. By general results of Cox ring in \cite{TVV}, such a divisor must be dreamy in the sense of \cite[Definition~1.3]{fujita19-valuative}. Thus, we can compute the $\beta$-invariant of the divisorial valuation $\mathrm{ord}_{C_1}$ as introduced in \cite{dervan-legendre23} and show its negativity, which will correspond to a destabilizing test configuration with integral central fiber \cite[Lemma~3.2 and Proposition~3.9]{dervan-legendre23}.

The remaining step is to show that the test configuration defined by $\mathrm{ord}_{C_1}$ is indeed special, i.e. the central fiber is normal and klt. This will be achieved by using the blowup descriptions arising from the classification.

The section is organized as follows. In Section~\ref{subsec:weighted dual graph}, under the non-klt hypothesis we show that $X$ is the minimal resolution of $Y$ and classify the weighted dual graphs as well as its minimal model. In Section~\ref{subsec:beta-invariant is negative}, we compute the $\beta$-invariant of the unique branching curve $C_1$. In Section~\ref{subsec:construction of special tc}, we prove that the test configuration defined by $\mathrm{ord}_{C_1}$ is special. In Section~\ref{subsec: proof of the choice of good divisor}, we complete the proof of Theorem~\ref{thm:divisor-start}.

\subsection{The weighted dual graphs and minimal model}\label{subsec:weighted dual graph}
In this subsection, we show that $X$ is the minimal resolution of $Y$, and classify weighted dual graphs over non-klt points as well as its minimal models.

Since $-K_X$ is big, we can write
\[
 -K_X=P+N
\]
as its unique Zariski decomposition. 
By \cite[Theorem~4.3]{sakai84}, we know that the anticanonical contraction $\pi:X\to Y$ is a resolution, and the anticanonical model $Y$ is a log del Pezzo surface with rational singularities. Moreover, we can write
\[
 P=\pi^*(-K_Y),\quad K_X+N=\pi^*K_Y.
\]
 We denote by $\Null(P)$ the union of irreducible curves $C$ with
$P\cdot C=0$. Since $P=\pi^*(-K_Y)$ and $-K_Y$ is ample, it is exactly the exceptional locus
of the anticanonical contraction $\pi$.

By our assumption, we can choose a non-klt point $y\in Y$. Let $f:S\to Y$ be a minimal resolution, and $C_i\subset S$ are exceptional curves in $S$ \textit{over} $y$. Since $(Y,y)$ is rational surface singularity, $C_i's$ form a tree of smooth rational curves. Denote by $\Gamma$ its weighted dual graph and $b_i=-C_i^2$, so $b_i\geq 2$ by minimality assumption. Let
\[
-K_S=P_S+N_S
\]
be the Zariski decomposition on $S$, and denote by $\sum a_i C_i$ the part of $N_S$ over $y$. Equivalently, the discrepancy of $C_i$ over $Y$ is $-a_i$, so we must have $a_i\geq 1$ for some $i$.

Then we have:
\begin{proposition}\label{prop:classification of weighted dual graph}
If $Y$ is not klt, then $X=S$ and $\Null(P)=\bigcup C_i$. Moreover, the weighted dual graph $\Gamma$ over $y$ is one of the rows of Table~\ref{tab:classification of weighted dual graph}. In particular, we have the inequality $-N^2\ge K_X^2/3$.
\end{proposition}
\begin{table}[htbp]
\centering\small
\begingroup
\newcommand{\treediagram}[2]{%
  \begin{tikzpicture}[x=.55cm,y=.52cm,baseline=(current bounding box.center),
                      vertex/.style={circle,draw,fill=white,inner sep=0pt,minimum size=3.7mm,font=\scriptsize}]
    \draw (#1,0)--(#2,0) (0,0)--(0,1);
    \node[vertex] at (0,1){0};
    \node[vertex] at (0,0){1};
    \node[vertex] at (-1,0){2};
    \node[vertex] at (1,0){3};
    \node[vertex] at (2,0){4};
    \ifnum#1<-1 \node[vertex] at (-2,0){5};\fi
    \ifnum#1<-2 \node[vertex] at (-3,0){6};\fi
    \ifnum#2>2  \node[vertex] at (3,0){5};\fi
  \end{tikzpicture}}
\begin{tabular}{@{}ccc@{}}
\(D_6\) & \(E_6\) & \(E_7\)\\[3pt]
\treediagram{-1}{3}\hspace{1.25em} &
\hspace{.4em}\treediagram{-2}{2}\hspace{1.25em} &
\hspace{.4em}\treediagram{-3}{2}
\end{tabular}
\endgroup\par\medskip
\begin{tabular}{@{}cclcccc@{}}
\toprule
Type & Diagram & Weights above two & $K_X^2$ & $-N^2$ & \(a_1\)\\
\midrule
A & \(D_6\) & \(b_0=b_5=3\) & 3 & \(24/19\) & \(20/19\) \\
B & \(E_6\) & \(b_4=4\)     & 3 & \(16/11\) & \(12/11\) \\
C & \(E_6\) & \(b_0=3\)     & 2 & \(2/3\)   & \(1\)     \\
D & \(E_7\) & \(b_4=3\)     & 2 & \(2/3\)   & \(4/3\)   \\
E & \(E_7\) & \(b_2=3\)     & 2 & \(15/17\) & \(18/17\) \\
F & \(E_7\) & \(b_0=3\)     & 2 & \(7/9\)   & \(4/3\)  \\
\bottomrule
\end{tabular}
\caption{Exceptional trees over a non-klt point. Unlisted weights are two.}\label{tab:classification of weighted dual graph}
\end{table}

Next we blow-down $(-1)$-curves to get an explicit description of the minimal model of $X$. Denote by $\mathbb F_n$ the $n$-th Hizebruch surface, $S_0$ for a section with $S_0^2=-n$ and
$F_0$ for a ruling fiber.

\begin{proposition}\label{prop:ruled-models}
For the configurations in Table~\ref{tab:classification of weighted dual graph}, the following hold:
\begin{enumerate}
\item In types A, B, D, E and F, $X$ contains a unique $(-1)$-curve $E_*$.
In type C, it has exactly two disjoint $(-1)$-curves $C_6,C_7$. There are two possible
intersection vectors, $(e_4,e_5)$ or $(e_0,e_5)$, after exchanging
the two length-two arms if necessary. Here the intersection vector of $E$ means $m(E)=(E\cdot C_i)_i$. Denote these cases by
C$_0$ and C$_1$, respectively.
\item Table~\ref{tab:ruled-contractions} gives successive contractions
to the indicated Hirzebruch surface.
\item The components of $\Null(P)$ and these $(-1)$-curves are all
the negative curves. Their classes form an integral basis of
$\operatorname{Pic}(X)$.
\end{enumerate}
\end{proposition}

\begin{table}[!htbp]
\centering\small
\begin{tabular}{@{}clccc@{}}
\toprule
Type & Curves contracted, in order & Surface & $S_0$ & $F_0$\\\midrule
A & $E_*,C_2,C_1,C_3,C_0$ & $\mathbb F_3$ & $C_5$ & $C_4$\\
B & $E_*,C_5,C_2,C_1,C_0$ & $\mathbb F_4$ & $C_4$ & $C_3$\\
C$_0$ & $C_7,C_5,C_2,C_1,C_3,C_4$ & $\mathbb F_0$ & $C_6$ & $C_0$\\
C$_1$ & $C_7,C_5,C_2,C_1,C_3,C_4$ & $\mathbb F_1$ & $C_6$ & $C_0$\\
D & $E_*,C_6,C_5,C_2,C_1,C_0$ & $\mathbb F_3$ & $C_4$ & $C_3$\\
E & $E_*,C_5,C_6,C_2,C_1,C_0$ & $\mathbb F_2$ & $C_4$ & $C_3$\\
F & $E_*,C_4,C_3,C_1,C_2,C_0$ & $\mathbb F_2$ & $C_6$ & $C_5$\\
\bottomrule
\end{tabular}
\caption{The contractions to ruled surfaces.}
\label{tab:ruled-contractions}
\end{table}

Since the proofs are lengthy and are based on case-by-case check, we postpone the proof of Proposition~\ref{prop:classification of weighted dual graph} and Proposition~\ref{prop:ruled-models} to Appendix~\ref{appendix:classification of weighted dual graph}.

\subsection{Negativity of the $\beta$-invariant}\label{subsec:beta-invariant is negative}

In this subsection, we compute the $\beta$-invariant of the branching curve found in Section~\ref{subsec:weighted dual graph}. The calculation here actually applies to a general class of curves in $X$.

Let $C\subset X$ be a prime divisor. Since $X$ is rational and $-K_X$ is big, its Cox ring is finitely generated by \cite[Theorem~1]{TVV}. In particular, $C$ is dreamy with respect to $L$ in the sense of \cite[Definition~1.3]{fujita19-valuative}, so we are in the setting of \cite{dervan-legendre23}.

Denote by $\tau_L(C)$ its
pseudoeffective threshold with respect to $L$. Then for each $0\le x<\tau_L(C)$, we can write
\[
L-xC=P_x+N_x
\]
as its unique Zariski decomposition. 

According to \cite[Definition~2.8]{dervan-legendre23}, we can write the $\beta$-invariant as:
\begin{equation}\label{eq:beta-convention}
 \beta_L(C)=L^2+\frac{2(-K_X\cdot L)}{L^2}
                    \int_0^{\tau_L(C)}P_x^2\,dx
                    +2\int_0^{\tau_L(C)}P_x\cdot K_X\,dx.
\end{equation}

Now we prove:
\begin{lemma}\label{lem:uniform-valuative-negativity}
Suppose that $(-K_X)\cdot L>0$ and
 $\frac{(K_X\cdot L)^2}{L^2}<\frac98P^2.$
If $C$ is a component of $N$ whose coefficient is at least one, then we must have:
\[
\beta_L(C)<0.
\]
\end{lemma}
\begin{proof}
Denote by $v(x)=\mathrm{Vol}(L-xC)=P_x^2$, so by general theory we have
\[
v'(x)=-2P_x\cdot C.
\]
By orthogonality, we now have
\[
P_x\cdot L=v(x)-\frac12xv'(x).
\]
Since $v(0)=L^2$ and $v(\tau_C)=0$, we can integrate by parts to get:
\[
 2\int_0^{\tau_L(C)}P_x\cdot C\,dx=L^2,\qquad
 2\int_0^{\tau_L(C)}P_x\cdot L\,dx
       =3\int_0^{\tau_L(C)}P_x^2\,dx.
\]
Denote by
\[
 H=P-\frac{2(-K_X\cdot L)}{3L^2}L.
\]
Substituting these identities into \eqref{eq:beta-convention}
and using $-K_X=P+N$, we obtain
\begin{equation}\label{eq:beta-big-direction}
 \beta_L(C)=-2\int_0^{\tau_L(C)}P_x\cdot(H+N-C)\,dx.
\end{equation}

Since $N-C$ is effective and $P_x$ is big and nef for
$x<\tau_L(C)$, it suffices to show that $H$ is big.
The inequality $P\cdot L\le(-K_X)\cdot L$ implies that
\[
 \begin{aligned}
 H^2&\ge P^2-\frac{8(K_X\cdot L)^2}{9L^2}>0,\\
 H\cdot P&\ge P^2-\frac{2(K_X\cdot L)^2}{3L^2}>\frac14P^2>0.
 \end{aligned}
\]
Thus $H$ is big by Riemann--Roch theorem. Combined with \eqref{eq:beta-big-direction}, we conclude that $\beta_L(C)<0$.
\end{proof}

Suppose the anticanonical model $Y$ is not klt. Then the key inequality in Proposition~\ref{prop:classification of weighted dual graph} together with the controlled cone condition imply that
\[
 \frac{(K_X\cdot L)^2}{L^2}<\frac32K_X^2
 \le\frac98(K_X^2-N^2)=\frac98P^2.
\]
Hence by Lemma~\ref{lem:uniform-valuative-negativity}, $\beta_L(C)<0$ for every component of $N$ with coefficient
at least one. In particular, we know that $\beta_L(C_1)<0$ for the component $C_1$ in Proposition~\ref{prop:classification of weighted dual graph}. Consequently, the result in \cite[Lemma~3.2 and Proposition~3.9]{dervan-legendre23} provides a destabilizing test configuration with integral central fiber. It remains to verify that this associated test configuration has normal klt central fiber. 

\subsection{Construction of special test configurations}\label{subsec:construction of special tc}
In this subsection, we show that the test configuration defined by $\mathrm{ord}_{C_1}$ is special.

\begin{proposition}\label{prop:construction of special tc}
For each configuration in Table~\ref{tab:classification of weighted dual graph}, the valuation $\ord_{C_1}$ defines a special test configuration of $(X,L)$ with negative Donaldson--Futaki invariant.
Moreover, the central fiber is smooth in types A, B, C, D and F, and has a unique cyclic quotient singularity of type
$\frac14(1,1)$ in the type E.
\end{proposition}

We briefly explain the idea of proof. We use the descriptions in Propositions~\ref{prop:ruled-models}, so $X$ is a successive blowup of a Hirzebruch surface. The idea is to move the blowup centers by natural $\mathbb C^*$-actions on the Hirzebruch surfaces and their
successive blowups. At each stage, the moving center defines a
section of the family by specifying the point to be blown up in
each fiber. Successive blowups along these sections give a smooth
family whose nonzero fibers are isomorphic to $X$.
Finally by expressing $L$ in the pullbacks of the section and fiber classes
and the total exceptional classes, we can take the same combination
of the corresponding divisors on the family to obtain an
extension $\mathcal L$.

In types A, B, C, D and F, each limiting center lies on the same
labeled curves as the original center, so the weighted dual graph
is unchanged and the Nakai--Moishezon criterion directly implies the relative
ampleness of the extension $\mathcal{L}$. 

In type E, however, the sixth blowup also
affects the fourth curve, decreasing its self-intersection from
$-2$ to $-3$. The extension of $L$ then has negative degree on this
curve. We therefore perform a log flip and prove that the
transformed polarization is relatively ample and the central
fiber is klt.

In each sequence of blowups, we denote by $E_i$ and $E_i'$ respectively, the total and strict transforms of the exceptional
curve created by the $i$-th blowup. For example, if the second center lies on the first
exceptional curve, then after the second blowup
$E_1=E_1'+E_2$.

\subsubsection{Smooth central fibers}

We first treat types A, B, C, D and F, where the central fiber of the test configuration is smooth. We move the blowup centers under a one-parameter group of automorphisms, as in
\cite[Section~2]{stoppa10}; see also
\cite[Section~3.2]{rollin15}.
 
Recall that there is a standard affine coordinates $(u,v)$ on $\mathbb F_n$ with $F_0=(u=0)$ and is adapted to the ruling $\pi:\mathbb F_n\to\mathbb P^1$. Here $u$ is the base coordinate, and $v$ is the coordinate along the fiber.

To see this, view $\mathbb F_n$ as the total space of $\mathcal O_{\mathbb P^1}(n)$ compactified by adding the section $S_0$ at fiberwise infinity, where $S_0^2=-n$. Over the base chart $Z_0\neq 0$, we choose $u=Z_1/Z_0$ and trivialize $\mathcal O(n)$. A vector in the fiber is then specified by a scalar $v$. The curve $v=0$ is a section through $(0,0)$.

We also need to see how this chart transits on overlaps, where integer $n$ enters. The coordinates are
\[
u'=\frac1u,\qquad v'=\frac{v}{u^n}.
\]
This fact will be used later to see that our diagonal action extends to the whole $\mathbb F_n$.

We may then assume the first blowup center is given by $(0,0)$. By Table~\ref{tab:ruled-contractions}, the second center is $F_0'\cap E_1$ in every case.
In A and F, the third center is $E_1'\cap E_2$, while in C$_0$ and C$_1$, it is $F_0'\cap E_2$.
After these two or three blowups, the new coordinates $(s,r)$ satisfy
\[
 (u,v)=
 \begin{cases}
 (s^3r,s^2r),&\text{in A, F},\\
 (s^2r,s),&\text{in B, D},\\
 (s^3r,s),&\text{in C}_0,\text{ C}_1.
 \end{cases}
\]
Thus newest exceptional curve is $(s=0)$, and its intersections
with the other curves correspond to $r=0,\infty$. Since the next center
avoids these intersections, its $r$-coordinate is finite and
nonzero. Up to a rescaling of $u,v$, we may assume it is given by $(s,r)=(0,1)$.

After blowing up this point, $(r-1)/s$ is a coordinate on the
new exceptional curve. Let $\alpha$ be its value at the next center.
We then continue on blowing up that center, so we have the coordinate $(r-1-\alpha s)/s^2$. Suppose its value at the following center is $\beta$.
Repeating this, we get a further coefficient $\gamma$ for blow-up center. In terms of coordinates, these are the Taylor coefficients in
Table~\ref{tab:smooth-degeneration-models}.

Now we choose the weights $(a,b)=(\ord_{C_1}(u),\ord_{C_1}(v))$.
Since $s$ is a local defining function for $C_1$ and $r$ is a
unit at its generic point, we can thus compute their values
in Table~\ref{tab:smooth-degeneration-models}.

\begin{table}[!htbp]
\centering\small
\begin{tabular}{@{}lccc@{}}
\toprule
Type & Surface & Weights & Local equation determining the centers\\\midrule
A & $\mathbb F_3$ & $(3,2)$ & $r=1+\alpha s+O(s^2)$\\
B & $\mathbb F_4$ & $(2,1)$ & $u=v^2+\alpha v^3+\beta v^4+O(v^5)$\\
C$_0$, C$_1$ & $\mathbb F_0$, $\mathbb F_1$ & $(3,1)$ & $u=v^3+\alpha v^4+\beta v^5+O(v^6)$\\
D & $\mathbb F_3$ & $(2,1)$ & $u=v^2+\alpha v^3+\beta v^4+\gamma v^5+O(v^6)$\\
F & $\mathbb F_2$ & $(3,2)$ & $r=1+\alpha s+\beta s^2+O(s^3)$\\
\bottomrule
\end{tabular}
\caption{The blowup models and the weights of $\rho$ on $(u,v)$.}
\label{tab:smooth-degeneration-models}
\end{table}

For the weights $(a,b)$ in the table, define:
\[
 \rho_\lambda(u,v)=(\lambda^a u,\lambda^b v).
\]
By our previous discussion, this action extends to $\mathbb F_n$ and satisfies
$\rho_\lambda(s,r)=(\lambda s,r)$ in the above charts.
Moving the centers by $\rho_t^{-1}$ replaces
$\alpha,\beta,\gamma$ by
$t\alpha,t^2\beta,t^3\gamma$, respectively.
The centers therefore extend to sections over $t=0$, and their
successive blowups give a smooth projective family over
$\mathbb A^1$.
The action $(x,t)\mapsto(\rho_\lambda^{-1}x,\lambda t)$ lifts
to the family. For $t\ne0$, $\rho_t$ identifies the blowup
sequence with that of $X$, so $X_t\simeq X$.
The central fiber $X_0$ is obtained by setting the displayed
coefficients to zero. More importantly, each center then lies on the same labeled
curves as before, so the weighted dual graph is unchanged.

The corresponding divisor classes identify the Picard groups of
the fibers. We can thus use the same coefficients as for $L$  to construct an
extension $\mathcal L$, whose restrictions to the nonzero fibers
are identified with $L$. The relative divisors are
$\mathbb C^*$-invariant, so $\mathcal L$ is linearized.

\begin{lemma}\label{lem:smooth-degeneration-polarization}
The line bundle $\mathcal L$ is relatively ample.
\end{lemma}
\begin{proof}
By Lemma~\ref{lem:effective-cone-negative-curves}, the negative curves
generate the effective cone of $X$. Moreover, their classes form a basis of $\operatorname{Pic}(X)$ by Proposition~\ref{prop:ruled-models}.
Thus the ample class $L$, lying in the interior of the effective
cone, is $\mathbb Q$-linearly equivalent to a positive combination
of the negative curves.

Every blowup center lies on the same labeled curves throughout
the family. Consequently, their strict transforms specialize to
irreducible curves with unchanged coordinates in the basis of
pullback and total exceptional classes. It follows that these
curves form a basis of $\operatorname{Pic}(X_0)$ and have the
same intersection numbers as on $X$.
Set $L_0=\mathcal L|_{X_0}$. Then by Nakai--Moishezon we know that $L_0$ is ample. Since all nonzero fibers are isomorphic to $(X,L)$, we conclude that $\mathcal L$ is relatively ample.
\end{proof}

\subsubsection{A klt central fiber in type E}\label{sec:remaining}

Next we deal with type E, where the central fiber has klt singularities. 

For previous constructed blowup family, the central fiber contains a
$(-3)$-curve on which the extension of $L$ has negative degree.
Therefore, we construct the relative ample model by a log flip, then make
the base change $s=t^3$ to obtain a special test configuration.

Again, we first determine every blowup center in terms of coordinates. Recall that $S_0$ is the negative section of $\mathbb F_2$ and $F_0$ is a fiber. We also use the same affine coordinate $(u,v)$ as before. The first two centers are $(0,0)$ and $F_0'\cap E_1$.
As in types B and D, we normalize the third center to $u/v^2=1$.
After this blowup, $w=(u/v^2-1)/v$ is a coordinate on the third
exceptional curve, and suppose $w=\alpha$ is the coordinate for the fourth center.
The fiber translation $v\mapsto v+b u$ changes $\alpha$ by
$-2b$, so we may assume $\alpha=0$.
The fifth center is the intersection of the strict transforms
of the third and fourth exceptional curves. On the fifth
exceptional curve, the sixth center has coordinate $v/w^2=R$,
where $R\ne0,\infty$. The action
\[
 \rho_\lambda(u,v)=(\lambda^2u,\lambda v)
\]
fixes the first five centers and sends $R$ to $\lambda^3R$,
so we may take $R=1$.

Before the sixth blowup, set
\[
 z=v/w,\qquad q=w^2/v.
\]
The fifth exceptional curve is $(z=0)$, and the strict transform
of the fourth is $(q=0)$. We keep the first five blowups fixed and
take the sixth center to be $(z,q)=(0,s)$. For $s\neq0$, it lies
only on the fifth curve; at $s=0$, it lies on both curves.
Blowing up this section, we get a smooth projective family
$\pi:\mathcal Y\to\mathbb A^1_s$, equivariant for
$(x,s)\mapsto(\rho_\lambda^{-1}x,\lambda^3s)$ with
$Y_s\simeq X$ for $s\ne0$. Using the same coefficients
in the corresponding relative divisors, we can extend $L$ to a
linearized line bundle $\mathcal L$ on $\mathcal Y$.

On each fiber, let $E_i$ denote the total exceptional classes,
and use $S_0,F_0$ for the pullback classes. Thus $E_i^2=-1$ and
$E_i\cdot E_j=0$ for $i\ne j$. We write $C_7=E_*$ for the unique
$(-1)$-curve on $X$. The boundary curves have classes
\[
\begin{aligned}
 C_0&=E_1-E_2,& C_1&=E_2-E_3,& C_2&=E_3-E_4-E_5,\\
 C_3&=F_0-E_1-E_2,& C_4&=S,& C_5&=E_5-E_6,\\
 C_6&=E_4-E_5,& C_7&=E_6.
\end{aligned}
\]
Then these classes form a basis of $\operatorname{Pic}(X)$ by
Proposition~\ref{prop:ruled-models}.
As in the proof of Lemma~\ref{lem:smooth-degeneration-polarization},
we may write
\begin{equation}\label{eq:type-e-positive-polarization}
 L\sim_{\mathbb Q}\sum_{i=0}^7\ell_iC_i,\quad \ell_i>0.
\end{equation}

Denote by $h_i=L\cdot C_i>0$. Since $K_X^2=2$, the controlled cone condition implies
\[
 0>(K_X\cdot L)^2-3L^2
 >2(2h_6-h_7)(h_6+h_7),
\]
hence
\begin{equation}\label{ex-eq:hard-wall}
 h_7>2h_6.
\end{equation}

On the central fiber, the sixth blowup also affects the fourth
exceptional curve. Its strict transform is
\[
 \Gamma=E_4-E_5-E_6=C_6-C_7,
 \qquad \Gamma^2=-3,\qquad
 \mathcal L\cdot\Gamma=h_6-h_7<0.
\]
It meets $C_7=E_6$ transversely at one point and is disjoint
from $C_0,\ldots,C_5$.
Let $\mathcal C_6$ be the closure of the curves $C_6$ in the
nonzero fibers, and let $\mathcal E_6$ be the sixth exceptional
divisor. Then
\begin{equation}\label{eq:type-e-boundary-specialization}
 \mathcal C_6|_{Y_0}=\Gamma+C_7,
 \qquad \mathcal E_6|_{Y_0}=C_7.
\end{equation}

We then remove the obstruction to ampleness by the following log flip.

\begin{lemma}\label{lem:type-e-flip}
There is a $\mathbb C^*$-equivariant small modification
$\mathcal Y\dashrightarrow\mathcal Y^+$ over $\mathbb A^1_s$
such that the strict transform $\mathcal L^+$ is relatively
ample. The central fiber $Y_0^+$ is klt and has a unique singular
point of type $\frac14(1,1)$.
\end{lemma}
\begin{proof}
We first construct a projective small contraction of $\Gamma$.
Set
\[
 \mathcal H=\mathcal L+(h_7-h_6)\mathcal E_6.
\]
By \eqref{eq:type-e-positive-polarization} and
\eqref{eq:type-e-boundary-specialization}, $\mathcal H|_{Y_0}$
is a positive combination of $C_0,\ldots,C_5,\Gamma,C_7$,
whose classes form a basis of $\operatorname{Pic}(Y_0)$.
Its degrees are
\[
 \mathcal H\cdot\Gamma=0,\qquad
 \mathcal H\cdot C_7=h_6,\qquad
 \mathcal H\cdot C_5=h_5+h_7-h_6.
\]
Moreover, $\mathcal H\cdot C_i=h_i$ for $0\le i\le4$. On a fiber over a non-zero point, $\mathcal H=L+(h_7-h_6)C_7$ has degree $h_6$ on $C_7$ and positive degree on every other curve. The argument in Lemma~\ref{lem:smooth-degeneration-polarization} therefore shows
that $\mathcal H|_{Y_0}$ is nef, with null locus exactly $\Gamma$.
Since
\[
 (\mathcal H|_{Y_s})^2=L^2+h_7^2-h_6^2>0,
\]
$\mathcal H$ is relatively nef and big, and is ample on the
nonzero fibers by Nakai--Moishezon.
As $K_{\mathcal Y}\cdot\Gamma=1$,
\begin{equation}\label{eq:type-e-log-negative}
 \left(K_{\mathcal Y}+\frac34\mathcal C_6\right)\cdot\Gamma
 =1+\frac34(-3+1)=-\frac12.
\end{equation}
For $m\gg1$, the restriction of
$m\mathcal H-(K_{\mathcal Y}+\frac34\mathcal C_6)$ to $Y_0$
is ample. Openness of ampleness and
equivariance then prove the relative ampleness over $\mathbb A^1_s$.
By the relative basepoint-free theorem
\cite[Theorem~3.24]{KM}, we obtain a
projective small extremal contraction with exceptional locus $\Gamma$.

The flip for the klt pair $(\mathcal Y,\frac34\mathcal C_6)$ exists by
\cite[Corollary~1.4.1]{BCHM} and is $\mathbb C^*$-equivariant
by uniqueness. To ensure that the central fiber remains klt after the flip,
consider the pair
\[
 \left(\mathcal Y,Y_0+\frac34\mathcal C_6\right).
\]
Since $(Y_0,\frac34(\Gamma+C_7))$ is klt, by \eqref{eq:type-e-boundary-specialization} and inversion of
adjunction \cite[Theorem~5.50]{KM} we know that this pair is plt.
Since the modification is small and over
$\mathbb A^1_s$, we also have $Y_0^+=\operatorname{div}(s)$.
Thus this is also the flip of
$(\mathcal Y,Y_0+\frac34\mathcal C_6)$, and the transformed pair
$(\mathcal Y^+,Y_0^++\frac34\mathcal C_6^+)$ is plt
\cite[Lemma~3.38]{KM}.
By adjunction it follows that $Y_0^+$ is normal and klt
\cite[Proposition~5.51 and Theorem~5.50]{KM}.
Moreover, $\mathcal Y^+$ is $\mathbb Q$-factorial
\cite[Proposition~3.37]{KM}, so $\mathcal L^+$ is a
$\mathbb Q$-line bundle.

We now identify the singularity of $Y_0^+$.
Before the sixth blowup, a neighborhood of the
curve $q=0$ has charts $(z,q)$ and $(z^{-1},z^2q)$.
On the sixth blowup, put $a=(s-q)/z$. The transition
$(z,a,q)\mapsto(z^{-1},za,z^2q)$ identifies a neighborhood of $\Gamma$
with a neighborhood of the zero section in
$\mathcal O_{\mathbb P^1}(-1)\oplus\mathcal O_{\mathbb P^1}(-2)$,
and the base function is $s=q+za$.
Locally, this modification is the inverse of the Francia flip
\cite[Section~2]{francia80}.
Its two charts along the flipped curve are
\begin{equation}\label{eq:type-e-flip-charts}
 \{x+y^2\zeta=s\},\qquad
 \{xy+z^2=s\}/\boldsymbol\mu_2,
\end{equation}
where the involution in the second chart changes the signs of $x,y,z$ and fixes $s$. On $s=0$, the first chart is smooth, while the second is $\mathbb C^2/\boldsymbol\mu_4$. Thus $Y_0^+$ has a unique singularity of type $\frac14(1,1)$.

We next prove ampleness of $\mathcal L^+$.
Let $E$ be the flipped curve, and write $C_i^+$ for the strict
transforms of $C_i$, $i=0,\ldots,5,7$.
The map to the first chart in \eqref{eq:type-e-flip-charts} is
\[
 (x,y,\zeta)=(za,a,q/a^2).
\]
In this chart, $E=(x=y=0)$,
$\mathcal C_6^+=(\zeta=0)$ and $\mathcal E_6^+=(x=0)$.
Restricting to $s=0$ gives
\[
 \mathcal C_6^+|_{Y_0^+}=C_7^+,
 \qquad \mathcal E_6^+|_{Y_0^+}=C_7^++2E.
\]
Set $L_0^+=\mathcal L^+|_{Y_0^+}$.
Using constancy of degree for a Cartier multiple of $\mathcal L^+$, we obtain $(L_0^+)^2=L^2$ and
\begin{equation}\label{eq:type-e-flipped-degrees}
 \begin{aligned}
 L_0^+\cdot C_i^+&=h_i &&(0\le i\le5),\\
 L_0^+\cdot C_7^+&=h_6,&
 L_0^+\cdot E&=\frac{h_7-h_6}{2}>0.
 \end{aligned}
\end{equation}
By specializing \eqref{eq:type-e-positive-polarization} after the
flip we see:
\[
 L_0^+\sim_{\mathbb Q}
 \sum_{i=0}^5\ell_iC_i^++(\ell_6+\ell_7)C_7^++2\ell_7E=\mathcal H^+|_{Y_0^+}-(h_7-h_6)(C_7^++2E).
\]

For any irreducible curve $C$ other than the eight curves above,
the positive expression for $L_0^+$ guarantees that $L_0^+\cdot C\geq0$.
If equality holds, we must have $C_7^+\cdot C=E\cdot C=0$, hence
$\mathcal H^+|_{Y_0^+}\cdot C=0$,  contradicting the fact that $\mathcal H^+|_{Y_0^+}$ is ample. Together with \eqref{eq:type-e-flipped-degrees}, this proves positivity on every curve. Since $(L_0^+)^2=L^2>0$, by Nakai--Moishezon it follows that $L_0^+$ is ample and $\mathcal L^+$ is relatively ample.
The small modification identifies sections of corresponding
sufficiently divisible powers of $\mathcal L$ and $\mathcal L^+$.
Thus $(\mathcal Y^+,\mathcal L^+)$ is the relative ample model.
\end{proof}

\begin{proof}[Proof of Proposition~\ref{prop:construction of special tc}]
By Lemmas~\ref{lem:smooth-degeneration-polarization}
and~\ref{lem:type-e-flip}, it remains to show that the constructed
test configurations are induced by $\ord_{C_1}$ and have negative Donaldson--Futaki invariant.

Denote by $(\mathcal X,\mathcal L)$ for one of these test configurations, where $t$ is base coordinate in type A,B,C,E,F, and $s=t^3$ after the base change in type E.
Let $(a,b)$ be the weights in
Table~\ref{tab:smooth-degeneration-models} and $(a,b)=(2,1)$
in type E. The map
$\rho_t$ identifies $\mathcal X_t$ with $X$ for $t\ne0$.
Thus the invariant extension of a rational function $f(u,v)$ on $X$ is
\[
 \bar f(t,u,v)=f(t^a u,t^b v).
\]
Then for every nonzero polynomial
$f=\sum c_{ij}u^iv^j$,
\[
 \ord_{\mathcal X_0}(\bar f)
 =\min_{c_{ij}\ne0}(ai+bj).
\]
The blowup charts above give the same formula for $\ord_{C_1}(f)$, as subsequent blowups at points do not change the order along the
strict transform of $C_1$. Since $\mathcal X_0$ is reduced,
$\ord_{\mathcal X_0}(t)=1$. It follows that its associated valuation is exactly
$\ord_{C_1}$ \cite[Definition~4.4]{BHJ17}.

Then we consider identification of sections. If $\bar\sigma$ denotes the invariant extension of
$\sigma\in H^0(X,krL)$, by normality we see that
$t^{-j}\bar\sigma$ extends across the integral central fiber
if and only if $\ord_{C_1}(\sigma)\ge j$; see
\cite[(2.1) and the proof of Lemma~5.17]{BHJ17}.
Consequently,
\[
 \mathcal F^jH^0(X,krL)
 =H^0(X,krL-\max\{j,0\}C_1),\qquad k\ge0,\quad j\in\mathbb Z.
\]
Since $\mathcal L$ is relative ample, the associated Rees algebra is finitely
generated and recovers the family as its relative
$\operatorname{Proj}$ \cite[Proposition~2.15]{BHJ17}.
Thus the constructed family is exactly the test configuration induced by
$\ord_{C_1}$. By \cite[Proposition~3.15]{dervan-legendre23}, its Donaldson--Futaki invariant is negative by
Lemma~\ref{lem:uniform-valuative-negativity}.
\end{proof}

\subsection{Proof of Theorem~\ref{thm:divisor-start}}\label{subsec: proof of the choice of good divisor}
Now we prove Theorem~\ref{thm:divisor-start}. Suppose the anticanonical model $Y$ is not klt, by Proposition~\ref{prop:classification of weighted dual graph} and Proposition~\ref{prop:construction of special tc} we can construct a special test configuration with negative Donaldson--Futaki invariant, contradicting to our assumption on  $K$-semistability with respect to special test configurations. Therefore the anticanonical model is klt. 

For the anticanonical contraction $\pi:X\to Y$, we have $P=\pi^*(-K_Y)$ and $-K_Y$ is ample. Moreover, by our discussion we know that the support of $N$ is simple normal crossing and its coefficients are less than one.

The remaining is a standard Bertini-type argument. Choose $m\geq2$ sufficiently divisible such that $-mK_Y$ is very ample. We can thus choose a general hyperplane that is smooth and avoids the finitely many images of the exceptional curves. Its pullback $H\in|mP|$ is thus smooth, connected and disjoint
from $\operatorname{supp}N$. Hence $D=N+H/m$ has the required properties.

\section{Openness of conical cscK metrics}\label{sec:snc-openness}
In this section, we prove the openness of conical cscK metrics when the automorphism group is discrete.

Let $X$ be a compact K\"ahler surface and we fix a smooth reference K\"ahler metric $\omega$. Let $D=\sum_{i=1}^r a_iD_i$ be an effective $\mathbb R$-divisor
with simple normal crossing support, where $0<a_i<1$ and
$c_1(D)=c_1(X) \text{ in }H^{1,1}(X,\mathbb R).$  For $t\in [0,1]$, denote by
\begin{equation}\label{eq-angle beta(t)}
    D_t=(1-t)D, \quad \beta_i(t)=1-(1-t)a_i.
\end{equation}

\begin{theorem}\label{thm:snc-openness}
Let $\omega_*\in[\omega]$ be a conical cscK metric
with angles $2\pi\beta_i(t_*)$ along $D_i$ for $0\leq t_*<1$.
Suppose that $\Aut_0(X,D^{\mathrm{red}})$ is trivial.
Then there are conical cscK metrics
$\omega_t\in[\omega]$ with angles $2\pi\beta_i(t)$ along $D_i$
and $\omega_{t_*}=\omega_*$, for every $t$ near $t_*$ in $[0,1)$.
\end{theorem}

The openness of conical canonical metrics has been studied extensively in the literature. For conical K\"ahler--Einstein metrics
on Fano manifolds along smooth anticanonical divisor, this was proved by Donaldson in his pioneer work \cite{donaldson2012-cone}. Based on a different approach using properness theorem, this was extended to simple normal crossing case in \cite{yao16}. In the conical cscK setting, Keller--Zheng established the Fredholm theory of the
Lichnerowicz operator in \cite[Theorem~1.1 and Corollary~1.2]{keller-zheng18} under
the restriction $0<\beta<1/2$.
The linear theory was later extended to the range $0<\beta<1$ by Zheng in \cite{zheng2019}, where the openness is stated as its consequence.
A proof using properness of the log $K$-energy is given in
\cite[Theorem~8.2]{zheng2020-openness-preprint} under the assumption
$c_1(D)>0$.

Here we give a direct implicit function theorem proof of the openness for every $0\leq t<1$. We follow Donaldson's argument and use the idea of Chen--Cheng \cite{chen-cheng} that writes the scalar curvature equation as a coupled system of second-order equations. The main point is to
construct approximate solutions and obtain a uniform inverse
bound as the cone angles, and hence the H\"older spaces, vary. The proof actually works in arbitrary dimensions. To simplify presentation, however, we only state it for surfaces.

\subsection{Reference metrics and H\"older spaces}\label{subsec--reference metrics and Holder spaces}

We first choose the reference metric and collect the basic linear theory in the literature.

Let $s_i$ be defining sections of $D_i$ and $h_i$ be smooth Hermitian
metrics on $\mathcal O(D_i)$. Denote by $\Theta_i$ their Chern curvature. We also write  
\[
\theta=\sum_i a_i\Theta_i,\quad V=\int_X\omega^2.
\]
Since $[\theta]=2\pi c_1(X)$, we can choose a smooth positive volume
form $dV$ with $\Ric(dV)=\theta$, and then define:
\begin{equation}\label{st-eq:volume}
 \mu_t=\frac{V\prod_i|s_i|_{h_i}^{-2(1-t)a_i}}
 {\int_X\prod_i|s_i|_{h_i}^{-2(1-t)a_i}\,dV}\,dV.
\end{equation}

We fix a compact interval $I\subset[0,1)$, so that the estimates below would be uniform on $I$. Since $a_i<1$, the
densities $\mu_t/dV$ are uniformly bounded in $L^p(dV)$ for
some $p>1$. Thus by \cite{Kolodziej}, the volume form equation
\begin{equation}\label{st-eq:MA}
 \eta_t^2=\mu_t,\quad \eta_t\in[\omega],
\end{equation}
has a unique weak solution with bounded potential. Moreover, by \cite[Theorems~A and Remark~2]{GP16}, over the compact interval $I$, the metrics $\eta_t$ are uniformly comparable to the corresponding
model cone metrics, and their weighted coefficients have uniform
H\"older bounds at some common H\"older exponent $\alpha$.
By construction, away from $\operatorname{supp}D$, for any $t\in [0,1]$ we have prescribed Ricci curvature:
\begin{equation}\label{st-eq:ricci}
 \Ric(\eta_t)=t\theta.
\end{equation}

Next we define the convergence in weighted $C^{\alpha}$-space when $t$ varies. Since the ambient manifold is fixed and compact, we can work with finitely many chosen local adapted charts.
\begin{definition}\label{def:weighted-convergence}
Let $0<\alpha<1$ be a given common H\"older exponent and suppose $t\to t_*\in[0,1)$. In a given local adapted chart, define:
\[
 \zeta_i=|z_i|^{\beta_i(t)-1}z_i,\qquad
 \vartheta_i(t)=|z_i|^{\beta_i(t)-1}dz_i\quad(1\leq i\leq k),
\]
and $\zeta_i=z_i$, $\vartheta_i(t)=dz_i$ for $i>k$.
We then express functions or $(1,1)$-forms in the $\zeta$-coordinate, and say that functions or $(1,1)$-forms converge in
\emph{weighted $C^\alpha$} as $t\to t_*$, if their values or coefficients in
the coframe $\vartheta_i(t)$, expressed as functions of $\zeta$,
converge in the usual Euclidean $C^\alpha_\zeta$-space on fixed smaller domains to the corresponding
values or coefficients at $t_*$.
\end{definition}

By discussions in \cite[Section~7.5]{GP16}, it is not hard to see that $\eta_t$ converges as $t$ converges in weighted $C^\alpha$.

Finally we recall the Schauder estimate in the conical setting. For every $\alpha$ satisfying
\begin{equation}\label{equa--openness-restriction on holder exponent}
 0<\alpha<\min\bigl\{1,\inf_{t\in I}\min_i(\beta_i(t)^{-1}-1)\bigr\},
\end{equation}
 we have Schauder estimates \cite[Theorem~1.6 and Proposition~3.32]{guo-song24}:
\begin{equation}\label{eq:openness-schauder}
 \|u\|_{C^{2,\alpha,\boldsymbol\beta(t)}}
 \leq C\bigl(\|\Delta_{\eta_t}u\|_{C^{\alpha,\boldsymbol\beta(t)}}
                  +\|u\|_{C^0}\bigr),
\end{equation}
where $C$ can be taken to be independent of $t\in I$. Consequently, there is a uniformly bounded inverse for $\Delta_{\eta_t}-1$.

\subsection{Proof of Theorem~\ref{thm:snc-openness}}

Now we prove our main theorem. We fix $\alpha>0$ satisfying \eqref{equa--openness-restriction on holder exponent}. For fixed $\alpha $ and $\boldsymbol\beta$, denote by
$C^{2,\alpha,\boldsymbol\beta}$ the H\"older space defined in \cite{guo-song24} and consider
\[
C_0^{2,\alpha,\boldsymbol\beta}=\{u\in C^{2,\alpha,\boldsymbol\beta}:\int_Xu\,dV=0\}.
\]

We first prove the invertibility of linearized operators.
\begin{lemma}\label{lem:snc-kernel}
Let $\omega$ be a conical cscK metric. Suppose that $\Aut_0(X,D^{\mathrm{red}})$ is trivial. Then
\begin{equation}\label{eq:snc-linear}
 \mathcal A(u,v,a)=
 \bigl(\Delta_\omega u-v,\,
 \Delta_\omega v+\langle\Ric(\omega),\ddc u\rangle_\omega+a\bigr)
\end{equation}
is an isomorphism
$C^{2,\alpha,\boldsymbol\beta}_0\times C^{2,\alpha,\boldsymbol\beta}\times\R\to\bigl(C^{\alpha,\boldsymbol\beta}\bigr)^2$,
after possibly decreasing $\alpha$ if necessary.
\end{lemma}
\begin{proof}

This is standard. We identify the kernel of the operator with holomorphic vector fields that are tangential to $D^{\mathrm{red}}$. Suppose that $\mathcal A(u,v,a)=0$.

Note that the gradients
$du,dv$ are bounded. Since $D$ has zero $2$-capacity, standard argument applied to $\Delta_\omega u=v$ implies that $\nabla^2u\in L^2$. Since $\omega$ is cscK, the Ricci curvature is divergence-free. Thus by integrating the second equation, we conclude that $a=0$.

Now we use the Lichnerowicz operator. Using the boundedness of $du$ and the fact that $\nabla^2u\in L^2$, we can integrate by parts to get:
\begin{equation}\label{eq:snc-lichnerowicz-energy}
 \int_X|\bar\partial\nabla^{1,0}u|^2\,dV_\omega
 =\int_Xu\bigl(\Delta_\omega v+
       \langle\Ric(\omega),\ddc u\rangle_\omega\bigr)\,dV_\omega=0,
\end{equation}
so $\nabla^{1,0}u$ is holomorphic on $X\setminus\supp D$. Since it has bounded $\omega$-length, the $i$th normal coefficient is bounded by $O(|z_i|^{1-\beta_i})$. It therefore extends holomorphically to $X$ and is tangent to every
$D_i$. By our assumption, it must vanish identically. Since $u\in C^{2,\alpha,\boldsymbol\beta}_0$, we must have $u=v\equiv 0$.

Now consider
\[
 (u,v,a)\longmapsto
 \bigl((\Delta_\omega-1)u+a,
 (\Delta_\omega-1)v+\langle\Ric(\omega),\ddc u\rangle_\omega\bigr),
\]
which is invertible. The original operator $\mathcal A$ is a compact perturbation of this operator, so is Fredholm with index zero. This finishes the proof.
\end{proof}

\begin{proof}[Proof of Theorem~\ref{thm:snc-openness}]
We write $\omega_*=\eta_{t_*}+\ddc\psi_*$ and
$F_*=\log(\omega_*^2/\eta_{t_*}^2)$. Thus the cscK equation implies that
\[
\Delta_{\omega_*}F_*=t_*\tr_{\omega_*}\theta-\underline S_{t_*},
\]
where the average scalar curvature at parameter $t$ is
\[
 \underline S_t=\frac{2t[\theta]\cdot[\omega]}{V}.
\]
To obtain potentials at nearby angles, we solve the following system:
\begin{equation}\label{eq:snc-transport}
 \begin{aligned}
 (\Delta_{\eta_t}-1)\psi_t
     &=(\Delta_{\eta_{t_*}}-1)\psi_*,\\
 (\Delta_{\eta_t}-1)F_t^0
     &=(\Delta_{\eta_{t_*}}-1)F_*.
 \end{aligned}
\end{equation}

We choose a small compact neighborhood $J$ of $t_*$ and a common H\"older exponent $\gamma$ for the reference metric $\eta_t$ near $t_*$
\[
 \gamma<\min\{1,\min_i(\beta_i(t)^{-1}-1)\},\quad t\in J,
\]
and then choose another exponent $0<\alpha<\gamma$. Then by our discussion in Section~\ref{subsec--reference metrics and Holder spaces}, we have uniform bound in $C^{\gamma}$ on the unique solutions $\psi_t, F_t^0$, thus we can assume they converge in the weighted $C^{\alpha}$-space. By the uniqueness of solution for the limit equation, we must have
\begin{equation}\label{eq:snc-transport-convergence}
 \psi_t\to\psi_*,\quad F_t^0\to F_*
 \quad\text{uniformly on }X,
\end{equation}
and their complex Hessians converge in weighted $C^\alpha$.

Now define:
\begin{equation}\label{eq:snc-approximate}
 \omega_t^0=\eta_t+\ddc\psi_t,\qquad
 \theta_t^0=t\theta-\ddc F_t^0.
\end{equation}
By construction, these forms have uniform weighted $C^\gamma$ bounds and converge
in weighted $C^\alpha$ to $\omega_*$ and
$\Ric(\omega_*)$, respectively. In particular, $\omega_t^0$ is
positive and uniformly comparable to the model cone metric.

Denote by $E_t$ and $E_{t,0}$ for the different H\"older spaces at angles
$\boldsymbol\beta(t)$. For any $(u,v,a)\in E_{t,0}\times E_t\times\R$, define
$\omega_{t,u}=\omega_t^0+\ddc u$ and the non-linear operator:
\begin{equation}\label{st-eq:coupled}
 \mathcal F_t(u,v,a)=
 \begin{pmatrix}
 \displaystyle\log\frac{\omega_{t,u}^2}{\eta_t^2}-F_t^0-v\\[4pt]
 \Delta_{\omega_{t,u}}v-\tr_{\omega_{t,u}}\theta_t^0
                                  +\underline S_t+a
 \end{pmatrix}.
\end{equation}
Then the above discussion yields convergence of $\mathcal F_t(0)\to0$ in
weighted $C^\alpha$, since the singular factors cancel in the
volume ratio. 

The linearization at zero is
\[
 \mathcal A_t(u,v,a)=
 \bigl(\Delta_{\omega_t^0}u-v,\,
 \Delta_{\omega_t^0}v+
       \langle\theta_t^0,\ddc u\rangle_{\omega_t^0}+a\bigr).
\]
Moreover, as in Lemma~\ref{lem:snc-kernel}, $\mathcal A_t$ is Fredholm
of index zero. We claim that for $t$ close to $t_*$, we have uniform bound on inverse operator:
\begin{equation}\label{eq:openness-uniform-inverse}
 \|u\|_{E_t}+\|v\|_{E_t}+|a|
 \leq C\|\mathcal A_t(u,v,a)\|_{(C^{\alpha,\boldsymbol\beta(t)})^2}.
\end{equation}
In fact, suppose this fails as $t\to t_*$, then we can choose triples of norm one with images tending to zero, i.e. $x_j=(u_j,v_j,a_j)$ of norm one with $\epsilon_j=\|\mathcal A_{t_j}x_j\|\to0$. Then by Schauder estimate, we have:
\[
1=\|u_j\|_{E_{t_j}}+\|v_j\|_{E_{t_j}}+|a_j|
\leq C\bigl(\epsilon_j+\|u_j\|_{C^0}+\|v_j\|_{C^0}+|a_j|\bigr),
\]
for some $C$ independent of $j$. By passing to a subsequence, we may assume $u_j\to u_*$ and $v_j\to v_*$ in weighted H\"older space, and $a_j\to a_*$. Hence
\[
\|u_*\|_{C^0}+\|v_*\|_{C^0}+|a_*|\geq C^{-1},
\]
i.e. the limiting triple is nonzero. On the other hand, the limit triple satisfies the equation
\[
\mathcal A_{t_*}(u_*,v_*,a_*)=0,
\]
so by Lemma~\ref{lem:snc-kernel} it must be zero, contradiction! Since $\mathcal A_t$ has index zero, it must be invertible with uniform bound on its inverse operator.

Now by uniform estimate of reference metric, estimate \eqref{eq:openness-uniform-inverse} and the fact that $\mathcal F_t(0)\to0$, we can apply the contraction mapping theorem to find
a unique solution $(u_t,v_t,a_t)$ with
\[
 \|u_t\|_{E_t}+\|v_t\|_{E_t}+|a_t|\to0
 \quad\text{as }t\to t_*.
\]
Thus $\omega_t=\omega_{t,u_t}$ is the desired cscK metric near $t_*$.
\end{proof}

\subsection{Openness along the continuity path}

We return to our main setting. Let $(X,L)$ satisfy
\eqref{eq-intro-controlled-cone} and be $K$-semistable with respect
to special test configurations. Let $D=N+H/m$ be the divisor in Theorem~\ref{thm:divisor-start} and
$\omega\in2\pi c_1(L)$.
We now verify the automorphism hypothesis in
Theorem~\ref{thm:snc-openness}.

\begin{lemma}\label{lem:snc-aut}
There is no nonzero holomorphic vector field tangent to $D^{\mathrm{red}}$.
\end{lemma}
\begin{proof}
The follows directly from the general result in \cite[Proposition~2.5]{berman22}, since $-K_X$ is big by controlled cone condition and $(X,D)$ is a log klt pair.

Alternatively, we can use the starting conical Ricci--flat metric $\omega_0$. By the Bochner technique in \cite[Theorem~6.1(iii)]{GP16}, every holomorphic vector $Z$ tangential to $D^{\mathrm{red}}$ must be parallel.

Since the curve $H$ is smooth and connected, by adjunction formula we have:
\[
 2g(H)-2=H\cdot(H+K_X)=m(m-1)P^2>0.
\]
As $H$ is disjoint from $\operatorname{supp}N$, $Z\vert_H$ can be regarded as a tangent vector of $H$. The genus condition $g(H)>1$ implies that $Z\vert_H\equiv 0$. It follows that $|Z|_{\omega_0}\to0$ along $H$. Since its length is constant,
we must have $Z\equiv 0$.
\end{proof}

Combining Theorem~\ref{thm:snc-openness} and Lemma~\ref{lem:snc-aut}, we obtain the following:
\begin{theorem}\label{st-thm:start}
The set $I$ is open in $[0,1)$.
\end{theorem}

\section{Uniform $L^2$-bound on Riemannian curvature}\label{sec:curvature-energy}

In this section, we prove that the $L^2$-Riemannian curvature for conical cscK metrics is expressed in terms of cohomological data, thus being uniformly bounded along the continuity path in \eqref{eq-continuity path}.

Assume that $X$ is a compact complex surface. For an $\mathbb R$-divisor $D=\sum_i(1-\beta_i)D_i$, we define
\begin{equation}\label{eq:log-chern-numbers}
 \begin{aligned}
 c_{1,D}&=c_1(X)-[D],\\
 c_{2,D}&=\chi(X)-\sum_i(1-\beta_i)\chi(D_i)
       +\sum_{i<j}(1-\beta_i)(1-\beta_j)D_i\cdot D_j.
 \end{aligned}
\end{equation}

The main result is as follows:
\begin{theorem}\label{thm-uniform L^2 bound along continuity path}
Let $\omega$ be a conical cscK metric on $(X,D)$. Then
$\vert\Rm(g)\vert\in L^2$ and 
\begin{equation}\label{eq:curvature-energy-log-pair}
 \int_{X\setminus\operatorname{supp}D}|\Rm(g)|^2\,dV_g
 =32\pi^2\left(c_{2,D}
       +\frac{(c_{1,D}\cdot[\omega])^2}{[\omega]^2}-c_{1,D}^2\right).
\end{equation}
In particular, for fixed $X$, $[\omega]$ and components $D_i$,
the curvature energy is uniformly bounded for all cone angles in $(0,2\pi]$.
\end{theorem}

For a smooth divisor, the above Chern--Weil calculation is due to
Song--Wang \cite[Proposition~4.11]{SongWang2016}.
The main point here is to allow divisors with simple normal crossings.

\subsection{Curvature estimates near the divisor}

We first establish some uniform local estimates near smooth divisor and then apply them on rescaled annuli around a crossing point.

Let $U$ be an adapted chart with divisor $\{z=0\}$. We choose a branch of $v=z^\beta$ on a angular sector and write $G=(g_{i\bar j})$
for the Hermitian metric matrix in $(v,w)$-coordinate.
Denote by $D_N$ and $D_T$ the real coordinate derivatives in $v$
and $w$, respectively. Let $\omega$ be a conical cscK metric with angle $2\pi\beta$ along $\{z=0\}$. Then we have:

\begin{lemma}\label{lem:uniform-edge-bootstrap}
For each $U'\Subset U$, there exist constants $\alpha_0,c>0$, such that for all integers $q,m\geq0$ we have H\"older continuity of tangential derivatives
\begin{equation}\label{eq:edge-bootstrap-input}
 \|D_T^qG\|_{C^{\alpha_0,\beta}(U')}\leq C_q,
 \end{equation}
and rescaled interior estimates
\begin{equation}\label{eq:edge-bootstrap-rescaled interior estimate}
    \|(D_T^qG)(x+|v(x)|\cdot)\|_{C^m(B_c(0))}\leq C_{q,m},
\end{equation}
where $f(x+\vert v(x)\vert\cdot)$ denotes a function of $y\in B_c(0)$ defined by: $y\mapsto f(x+\vert v(x)\vert y)$ and the $C^m$-norm allows derivatives in all directions in $y$.
\end{lemma}
\begin{proof}
We choose
$0<\alpha_0<\min\{\alpha,1,\beta^{-1}-1\}$, so by standard theory we know that the local potential $\phi\in C^{2,\alpha_0,\beta}$ with controlled norm. Thus the metric coefficients are uniformly bounded in $C^{\alpha,\beta}$, thus bounding $H=\log\det G$ in $C^{\alpha,\beta}$.

Now by the cscK equation
\[
 \Delta_\omega H=-S_\omega,
\]
we can apply Donaldson's Schauder estimate to uniformly bound $H$ in $C^{2,\alpha_0,\beta}$. The result then follows from \cite[Section~4]{zheng2019}.
\end{proof}

Now we prove the curvature estimate near a crossing point $p$.

\begin{lemma}\label{lem:crossing-annular-decay}
In an adapted coordinate centered at $p$, define
$r^2=|z_1|^{2\beta_1}+|z_2|^{2\beta_2}$. Then there exist
$C>0$ and $0<\eta<1/2$, such that for all
$x\notin\operatorname{supp}D$, we have:
\begin{equation}\label{eq:crossing-curvature-decay}
 |\Rm(g)|_g(x)\leq\frac{C}{r(x)}
 \left(|z_1(x)|^{\beta_1(\eta-1)}  +|z_2(x)|^{\beta_2(\eta-1)}\right).
\end{equation}
In particular, the curvature is $L^2$-integrable near $p$.
\end{lemma}
\begin{proof}
Define the cone dilation
\[
 \delta_R(z_1,z_2)=(R^{1/\beta_1}z_1,R^{1/\beta_2}z_2),
 \qquad \omega_R=R^{-2}\delta_R^*\omega,\quad g_R=R^{-2}\delta_R^*g.
\]
We then cover $\{1/2\leq r\leq2\}$ by finitely many adapted charts compactly contained in $\{1/4<r<4\}$, so that each chart meets at most one divisor component. 

For each local adapted chart, we can then cover by finitely many angular sectors and choose a lifted coordinate
\[
(v,w)=(z_1^{\beta_1},z_2^{\beta_2}).
\]
We work with a fixed lifted coordinate, and without loss of generality we assume we are near $\{z_1=0\}$. Denote by $G_R$ the metric matrices in a lifted coordinate. We also denote by $G_0$ the constant metric matrix in the original crossing chart by freezing the weighted coefficients at $p$. Since changing a branch only rotates $dv_i$, by H\"older continuity of the metric at $p$, we can find some $\alpha>0$ such that
\begin{equation}\label{eq:annular-coefficient-smallness}
 \|G_R-G_0\|_{C^{\alpha,\boldsymbol\beta}}\leq CR^\alpha,
\end{equation}
where the constant $C$ does not depend on the choice of sectors. Also by local boundedness of Ricci curvature in Lemma~\ref{lem-non-effective Ricci bound}, in terms of rescaled metric we have:
\begin{equation}\label{eq:annular-ricci-smallness}
 |\Ric(g_R)|_{g_R}\leq CR^2.
\end{equation}
Thus Lemma~\ref{lem:uniform-edge-bootstrap} applies uniformly in $R$.

By the small $C^0$ norm in \eqref{eq:annular-coefficient-smallness} and the uniform higher tangential H\"older bounds in
\eqref{eq:edge-bootstrap-input}, we can expand in Taylor polynomial to obtain some $0<2\eta\le\min\{\alpha/4,\alpha_0/2\}$, such that
\[
 \|D_T^q(G_R-G_0)\|_{C^{2\eta,\beta_1}}\leq CR^{2\eta},
 \qquad q=0,1,2.
\]
Then for a regular point $x$ and a coefficient $f$ of $G_R$ or $D_TG_R$, we can apply \eqref{eq:edge-bootstrap-rescaled interior estimate} to get:
\[
 |D_Nf(x)|\leq C|v(x)|^{-1}(R^{2\eta}|v(x)|^{2\eta})^{1/2}
             =CR^\eta|v(x)|^{\eta-1}.
\]
Hence
\begin{equation}\label{eq:annular-derivative-decay}
 \begin{split}
 |D_TG_R|+|D_T^2G_R|&\leq CR^\eta,\\
 |D_NG_R|+|D_ND_TG_R|
                  &\leq CR^\eta|v(x)|^{\eta-1}.
 \end{split}
\end{equation}

Note that $\omega$ is quasi-isometric to the model cone metric by assumption, so $g_R^{1\bar1}\geq C^{-1}$. In the coordinates $(v,w)$, we have the K\"ahler curvature formula:
\[
 \begin{aligned}
 R_{i\bar j2\bar2}
 &=-\partial_w\partial_{\bar w}g_{i\bar j}
   +\sum_{p,q}g_R^{p\bar q}
       (\partial_wg_{i\bar q})(\partial_{\bar w}g_{p\bar j}),\\
 R_{1\bar2 1\bar2}
 &=-\partial_v\partial_{\bar w}g_{1\bar2}
   +\sum_{p,q}g_R^{p\bar q}
       (\partial_vg_{1\bar q})(\partial_{\bar w}g_{p\bar2}).
 \end{aligned}
\]
Thus \eqref{eq:annular-derivative-decay} implies
\[
 \begin{aligned}
 |R_{i\bar j2\bar2}|
 &\leq C\bigl(|D_T^2G_R|+|D_TG_R|^2\bigr)
  \leq CR^\eta,\\
 |R_{1\bar2 1\bar2}|
 &\leq C\bigl(|D_ND_TG_R|+|D_NG_R|\,|D_TG_R|\bigr)
  \leq CR^\eta|v(x)|^{\eta-1}.
 \end{aligned}
\]
By the K\"ahler symmetries and complex conjugation, it remains to consider $R_{1\bar2 1\bar1}$ and $R_{1\bar1 1\bar1}$.
We can use the Ricci contraction:
\[
 \begin{aligned}
 g_R^{1\bar1}R_{1\bar2 1\bar1}
 &=\Ric_{1\bar2}
   -g_R^{1\bar2}R_{1\bar2 1\bar2}
   -g_R^{2\bar1}R_{1\bar1 2\bar2}
   -g_R^{2\bar2}R_{1\bar2 2\bar2},\\
 g_R^{1\bar1}R_{1\bar1 1\bar1}
 &=\Ric_{1\bar1}
   -2\operatorname{Re}\bigl(g_R^{1\bar2}R_{1\bar2 1\bar1}\bigr)
   -g_R^{2\bar2}R_{1\bar1 2\bar2}.
 \end{aligned}
\]
Here $R_{1\bar2 2\bar1}=R_{1\bar1 2\bar2}$, and the two
off-diagonal terms in the second identity are complex conjugates.
Using \eqref{eq:annular-ricci-smallness} and
$g_R^{1\bar1}\geq C^{-1}$, the first identity now bounds
$R_{1\bar2 1\bar1}$ by $CR^\eta|v(x)|^{\eta-1}$;
the second gives the same bound for $R_{1\bar1 1\bar1}$.
It follows that:
\begin{equation}\label{eq:annular-curvature-decay}
 |\Rm(g_R)|_{g_R}(x)\leq CR^\eta|v(x)|^{\eta-1}.
\end{equation}
Since $|\Rm(g)|_g\circ\delta_R=R^{-2}|\Rm(g_R)|_{g_R}$
and $|z_i\circ\delta_R|^{\beta_i}=R|z_i|^{\beta_i}$,
rescaling back with $R=r(x)$ proves
\eqref{eq:crossing-curvature-decay}.

Finally, the $L^2$-integrability of curvature follows from integrating over dyadic annuli using \eqref{eq:crossing-curvature-decay}.

\end{proof}

\subsection{The Gau\ss--Bonnet--Chern formula}
In this subsection, we prove the following Gau\ss--Bonnet--Chern formula. The proof of Theorem~\ref{thm-uniform L^2 bound along continuity path} follows from Theorem~\ref{thm:snc-chern-gauss-bonnet} and Lemma~\ref{lem-non-effective Ricci bound}.

\begin{theorem}\label{thm:snc-chern-gauss-bonnet}
For a conical cscK metric on $(X,D)$, we have:
\begin{equation}\label{eq:snc-gb-needed}
 \frac{1}{32\pi^2}\int_{X\setminus\operatorname{supp}D}
       (|\Rm(g)|^2-4|\Ric(g)|^2+s_g^2)\,dV_g=c_{2,D}.
\end{equation}
\end{theorem}

For a smooth divisor, such a Gau\ss--Bonnet--Chern formula is proved
in \cite{atiyah-lebrun2013} for
edge-cone metrics under certain regularity assumption, and in
\cite{SongWang2016} for
polyhomogeneous K\"ahler metrics with bounded Ricci curvature. We now extend this to divisors with snc support.

\begin{proof}
Denote by
\[
 e(g)=\frac{1}{32\pi^2}
       \bigl(|\Rm(g)|_g^2-4|\Ric(g)|_g^2+s_g^2\bigr)\,dV_g
\]
the Euler form of $g$. We compare $g$ with a reference metric $g_*$ with the same cone angles.

\smallskip
\noindent\textbf{Step 1}. Choice of the reference metric.

Denote by $D_i^\circ=D_i\setminus\bigcup_{j\ne i}D_j$, i.e. the regular set of $D$ along $D_i$. We choose a metric $h_i$ on $D_i$ that is smooth on $D_i^\circ$ and equals to the flat cone $g_0$ of angle $2\pi\beta_j$ near each point
of $D_i\cap D_j$. 

Let $H_i$ be a smooth Hermitian form on $N_{D_i/X}$ over $D_i$ and we choose a smooth identification between a disk bundle in $N_{D_i/X}$ with a neighborhood of $D_i$ in $X$. We then choose a unitary connection $A_i$ on $N_{D_i/X}$, which is trivial near the crossing points. Define
\[
\rho_i\coloneqq \vert\cdot\vert_{H_i}^{\beta_i},
\]
so there is a tubular metric in a neighborhood of $D_i$:
\[
 g_*=d\rho^2+\beta_i^2\rho_i^2(d\vartheta+A_i)^2+\pi^*h_i.
\]
One can further assume near crossing points, we have identifications
\[
\rho_i=|z_1|^{\beta_i},\quad \rho_j=|z_2|^{\beta_j}.
\]
Thus $g_*$ agrees with $g_0$ in the crossing charts. We can then arbitrarily extend it to a reference metric on $X\setminus\operatorname{supp}D$.

\noindent\textbf{Step 2}. Gau\ss--Bonnet--Chern formula for the reference metric.

Let $K_{h_i}$ be the Gaussian curvature of $h_i$, so we can use the surface Gau\ss--Bonnet formula:
\[
 \frac1{2\pi}\int_{D_i^\circ}K_{h_i}\,dA_{h_i}
 =\chi(D_i)-\sum_{j\ne i}(1-\beta_j)D_i\cdot D_j.
\]
The boundary term can be computed directly using the flat nature of $h_i$ near crossing points.

We next compute the Euler form of $g_*$ by regularizing $g_*$. For the normal cone along $D_i$, choose a function $F\in C^\infty([0,1])$, such that it is positive on $(0,1]$ with $F(t)=t$
near zero and $F(t)=\beta_i t$ near one. Define:
\[
 f_\delta(\tau)=\delta F(\tau/\delta),\quad 0\leq\tau\leq\delta.
\]
We can then define a cap metric $d\tau^2+f_\delta^2d\vartheta^2$, which is smooth near the center and agrees with the cone near its boundary. Gluing these caps into the normal
disk bundles, we obtain a
smooth metric $g_\delta$ that equals to $g_*$ outside a tubular neighborhood of $\cup_i D_i$. The curvature and area form of cap metrics satisfy
\[
 K_\delta=-\frac{f_\delta''}{f_\delta},\qquad
 dA_\delta=f_\delta\,d\tau\,d\vartheta,
\]
so
\[
 \frac1{2\pi}\int_{\mathrm{cap}}K_\delta\,dA_\delta
       =-\int_0^\delta f_\delta''\,d\tau=1-\beta_i.
\]
Note that by rescaling, we also have $f_\delta=O(\delta)$,
$f_\delta'=O(1)$ and $f_\delta''=O(\delta^{-1})$.

Outside fixed crossing neighborhoods, the regularized metric is
\[
 g_\delta=d\tau^2+f_\delta^2(d\vartheta+A_i)^2+\pi^*h_i.
\]
Locally, we choose an oriented orthonormal coframe with 
\[
\theta^1=d\tau,\quad \theta^2=f_\delta(d\vartheta+A_i),
\]
and $\theta^3,\theta^4$ being horizontal. Let $\Omega_{ij}$ be the curvature forms. Then the horizontal
sectional curvature is $K_{h_i}-\frac34f_\delta^2|dA_i|_{h_i}^2$,
and the only possibly unbounded term is
$K_\delta\theta^1\wedge\theta^2$ in $\Omega_{12}$.

The Pfaffian is given by:
\[
 4\pi^2e(g_\delta)
 =\Omega_{12}\wedge\Omega_{34}
  -\Omega_{13}\wedge\Omega_{24}
  +\Omega_{14}\wedge\Omega_{23}.
\]
Since wedging with $\theta^1\wedge\theta^2$ selects only the horizontal
component of $\Omega_{34}$, we have:
\[
 \theta^1\wedge\theta^2\wedge\Omega_{34}
   =\bigl(K_{h_i}+O(f_\delta^2)\bigr)\,dV_{g_\delta}.
\]
The remaining products have bounded coefficients, so
\[
 e(g_\delta)=\left(\frac{K_\delta K_{h_i}}{4\pi^2}
             +O(1+|f_\delta''|f_\delta)\right)dV_{g_\delta}.
\]
Since $|f_\delta''|f_\delta=O(1)$ and
$dV_{g_\delta}=f_\delta\,d\tau\,d\vartheta\,dA_{h_i}$,
the error integrates to $O(\delta^2)$.
We can then integrate the leading term over the normal cap. Using the fact that $K_{h_i}=0$ near crossings, the limiting contribution is given by
\[
\frac{1-\beta_i}{2\pi}\int_{D_i^\circ}K_{h_i}dA_{h_i}.
\]

On the other hand, inside a crossing neighborhood the metric is a product.
Its Euler form vanishes wherever either factor remains a flat
cone, while the product of the two caps contributes exactly
$(1-\beta_i)(1-\beta_j)$ by multiplicativity.

Since the metrics agree
outside the shrinking tubes, we now have:
\begin{equation}\label{eq:reference-euler}
 \begin{aligned}
 \int_{X\setminus\operatorname{supp}D}e(g_*)
 &=\lim_{\delta\to0}\int_X e(g_\delta)
   -\sum_i\frac{1-\beta_i}{2\pi}
                      \int_{D_i^\circ}K_{h_i}dA_{h_i}\\
 &\quad-\sum_{i<j}(1-\beta_i)(1-\beta_j)D_i\cdot D_j\\
 &=\chi(X)-\sum_i(1-\beta_i)\chi(D_i)\\
 &\quad+\sum_{i<j}(1-\beta_i)(1-\beta_j)D_i\cdot D_j\\
 &=c_{2,D}.
 \end{aligned}
\end{equation}

\smallskip
\noindent\textbf{Step 3}. Comparison with the reference metric.

We use the comparison argument of \cite[Lemma~2.1]{atiyah-lebrun2013}. We write $A=\nabla-\nabla_*$ for the connection difference and $\Omega,\Omega_*$ the curvature
forms. Let $P$ be the invariant symmetric bilinear form defining
the Euler form, i.e. $P(\Omega,\Omega)=e(g)$.
We then have the Chern--Simons transgression \cite[Propositions~3.2 and 3.8]{chern-simons1974}:
\begin{equation}\label{eq:euler-transgression-terms}
 \begin{split}
 e(g)-e(g_*)&=dQ,\\
 Q&=P(A,\Omega+\Omega_*)-\frac13P(A,A\wedge A).
 \end{split}
\end{equation}

Let $X_\delta$ be the complement of $\delta$-neighborhoods of divisors. Since by Lemma~\ref{lem:crossing-annular-decay} and Step~2, both Euler forms are integrable, it suffices to show:
\begin{equation}\label{eq-boundary term goes to 0}
  \int_{\partial X_\delta}|Q|\to0.
\end{equation}

We first deal with neighborhoods away from crossings. We choose tubular coordinates $(\rho,\vartheta,y_1,y_2)$, where $y_a$ are coordinates on $D_i$ and $|\partial_\vartheta|_{g_*}=\beta_i\rho$. Again we use the lifted coordinate $v=z^{\beta_i}$. On the level set $\rho=\delta$, we have $|v|\sim\delta$, and the normal components of $\partial_{y_a}$ are
$O(\delta)$. By Lemmas~\ref{lem:uniform-edge-bootstrap}, Lemma~\ref{lem:crossing-annular-decay} and the tubular expression for $g_*$, the components of
$A,\Omega,\Omega_*$ in the $\partial_{y_a}$-directions are bounded, while
contraction with $\partial_\vartheta$ is $O(\delta^\eta)$ for
some $\eta>0$. Each term of $Q(\partial_\vartheta,\partial_{y_1},\partial_{y_2})$ contains such a
contraction, so integration in $(\vartheta,y_1,y_2)$ gives a boundary
contribution $O(\delta^\eta)$ on each fixed chart.

Next we deal with the crossing points. Denote by $\rho_i=|z_i|^{\beta_i}$ and
$\vartheta_i=\arg z_i$. We decompose
$\{\rho_1=\delta,\ \rho_2\geq\delta\}$ into dyadic pieces $\{\rho_1=\delta,\ R/2\leq\rho_2\leq R\}$, where $R=2^k\delta$ for $k\geq1$. Under the dilation $\delta_R$ of
Lemma~\ref{lem:crossing-annular-decay}, this becomes
$\{\rho_1=\delta/R,\ 1/2\leq\rho_2\leq1\}$ in a fixed annulus.

Let $A_R,\Omega_R,Q_R$ be the corresponding forms for the rescaled metrics $g_R,g_0$. It is clear that $Q_R=\delta_R^*Q$.
In the lifted coordinate $(v,w)=(z_1^{\beta_1},z_2^{\beta_2})$, denote by $T_a$ the real coordinate vectors in $w$. Since
$dv(\partial_{\vartheta_1})=\ii\beta_1v$,
$dw(\partial_{\vartheta_1})=0$ and $|v|=\delta/R$, the estimates
\eqref{eq:annular-derivative-decay} and \eqref{eq:annular-curvature-decay}
imply that
\[
 \begin{aligned}
 |A_R(T_a)|+|\Omega_R(T_1,T_2)|&\leq CR^\eta,\\
 |A_R(\partial_{\vartheta_1})|
 +|\Omega_R(\partial_{\vartheta_1},T_a)|
 &\leq CR^\eta(\delta/R)^\eta.
 \end{aligned}
\]
Substituting into \eqref{eq:euler-transgression-terms} and
integrating in $d\vartheta_1dA_w$, we now get:
\begin{equation}\label{eq:crossing-transgression-decay}
 \int_{\{\rho_1=\delta,\ R/2\leq\rho_2\leq R\}}|Q|
 \leq C(R^{2\eta}+R^{3\eta})(\delta/R)^\eta
 \leq C\delta^\eta R^\eta.
\end{equation}
The desired estimate \eqref{eq-boundary term goes to 0} now follows from \eqref{eq:crossing-transgression-decay}.
\end{proof}

\section{Sobolev constant bound along continuity path}\label{sec-controlled cone}
In this section, we prove the crucial fact that a uniform Sobolev inequality holds along our conical continuity path \eqref{eq-continuity path}, as long as the initial class belongs to the controlled cone.

We follow the notation in Section~\ref{subsec--intro continuity path}. By openness of conical cscK metrics, we can always find some $t_0>0$, such that $[0,t_0]\subset I$. The main theorem in this section is as follows:

\begin{theorem}[=Theorem~\ref{intro--sob bound}]\label{thm--in the non-collapsing class}
    There exist constants $C_S, V, \Lambda$ such that for any $\bar t\in (t_0, 1]$ and $t\in [t_0,\bar t]\cap I$, we have 
    \begin{equation}
        (X,(1-t)D,L,\omega_t)\in \mathcal{K}(C_S,V,\Lambda, 1-{\min_i a_i}(1-\bar t)).
    \end{equation}
\end{theorem}

By the results established in the previous sections, it is enough to prove a uniform bound on the Sobolev constants for conical cscK metrics.
Recall that if $(X,\omega)$ is compact, then $C_S(X,\omega)$ is defined to be the smallest positive constant, such that for any $f\in W^{1,2}(X,\omega)$, we have:
\[
    \Vert f\Vert_{L^4}\leq C_S(X,\omega)(\Vert\nabla f\Vert_{L^2}+\Vert f\Vert_{L^2}).
\]
It is easy to see that for a given conical cscK metric, $C_S(X,\omega)<\infty$. 

The proof follows the usual strategy of deriving Sobolev bounds inside controlled cone \cite{tian-viaclovsky1,chen-lebrun-weber08,han-viaclovsky20}, as adapted to conical setting. Therefore, we need to study the Yamabe problem on singular spaces, which has been established in \cite{ACM14} under a fairly general assumption. 

The section is organized as follows. In Section~\ref{subsec--yamabe on singular space}, we collect relevent results needed for our argument. Then in Section~\ref{subsec--proof of sobolev bound along continuity path}, we prove Theorem~\ref{thm--in the non-collapsing class}.

\subsection{Yamabe minimizer on singular spaces}\label{subsec--yamabe on singular space}
In this subsection, we review the result in \cite{ACM14} and \cite{mondello17}.

Let $(M,d,\mu)$ be a compact metric measure space. We assume it is almost smooth, in the sense that there exists an open dense subset $\Omega\subset M$ and a smooth Riemannian metric $g$ on $\Omega$, such that
\[
\overline{(\Omega,d_g)}=(M,d),\qquad \mu=e^{2f}d\mathrm{Vol}_g,\quad f\in C^{\infty}(\Omega)\cap C^0(M).
\]

In \cite{ACM14}, the target singular space is required to satisfy the following conditions:
\begin{itemize}
    \item [(i)] Let $W^{1,2}(M;d\mu)$ be the Sobolev space given by the completion of the space of Lipschitz functions with respect to natural norm. Then we require $C^1_c(\Omega)$ is dense in $W^{1,2}(M;d\mu)$. In particular, this excludes the existence of codimension one boundaries.
    \item [(ii)] The $n$-dimensional Hausdorff measure is absolutely continuous with respect to $d\mu$, and both $\mathcal H^n$ and $\mu$ are Ahlfors $n$-regular, i.e.
    \[
    C^{-1}r^n\leq\mu(B(p,r))\leq Cr^n
    \]
    for some $C>0$ and every $p\in M$ and $r\leq\mathrm{diam}(M,d)$.
    \item [(iii)] Sobolev inequality holds, i.e. there exists $C_S>0$, such that
    \[
    \Vert f\Vert_{L^{\frac{2n}{n-2}}}\leq C_S\Vert f\Vert_{W^{1,2}}
    \]
    for all $f\in W^{1,2}(M;d\mu)$.
    \item [(iv)] The scalar curvature satisfies $s_g\in L^{>n/2}(M,d\mu)$\footnote{There are two other alternative conditions used in \cite{ACM14}. Since our background metric would have constant scalar curvature, we choose to present in this way and omit their general discussion.}.
\end{itemize}

We can define the global Yamabe constant as usual. To handle singularities, a local Yamabe constant was also introduced there:
\begin{definition}[Yamabe constants \cite{ACM14}]
    The global Yamabe constant of $(M,g)$ is defined to be
    \[
        Y(M,[g])\coloneqq\inf_{0\neq u\in W^{1,2}(M,g)}\frac{\int_M(\frac{4(n-1)}{n-2}\vert\nabla u\vert^2+s_gu^2)d\mu_g}{(\int_M u^{\frac{2n}{n-2}}d\mu_g)^{\frac{n-2}{n}}}.
    \]
    The local Yamabe constant is defined to be
    \[
        Y_{\mathrm{loc}}(M,[g])\coloneqq\inf_{p\in M}\lim_{r\to 0^+}Y(B(p,r)),
    \]
    where 
    \[
        Y(B(p,r))\coloneqq\inf_{0\neq u\in W^{1,2}_0(B(p,r))}\frac{\int_{B(p,r)}(\frac{4(n-1)}{n-2}\vert\nabla u\vert^2+s_gu^2)d\mu_g}{(\int_{B(p,r)} u^{\frac{2n}{n-2}}d\mu_g)^{\frac{n-2}{n}}}.
    \]
\end{definition}

From the definition, it is clear that in our setting, it suffices to derive a positive uniform lower bound on $Y(X,[g_\beta])$ along continuity path. For this, we need an existence result for \textit{bounded} minimizers of the Yamabe problem. This was the main object studied in \cite{ACM14}, following the classical approach of Trudinger and Aubin:
\begin{theorem}[Theorem 1.12 and Proposition 1.15 in \cite{ACM14}]\label{thm-existence of bounded positive minimizer}
    Assume $Y(M,[g])<Y_{\mathrm{loc}}(M,[g])$. Then there exists a function $u\in W^{1,2}(M,g)\cap L^{\infty}(M)$ such that $\Vert u\Vert_{L^\frac{2n}{n-2}}=1$ and 
    \[
        Y(M,[g])=\int_M(\frac{4(n-1)}{n-2}\vert\nabla u\vert^2+s_gu^2)d\mu_g.
    \]
    In particular, on the smooth locus $\Omega\subset M$, the minimizer satisfies
    \[
    \Delta u-\frac{n-2}{4(n-1)}s_g u+\frac{n-2}{4(n-1)}Y(M,[g])u^{\frac{n+2}{n-2}}=0,
    \]
    thus being smooth there. Moreover, we have $\inf_M u>0$.
\end{theorem}

The regularity of bounded solutions of Yamabe equation is also proved in \cite{ACM14}, which is based on the theory of edge calculus developed in \cite{mazzeo91}. We provide a short self-contained proof in our conical K\"ahler background, using the well-established elliptic theory in the literature.
\begin{proposition}\label{prop-regularity of yamabe minimizers}
    Let $(X,D,\omega)$ be an $n$-dimensional conical cscK along some simple normal crossing divisor $D$. Let $u\in W^{1,2}\cap L^{\infty}$ be a weak solution of Yamabe equation, i.e.
    \[
        \Delta_{\omega} u-c(n)S_{\omega}u+c(n)\Lambda u^{\frac{n+1}{n-1}}=0.
    \]
    Then we have $u\in C^{\infty}(\Omega)\cap C^{2,\alpha,\boldsymbol\beta}(X)$.
\end{proposition}
\begin{proof}
    The regularity away from divisor is standard. Since $\omega$ has constant scalar curvature and $u$ is bounded, from the equation we see that $\Delta_{\omega}u\in L^{\infty}(X)$. Then by Moser iteration in \cite[Section 5.2]{calamai-zheng15}, we know that $u\in C^{0,\alpha,\boldsymbol\beta}(X)$. By Yamabe equation this implies that $\Delta_\omega u\in C^{0,\alpha,\boldsymbol\beta}(X)$, so by Schauder estimate in \cite{guo-song24}, we conclude that $u\in C^{2,\alpha,\boldsymbol\beta}(X)$.
\end{proof}

\

To utilize Theorem~\ref{thm-existence of bounded positive minimizer}, we also need to compute explicitly the local Yamabe constant for our model cone metric. This has been studied in \cite{mondello17} for a broad class of iterated spaces. Since we only need the very special case of the flat cone $\mathbb C_{\beta_1}\times\cdots \mathbb C_{\beta_k}\times\mathbb C^{n-k}$, we include a short proof here for completeness.
\begin{proposition}[Corollary~3.2 and Lemma~3.3 in \cite{mondello17}]\label{prop--explicit formula for local yamabe constant}
    Denote by $g_\beta$ the model flat cone metric on $\mathbb C^n$ with angles $2\pi\beta_i$ for $1\leq i\leq k$. Then we have
    \[
        Y_{\mathrm{loc,0}}=Y(\mathbb C^n,[g_\beta])=(\prod\beta_i)^{\frac{1}{n}}\cdot Y_{2n},
    \]
    where $Y_{2n}$ is the Yamabe constant of the round sphere of dimension $2n$.
\end{proposition}
\begin{proof}
    By conformal invariance, it's easy to see that for our conical metric, the local Yamabe constant is the same as the global Yamabe constant for model cone metric, i.e.
\[
    \begin{aligned}
        Y_{\mathrm{loc,0}}&=Y(\mathbb C^n,[g_\beta])\\
        &= \inf_{0\neq u\in W^{1,2}(\mathbb C^n,g_\beta)}\frac{\frac{4(m-1)}{m-2}\int_M\vert d u\vert_{g_\beta}^2d\mu_{g_\beta}}{(\int_M u^{\frac{2m}{m-2}}d\mu_{g_\beta})^{\frac{m-2}{m}}}.
    \end{aligned}
    \]
    Here $m=2n$ is the real dimension. Note that since the singular set has zero $2$-capacity, it suffices to consider smooth functions supported in the regular set. 

   Using the Euclidean coordinate, we can write:
\[
 g_\beta=|dy|^2+\sum_{i}
             \bigl(dr_i^2+\beta_i^2r_i^2\,d\theta_i^2\bigr),
 \qquad y\in\mathbb R^{m-2k},\quad
 \theta_i\in\mathbb R/2\pi\mathbb Z.
\]
We also denote by $g_{0}$ be the smooth Euclidean metric in the same coordinates and $\Theta\coloneqq\prod\beta_i$.

Since every $\beta_i\leq1$, we have:
\[
 d\mu_{g_\beta}=\Theta\,d\mu_{g_0},\quad
 |du|_{g_\beta}^2=|\nabla_yu|^2+\sum_{i}
 \left(|\partial_{r_i}u|^2+
       \frac{|\partial_{\theta_i}u|^2}{\beta_i^2r_i^2}\right)
 \geq |du|_{g_0}^2.
\]
Then by the sharp Euclidean Sobolev inequality we have:
\[
 Q_{g_\beta}(u)\geq\Theta^{1-2/2^*}Q_{g_0}(u)
          \geq\Theta^{2/m}Y_m,
\]
where $2^*=\frac{2m}{m-2}$. 

The estimate is sharp by considering compactly supported truncations of the standard function:
\[
U=(1+|y|^2+\sum_{i}r_i^2)^{-(m-2)/2}.
\]
Since it has no angular component, the gradient norm remains the same using either metric.
\end{proof}

\subsection{Proof of Theorem~\ref{thm--in the non-collapsing class}}\label{subsec--proof of sobolev bound along continuity path}

Now we prove Theorem~\ref{thm--in the non-collapsing class}. 

\begin{proof}[Proof of Theorem~\ref{thm--in the non-collapsing class}]
     Denote by $g=g_t$. We aim at obtaining a positive uniform lower bound on its Yamabe constant. Note that there are two possibilities. Either we have $Y_{[g]}\geq Y_{\mathrm{loc}}$, so by formula in Proposition~\ref{prop--explicit formula for local yamabe constant}, a uniform lower bound is automatic; or $Y_{[g]}<Y_{\mathrm{loc}}$ so a Yamabe minimizer exists. In the latter case we choose $\tilde g=u^2g$ to be one minimizer. 
     
     The usual way of deriving bound for Yamabe constant is to combine the four-dimensional signature theorem and Gau\ss--Bonnet--Chern theorem. Here we use the conformal geometry, namely the use of $Q$-curvature, to simplify the proof.

 Recall that the $Q$-curvature in dimension four is defined to be \cite{Chang-Yang08}:
    \[
        Q(g)=\frac{1}{6}(-\Delta_g R_g+R_g^2-3\vert\Ric_g\vert^2).
    \]
  There is a Paneitz operator \cite{Chang-Yang08}, defined as follows, relating difference of $Q$-curvature:
    \[
        P(\varphi)=\Delta_g^2\varphi+\mathrm{div}((2\Ric_g-\frac{2}{3}R_gg)d\varphi),
    \]
    where in terms of local orthonormal basis it is written as:
    \[
        P(\varphi)=\Delta_g^2\varphi+2\mathrm{div}(\Ric_g(\nabla_g\varphi,e_i)e_i)-\frac{2}{3}\mathrm{div}(R_g\nabla_g\varphi).
    \]
    And under a conformal change $\tilde g=e^{2\varphi}g$, we have
    \[
        P(\varphi)+Q_g=e^{4\varphi}\cdot Q_{\tilde g}.
    \]
   
    Now let us go back to our setting. Since $\inf u>0$, we can write $u=e^{\varphi}$. Our goal is to show 
    \[
    \int Q_{\tilde g}d\mu_{\tilde g}=\int Q_gd\mu_g,
    \]
    for which it suffices to prove:
    \[
    \int P(\varphi)d\mu_g=0.
    \]
    The second term in $P(\varphi)$ can be simply disregard by integration by parts, using the boundedness of Ricci curvature and gradient of $\varphi$ established in Proposition~\ref{prop-regularity of yamabe minimizers}. For the first term in $P(\varphi)$, we use the Yamabe equation:
    \[
        \Delta_g\varphi=\frac{1}{6}(-e^{2\varphi}R_{\tilde g}+R_g)-\vert d\varphi\vert^2_{g},
    \]
    so by cscK condition, we can differentiate to get:
    \[
        \Delta_g^2\varphi=-\frac16R_{\tilde g}\Delta_g(e^{2\varphi})-\Delta_g(\vert d\varphi\vert^2_g).
    \]  
    The claim then follows.

    Since both $\tilde g$ and $g$ have constant scalar curvature, by Lemma~\ref{lem-non-effective Ricci bound} we now have
    \[
    \begin{aligned}
        4\pi^2 c_{1,D_t}^2&=\int Q_gd\mu_g+\frac{1}{12}\int s_g^2d\mu_g\\
        &=\frac{Y_{[g]}^2}{24}-\frac{1}{2}\int\vert\overset{\circ}\Ric_{\tilde g}\vert^2d\mu_{\tilde g}+\frac{1}{12}\int s_g^2 d\mu_g\\
        &=\frac{Y_{[g]}^2}{24}-\frac{1}{2}\int\vert\overset{\circ}\Ric_{\tilde g}\vert^2d\mu_{\tilde g}+\frac{8\pi^2t^2}{3}\frac{(c_1(X)\cdot[\omega])^2}{[\omega]^2}.
    \end{aligned}
    \]
    Throwing away the traceless Ricci term, we get a lower bound on $Y_{[g]}^2$:
    \[
\frac{Y_{[g_t]}^2}{96\pi^2}
\geq t^2\left(c_1(X)^2-\frac23\frac{(c_1(X)\cdot c_1(L))^2}{c_1(L)^2}\right).
\]
Since $s_{g}>0$ for any $t>0$, this proves a lower bound on $Y_{[g]}$ as long as $t\geq t_0$.
\end{proof}

\section{Ruductivity, Donaldson-Futaki invariants and algebraic convergence}\label{sec-algebraic-convergence}
In this section, we prove Theorem~\ref{thm-convergence in a flat family} and Theorem~\ref{thm-automorphism group and Futaki invariants}, thereby finishing the proof of Theorem~\ref{thm--main theorem}.

\subsection{Proof of Theorem \ref{thm-convergence in a flat family}}
The proof uses the key observation in \cite{ZZ26}, i.e. the algebraic convergence follows \textit{immediately} from an orbifold compactness theory, without a further application of H\"ormander's estimate. This requires the use of Riemann-Roch formula on orbifolds, so we need to first compute the intersection number using our mildly singular cscK metric.  

Let $(W,(1-t_\infty)\Delta,L_\infty,\omega_\infty)$ be the limit along a subsequence $t_j\to t_\infty$, where
$\omega_\infty\in2\pi c_1(L_\infty)$ is a mildly singular conical cscK metric. For simplicity, we omit the subscript in what follows and write $W_0=W\setminus S$, where $S$ is the finite exceptional set.

\begin{lemma}\label{lem--scalar curvature in terms of intersection number on singular limit}
   The total scalar curvature of a mildly singular cscK metric is given by
    \begin{equation}
      \int_{W_0\setminus\supp\Delta} S_\omega\frac{\omega^2}{2}=4\pi^2\big(c_1(W)-(1-t)[\Delta]\big)\cdot c_1(L).
    \end{equation}
\end{lemma}
\begin{proof}
  Let $\omega_0$ be a smooth \textit{orbifold} metric on $W$, and $h$ be a smooth orbifold Hermitian metric on $\mathcal O_W(m\Delta)$. Denote by $s$ the defining section of $m\Delta$, so we can write 
    \[
        \omega^2=e^f\vert s\vert^{\frac{2t-2}{m}}\omega_0^2,\quad \theta=\Ric_{\omega_0}-\frac{1-t}{m}\sqrt{-1}\Theta_h.
    \]
  where $\theta$ is a closed, smooth \textit{orbifold} $(1,1)$-form representing
  \[
2\pi\bigl(c_1(W)-(1-t)[\Delta]\bigr).
\]
The cscK equation then implies that on $W_0\setminus\mathrm{supp}\Delta$, we have
    \[
    \Delta_\omega f=\tr_{\omega}\theta-\underline{S}_\omega.
    \]
    
 Now we write $\omega=\omega_1+dd^c\varphi$ for a smooth K\"ahler form $\omega_1$ in the class $2\pi c_1(L)$, then it is easy to see that the intersection formula follows from the following identities:
\begin{itemize}
    \item 
    $\int dd^cf\wedge\omega=0$,
    \item 
    $\int\theta\wedge dd^c\varphi=0$,
    \item 
    $\int\theta\wedge\omega_1
=(2\pi)^2
\bigl(c_1(W)-(1-t)[\Delta]\bigr)\cdot c_1(L)$.
\end{itemize}
Here all the integrals are carried out over the regulart set $W_0\setminus\supp\Delta$, and we always omit the integration domain to simplify notation.
 
We start with the first item. By the gradient estimate for local holomorphic coordinates in the proof of Proposition~\ref{prop--normal complex analyticity of GH limit}, we can conclude that $\omega\geq C^{-1}\omega_0$. The key ingredients there are the refined Kato inequality and Sibner's lemma. It follows that $\mathrm{tr}_\omega\theta$ is bounded on $W$. Thus
\[
F\coloneqq \Delta_\omega f\in L^{\infty}(W)\subset L^1(W).
\]
Now we choose a sequence of cut-off functions $\eta_j$ supported on $W_0\setminus\supp\Delta$, such that
\[
\int\vert d\eta_j\vert_\omega^2d\mu_\omega\to 0,\quad j\to\infty.
\]
Integration by parts on regular set then gives
\[
\int\eta_j^2df\wedge d^cf\wedge\omega=-\int\eta_j^2 fFd\mu_\omega-2\int\eta_jfd\eta_j\wedge d^cf\wedge\omega.
\]
By standard term absorbing, we get
\[
\int\eta_j^2\vert\nabla f\vert_\omega^2\leq C\Vert f\Vert_{L^{\infty}}\Vert F\Vert_{L^1}+C\Vert f\Vert_{L^{\infty}}^2\int_W\vert d\eta_j\vert_\omega^2d\mu_\omega.
\]
By Fatou's lemma, we conclude that $\vert\nabla f\vert_\omega\in L^2(W)$. Now we integration by parts again:
\[
\int\eta_j\,dd^cf\wedge\omega
=-\int d\eta_j\wedge d^cf\wedge\omega,
\]
so
\[
\left|\int\eta_j\,dd^cf\wedge\omega\right|
\le C \left(\int\vert d\eta_j\vert_\omega^2d\mu_\omega\right)^{1/2}
\left(\int|d f|_\omega^2\,d\mu_\omega\right)^{1/2}
\longrightarrow0.
\]
Since $dd^cf\wedge\omega=Fd\mu_\omega$ and $F\in L^{1}(W)$, by Lebesgue's dominated convergence theorem we get
\[
\int dd^cf\wedge\omega=0.
\]
This proves the first item.
   
Next we deal with the second item. The argument is similar, but this time we use cut-off functions $\eta_j$ such that
\[
\int\vert d\eta_j\vert_{\omega_0}^2d\mu_{\omega_0}\to 0,\quad j\to\infty.
\]
Here $\omega_0$ is the smooth orbifold reference form. 

By Proposition~\ref{prop--extension of line bundle and kahler current across exceptional set}, the potential $\varphi$ is locally bounded, so by the well-known fact, $\varphi\in W^{1,2}(W,d\mu_{\omega_0})$. Now the same argument yields
\[
\left|\int\eta_j\,\theta\wedge dd^c\varphi\right|
\leq C
\left(\int|d\eta_j|_{\omega_0}^2\,d\mu_{\omega_0}\right)^{1/2}
\left(\int|d\varphi|_{\omega_0}^2\,d\mu_{\omega_0}\right)^{1/2}
\longrightarrow0.
\]
Using \(dd^c\varphi=\omega-\omega_1\), we see
\[
\bigl|\theta\wedge dd^c\varphi\bigr|
\leq C\bigl(\omega_0\wedge\omega+\omega_0^2\bigr).
\]
The result then follows again from Lebesgue's dominated convergence theorem.

Finally, to see the last identity, by ampleness of $L$ we may choose a smooth curve $C\in\vert kL\vert$ avoiding orbifold singularities. The result then follows from Poincar\'e--Lelong formula and standard Chern--Weil theory on curve.
\end{proof}

We also need the following:
\begin{lemma}\label{lem--limit divisor is still plurianticanonical}
    The limit $\mathbb Q$-divisor $\Delta$ is $\mathbb Q$-linearly equivalent to $-K_W$.
\end{lemma}
\begin{proof}
Since $W$ is an orbifold, we can choose $m\geq1$ sufficiently divisible such that
\[
E=\mathcal O_W\bigl(m(\Delta+K_W)\bigr)
\]
is a line bundle and $E_j=\mathcal O_{X_j}\bigl(m(D_j+K_{X_j})\bigr)\cong\mathcal O_{X_j}$.
Our goal is to show that $E$ is trivial.

By the local convergence of divisor cycles in Section~\ref{sec-epsilon regularity}, on local charts in $W_0$ we can choose local equations for $mD_j$ converging to those for $m\Delta$, with multiplicities. Their quotients on overlaps and their inverses converge locally uniformly by the maximum principle on transverse discs with boundaries avoiding $\supp\Delta$. Together with smooth convergence of the complex structures, this gives convergence of the transition functions of $E_j$ to those of $E$.

We then follow the argument of \cite[Lemma~2.2]{buchdahl99}. We remove disjoint small orbifold balls around $S$, so the remaining part is a compact domain $M$ with strictly pseudoconcave boundary. Using smoothly converging Hermitian metrics, we normalize nowhere-vanishing trivializations $s_j$ of $E_j$ by $\sup_M|s_j|=1$. By pseudoconcavity of the boundary, we can slightly extends the local defining holomorphic function, so we may apply the maximum principle on holomorphic discs near $\partial M$, whose boundaries lie in a fixed compact subset of
$M^\circ$, to obtain uniform bounds near $M$ and
\[
1\leq C\sup_K|s_j|,\quad K\Subset M^\circ,
\]
for fixed $K$ and $C$. Therefore, by passing to a subsequence, the limit section $s$ is \textit{nonzero} on $M$.

The local coefficients of $s_j$ are nowhere vanishing, so their locally uniform limits are either identically zero or nowhere vanishing. Since $s\not\equiv0$, it must trivialize $E$ near $M$. We can now apply Hartogs' theorem to $s$ and its inverse on each uniformizing ball, so we get a trivialization over the whole $W$. It follows that $E$ is trivial.
\end{proof}

Now we are ready to prove the algebraic convergence theorem:
\begin{proof}[Proof of Theorem~\ref{thm-convergence in a flat family}]
By standard argument using Moser iteration, to prove the convergence of algebraic varieties, it suffices to show that the limit Hilbert polynomial does not jump. As in \cite{ZZ26}, we use the surface geometry to compare the Hilbert polynomials directly. 

By the volume estimate of singular set and the volume convergence result in Lemma~\ref{lem--volume convergence under regularity scale for angle<1}, we know that volume convergence holds, i.e.
\[
\lim_{j\to\infty}\mathrm{Vol}(X_j,\omega_{t_j})=\mathrm{Vol}(W,\omega).
\]
Writing this in terms of intersection numbers, we see
\[
L_j^2=L^2,
\]
so the leading coefficient in Riemann-Roch formula remains unchanged.

Next we consider the linear coefficient. By the convergence of scalar curvature on regular set and Lemma~\ref{lem--scalar curvature in terms of intersection number on singular limit}, we see
\begin{equation}
    \lim_{j\to\infty}\big(c_1(X_j)-(1-t_j)[D_j]\big)\cdot c_1(L_j)=\big(c_1(W)-(1-t_\infty)[\Delta]\big)\cdot c_1(L).
\end{equation}
By Lemma~\ref{lem--limit divisor is still plurianticanonical}, since $D_j\sim_{\mathbb Q}- K_{X_j}$ and $\Delta\sim_{\mathbb Q}- K_{W}$, we can conclude that 
\[
\lim_{j\to\infty}\big(1-(1-t_j)\big)c_1(X_j)\cdot c_1(L_j)=\big(1-(1-t_\infty)\big)c_1(W)\cdot c_1(L),
\]
hence $\lim_{j\to\infty}c_1(X_j)\cdot c_1(L_j)=c_1(W)\cdot c_1(L)$. Thus the linear term in Hilbert polynomial also remains unchanged.
    
    Now it suffices to show that the constant term of Hilbert polynomial does not jump under Gromov--Hausdorff convergence. This uses the key observation in \cite{ZZ26} and for completeness, we include some details here. 
    
    Before taking limit we can simply apply the Riemann--Roch formula for smooth surfaces. Since $K_{X_j}\cdot L_j<0$, by Hodge theory and Serre duality, the constant term is given by
    \[
    \begin{aligned}
         \chi(\mathcal O_{X_j})&=h^0(X_j,\mathcal O_{X_j})-h^1(X_j,\mathcal O_{X_j})+h^2(X_j,\mathcal O_{X_j})\\
         &=1-\frac12 b_1(X_j)+0\\
         &=1.
    \end{aligned}
   \]
   In the last part, we use the fact that $X_j$ must be iterated blow-up of $\mathbb P^2$ or Hizebruch surfaces, since $c_1(L_j)$ belongs to the controlled cone.

    On the other hand, we compute the Hilbert polynomial of the limit space. In general, without controlling the singularities, we can only conclude that $\chi(W,kL)$ is a polynomial for $k$ large but cannot explicitly pin down the coefficients. At this step we use the fact that $W$ is an orbifold. 
    
    We choose a resolution $\widetilde W\to W$. Since $W$ is klt, it has rational singularities. Therefore by projection formula, for any \textit{Cartier} divisor $F$ we have natural isomorphisms
    \[
    H^i(\widetilde W,\pi^*F)\cong H^i(W,F).
    \]
    Without loss of generality, we assume $L$ is Cartier. Thus the Hilbert polynomial of $W$ transfers to that of $(\widetilde W,\pi^*L)$, so by Riemann--Roch for smooth surfaces, the constant term is given by $\chi(\mathcal O_{\widetilde W})$. Since the scalar curvature is positive, we have
    \[
    c_1(W)\cdot c_1(L)=\lim_{j\to\infty}c_1(X_j)\cdot c_1(L_j)>0.
    \]
    Therefore we again have $h^{2}(\mathcal O_{\widetilde W})=0$. Now we encounter the correct sign appearing in this expression 
    \[
    \chi(\mathcal O_{\widetilde W})=1-\frac12b_1(\widetilde W)\leq 1=\chi(\mathcal O_{X_j}).
    \]

It follows that $T_j(X_j)$ converges to $W$ in the Hilbert scheme. For the convergence of algebraic cycles, after clearing denominators, every Chow limit of $D_j$
contains $\Delta$. Moreover, its multiplicities coincide by the local convergence of divisor cycles away from the finite set $S$. Since
$D_j\cdot L_j=\Delta\cdot L$, the two cycles have the same degree and hence coincide.
\end{proof}

\subsection{Proof of Theorem \ref{thm-automorphism group and Futaki invariants}: Reductivity of automorphism group}\label{subsec--reductivity}
In this subsection, we prove the reductivity of automorphism groups of polarized pairs admitting mildly singular cscK metrics. Since the uniqueness of singular cscK metrics on klt varieties is not known at this moment, the method in \cite{CDSIII} breaks down. Instead, we follow the very classical approach of Lichnerowicz \cite{lichnerowicz57}, so we need to justify integration by parts using our knowledge on singular cscK metrics.

We start with the following observation:
\begin{lemma}\label{lem--holo vector field is bounded}
    Let $V$ be a holomorphic vector field on $W$ tangential to $\Delta$, then we have 
    \begin{equation}
        |V|_{\omega}\in L^\infty(W), \quad |\nabla V|\in L^2(W).
    \end{equation}
\end{lemma}
\begin{proof}
Since $V$ is tangential to $\Delta$, it is automatically bounded away from the curvature singularity. In the following, we show that $|V|_{\omega}$ is bounded near the curvature singularities.
    Using the same trick as in \cite{bando-siu}, we consider 
    \[
        \log_{+}|V|_{\omega}:=\max\{\log |V|_{\omega}, 0\}.
    \]
    Then we have the elliptic inequality that 
    \[
        \Delta \log_+|V|_{\omega}\geq -|\Ric|_{\omega}.
    \]
    Note that since $|V|_{\omega_0}$ is bounded and $\omega\geq C^{-1}\omega_0$, 
    \[
        |V|_{\omega}\leq C (\tr_{\omega_0}\omega)^{\frac12}\leq C \left(\frac{\omega^2}{\omega_0^2}\right)^{\frac12}
    \]
    By the bound on the volume form $\omega$ and the fact that the pair $(W, (1-t_{\infty})\Delta)$ is klt, we know that there exists $\delta>0$ such that $\left(\frac{\omega^2}{\omega_0^2}\right)^{\frac12}\in L^{\delta}(W,\omega^2)$. Therefore we know that for any $p>0$, 
    \[
        \log_+|V|_{\omega}\in L^p(W,\omega^2).
    \]
    Then Moser iteration in Lemma~\ref{lem-sibner's lemma} implies that 
\[
        |V|_{\omega}\in L^\infty(W).
\]

From the inequality
\[
    \Delta |V|^2\geq |\nabla V|^2-|\Ric||V|^2,
\]
we multiply by cut-off functions and integrate by part to conclude that
\[
    |\nabla V|\in L^2(W,\omega^2).
\]
\end{proof}

Now we prove the reductivity of automorphism groups. Let $V$ be a holomorphic vector field with holomorphy potential $f$, i.e., 
\[
    \iota_V \omega=\ii\pp f.
\]
Locally if we write $\omega=\ii\p\pp \varphi$, this means
\[
    f=V\varphi+g,
\]
where $g$ is a holomorphic function. Thus by the gradient estimate on $\varphi$ in Proposition~\ref{prop--normal complex analyticity of GH limit} and Lemma~\ref{lem--holo vector field is bounded}, we know that the function $f$ is bounded and $\Delta_\omega f=\operatorname{div}_\omega V\in L^2$.

Consider the operator 
\[
    \mathcal{D}(f):=\pp \nabla^{1,0}f=\nabla_{\bar{k}}\left(g^{j \bar{q}} \nabla_{\bar{q}} f\right).
\]
Since $V=\nabla^{1,0}f$ is holomorphic, $\mathcal D(f)=0$. In order to show the reductivity of the automorphism group, it suffices to prove $\mathcal D(\bar f)=0$.

Let $0\leq\chi\leq1$ be a cutoff to be chosen, which is compactly supported in $W_0\setminus\supp\Delta$. For any \textit{complex-valued} function $h$, in a unitary frame we can integrate by parts to get
\[
\int\chi^2\vert\mathcal Dh\vert^2=-\re\int(\chi^2\nabla_i h_{\bar i\bar j}+(\chi^2)_ih_{\bar i\bar j})\overline{h_{\bar j}}.
\]
We then commute derivatives
\[
\nabla_i h_{\bar i\bar j}=(\Delta h)_{\bar j}+R_{k\bar j}h_{\bar k},
\]
and integrate by parts the $\bar j$-derivative for the $\Delta h$:
\begin{equation}\label{equa:reductivity integration by parts}
    \int\chi^2\vert\mathcal Dh\vert^2=\int\chi^2(\vert\Delta h\vert^2-Q(h))+E(h).
\end{equation}
where
\[
Q(h)=R_{k\bar j}h_{\bar k}\overline{h_{\bar j}},\quad E(h)=\re\int\left((\chi^2)_{\bar j}(\Delta h)\overline{h_{\bar j}}-(\chi^2)_ih_{\bar i\bar j}\overline{h_{\bar j}}\right).
\]
In particular, it is easy to see that
\[
\vert E(h)\vert\leq C\int\chi\vert d\chi\vert\vert\pp h\vert(\vert\Delta h\vert+\vert\mathcal Dh\vert).
\]
Now we apply \eqref{equa:reductivity integration by parts} to $h=f,\bar f$. Since $\mathcal Df=0$ and $\Delta\bar f=\overline{\Delta f}$, we have
\[
\int\chi^2\vert\mathcal D\bar f\vert^2-\int\chi^2\vert\mathcal D f\vert^2=\int\chi^2(Q(f)-Q(\bar f))+E(\bar f)-E(f).
\]

For the difference of Ricci term, it is easy to see that
\[
\left(Q(\bar f)-Q(f)\right)dV_\omega=\ii df\wedge d\bar f\wedge(S_\omega\omega-\Ric_\omega).
\]
Since $S_\omega$ is constant and $\Ric_\omega$ is closed, we can integrate by parts to get
\[
-\int_M \chi^2\ii df\wedge d\bar f\wedge(S_\omega\omega-\Ric_\omega)
=\int_M \ii fd(\chi^2)\wedge d\bar f\wedge(S_\omega\omega-\Ric_\omega).
\]
Consequently, the Ricci term is bounded by
\[
\int\chi\vert d\chi\vert\vert df\vert\vert f\vert\vert\Ric\vert.
\]

Combining all the above estimate and using the fact that $\mathcal D f=0$, we obtain
\[
 \|\chi\mathcal D(\bar f)\|_2^2
 \leq C\int\chi|d\chi|\,|df|
       \bigl(|\mathcal D(\bar f)|+|\Delta_\omega f|+|f|\,|\Ric|\bigr).
\]
Since $f$ is bounded and $\Delta_\omega f,\Ric\in L^2$, by absorbing terms it suffices to choose $\chi\to1$ with $\int|d\chi|^2|df|^2\to0$.

We first deal with the generic region away from the exceptional set $S$. Near a smooth branch $\{z=0\}$ in $W_0$ of angle $2\pi\gamma<2\pi$, we write $\det g=|z|^{2\gamma-2}e^H$ and $V=V^z \partial_z+ V^w \partial_w$. Then $H\in C^{2,\alpha,\gamma}$ as in
the proof of Lemma~\ref{lem:uniform-edge-bootstrap}. Since $V$ is tangential to $\{z=0\}$, $V^z/z$ is holomorphic and then
\[
 \Delta_\omega f=\operatorname{div}_\omega V
 =\partial_iV^i+(\gamma-1)\frac{V^z}{z}+V(H)\in C^{\alpha,\gamma}.
\]
Since $f$ is bounded and $\Delta_0$ has zero $2$-capacity, the weak equation extends across
the divisor. By \cite[Corollary~3.40]{guo-song24}, it follows that $|df|$ is locally bounded. This handles the cut-off on compact subsets of $W_0$.

For $p\in S$, we use the fact that $f$ is bounded and $\Vol B(p,2r)\leq Cr^4$. It follows that
\[
 \int_{B(p,r)}|df|^2\leq Cr^{-2}\Vol B(p,2r)
       +C\|\Delta_\omega f\|_{L^2}\Vol(B(p,2r))^{1/2}\leq Cr^2.
\]
We can then choose a logarithmic cutoff, which grows from zero to one linearly in $\log d(p,\cdot)$ between radii $\epsilon^2$ and $\epsilon$. On each of the $O(|\log\epsilon|)$ dyadic annuli, the gradient of cut-off is bounded by $(r|\log\varepsilon|)^{-1}$, where $r$ is the inner
radius. By summing the preceding estimate, we obtain that
\[
\int|d\chi|^2|df|^2\leq C/|\log\epsilon|.
\]
This handles the cut-off near $S$, so $\mathcal D\bar f\equiv 0$.

\subsection{Proof of Theorem \ref{thm-automorphism group and Futaki invariants}: Donaldson-Futaki invariant}
In this subsection, we show the vanishing of log Donaldson-Futaki invariants when the polarized pair admits a weak singular cscK metric. We follow the approach of \cite{CDSIII} that relies on some general results from pluripotential theory. Therefore, the discussion in this part actually applies to a more general setting. 

We start by fixing the notation. Let $(W,L)$ be a normal projective polarized $\mathbb Q$-Gorenstein variety of dimension $n$. Let $\Delta=\sum_i \alpha_iD_i$ be an effective $\mathbb Q$-Cartier
Weil divisor on $W$. Suppose
that $(W,(1-\beta)\Delta)$ is log klt pair for $0<\beta<1$. Since $\Delta$ is effective, this implies that $W$ itself is also klt. 

Let $\omega$ be a smooth K\"ahler form in $2\pi c_1(L)$ and denote by $V=\int_W\omega^n$. We consider the space of bounded potentials and the corresponding K\"ahler forms:
\[
 \mathcal H_\infty\coloneqq\mathrm{PSH}(W,\omega)\cap L^\infty(W),\qquad
 \omega_u\coloneqq\omega+dd^c u,\quad\forall u\in\mathcal H_\infty.
\]

Next we choose $r\geq1$ such that $r\Delta$ is Cartier and denote by $s_r$ its defining section. We fix a smooth Hermitian metric $h_r$ on $L_{r\Delta}$, then
\[
dd^c\log\vert s_r\vert^2_{h_r}= 2\pi r[\Delta]-\ii\Theta_{L_{r\Delta},h_r}.
\]
On the other hand, since $W$ is klt, we can fix an adapted measure $\mu_h$ for $K_W$. Denote by $\rho=\Ric(\mu_h)$ its Ricci form, and write
\[
 f=(1-\beta)r^{-1}\log\vert s_r\vert^2_{h_r},\qquad
 T_\beta=2\pi (1-\beta)[\Delta],
 \]
\[ 
\chi_\beta=\rho-(1-\beta)r^{-1}\ii\Theta_{L_{r\Delta},h_r},\qquad
 \nu_\beta=e^{-f}\mu_h.
\]
Since $(W,(1-\beta)\Delta)$ is klt, we know that $\nu_\beta$ has finite mass. By rescaling, we may also assume $\int_W\nu_\beta=V$. Denote by
\begin{equation}\label{eq:average}
 \bar s_\beta=\frac nV\int_W\chi_\beta\wedge\omega^{n-1}
 =n\,\frac{(-K_W-(1-\beta)\Delta)\cdot L^{n-1}}{L^n}.
\end{equation}

For $u\in\mathcal H_\infty$, a closed positive $(1,1)$-current $\eta$ and a Radon measure $\nu$, we have the following standard definition:
\begin{align*}
 \mathbf E(u)&=\frac1{(n+1)V}\sum_{j=0}^n
       \int_Wu\,\omega_u^j\wedge\omega^{n-j},\\
 \mathbf E_\eta(u)&=\frac1{nV}\sum_{j=0}^{n-1}
       \int_Wu\,\eta\wedge\omega_u^j\wedge\omega^{n-1-j},\\
 \mathbf H_\nu(u)&=\frac1V\int_W
       \log\!\left(\frac{\omega_u^n}{\nu}\right)\omega_u^n.
\end{align*}
The wedge product of singular currents is understood in the Bedford-Taylor sense, since $u$ is a bounded potential. The entropy term $\mathbf H_\nu(u)$ is defined to be $+\infty$ if $\omega_u^n$ is not absolutely continuous with
respect to $\nu$, or if the integral diverges.

\begin{definition}
    The log Mabuchi functional $\mathbf M_\beta:\mathcal H_\infty\to\mathbb R\cup\{+\infty\}$ is defined as follows:
    \[
 \mathbf M_\beta(u)=\mathbf H_{\nu_\beta}(u)-\mathbf H_{\nu_\beta}(0)+\bar s_\beta \mathbf E(u)-n\mathbf E_{\chi_\beta}(u).
\]
\end{definition}

Then we have the following convexity result, which is a direct consequence of \cite{PTT23}. The latter is based on convexity statement for smooth manifolds proved in \cite{BB17,BDL17,DL22}.
\begin{theorem}\label{thm:convexity}
The functional $\mathbf M_\beta:\mathcal H_\infty\to\R\cup\{+\infty\}$ is convex along bounded geodesic segments.
\end{theorem}

\begin{proof}
Let $\mathbf M_0$ be the normalized ordinary Mabuchi functional, i.e.
\[
\mathbf M_0(u)\coloneqq\mathbf H_{\mu_h}(u)-\mathbf H_{\mu_h}(0)+\bar s_0\mathbf E(u)-n\mathbf E_{\rho}(u),
\]
where
\[
\bar s_0=nV^{-1}\int_W\rho\wedge\omega^{n-1}.
\]

To relate this to log Mabuchi functional, denote by
\[
 \lambda_\beta=\frac nV\int_WT_\beta\wedge\omega^{n-1}
              =\bar s_0-\bar s_\beta,
\]
then we have the following identity
\begin{equation}\label{eq:decomposition}
 \quad
 \mathbf M_\beta(u)=\mathbf M_0(u)+n\mathbf E_{T_\beta}(u)-\lambda_\beta \mathbf E(u).
 \quad
\end{equation}
The proof is straightforward, so we omit.

Since $W$ is klt, by
\cite[Propositions 4.3 and 4.7]{PTT23} we know that $\mathbf M_0$ is convex along bounded weak geodesics. Note that the convexity of $\mathbf M_0$ is proved there by passing to resolution and using \cite{di-nezza-lu17}, so does not require the smoothable assumption there.

It suffices to deal with the correction terms. Let $u_t$ be a bounded weak geodesic. It is well-known that $\mathbf E(u_t)$ is affine along $u_t$, so this term is convex. We then compute derivative of $\mathbf E_{T_\beta}(u_t)$. On the annulus
$A=\{e^{-1}<|\zeta|<1\}$, write $u_\zeta=u_{-\log|\zeta|}$ and let
\[
 U(x,\zeta)=u_{-\log|\zeta|}(x),\qquad
 \Omega=p_W^*\omega+dd^c U.
\]
Then the geodesic equation becomes $\Omega\geq0$ and $\Omega^{n+1}=0$. By positivity of $T_\beta$, we conclude that
\[
dd^c_\zeta E_{T_\beta}(u_\zeta)
 =\frac1{nV}(p_A)_*(p_W^*T_\beta\wedge\Omega^n)\geq0.
 \label{eq:energy-curvature}
\]
Hence $\mathbf E_{T_\beta}(u_t)$ is convex.
\end{proof}

Now we introduce the notion of a weak conical cscK metric:
\begin{definition}[cf. Definition 4.1 in \cite{PTT23}]\label{def--weak conical cscK metric}
    A weak conical cscK metric $\omega_u$ is given by $u\in\mathcal H_\infty$ such that 
    \[
        \omega_u^n=e^F\nu_\beta
    \]
    for some function $F\in L^{\infty}(W)$ and satisfies
   \[
 \bar s_\beta\,\omega_u^n
 =n\bigl(\Ric(\omega_u)-T_\beta\bigr)\wedge\omega_u^{n-1}
\]
in the sense of current, i.e.
\[
 \int_WF\,dd^c\varphi\wedge\omega_u^{n-1}
 =\int_W\varphi\,\chi_\beta\wedge\omega_u^{n-1}
   -\frac{\bar s_\beta}{n}\int_W\varphi\,\omega_u^n
\]
holds for all smooth real test functions $\varphi$ on $W$.
\end{definition}

The following result is what we need:
\begin{proposition}\label{cor--singular cscK minimizers log Mabuchi}
    Let $(W,(1-\beta)\Delta)$ be a klt pair which admits a weak conical cscK metric $\omega_{u}$ in the class $2\pi c_1(L)$. Assume further that
    \begin{itemize}
        \item $\omega_u$ is a K\"ahler current;
        \item  $F\in C^0(W)$.
    \end{itemize}
    Then $\mathbf M_\beta$ attains its minimum at $u$. In particular, it is bounded from below on $\mathcal H_\infty$.
\end{proposition}

Note that the minimizing property of weak cscK metrics is established in \cite{PTT23} for $\mathbb Q$-Gorenstein smoothable klt varieties without these two extra assumptions. The proof there relies on uniform estimates for general fibers, so cannot be directly invoked in our setting. Instead, we assume the above two conditions to go around issue on integration by parts. A natural question is whether one can remove these auxiliary assumptions.

For our application, we can verify these two assumptions directly. The K\"ahler current property is established in Lemma~\ref{lem--scalar curvature in terms of intersection number on singular limit}. For the continuity of $F$, we use the cscK equation
\[
 \Delta_{\omega_u}F=\tr_{\omega_u}\chi_\beta-\bar s_\beta
 \qquad\text{on }W_0\setminus\supp\Delta.
\]
It suffices to consider a neighborhood of exceptional set. By passing to a local cover, we subtract a smooth local potential of $\chi_\beta$
from $F$. The resulting bounded function has constant Laplacian $-\bar s_\beta$, so its gradient is bounded by the same argument. The local potential also has bounded gradient by the metric lower bound. Thus $F$ is Lipschitz and extends continuously to the metric completion $W$. It is also not hard to see that mildly singular cscK metrics are weak conical cscK metrics in the sense of Definition~\ref{def--weak conical cscK metric}.

\begin{proof}[Proof of Proposition~\ref{cor--singular cscK minimizers log Mabuchi}]

    Let $u_1\in\mathcal H_\infty$ be an arbitrary bounded potential and we may assume $\mathbf M_\beta(u_1)<\infty$. We choose a weak bounded geodesic segment $u_t$ connecting $u$ and $u_1$, so by convexity it suffices to show
    \begin{equation}\label{equa--slope of log mabuchi at end point}
\liminf_{t\downarrow0}
\frac{\mathbf M_\beta(u_t)-\mathbf M_\beta(u)}t\ge0.
\end{equation}

\noindent\textbf{Claim}: there exists $C$ depending on $u$, such that for all $v\in\mathcal H_\infty$, we have estimate
\[
\mathbf M_\beta(v)-\mathbf M_\beta(u)\ge -C \mathbf I(u,v),
\]
where
\[
\mathbf I(u,v)\coloneqq \int_W(v-u)(\mu_u-\mu_v), \quad \mu_v=\frac{\omega_v^n}{V}.
\]
Assuming \textbf{Claim}, the proof of \eqref{equa--slope of log mabuchi at end point} is standard. We need to show
\[
\mathbf I(u,u_t)=o(t).
\]
Since we assume $\mathbf M_\beta(v)<\infty$, the convexity implies
\[
\sup_{t\in[0,1]}\mathbf H_\nu(u_t)<\infty.
\]
Then by \cite[Lemma 2.2 and Lemma 2.4]{DL22}, we have
\[
\int_W q_t\,d\mu_{u_t}
\longrightarrow
\int_W\dot u_0^+\,d\mu_u,
\quad
\int_W q_t\,d\mu_u
\longrightarrow
\int_W\dot u_0^+\,d\mu_u,
\]
where
\[
q_t\coloneqq\frac{u_t-u}{t}.
\]
It follows that $t^{-1}\mathbf I(u,u_t)\to 0$ as $t\to 0$.

Now we prove \textbf{Claim}. We first consider the difference of energy terms. To simplify notation, we write
\[
\mathbf M_\beta(v)=\mathbf H_{\nu_\beta}(v)+\mathbf R(v),
\]
so $\mathbf R$ is the combination of various energy terms up to some constant. Denote also by $h=v-u\in L^{\infty}(W)$. Since $\omega_u$ is a K\"ahler current, the usual energy cocycle formulas and integration by parts give the estimate:
\[
\mathbf R(v)-\mathbf R(u)
=
\bar s_\beta\int_W h\,d\mu_u
-\frac nV\int_W h\,\chi_\beta\wedge \omega_u^{n-1}
+O(I(u,v)).
\]
Using the cscK equation, we can further write this as
\[
\mathbf R(v)-\mathbf R(u)
=-\frac nV\int_W F\,dd^ch\wedge \omega_u^{n-1}
+O(I(u,v)).
\]
Thus taking into account of the entropy term, we now get
\[
\mathbf M_\beta(v)-\mathbf M_\beta(u)
=\mathbf H_{\mu_u}(v)+\int_W Fd\tilde \mu+O(I(u,v)),
\]
where
\[
\tilde\mu=\mu_v+(n-1)\mu_u-n\frac{\omega_v\wedge\omega_u^{n-1}}{V}.
\]
Since the entropy is non-negative, it remains to control the middle term. This is where we need $F$ to be continuous.

Let $G$ be a smooth function on $W$ uniformly approximating $F$, for which the error is to be determined. Then integration by parts gives
\[
\int_W Gd\tilde\mu
=
-\frac1V\sum_{j=0}^{n-2}(n-1-j)
\int_W dh\wedge d^ch\wedge dd^cG
\wedge\omega_v^j\wedge \omega_u^{n-2-j}.
\]
Again using the fact that $\omega_u$ is a K\"ahler current, we obtain
\[
\left|\int_W Gd\tilde\mu\right|\le C_G \mathbf I(u,v).
\]
Then we want to estimate the total variation of $\tilde\mu$ in terms of entropy. By the mixed Monge--Amp\`ere inequality in \cite{dinew09} and  \cite[Proposition 1.11]{BEGZ10}, we have
\[
\frac{\omega_v\wedge\omega_u^{n-1}}V
\ge \zeta^{1/n}\frac{\omega_u^n}V,
\]
where 
\[
\zeta:=\frac{d\mu_v}{d\mu_u}.
\]
Here we use the fact that $\mu_v\ll\nu_\beta$ and $F\in L^{\infty}(W)$, since $v$ has finite entropy. Thus we can decompose $\tilde\mu$ as
\[
\tilde\mu=
\underbrace{(\zeta+n-1-n\zeta^{1/n})\mu_u}_{A\ge0}
-
\underbrace{n(\frac{\omega_v\wedge\omega_u^{n-1}}{V}-\zeta^{1/n}\mu_u)}_{B\ge0}.
\]
One can check that both measures $A,B$ have equal mass, so
\[
\|\tilde\mu\|_{\mathrm{TV}}
=\|A-B\|_{\mathrm{TV}}
\le A(W)+B(W)
=2A(W).
\]
Therefore by the elementary inequality
\[
x+n-1-nx^{1/n}
\le(n-1)(x\log x-x+1),
\]
we get
\[
\begin{aligned}
A(W)
&=\int_W(\zeta+n-1-n\zeta^{1/n})\,d\mu_u\\
&\le(n-1)\int_W(\zeta\log \zeta-\zeta+1)\,d\mu_u\\
&=(n-1)\int_W \zeta\log \zeta\,d\mu_u\\
&=(n-1)H_{\mu_u}(\mu_v).
\end{aligned}
\]

Combining all the above estimate, we get
\[
\mathbf M_\beta(v)-\mathbf M_\beta(u)
\ge
\bigl[1-2(n-1)\|F-G\|_\infty\bigr]\mathbf H_{\mu_u}(v)-C_GI(u,v),
\]
so by choosing 
\[
2(n-1)\|F-G\|_\infty\le\frac12,
\]
we can finish the proof of \textbf{Claim}.
\end{proof}

\

 On the other hand, we need to relate the (algebraic) log Donaldson--Futaki invariants to log Mabuchi functional. We first provide definitions of log Donaldson--Futaki invariants. As in \cite{CDSIII}, this will be defined in both analytic and algebraic way.

We start with the algebraic definition. Suppose there is a $\mathbb C^*$-action on $W$, which lifts to $m_0L$ for some $r>0$. By general theory in \cite{donaldson05} and \cite[Theorem 3.1]{BHJ17}, we have the asymptotic expansions:
\begin{itemize}
    \item $\chi(W,L^{km_0})=a_0k^n+a_1k^{n-1}+O(k^{n-2})$,
    \item $w_k\coloneqq$ total weight of $\mathbb C^*$-action on $H^0(W,L^{km_0})$, which also has an asymptotic expansion $w_k=b_0k^{n+1}+b_1k^n+O(k^{n-1})$.
\end{itemize}

\begin{definition}
    The Donaldson-Futaki invariant $\mathrm{DF}^{ag}(W,L)$ of the polarized $\mathbb G_m$-scheme $(W,L)$ is defined to be
    \begin{equation}
        \mathrm{DF}^{\mathrm{alg}}(W,L)\coloneqq\frac{a_1b_0-a_0b_1}{a_0^2}.
    \end{equation}
\end{definition}

Suppose moreover the $\mathbb C^*$-action preserves $\Delta$, so we can consider the induced action on $m_0L\vert_\Delta$ and expand weights in the same way. Here is one more subtle point caused by $\mathbb Q$-coefficients of $\Delta$. Recall that we choose $r\Delta$ to be Cartier, so we consider\footnote{Note that the lower coefficients may depend on $r$, but we only need the leading coefficient to define the log Donaldson--Futaki invariant which does not depend on $r$.}
\begin{itemize}
    \item $\frac{1}{r}\chi(r\Delta,L^{km_0}\vert_{r\Delta})=\tilde a_0k^{n-1}+O(k^{n-2})$,
    \item $\tilde w_k\coloneqq$ total weight of $\mathbb C^*$-action on $H^0(r\Delta,L^{km_0}\vert_{\Delta})$, which also has an asymptotic expansion $\frac{1}{r}\tilde w_k=\tilde b_0k^{n}+O(k^{n-1})$.
\end{itemize}

\begin{definition}\label{def--algebraic log DF invariant}
    The algebraic log Donaldson--Futaki invariant $\mathrm{DF}_\beta^{\mathrm{alg}}(W,\Delta,L)$ is defined to be
    \begin{equation}
        \mathrm{DF}^{\mathrm{alg}}_\beta(W,\Delta,L)\coloneqq\mathrm{DF}^{\mathrm{alg}}(W,L)+(1-\beta)\frac{(a_0\tilde b_0-\tilde a_0b_0)}{2a_0^2}.
    \end{equation}
\end{definition}

For the analytic definition, suppose the $U(1)$-action on $m_0L$ is generated by a Hamiltonian function $u$. We choose a $U(1)$-invariant smooth metric $\omega\in 2\pi c_1(L)$ as a reference form. Then we define:
\begin{definition}
    The analytic log Donaldson--Futaki invariant $\mathrm{DF}^{\mathrm{an}}_\beta(W,\Delta,L)$ is defined to be:
    \[
    \begin{aligned}
\mathrm{DF}^{\mathrm{an}}_\beta(W,\Delta,L)\coloneqq&\frac{1}{2V}\big(\bar s_\beta\int_Wu\omega^n-n\int_Wu\Ric_\omega\wedge\omega^{n-1}\\
         &+2\pi n(1-\beta)\int_\Delta u\omega^{n-1}\big).
         \end{aligned}
    \]
\end{definition}
We also need another description of the analytic log Donaldson--Futaki invariant. Let $f_t$ be the real one parameter subgroup of the $\mathbb C^*$-action, and we write $f_t^*\omega=\omega+\sqrt{-1}\partial\pp\phi_t$. The function $\dot\phi_t(0)$ is then the Hamiltonian function generating the $U(1)$-action. Note that $\phi_t$ is a \textit{smooth} $\omega$-psh function. Denote by
\[
q_\beta
=\left.\frac{d}{dt}\right|_{t=0}
 \log\frac{f_t^*\nu_\beta}{\nu_\beta}.
\]
Thus we claim the following identity holds:
\[
\int_Wq_\beta\,\omega^n
=
n\int_{W}\dot\phi_t(0)
       \bigl(\chi_\beta-\Ric(\omega)\bigr)
       \wedge\omega^{n-1}
+2\pi n(1-\beta)\int_\Delta\dot\phi_t(0)\,\omega^{n-1}.
\]
To see this, let $Z$ be the holomorphic vector field generating the $\mathbb C^*$-action. Denote by
\[
\psi=\log\frac{\omega^n}{\nu_\beta}.
\]
Then on $W^{\mathrm{reg}}$, we have
\[
Z\psi=\Delta_\omega\left(\dot\phi_t(0)\right)-q_\beta,
\qquad
dd^c\psi=-\Ric(\omega)+\chi_\beta+T_\beta.
\]
Integrating by parts gives the desired identity. Therefore we can also write $\mathrm{DF}^{\mathrm{an}}_\beta$ in the following way:
\begin{equation}\label{equa--altervative expression of analytic DF}
\mathrm{DF}^{\mathrm{an}}_\beta
=
\frac1{2V}
\left(
 \int_Wq_\beta\,\omega^n
 +\bar s_\beta\int_W\dot\phi_t(0)\,\omega^n
 -n\int_W\dot\phi_t(0)\,\chi_\beta\wedge\omega^{n-1}
\right).
\end{equation}

The following identification follows from the argument in \cite{donaldson2002}, by passing to an equivariant resolution and using equivariant Riemann--Roch formula. Note that the key input is that $W$ has klt singularities, so being rational. Therefore by projection formula and Leray spectral sequence, all the cohomologies transfer to resolutions.
\begin{proposition}\label{prop--analytic DF=algebraic DF}
  For a polarized orbifold surface, we have
    \[
        \mathrm{DF}^{\mathrm{alg}}_\beta(W,\Delta,L)= \mathrm{DF}^{\mathrm{an}}_\beta(W,\Delta,L).
    \]
     In particular, $\mathrm{DF}^{\mathrm{an}}_\beta(W,\Delta,L)$ is independent of the choice of smooth invariant K\"ahler metrics in the class $2\pi c_1(L)$.
\end{proposition}

The proof of the remaining part of Theorem~\ref{thm-automorphism group and Futaki invariants} follows from the lemma below:
\begin{lemma}
    We have 
    \[
    \frac{d}{dt}\mathbf M_\beta(\phi_t)=2\mathrm{DF}_\beta^{\mathrm{alg}}(W,\Delta,L).
    \]
\end{lemma}
\begin{proof}
    Since $\omega_{\phi_t}^n=f_t^*\omega^n$, the entropy changes in the following way
    \[
\mathbf H_{\nu_\beta}(\phi_t)
=
\mathbf H_{\nu_\beta}(0)
+\frac1V\int_W
 \log\frac{f_t^*\nu_\beta}{\nu_\beta}\,
 f_t^*\omega^n.
\]
Differentiating this, we get
\[
\left.\frac{d}{dt}\right|_0\mathbf H_{\nu_\beta}(\phi_t)
=\frac1V\int_Wq_\beta\,\omega^n.
\]

On the other hand, the energy term can be computed directly:
\[
\left.\frac{d}{dt}\right|_0\mathbf E(\phi_t)
=\frac1V\int_W\dot\phi_t(0)\,\omega^n,
\qquad
\left.\frac{d}{dt}\right|_0\mathbf E_{\chi_\beta}(\phi_t)
=\frac1V\int_W\dot\phi_t(0)\,\chi_\beta\wedge\omega^{n-1}.
\]
The result then follows from \eqref{equa--altervative expression of analytic DF} and Proposition~\ref{prop--analytic DF=algebraic DF}.
\end{proof}

\subsection{Completion of proof of Theorem~\ref{thm--main theorem}}\label{sec--proof of main thm}

\begin{proof}[Proof of Theorem~\ref{thm--main theorem}]
By \cite{BDL20}, the existence of cscK metrics implies the ordinary $K$-polystability. 

Conversely,
assume $(X,L)$ is $K$-polystable with respect to special test
configurations. We set up the conical continuity path as in Section~\ref{subsec--intro continuity path}. As discussed there, it suffices to show $I$ is closed. 

Let $\{t_j\}\subset I$ be a sequence of points converging to $t_\infty\in(0,1]$. By Theorem~\ref{intro--sob bound}, $(X,\omega_{t_j})$ belongs to the non-collapsing class, so the compactness results in Part I apply. Moreover, Theorem~\ref{thm-convergence in a flat family} implies that the Gromov--Hausdorff convergence can be realized in a fixed Hilbert scheme, and the divisor converges to an limit algebraic cycle in a fixed Chow scheme.

Suppose $t_\infty<1$. By
Theorem~\ref{thm-automorphism group and Futaki invariants} and the
Luna slice theorem in \cite{donaldson2010}, the limiting pair is the central
fiber of a log test configuration with
$\mathrm{DF}_{t_\infty}=0$. Therefore, it defines a special test configuration, so by our assumption we have
\[
\mathrm{DF}_1\geq 0.
\]
Since $(X,D)$ is a klt log Calabi--Yau pair,
it is log $K$-stable by \cite[Theorem~4.1]{odaka-sun15}. Thus
\[
\mathrm{DF}_{0}\geq 0,
\]
with equality holds if and only if the log test configuration is trivial. Now we use the linearity of log Donaldson--Futaki invariant in the angle:
\[
 0=\mathrm{DF}_{t_\infty}
 =(1-t_\infty)\mathrm{DF}_{0}
  +t_\infty\mathrm{DF}_1.
\]
The above discussion then yields $\mathrm{DF}_{0}=0$, so $(W,\Delta,L)\cong(X,D,L)$. Consequently, we can apply Theorem~\ref{thm-regularity after K-stability} to gain regularity, so $t_\infty\in I$.

Suppose $t_\infty=1$. The limit is a smooth orbifold cscK metric, so would have reductive
automorphism group and vanishing Futaki invariant. Then the same
construction gives a special test configuration with
$\mathrm{DF}_1=0$. By our stability assumption, we must have $(W,L)\cong(X,L)$, so the limit metric gives the required smooth cscK metric on $X$.
\end{proof}

\section{Discussions}\label{sec--discussion}

In this section, we discuss some examples and raise new questions for future study.

\subsection{Examples}
We discuss here two examples to test the scope of our main theorem.

The first example shows that for polarized surfaces considered in Theorem~\ref{thm--main theorem}, it is still possible that $\mathrm{Aut}^0(X,L)$ is continuous and reductive while being non-toric. Therefore, the $K$-polystability condition in Theorem \ref{thm--main theorem} is not redundant but is also not covered by the known theory.
\begin{example}
    Consider $X=\mathrm{Bl}_{p_1,p_2,p_3,p_4}\mathbb P^2$, where exactly three points are collinear. This gives a weak del Pezzo surface of degree $5$. For instance, we can take
    \[
    p_1=[1:0:0],\quad p_2=[0:1:0],\quad
p_3=[1:1:0],\quad p_4=[0:0:1].
    \]
    Every automorphism in $\mathrm{Aut}^0(X)$ must fix the exceptional divisor, so descend to a projective morphism fixing all four points. Therefore
    \[
    \mathrm{Aut}^0(X)=\{t\in\mathbb C^*:g_t([x:y:z])=[x:y:tz]\}.
    \]
    They preserve every line bundle on $X$, so 
    \[
    \mathrm{Aut}^0(X,L)=\mathrm{Aut}^0(X)\cong\mathbb C^*.
    \]
    For the controlled cone condition, one can take
    \[
    L=4H-\sum_{i=1}^4 E_i=-K_X+H.
    \]
    Therefore $L$ intersects every curve positively. Since $L^2=12$, by Nakai-Moishezon criterion we see this class is ample. Moreover,
    \[
    (-K_X)\cdot L=8>0,\quad K_X^2-\frac{2}{3}\frac{((-K_X)\cdot L)^2}{L^2}=\frac{13}{9}>0,
    \]
    so it belongs to the controlled cone.
\end{example}

The second example shows that we can indeed find polarized surfaces in Theorem~\ref{thm--main theorem} admitting no cscK metrics. Thus Corollary~\ref{cor--algebraic consequence of main theorem} indeed applies to these examples.
\begin{example}
    Let $X$ be the degree $5$ del Pezzo surface and $E_i$ are corresponding exceptional divisors coming from blowing up $\mathbb P^2$. Consider the polarization
\[
L=-K_X+a_1E_1+a_2E_2+a_3E_3+a_4E_4.
\]
Then by \cite{Cheltsov-Martinez-Garcia19}, if
\[
 0<a_1<\frac18,\quad \frac34<a_2,a_3,a_4<\frac45,
\]
then $(X,L)$ admits no cscK metric.

To check the controlled cone condition, set $S\coloneqq \sum a_i$ and $Q\coloneqq \sum a_i^2$, then in our range we have $\lvert S-\tfrac52\rvert<\tfrac14$ and $Q<2$. It follows that:
\[
3K_X^2L^2-2(K_X\cdot L)^2
=\frac{75}{2}-2\left(S-\frac52\right)^2-15Q
>\frac{59}{8}>0.
\]

One can also find unstable examples for all degrees at least $5$, using the criterion of \cite{Cheltsov-Martinez-Garcia19}. We leave this for interested readers.
  
\end{example}

Note that the method in \cite{Cheltsov-Martinez-Garcia19} constructs destabilizing object by modifying deformation to normal cones, so would have multiple irreducible components in the central fiber. In other words, those directly constructed degenerations are not special test configurations.

\subsection{Questions}\label{subsec--questions}

In this subection, we raise some questions for future study. Together with the uniform Yau--Tian--Donaldson correspondence
\cite[Theorem~A]{trusiani2026}, Theorem \ref{thm--main theorem}
identifies $K$-polystability with respect to special test configurations, ordinary $K$-polystability,
and $\Aut^\circ(X,L)$-uniform $K$-stability throughout the controlled cone.
Here ordinary $K$-polystability is tested against all normal ample
test configurations. This raises the following natural algebro-geometric question:

\begin{question}\label{ques:algebraic-controlled-cone}
Under the hypotheses of Theorem~\ref{thm--main theorem}, can the
equivalence of these stability conditions be proved purely algebraically?
\end{question}

A relevant question is as follows:

\begin{question}\label{ques:good divisor existence}
    Can we prove Theorem~\ref{thm:divisor-start} in a more conceptual way, without relying on case-by-case study?
\end{question}

This should be regarded as an Odaka-type result \cite{odaka13}, namely the $K$-stability would put a strong restriction on the singularities of the underlying variety. The result of \cite{xu23} may also be related to both the above questions, although it seems to us that the choice of polarizations still matters in a significant way.

Although the differential geometric method is limited to the controlled cone, it reveals the possibility that a YTD-type correspondence via special test configurations may still hold for a certain class of \textit{``non-collapsed''} polarized manifolds. Moreover, from the differential geometric viewpoint, it would be interesting to relate the failure of YTD-type correspondence via special test configurations to the collapsing geometry of conical cscK metrics. We will leave this for future study.

 Motivated by this, we ask for a systematic characterization of equivalence between these different stability conditions:

\begin{question}\label{ques:scope-stability-equivalence}
Let $(X,L)$ be a smooth polarized variety. Under what algebraic or numerical hypotheses do $K$-polystability with respect to special test configurations, ordinary $K$-polystability, and $\Aut^\circ(X,L)$-uniform $K$-stability coincide? Can the controlled-cone hypothesis be weakened for surfaces, and what analogous conditions suffice in higher dimensions?
\end{question}

Regarding Question~\ref{ques:scope-stability-equivalence}, we would like to mention two recent results, both discovered by AI. First,
the constant $\tfrac{2}{3}$ in \eqref{eq-intro-controlled-cone} is sharp for Theorem~\ref{thm--main theorem}. Indeed, replacing it by any smaller constant, one can find smooth polarized surfaces in the
enlarged cone which are $K$-unstable, but $K$-stable with respect to all test configurations with normal central fiber. Second, the uniform bound on the Sobolev constants along the conical continuity
path \eqref{eq-continuity path}, still holds if we replace $\tfrac{2}{3}$ by $\tfrac{5}{9}$ in
\eqref{eq-intro-controlled-cone}. The key observation is that in the K\"ahler setting, the trace-less Ricci term in the proof of Theorem~\ref{thm--in the non-collapsing class} can be utilized to refine the argument. Under this weaker numerical assumption, the arguments in this paper establish that the existence of a cscK metric in $c_1(L)$ is equivalent to $K$-polystability of $(X,L)$ with respect to test configurations with \textit{integral} central fiber. We leave details for interested readers.

\appendix

\section{Moser iteration and logarithmic gradient estimates}\label{sec-morser and gradient}

In this Appendix, we collect some basic analytic results used throughout the paper. All the results here should be well-known to experts.

\subsection{Moser iteration I}\label{sec--moser iteration for codim 2} In this subsection, we prove Moser iteration type results for space with real codimension $2$ singular set.

Let $B=B_1(p)$ be the metric ball of radius 1 centered at a point $p$ inside a complete metric space. We assume that $B$ is a connected 4-dimensional manifold, and that $D$ is a closed subset of $U$. Let $g$ be a smooth Riemannian metric on $B\setminus D$ such that  ambient distance function on $B \setminus D$ coincides locally with the distance induced by the Riemannian metric $g$. We view $dV_g$ as a global measure on $B_1(p)$ by extending the standard volume form on $B \setminus D$ by zero. 
In what follows, whenever we refer to the volume of a set, it is understood to be taken with respect to this measure. 

Now we assume the following conditions:
\begin{itemize}
    \item finite volume: $\Vol(B)<\infty$;
\item The set $D$ has locally zero $2$-capacity in $B$. For every open set $U\Subset B$, there are locally Lipschitz
functions $0\leq\rho_i\leq1$ on $U$ which vanish near $D\cap U$ and equal one on each compact subset of $U\setminus D$ for all sufficiently large $i$. Moreover,
\begin{equation}\label{eq-zero-capacity condition}
    \int_{U\setminus D}|\nabla\rho_i|_g^2\,dV_g\longrightarrow0.
\end{equation}
    \item local Sobolev inequality hold: there exists a constant $C_S>0$ such that for all Lipschitz functions $f$ compactly supported on $B\setminus  D$, we have 
    \begin{equation}\label{eq--sob bound}
        \|f\|_{L^4}\leq C_S \|\nabla f\|_{L^2}.
    \end{equation}
\end{itemize}

We are interested in the following differential inequality:
\begin{equation}\label{equa:appendix--target inequality}
    \Delta u \geq -f u,
\end{equation}
where $u\geq 0$ and $f\geq 0$ are non-negative functions. Suppose $u\in W^{1,2}_{\mathrm{loc}}(B\setminus D)$ and the elliptic inequality \eqref{equa:appendix--target inequality} holds weakly on $B\setminus D$. Then we have:
\begin{lemma}\label{lemma-standard moser iteration}
Let $B_{2r}=B_g(x,2r)\Subset\Omega$ be a fixed metric ball. Suppose $u\in W^{1,2}(B_{2r})$ and $f\in L^2(B_{2r})$, then the following hold.
\begin{enumerate}
\item For any $p=2^k\geq4$, there are
$\epsilon=\epsilon(p,C_S)>0$ and $C=C(p,C_S)$ such that
$\|f\|_{L^2(B_{2r})}<\epsilon$ implies
\[
 \|u\|_{L^p(B_r)}
 \leq C r^{4/p-2}\|u\|_{L^2(B_{2r})}.
\]
\item Suppose there exists some exponent $q>2$ such that $r^{2-4/q}\|f\|_{L^q(B_{2r})}\leq F<\infty$, then for every $s>0$ there exists $C=C(C_S,q,F,s)$ such that
\[
 \|u\|_{L^\infty(B_r)}\leq C r^{-4/s}\|u\|_{L^s(B_{2r})}.
\]
\end{enumerate}
\end{lemma}
\begin{proof}
By standard Moser iteration \cite{han-lin11}, it suffices to prove that \eqref{equa:appendix--target inequality} holds weakly across $D$. Let $\psi$ be any test function on $B_{2r}$, and we can test \eqref{equa:appendix--target inequality} with $\rho_i\psi$ for the cut-off functions in \eqref{eq-zero-capacity condition}:
\[
\int\psi\langle\nabla u,\nabla\rho_i\rangle+\int\rho_i\langle\nabla u,\nabla\psi\rangle\leq\int u\psi\rho_i.
\]
Since $\nabla u\in L^2$ and $\int\vert\nabla\rho_i\vert^2\to 0$, the first term disappears when $i\to \infty$. By dominated convergence theorem, the remaining terms converge to
\[
\int\langle\nabla u,\nabla\psi\rangle\leq\int u\psi.
\]
This proves the claim.

\end{proof}

\begin{remark}[An inhomogeneous term]\label{rem-moser-inhomogeneous}
If moreover we have an inhomogeneous term, i.e. $\Delta u\geq-fu-h$, where $f,h\geq0$ belong to
$L^q(B_{2r})$, $q>2$. Suppose we further have a volume upper bound $\Vol B_{2r}\leq vr^4$, then we can still obtain:
\[
 \|u\|_{L^\infty(B_r)}
 \leq C\left(r^{-2}\|u\|_{L^2(B_{2r})}
             +r^{2-4/q}\|h\|_{L^q(B_{2r})}\right),
\]
where $C=C(C_S,q,F,v)$ and
$r^{2-4/q}\|f\|_{L^q(B_{2r})}\leq F$. In fact, after rescaling to
$r=1$, we can apply Lemma~\ref{lemma-standard moser iteration}(2)
to $u+k$, with $k=\|h\|_q>0$ and potential $f+h/k$. The volume bound controls
the $L^2$ norm of the added constant.
\end{remark}

Therefore, the crux is to show $u\in W^{1,2}_{\mathrm{loc}}(B)$. The following lemma provides a useful criterion ensuring that $u \in W^{1,2}$, so that the result of Lemma~\ref{lemma-standard moser iteration} applies. In the following, we let $T_r(D)$ denote the $r$-neighborhood of $D$ in $B$, that is,
\begin{equation}
    T_r(D) := \{ x \in B \mid d(x,D) < r \}.
\end{equation}
\begin{lemma}\label{lem-differential inequality across divisor}
   Assume either  
 $u \in L^\infty(B)$, or $\int_{T_r(D)} |u|^2 \leq C r^2$.
Then we have 
\begin{equation}
    u \in W^{1,2}_{\mathrm{loc}}(B).
\end{equation}
\end{lemma}
\begin{proof}

     We first consider the case that $u$ is bounded.  Fix a Lipschitz cut-off function $0\leq \psi\leq 1$, compactly supported on $B$, $\psi\equiv 1$ on $\frac{1}{2}B$ and $\vert\nabla\psi\vert\leq C$. Since $D$ has zero $2$-capacity, let $\rho_i$ be the cut-off functions satisfying \eqref{eq-zero-capacity condition}.
   By our assumption, we have
   \begin{equation}
       \begin{aligned}
           \int\psi^2\rho_i^2\vert\nabla u\vert^2&\leq-2\int\psi\rho_i^2\langle\nabla u,\nabla\psi\rangle-2\int\rho_i\psi^2u\langle\nabla u,\nabla\rho_i\rangle+\int\psi^2\rho_i^2u^2f\\
         &\leq\frac{1}{2}\int\psi^2\rho_i^2\vert\nabla u\vert^2+4\int\rho_i^2u^2\vert\nabla\psi\vert^2+4\int\psi^2u^2\vert\nabla\rho_i\vert^2+\int\psi^2\rho_i^2u^2f\\
         &\leq\frac{1}{2}\int\psi^2\rho_i^2\vert\nabla u\vert^2+4\Vert u\Vert_{L^{\infty}}^2(\int\vert\nabla\psi\vert^2+\vert\nabla\rho_i\vert^2)+(\int u^4)^{\frac{1}{2}}(\int f^2)^{\frac{1}{2}}.
       \end{aligned}
       \end{equation}
   Let $i\rightarrow \infty$,  we see that $\vert\nabla u\vert\in L^2(\frac12 B)$ and similar argument shows that $\vert\nabla u\vert\in L^2_{\loc}(B)$. 

Next, we consider the second assumption. There exists a sequence $\epsilon_i \to 0$ and a sequence of cut-off functions $\phi_i$ such that 
    $\phi_i = 1$ outside $T_{2\epsilon_i}(D)$, $\phi_i = 0$ on $T_{\epsilon_i}(D)$, 
    $|\nabla \phi_i| \leq \frac{C}{\epsilon_i}$, and. Since $f\in L^2(B)$, we can fix a Lipschitz cut-off function $0\leq \psi\leq 1$, compactly supported on $B$, $\psi\equiv 1$ on $rB$ for some $r>0$, $\vert\nabla\psi\vert\leq C$ such that 
\begin{equation}\label{eq--f l2 small}
    \int_{rB}|f|^2\leq \frac{1}{100 C_S^4}.
\end{equation}

Then using the assumption on the cut-off functions and the quantitative integrability of $u$, the Sobolev inequality and \eqref{eq--f l2 small}, we get 
     \begin{equation}
       \begin{aligned}
           \int\psi^2\phi_i^2\vert\nabla u\vert^2&\leq-2\int\psi\phi_i^2\langle\nabla u,\nabla\psi\rangle-2\int\phi_i\psi^2u\langle\nabla u,\nabla\phi_i\rangle+\int\psi^2\phi_i^2u^2f\\
         &\leq\frac{1}{2}\int\psi^2\phi_i^2\vert\nabla u\vert^2+4\int\phi_i^2u^2\vert\nabla\psi\vert^2+4\int\psi^2u^2\vert\nabla\phi_i\vert^2+\int\psi^2\phi_i^2u^2f\\
         &\leq\frac{1}{2}\int\psi^2\phi_i^2\vert\nabla u\vert^2+C(\|u\|_{L^2}^2+1)+(\int (\psi\phi_iu)^4)^{\frac{1}{2}}(\int_{rB} f^2)^{\frac{1}{2}}\\
         & \leq\frac{1}{2}\int\psi^2\phi_i^2\vert\nabla u\vert^2+C(\|u\|_{L^2}^2+1)+\frac{1}{8}\int|\nabla(\psi\phi_i u)|^2 \\
         &\leq\frac{1}{2}\int\psi^2\phi_i^2\vert\nabla u\vert^2+C(\|u\|_{L^2}^2+1)+\frac{1}{4}\left(\int|\psi\phi_i\nabla u|^2+\int |u\nabla(\psi\phi)|^2\right)
         .
       \end{aligned}
       \end{equation}
       Therefore we have 
       \begin{equation}
           \int \psi^2\phi_i^2|\nabla u|^2\leq C(\|u\|_{L^2}^2+1)
       \end{equation}
       Let $i\rightarrow \infty$, we get that $|\nabla u|\in L^2(rB)$. Similar argument can be used to show that $|\nabla u|\in L^2_{\loc}(B)$.
\end{proof}

\subsection{Logarithmic gradient and Harnack inequality}

In this subsection, we derive a Harnack inequality for positive solutions of $\Delta_g u=-c$ using the integral $L^p$-Ricci bound. The proof is taken from \cite{dai-wei-zhang18}.

In addition to \eqref{eq-zero-capacity condition} and \eqref{eq--sob bound},
we assume now that for some $q>2$, we have:
\[
 \Vol_g B_{2r}\leq vr^4,\quad
 r^{2-4/q}\|\kappa_g\|_{L^q(B_{2r})}\leq B,\quad
 r^2\|c/u\|_{L^\infty(B_{2r})}\leq H,
\]
where $\kappa_g=|\Ric_-(g)|$. 

\begin{lemma}\label{lem:angle-one-log-gradient}
Let $u>0$ be a continuous weak solution of $\Delta_g u=-c$ on a relatively compact ball
$B_{2r}=B_g(p,2r)$ in a conical K\"ahler surface, where $c\in\mathbb R$ constant. Then there exists a constant $C=C(C_S,v,q,B,H)$, such that
\begin{equation}\label{eq:angle-one-unified-gradient}
 r\sup_{B_r}|\nabla\log u|\leq C,\qquad
 \sup_{B_{r/2}}u\leq C\inf_{B_{r/2}}u.
\end{equation}
\end{lemma}

\begin{proof}
Without loss of generality, we may rescale to $r=1$. By the elliptic regularity in
\cite{donaldson2012-cone,guo-song24}, we know that
$u\in C^{2,\alpha',\beta}_{\loc}$ in each conical chart for some $\alpha'>0$. In particular, $u$ is smooth away from the divisor and $|\nabla u|$ is locally bounded across it.

Consider
$f=\log u$, $w=|\nabla f|^2$ and $a=c/u$. Then
$|a|\leq H$, $\nabla a=-a\nabla f$, and $\Delta f=-w-a$ hold on regular set, and it is not hard to see it extends weakly across $D$. Now we test it with $\eta^2$, where $\eta=1$
on $B_{7/4}$ and $\eta$ is supported in $B_2$ with
$|\nabla\eta|\leq C$, so:
\[
 \int\eta^2w
 =2\int\eta\langle\nabla\eta,\nabla f\rangle-\int\eta^2a
 \leq\tfrac12\int\eta^2w+2\int|\nabla\eta|^2+H\int\eta^2.
\]
Thus
\begin{equation}\label{eq:appendix-log-integral}
 \int_{B_{7/4}}w\leq C(1+H)v.
\end{equation}

We use the Bochner argument underlying
\cite[Theorem~5.3]{dai-wei-zhang18}. In real dimension four,
\begin{equation}\label{eq:angle-one-log-bochner}
 \Delta w\geq\tfrac12(w+a)^2+2aw-2\kappa_gw
                         -2\langle\nabla f,\nabla w\rangle.
\end{equation}
This inequality also holds weakly across the divisor. To see
this, first test the function $\chi^2\eta_i^2w$.
By the local boundedness of $w$ and Cauchy's inequality, we can uniformly bound
$\int\chi^2\eta_i^2|\nabla w|^2$ in $i$. The errors caused by
capacity are bounded by $\int_{\supp\chi}|\nabla\eta_i|^2$ up to a costant. Hence
$w\in W^{1,2}_{\loc}$, and passage to the limit gives
\eqref{eq:angle-one-log-bochner} weakly.

For $m\geq5$, test \eqref{eq:angle-one-log-bochner} with
$\chi^2w^{m-1}$. The logarithmic equation now implies:
\[
 \int\chi^2w^{m-1}\langle\nabla f,\nabla w\rangle
 =\frac1m\int\chi^2(w^{m+1}+aw^m)
   -\frac2m\int\chi w^m\langle\nabla\chi,\nabla f\rangle.
\]
After substitution, the coefficient of $\int\chi^2w^{m+1}$ is
$\tfrac12-\tfrac2m\geq1/10$. Thus this term can absorb the mixed
cutoff term containing $w^{m+1/2}$. Applying Cauchy's inequality and absorbing terms, we obtain
\begin{equation}\label{eq:angle-one-log-energy}
 \int|\nabla(\chi w^{m/2})|^2
 \leq C m^2\int
       \bigl(|\nabla\chi|^2+(\kappa_g+H)\chi^2\bigr)w^m.
\end{equation}
We can then iterate to get:
\[
 \sup_{B_1}w\leq C\|w\|_{L^1(B_{7/4})}
 \leq C(C_S,v,q,B,H).
\]
This finishes the proof.
\end{proof}

\subsection{Moser iteraion II}
In this subsection, we establish Moser iteration type results for real codimension $4$ singularities. The results here are direct generalizations of those in \cite[Sections 4 and 5]{BKN1989}, with additional considerations to handle the challenges posed by conical singularities.
 
Let $B=B_1(p)$ be a metric ball of radius $1$ contained in a complete metric space. 
We assume that $B^*:= B_1(p) \setminus \{p\}$ is a connected complex surface, and that $D = \sum_{i=1}^N (1-\beta_i) D_i$
is an $\mathbb{R}$-divisor on $B^*$. 
Let $\omega$ be a local conical cscK metric on $(B^*, D)$, such that the ambient distance function on $B^* \setminus \operatorname{supp}(D)$ coincides locally with the distance induced by the Riemannian metric $g$. We view $dV_g$ as a global measure on $B_1(p)$ by extending the standard volume form on $B^* \setminus D$ by zero. 
In what follows, whenever we refer to the volume of a set, it is understood to be taken with respect to this measure.

We now assume the following conditions:
\begin{itemize}
    \item volume ratio upper bound: there exists a constant $v>0$ such that
    \begin{equation}\label{eq--volume ratio assumption in moser}
        \Vol(B_r(p))\leq v r^4, \quad 0<r<1.
    \end{equation}

\item The support of $D$ has locally zero $2$-capacity in $B^*$. For every open $U\Subset B^*$, there are locally Lipschitz cutoffs $0\leq\rho_i\leq1$ on $U$ that vanish near $U\cap\supp D$,
are eventually equal to one on each compact subset of $U\setminus\supp D$, and satisfy
\begin{equation}\label{eq--cut-off function rho}
    \int_{U\setminus\supp D}|\nabla\rho_i|_g^2\,dV_g\longrightarrow0.
\end{equation}
    \item local Sobolev inequality holds: there exists a constant $C>0$ such that for all Lipschitz functions $f$ compactly supported on $B^*\setminus \supp D$, we have 
    \begin{equation}\label{eq--local poincare}
        \|f\|_{L^4}\leq C \|\nabla f\|_{L^2}.
    \end{equation}
\end{itemize}
We are again interested in the following differential inequality:
\begin{equation}
    \Delta u\geq -fu,
\end{equation}
where $u,f\geq 0$ are non-negative functions, $u\in W^{1,2}_{\mathrm{loc}}(B^*\setminus\supp D)$ and $f\in L^2(B)$.

\begin{lemma}\label{lem-sibner's lemma}
    Suppose $u\in L_{\loc}^{\infty}(B^*)$ and there exist $\delta>0$ such that 
    \begin{equation}\label{eq-integrability assumption}
        \int_{B_r(p)} u^{1+\delta}=o(r^2).
    \end{equation} Then we have
    \begin{enumerate}
        \item $u\in L^p$ for any $p>0$. In particular if $u \in L_{\loc}^{\infty}(B^*)\cap L^{2+\delta}$ for some $\delta>0$, then $u\in L^p$ for any $p>0$.
    \item If $f \in L^{q}(B)$ for some $q>2$, then $u\in L^{\infty}_{\loc}(B)$. \end{enumerate} 
\end{lemma}
\begin{proof}
     For $r>0$ sufficiently small, we let $\psi_r$ denote the Lipschitz cut-off function such that $\psi_r\equiv 1$ outside $B_r(p)$ and equals zero on $B_{r/2}(p)$ and $r|\nabla \psi_r| \leq C$. Let $\rho_i$ be the cut-off functions satisfying \eqref{eq--cut-off function rho}. Then a similar computation as that in \eqref{lem-differential inequality across divisor} using  Cauchy-Schwarz and the Poincare inequality \eqref{eq--local poincare} shows that for any $p> 1$, we have 
     \begin{equation}
     \begin{aligned}
          \left(\int (\rho_i\psi_r(1-\psi_{r_0})u^{p/2})^4\right)^{1/2}\leq& C\left(\frac{p^2}{p-1}\int f\rho_i^2\psi_r^2(1-\psi_{r_0})^2u^{p}\right.\\
          &\left.+(\frac{p^2}{(p-1)^2}+1)\int |\nabla (\rho_i\psi_r(1-\psi_{r_0}))|^2u^p\right).
     \end{aligned}
    \end{equation}Since $f\in L^2(B)$, for any given $p\geq 1$, we can choose $r_0$ small such that 
     \begin{equation}
         \int_{\supp(1-\psi_{r_0})}f^2\leq \frac{(p-1)}{2Cp^2}.
     \end{equation}Then we obtain that 
     \begin{equation}
         \left(\int (\rho_i\psi_r(1-\psi_{r_0})u^{p/2})^4\right)^{1/2}\leq C(\frac{p^2}{(p-1)^2}+1)\int |\nabla (\rho_i\psi_r(1-\psi_{r_0}))|^2u^p.
     \end{equation} For each $r$ fixed, we let $i\rightarrow \infty$, using \eqref{eq--cut-off function rho} and the assumption that $u\in L^\infty_{\loc}(B^*)$, we obtain that 
     \begin{equation}\label{eq--intermediate estimate}
          \left(\int (\psi_r(1-\psi_{r_0})u^{p/2})^4\right)^{1/2}\leq C(\frac{p^2}{(p-1)^2}+1)\int |\nabla (\psi_r(1-\psi_{r_0}))|^2u^p.
     \end{equation}Then we choose $p=1+\delta$ and use the assumption \eqref{eq-integrability assumption} and let $r\rightarrow 0$, we can obtain that $u\in L^{2(1+\delta)}_{\loc}(B)$.

     (1) The proof follows from the same argument as that in \cite[Lemma 5.8 and Lemma 5.9]{BKN1989}. Indeed by \eqref{eq--intermediate estimate}, we apply Cauchy-Schwarz to the right hand side and use the volume ratio upper bound \eqref{eq--volume ratio assumption in moser}, we obtain that as long as $u\in L^{2p}$, we can let $r\rightarrow 0$. We obtain that for any $p\geq 1+\delta $, if $u\in L^{2p}_{\loc}(B)$, then there exists constant $C=C(\delta)$ and $r_0=r_0(p)$ such that for any $r\leq r_0$, we have 
     \begin{equation}\label{eq--polynomial integral}
         \left(\int_{B_{r/2}(p)}u^{2p}\right)^{1/2}\leq C \left(\int_{B_{r}(p)\setminus B_{r/2}(p)} u^{2p}\right)^{1/2}.
     \end{equation}Note that the constant $C$ here depends only on $\delta$ and is independent of $p$ and therefore iterating on $r$, we obtain that there exists $\epsilon=\epsilon(\delta)$ such that as long as $u\in L^{2p}_{\loc}(B)$ for some $p\geq 1+\delta$, then for $r$ sufficiently small, 
     \begin{equation}
         \int_{B_r(p)}u^{2p}=O(r^{\epsilon}).
     \end{equation} From this inequality, we can derive that $u\in L^{p}_{\loc}(B)$ for all positive $p$. Indeed let $\bar p$ denote the supremum of $p$ such that $u\in L^{2p}_{\loc}(B)$ and suppose $\bar p<\infty$. Then by \eqref{eq--intermediate estimate} and H\"older inequality, we obtain that for any $p$ and $r\leq r_0\leq r_0(p)$, we have 
     \begin{equation}
    \begin{aligned}
        \left(\int_{B_{\frac{r_0}{2}}(p)\setminus B_{r}(p)}u^{2p}\right)^{\frac12}\leq &C(\int |\nabla \psi_r|^{2s})^{\frac{1}{s}}(\int_{\supp(\nabla \psi_r)} u^{tp})^{\frac{1}{t}}\\
        &+C(\int |\nabla \psi_{r_0}|^{2s})^{\frac{1}{s}}(\int_{\supp(\nabla \psi_{r_0})} u^{tp})^{\frac{1}{t}}
    \end{aligned}
\end{equation}where $s>2$ and $\frac{1}{s}+\frac{1}{t}=1$. We choose $p=\bar p+\tau$ for some $\tau >0$ small and  
\begin{equation}
    t=\frac{2(\bar p-\tau)}{\bar p+\tau}.
\end{equation}We choose $\tau$ small such that 
\begin{equation}
    \frac{\bar p+\epsilon}{\bar p-\tau}\leq \frac{2+\epsilon}{2},
\end{equation}where $\epsilon$ is the constant in \eqref{eq--polynomial integral}.
Then by volume ratio upper bound \eqref{eq--volume ratio assumption in moser} and the gradient estimate of the cut-off function, we obtain that $u\in L^{2(\bar p+\tau)}_{\loc}(B)$, which contradicts the choice of $\bar p$.

 (2) Similar computation as above shows that $u\in W^{1,2}_{\loc}(B)$ and $\Delta u\geq -f u$ holds weakly on the ball $B$. Then the $L^{\infty}$-bound on $u$ follows from Lemma~\ref{lemma-standard moser iteration}.
\end{proof}

\section{Classification of weighted dual graphs and the minimal model}\label{appendix:classification of weighted dual graph}
In this Appendix, we prove Proposition~\ref{prop:classification of weighted dual graph} and Proposition~\ref{prop:ruled-models}.

\subsection{Numerical restriction}\label{subsec:numerical restriction}

We first provide some numerical restrictions on $\Gamma$.

By \cite[Proposition~4.2]{sakai84} and \cite[Proposition~4]{badescu83}, we can factor through the minimal resolution to get a morphism $X\to S$ by a sequence of blow-ups. Denote by $t$ the number of successive blow-ups. Then we have:
\begin{lemma}\label{lem:appendix.1}
    The following hold:
\[
K_X^2=K_S^2-t,\quad N^2=N_S^2-t,
\]
and
\[
-2N_S^2< K_S^2-3t.
\]
\end{lemma}
\begin{proof}
    The first follows from the fact that the positive part of Zariski decomposition pulls back. In fact, they are both pull-back of $-K_Y$. For the second inequality, we use the Hodge index theorem and the controlled cone condition:
    \[
    K_X^2-N^2=P^2\leq\frac{(P\cdot L)^2}{L^2}\leq\frac{(K_X\cdot L)^2}{L^2}<\frac32 K_X^2.
    \]
\end{proof}

Denote by $r$ the number of exceptional curves $C_i$ over $y$ in $S$. We define the intersection matrix
\[
M\coloneqq -(C_i\cdot C_j)_{ij},
\]
which is positive definite by \cite{mumford1961}. 

\begin{lemma}\label{lem:appendix.2}
    We have $\rho(S)+K_S^2=10$. In particular, we have $r\leq 9-K_S^2$.
\end{lemma}
\begin{proof}
    The first identity holds for every smooth projective rational surface. For the second inequality, note that the orthogonal complement of $P_S$ is negative definite.
\end{proof}

\begin{lemma}\label{lem:appendix.3}
    The following hold:
    \begin{itemize}
        \item[(1)] The weighted graph $\Gamma$ is a tree, i.e. it is a connected graph with no cycles. Equivalently, there are exactly $r-1$ edges.
        \item[(2)]  For any two adjacent vertices $i\neq j$, we have $C_i\cdot C_j=1$.
        \item [(3)] The weighted graph contains at least one branching vertex, i.e. a vertex that has at least three neighbors. In particular, we have $r\geq 4$.
    \end{itemize}
\end{lemma}
\begin{proof}
    For item (1) and (2), since $Y$ has rational singularities, all $C_i$ are smooth rational curves. We apply Artin's genus inequality \cite[Proposition~1]{artin66} to the positive cycle $Z=\sum C_i$, so 
    \[
0\geq p_a(Z)
=1+\frac{Z^2+K_S\cdot Z}{2}
=1-r+\sum_{i<j}C_i\cdot C_j.
\]
Hence 
\[
\sum_{i<j}C_i\cdot C_j\leq r-1.
\]
On the other hand, by Zariski's main theorem, the fiber over $y$ is connected. Thus at least $r-1$ distinct pairs of components meet, and each such pair contributes at least $1$ to the sum. It follows that we have exactly $r-1$ edges and $C_i\cdot C_j=1$ for two adjacent vertices $i\neq j$. In particular, three components cannot pass through one common point, since they would give a triangle.

For item (3), suppose there is no branching vertex. Then the tree is a chain, which we order as $C_1,\cdots,C_r$. Recall we denote by $b_i=-C_i^2\geq 2$, and 
\begin{equation}\label{equa:appendix-lemma 3}
K_S+\sum_{i=1}^r a_iC_i=f^*K_Y.
\end{equation}
Moreover, by non-klt condition we have $A:=\max_i a_i\geq 1$.

Denote by $a_0=a_{r+1}=0$ in the calculation below. Intersecting \eqref{equa:appendix-lemma 3} with $C_i$ and using adjunction $K_S\cdot C_i=b_i-2$, we get
\[
b_i a_i-a_{i-1}-a_{i+1}=b_i-2,
\]
i.e.
\[
a_{i-1}+a_{i+1}-2a_i=(b_i-2)(a_i-1).
\]
Choose the first index $i$ such that $a_i=A$, so $a_{i-1}<A$ and $a_{i+1}\leq A$. Therefore, the left-hand side is strictly negative. On the other hand, the right-hand side is nonnegative because $b_i\geq2$ and $A\geq1$, contradiction!
\end{proof}

Now we consider column vectors
\[
k\coloneqq (b_i-2)_i,\quad a\coloneqq M^{-1}k.
\]
Note that such defined $a_i$ is the same as the the negative of the discrepancy of $C_i$ over $y$, i.e. the part of $N_S$ supported over $y$ is $\sum a_i C_i$. To see this, we can use the adjunction $K_S\cdot C_i=b_i-2$ and $P_S\cdot C_i=0$. In particular, $k\neq 0$ and all $a_i>0$.

 Define $q_\Gamma=k^TM^{-1}k$ and $s=\sum_i(b_i-2)$ as the sum of excess. Then we have:
\begin{lemma}\label{lem:appendix.4}
    We have $K_S^2\geq 2$ and $4\leq r\leq 7$. For $r=4,5,6,7$, there is an upper bound $3,2,2,1$ for $s$ respectively.
\end{lemma}
\begin{proof}
    The fact that $r\geq 4$ is already proven in Lemma~\ref{lem:appendix.3}. Denote by $N_\Gamma=\sum_i a_iC_i$ for the part of $N_S$ over $y$. Since $Ma=k$, we have
\[
-N_\Gamma^2=a^TMa=k^TM^{-1}k=q_\Gamma.
\]
The remaining components of \(N_S\) lie over other points, so they are disjoint from \(N_\Gamma\) and have negative-definite intersection matrix. Thus by Lemmas~\ref{lem:appendix.1} and Lemma~\ref{lem:appendix.2}, we have inequality
\begin{equation}\label{equa:appendix lem.4 1}
2q_\Gamma\leq -2N_S^2<K_S^2-3t\leq K_S^2\leq 9-r.
\end{equation}

We first show that $q_\Gamma\geq1/2$. Granted this, it follows from \eqref{equa:appendix lem.4 1} that $r\leq 7$ and $K_S^2\geq 2$.

For every nonzero vector $x$, by Cauchy–Schwarz inequality in the $M$-inner product we see:
\begin{equation}\label{equa:appendix--lem 4, cauchy-schwarz}
q_\Gamma\ge \frac{(k^Tx)^2}{x^TMx}.
\end{equation}
Now we apply this to $x=\mathbf 1$. Since the tree has $r-1$ edges,
\[
\mathbf 1^TM\mathbf 1=\sum_i b_i-2(r-1)=s+2,
\]
so
\begin{equation}\label{equa:appendix--lem 4, lower bound on q}
q_\Gamma\geq \frac{s^2}{s+2}.
\end{equation}
In particular, this implies $q_\Gamma\geq1$ if $s\geq2$.

It remains to treat the case when $s=1$. Then there is a unique vertex $v$ of weight $3$ and we have $k=e_v$. By Lemma~\ref{lem:appendix.3}, we can also choose a branching vertex $o$. Now set $x=1$ along the path from $v$ to $o$, $x=1/2$ at two neighbors of $o$ outside the path, and $x=0$ elsewhere. Apply \eqref{equa:appendix--lem 4, cauchy-schwarz} to such $x$, we see $q_\Gamma\geq 1/2$.

Next we derive the bounds on $s$. Combining \eqref{equa:appendix lem.4 1} and \eqref{equa:appendix--lem 4, lower bound on q}, we obtain:
\[
\frac{s^2}{s+2}<\frac{9-r}{2}.
\]
For $r=4,6,7$, this gives $s\leq 3,2,1$, respectively. For $r=5$, it gives $s\leq 3$, so we need to exclude exactly $s=3$.

Suppose $r=5$ and $s=3$. Let $o$ be a branching vertex and we take $x=2\mathbf 1+e_o$. Since $\mathbf 1^TM\mathbf 1=5$ and $\mathbf 1^TMe_o=b_o-\deg(o)$, we get
\[
\begin{aligned}
k^Tx&=6+k_o,\\
x^TMx
&=20+4\bigl(b_o-\deg(o)\bigr)+b_o
\leq 18+5k_o,
\end{aligned}
\]
where $b_o=2+k_o$ and $\deg(o)\geq 3$. Consequently,
\[
q_\Gamma\geq\frac{(6+k_o)^2}{18+5k_o}
=2+\frac{k_o(k_o+2)}{18+5k_o}\ge2.
\]
But by \eqref{equa:appendix lem.4 1} we must have $2q_\Gamma<9-5=4$, contradiction! This finishes the proof.
\end{proof}

\begin{corollary}\label{cor:appendix.5}
     If $q_\Gamma<1$, then there is exactly one vertex of weight three and all other vertices have weight $2$. Moreover, in this case we know that $2I-\mathrm{Adj}(\Gamma)$ is positive definite. Here $\mathrm{Adj}(\Gamma)$ is the adjacency matrix of the dual graph, i.e. its diagonal is zero, and for $i\neq j$, its $ij$-entry is $C_i\cdot C_j$.
\end{corollary}
\begin{proof}
Assume $q_\Gamma<1$. Since $k\neq 0$ by the non-klt condition, we know that $s=\sum_i(b_i-2)$ is a positive integer. The bound \eqref{equa:appendix--lem 4, lower bound on q} now forces $s=1$. Since $b_i\geq 2$, exactly one equals $1$ and all the others equal $0$. We can thus write $k=e_v$ for some vertex $v$, so the inequality \eqref{equa:appendix--lem 4, cauchy-schwarz} shows that $M-e_ve_v^T=2I-\mathrm{Adj}(\Gamma)$ is positive definite.
\end{proof}

We also need to use the $(-1)$-curves on $S$. Such curves exist since $S$ is rational and $\rho(S)\geq r+1\geq 5$. Moreover, since $b_i\geq 2$, they are not contracted by the minimal resolution $f:S\to Y$. Let $Z_f=\sum z_iC_i$ be the fundamental positive cycle of $y$ in the sense of Artin \cite{artin66}. Then by \cite[Theorem~3]{artin66}, we know that $p_a(Z_f)=0$. Moreover, for any positive cycle $T$ supported over $y$, we have $p_a(T)\leq 0$ \cite[Proposition~1]{artin66}. Then we have:
\begin{lemma}\label{lem:appendix.6}
    Every $(-1)$-curve $E$ on $S$ satisfies $E\cdot Z_f\leq 1$. If $r=\rho(S)-1$, then $E$ meets exactly one component $C_i$ transversely at one point. Moreover, for such $C_i$, we must have $b_i=2$ and $a_i<1$.
\end{lemma}
\begin{proof}
    We first establish $E\cdot Z_f\leq 1$. Consider $D=E+Z_f$. Since $p_a(Z_f)=0$ and $p_a(E)=0$, by adjunction we get
\[
p_a(D)=p_a(E)+p_a(Z_f)+E\cdot Z_f-1=E\cdot Z_f-1.
\]
Thus it suffices to prove $p_a(D)\leq 0$.

Write $-K_S=P_S+N_S$. Since the minimal resolution $f$ does not contract $E$, $P_S=f^*(-K_Y)$ must have positive intersection with $E$. Since $N_S$ is effective, we also have $N_S\cdot E\geq 0$. By adjunction formula we have $(-K_S)\cdot E=1$, so
\[
0<P_S\cdot E=1-N_S\cdot E\le1.
\]
By Lemma~\ref{lem:appendix.4}, $P_S^2=K_S^2-N_S^2\geq 2$. As a result, using $P_S\cdot N_S=P_S\cdot Z_f=0$ we obtain
\[
P_S\cdot(K_S+D)=-P_S^2+P_S\cdot E<0.
\]
Since $P_S$ is nef, it follows that $h^0(K_S+D)=0$. By Serre duality we then get $h^2(K_S+D)=h^0(-D)=0$, since $D$ is nonzero and effective. Now use the fact that $S$ is rational, so $\chi(\mathcal O_S)=1$. By Riemann–Roch we now get:
\[
p_a(D)=1+\tfrac12 D\cdot(K_S+D)
=\chi\bigl(\mathcal O_S(K_S+D)\bigr)
=-h^1(K_S+D)\leq0.
\]

Now suppose $r=\rho(S)-1$. Then $C_j$'s span $P_S^\perp$ by the rank assumption. If $E$ were disjoint from all of them, its class would lie in the positive line $\mathbb RP_S$, contradicting to the fact that $E^2=-1$. Combined with the above estimate, we now have:
\[
1=E\cdot Z_f=\sum_j z_j(E\cdot C_j).
\]
Since each $z_j$ is a positive integer, there can be only one unique $i$ such that $E\cdot C_i=z_i=1$. Because $a_iC_i$ occurs in $N_S$, we also have
\[
a_i\le N_S\cdot E=1-P_S\cdot E<1.
\]

Finally we show that $b_i=2$. Consider the big divisor $B=-K_S+E$, so
\[
B\cdot E=0,\quad B\cdot C_j=2-b_j+\delta_{ij}.
\]
Then at least one of these numbers must be positive. In fact, let $B=Q+F$ be its Zariski decomposition. It is easy to see that any irreducible curve $C$ with $B\cdot C\leq 0$ must satisfy $Q\cdot C=0$.

Now $E,C_1,\cdots,C_r$ span $N^1(S)_{\mathbb R}$, since the $C_j$ span $P_S^\perp$ and $P_S\cdot E>0$. Consequently, if all the displayed intersections were nonpositive, $Q$ would be numerically trivial, contradicting to $Q^2>0$ for the big divisor $B$. However, since every $b_j\geq2$, the only possible positive intersection is $B\cdot C_i=3-b_i$, i.e. $b_i=2$.

\end{proof}

\

Now suppose $\Gamma$ has a unique branching vertex $o$ with exactly three neighbors. For each arm of $o$ we can associate an invariant $p$ as follows. Suppose the curves in the $j$-th arm have weights $[b_1,\cdots, b_\ell]$ in the order moving outward from $o$, we define a matrix $A_j$, whose diagonal entries are exactly these weights, $-1$ between consecutive vertices, and $0$ for non-consecutive vertices. More invariantly, we consider the sub-matrix formed by rows and columns in the (negative) intersection matrix $M$ belonging to this arm. For instance for an arm of length three, we have
arm of length three,
\[
A_j
=\begin{pmatrix}
b_1 & -1 & 0\\
-1 & b_2 & -1\\
0 & -1 & b_3
\end{pmatrix}.
\]
Then we define $p_j\coloneqq\det A_j$. In particular, since $M>0$, we have $p_j>0$. Moreover, if all vertices in this arm has weight $2$, then $p=\ell+1$. We also define
\[
g_j=(A_j^{-1})_{11}.
\]
Then we have the following:
\begin{lemma}\label{lem:appendix.7}
    The discrepancy at the branching curve $C_o$ satisfies
    \[
    (b_o-g_1-g_2-g_3)(1-a_o)=\frac{1}{p_1}+\frac{1}{p_2}+\frac{1}{p_3}-1.
    \]
    In particular, the point $y$ is non-klt precisely when $\sum1/p_j\leq 1$. In this case, we have $a_o\geq 1$.
\end{lemma}
\begin{proof}
    For any vertex $v$, denote by $w_v=1-a_v$ the log discrepancy of $C_v$. Since $Ma=(b_v-2)_v$ and $(M\mathbf 1)_v=b_v-\deg(v)$, the equation at each vertex becomes
\begin{equation}\label{equa:appendix--lem.7 equation at each vertex}
b_vw_v-\sum_{u\sim v}w_u=2-\deg(v).
\end{equation}
The right-hand side is $-1$ at the trivalent vertex $o$, zero at each interior vertex of an arm, and $1$ at each tip.

Now we solve the equation along one arm. We number the vertices of the $j$-th arm from $1$ to $\ell$ starting next to $o$. We also denote by $w^{(j)}=(w_{j,1},\ldots,w_{j,\ell})^T$. Then we can write \eqref{equa:appendix--lem.7 equation at each vertex} as:
\[
A_jw^{(j)}=w_o e_1+e_\ell.
\]
By linear algebra, we then get:
\begin{equation}\label{equa:appendix--lem.7 solve the first coefficient}
w_{j,1}=(A_j^{-1})_{11}w_o+(A_j^{-1})_{1\ell}
=g_jw_o+\frac1{p_j}.
\end{equation}

At the center $o$, the equation \eqref{equa:appendix--lem.7 equation at each vertex} reads as $b_ow_o-\sum_{j=1}^3w_{j,1}=-1$. Substituting \eqref{equa:appendix--lem.7 solve the first coefficient} into this, we then get the desired identity:
\[
\left(b_o-\sum_{j=1}^3g_j\right)(1-a_o)
=\sum_{j=1}^3\frac1{p_j}-1.
\]

Next we show that the factor on the left is strictly positive. In fact, by linear algebra we can get:
\[
b_o-\sum_{j=1}^3g_j=\frac{\det M}{p_1p_2p_3}>0.
\]
Consequently, $\sum_j1/p_j\leq 1$ implies $a_o\geq 1$, so $y$ is non-klt.

Conversely, suppose $\sum_j 1/p_j>1$, and we want to show all log discrepancies on this resolution are positive. 

By our identity, we know that $w_o>0$. On a given arm, set $w_0=w_o$ and introduce the boundary value $w_{\ell+1}=1$. Then \eqref{equa:appendix--lem.7 equation at each vertex} now reads as
\[
b_iw_i=w_{i-1}+w_{i+1},\quad 1\le i\le\ell.
\]
Suppose not all $w_i$ are positive, then we choose the rightmost arm vertex attaining a nonpositive minimum $m$. Since $w_0,w_{\ell+1}>0$, there are both left and right neighbors. By construction, its left neighbor has value at least $m$, and its right neighbor has value strictly greater than $m$. Thus
\[
w_{i-1}+w_{i+1}>2m\geq b_i m,
\]
contradiction!
\end{proof}

We also need the following restriction for $(-1)$-curve:
\begin{lemma}\label{lem:appendix.8}
    Assume $r=\rho(S)-1$, $b_o=2$ and the underlying diagram is of type $D$ or $E$ with arms of length at most three. Then any $(-1)$-curve meets either the tip of an arm consisting entirely of weight-two vertices, or the middle vertex of an arm with weight $[3,2,2]$. In either case, denoting the other two arms $j,h$, one has
    \[
    p_jp_h(g_j+g_h-1)\ \text{is a positive integer square.}
    \]
\end{lemma}
\begin{proof}
    Let $E$ be a $(-1)$-curve. By Lemma~\ref{lem:appendix.6}, $E$ meets a unique component $C_v$ transversely at one point. Moreover, $b_v=2$ and $z_v=1$, where $Z_f=\sum_i z_iC_i$ is the fundamental cycle. Since $r=\rho(S)-1$, all $C_i$'s span $P_S^\perp$. By $P_S\cdot E>0$ we thus know that the classes $E,C_1,\cdots,C_r$ form a basis of $\mathrm{NS}(S)_{\mathbb Q}$. 

Now we determine where $E$ can meet the tree using a blow-down argument. When we contract $E$, the images of the remaining curves still form a rational basis on the new surface. Moreover, since $b_v=2$, the image of $C_v$ now becomes a $(-1)$-curve. 

Suppose first that $E$ meets the tip of the arm $C_1,\cdots,C_\ell$, numbered from the center outwards. By our discussion, after contracting $E$, the tip $C_\ell$ has square $-1$. More generally, suppose we can successively contracting \(E,C_\ell,\ldots,C_{k+1}\), the image of $C_k$ then has square
\[
b_k'=C_k^2+1=1-b_k.
\]
We claim that now we must have $b_k=2$. If not, i.e. $b_k\geq3$, then its image has weight $b_k-1\geq2$. Every other remaining curve still has its original weight, which is also at least two. For the blow-down surface, the intersection matrix can be now written as
\[
-Q'
=\bigl(2I-\operatorname{Adj}(\Gamma')\bigr)
+\operatorname{diag}(b_i'-2),
\]
where $\Gamma'$ is the dual graph of the blow-down surface. By our assumption, $\Gamma'$ is a shortened finite $D$- or $E$-diagram, so the first matrix is positive definite. Since $b_i'\geq 2$, the whole intersection matrix $Q'$ must be negative definite. But the remaining curves still span $\mathrm{NS}_{\mathbb Q}$ of the new surface, since each blowdown quotients out precisely the contracted class. This contradicts the existence of an ample class of positive square.

Suppose now $E$ meets the interior of an arm. Then $v\neq o$. This follows from Lemma~\ref{lem:appendix.6} that $a_v<1$ and Lemma~\ref{lem:appendix.7} that $a_o\geq 1$. Alternatively, by the defining property of the fundamental cycle, we have $Z_f\cdot C_o\leq 0$. Since the center has weight $2$ and three neighbors, it follows that
\[
2z_o\ge\sum_{u\sim o}z_u\ge3,
\]
so $z_o\geq2$, which is different from $z_v=1$. Using the same argument we also see that the component $C_v$ cannot be adjacent to the center. In fact, if $C_v$ were the first vertex of the arm and had another neighbor $C_u$, then $Z_f\cdot C_v\leq0$ would give
\[
2=b_vz_v\ge z_o+z_u\ge 2+1=3,
\]
a contradiction.

In particular, by our assumption we can assume this arm is of length three with weights $[b,2,c]$. Then we must have $b\geq 3$. To see this, we apply $ Z_f\cdot C_2\leq 0$ to see:
\[
z_1+z_3\le 2z_2=2.
\]
Both $z_1$ and $z_3$ are positive integers, so $z_1=z_3=1$. Now apply $Z_f\cdot C_1\leq 0$:
\[
b z_1\ge z_o+z_2.
\]
Since $z_o\geq2$, we then have $b\geq z_o+1\ge3$.

Starting with $[b,2,c]$, we can first contract $E$ and then the middle curve to get $[b-1,c-1]$. Since $b-1\geq2$, by the same argument as the tip case we see $c=2$. Contracting that terminal curve would give us $[b-2]$, which forces $b=3$ by the same argument.

 Finally we prove the desired square property. In either permitted case, by discussion above we can contract $E$ and the entire arm it meets. In particular, since $b_o=2$, the last contraction lowers the central weight from $2$ to $1$. Denote by $T$ the resulting smooth rational surface, then the remaining curves are the center and the two untouched arms $j,h$.

Let $B$ be the negative of their intersection matrix. Eliminating the two arm blocks as in Lemma~\ref{lem:appendix.7}, we would get:
\[
\det B=p_jp_h(1-g_j-g_h).
\]
By our construction, the remaining curves form a rational basis of \(\mathrm{NS}(T)_{\mathbb Q}\). The Hodge index theorem implies that $B$ has exactly one negative eigenvalue, so $\det B<0$.

Let $\Lambda$ be the integral lattice generated by these remaining curves, which has finite index in \(\mathrm{NS}(T)\). Since the intersection lattice of a smooth rational surface is unimodular, it follows that
\[
 p_jp_h(g_j+g_h-1)
=|\det B|
=[\mathrm{NS}(T):\Lambda]^2.
\]

\end{proof}

\subsection{Classification of exceptional trees}

Based on the obstructions in Section~\ref{subsec:numerical restriction}, we give a case-by-case study on weighted dual graphs. The cases will be distinguished according to both $q_\Gamma$ and $r$.

\noindent\textbf{Case 1}. $q_\Gamma<1$.

 We first classify \textit{unweighted} graphs.

\noindent\textbf{Claim}. There exists a unique branching vertex $v$, which has three neighbors. Moreover, at least one of its neighbors must already be a leaf.

\begin{proof}[Proof of the Claim]
    By Corollary~\ref{cor:appendix.5}, we know that $H=2I-\mathrm{Adj}(\Gamma)>0$ is positive definite. Our goal is to find a non-zero $x$ with $x^THx=0$ for any non-existing configuration. 
    
    Since $C_i\cdot C_j=1$ for $i\neq j$, we can write
    \[
x^THx=\sum_i x_i\left(2x_i-\sum_{j\sim i}x_j\right).
\]
It suffices to rule out the following cases:
\begin{itemize}
    \item If there is a vertex with at least four neighbors. 

    Assign $2$ at this center vertex, $1$ at four of its neighbors, and $0$ everywhere else. At the center the neighbor sum is $1+1+1+1=4=2\cdot2$. At each chosen neighbor the sum is $2=2\cdot1$, since by Lemma~\ref{lem:appendix.3} the graph is a tree and the chosen neighbors have no edges between them. Thus $x^THx=0$, contradiction!
    \item If there are two branching vertices.

    Assign $2$ along the path joining them, including both endpoints. At each endpoint, we choose two neighbors off the path and assign $1$ there. Assign $0$ elsewhere. At an interior path vertex the neighbor sum is $2+2=4$. At either endpoint it is $2+1+1=4$. At each vertex labeled $1$ it is $2$. Again we have $x^THx=0$, contradiction!
    \item If there is a branching vertex that has exactly three neighbors, but each of the arm has length at least $2$.

    Assign $3$ at the center, and $2,1$ on the first two vertices of each arm. Assign $0$ elsewhere. Again we have $x^THx=0$, contradiction!
\end{itemize}
\end{proof}

Now we label the arm lengths as $1=\ell_1\le\ell_2\le\ell_3$, here an arm means a connected chain of $\Gamma$ \textit{removing} the unique branching vertex $v$ and its length means the number of vertices on this chain. Therefore $1+\ell_1+\ell_2+\ell_3=r\leq 7$, so at this moment, we have the following candidates:
\[
\underbrace{(1,1,r-3)}_{D_r,\;4\le r\le7},
\qquad
\underbrace{(1,2,2)}_{E_6},
\qquad
\underbrace{(1,2,3)}_{E_7}.
\]

To further rule out some cases, we use the non-klt assumption. By Lemma~\ref{lem:appendix.7}, the actual arm determinants must satisfy $\sum_j1/p_j\leq 1$. On the other hand, by Corollary~\ref{cor:appendix.5} there is exactly one vertex having weight $3$, while all others have weights $2$.
\begin{itemize}
    \item If the weight $3$ is on the center or on the long arm. 

    Then both short arms have $p_1=p_2=2$, so $p_1^{-1}+p_2^{-1}$ is already equal to $1$. Adding $p_3^{-1}>0$ would violate Lemma~\ref{lem:appendix.7}.
    \item If the weight $3$ is on the short arm.

    Then the short arms have $p_1=2,p_2=3$ respectively. The long arm has all weights $2$, so $p_3=r-2$. Thus by Lemma~\ref{lem:appendix.7}, 
    \[
    \frac{1}{2}+\frac{1}{3}+\frac{1}{r-2}\leq 1,
    \]
    which implies $r\geq 8$, contradicting to Lemma~\ref{lem:appendix.4}.
\end{itemize}
Thus only $E_6$ and $E_7$ survive when $q_\Gamma<1$.

Now we determine the weights of every vertex. By Corollary~\ref{cor:appendix.5}, it remains to decide which vertex has weight $3$.

\noindent--\textbf{Case 1.1}. $\Gamma$ has the shape of $E_6$.

We consider the position of weight $3$:
\begin{itemize}
    \item The center has weight $3$.

    Then the arm determinants are $(2,3,3)$, so $\sum p_j^{-1}=7/6>1$, contradiction!
    \item The weight $3$ appears in either vertex of a length-two arm.

    Then the arm determinants are $(2,3,5)$, so $\sum p_j^{-1}=31/30>1$, contradiction!
    \item The weight $3$ appears on the length-one arm.

    Then the arm determinants are $(3,3,3)$, so $\sum p_j^{-1}=1$.
\end{itemize}

Thus only the last possibility survives, which corresponds to type $C$ in Table~\ref{tab:classification of weighted dual graph}.

\noindent--\textbf{Case 1.2}. $\Gamma$ has the shape of $E_7$.

Now $r=7$, so $K_S^2=2$ and $\rho(S)=8$. The seven exceptional curves span a negative definite subspace, so adding $K_S$ would give a full-rank sublattice $\Lambda\subset NS(S)$. Since $NS(S)$ is unimodular, the determinant $\vert\det\Lambda\vert$ must be a square.

Let $o$ be the vertex with weight $3$ and $H=2I-\operatorname{Adj}(E_7)$. In particular $\det H=2$. Denote by $t_o$ be the determinant obtained by deleting rows and columns containing $o$ from $H$. Since $\det H=2$ and $M=H+e_oe_o^T$, we have $\det M=2+t_o$. On the other hand, by adjunction we have $K_S\cdot C_i=\delta_{io}$. Thus the Gram determinant is
\[
\left|\det
\begin{pmatrix}
-M&e_o\\
e_o^T&2
\end{pmatrix}\right|
=2\det M+t_o
=4+3t_o.
\]
Now we do a case-by-case check. There are $6$ cases in total to be checked, and we omit the details and only present the cases that survive:
\begin{itemize}
 \item $o$ appears on the length-two arm as the tip.

    In this case $t_o=4$, so $4+3t_o=4^2$. This corresponds to type $D$ in Table~\ref{tab:classification of weighted dual graph}.
    \item $o$ appears on the length-three arm, nearest the center.

    In this case $t_o=15$, so $4+3t_o=7^2$. This corresponds to type $E$ in Table~\ref{tab:classification of weighted dual graph}.
    \item $o$ appears on the length-one arm.

    In this case $t_o=7$, so $4+3t_o=5^2$. This corresponds to type $F$ in Table~\ref{tab:classification of weighted dual graph}.
   \end{itemize}

\noindent\textbf{Case 2}. $q_\Gamma\geq 1$.

In this case, the inequality $q_\Gamma<K_S^2/2$ forces $K_S^2\geq 3$, hence $r\leq 6$. Our goal is to rule out the cases when $r=4,5$.

\noindent--\textbf{Case 2.1}. $r=4$.

Since by Lemma~\ref{lem:appendix.3}, we know that $\Gamma$ is a tree with a branching vertex, the only possible configuration is a central branching vertex with arm lengths $(1,1,1)$. By Lemma~\ref{lem:appendix.4}, we have $s\leq 3$, i.e.
\[
\sum_{i=0}^3 b_i\leq 9.
\]
Hence by Lemma~\ref{lem:appendix.7}, we have
\[
1\geq \frac{1}{b_1}+\frac{1}{b_2}+\frac{1}{b_3}\geq\frac{1}{b_1+b_2+b_3}\geq 1.
\]
It follows that $b_1=b_2=b_3=3$ and $b_0=2$. In particular, $q_\Gamma=2$, so $K_S^2=5$ and $r=\rho(S)-1$. Since $S$ is rational and $\rho(S)>2$, we can find a $(-1)$-curve. By Lemma~\ref{lem:appendix.6}, such an external $(-1)$-curve must meet a weight-two vertex with coefficient $a_i<1$. Such a vertex must then be the center. On the other hand, using the identity $Ma=k$, where $k=(b_i-2)_i$ we can solve all the coefficients $a_i$. In particular, $a_0=1$, thus being a contradiction!

\noindent--\textbf{Case 2.2}. $r=5$.

There are two possible shapes: a trivalent tree with arm lengths $(1,1,2)$ or a four-leaf star. In both cases, we have $1\leq q_\Gamma<K_S^2/2$ and $K_S^2\leq 9-r=4$, so $K_S^2$ is either $3$ or $4$. Moreover, by Lemma~\ref{lem:appendix.4} we have
\begin{equation}\label{equa:case 2.2, s leq 2}
s=\sum_i(b_i-2)\leq 2.
\end{equation}

\noindent--\textbf{Case 2.2.1}. A trivalent tree with arm lengths $(1,1,2)$.

We first show both short leaves have weight at least $3$. Let us label the center by $0$, two short leaves by $1,2$ and the long arm by $3,4$. Suppose not, then $b_1=2$. Consider the weight $b_2$, which is at most $4$ by \eqref{equa:case 2.2, s leq 2}:
\begin{itemize}
    \item If $b_2=2$, then two short arms already contribute $1/2+1/2$ to $\sum p_j^{-1}$, contradiction!
    \item If $b_2=3$, then by \eqref{equa:case 2.2, s leq 2}, the determinant of the long arm is at most $2\cdot 3-1=5$. Thus the reciprocal sum is at least $1/2+1/3+1/5=31/30>1$, contradiction!
    \item If $b_2=4$, then by \eqref{equa:case 2.2, s leq 2}, the long arm must have weights $[2,2]$. Thus the reciprocal sum is $1/2+1/4+1/3=13/12>1$, contradiction!
\end{itemize}
Thus both short leaves have weight at least three. Using \eqref{equa:case 2.2, s leq 2} again we see that $b_0=2$, and all arms have weights
\[
[b_1=3],\quad [b_2=3],\quad [b_3=2,b_4=2].
\]
Using the identity $Ma=k$ we can now solve the coefficients:
\[
a_0=1,\quad a_1=a_2=a_3=\frac23,\quad a_4=\frac13,
\]
and compute
\[
q_\Gamma=\frac{4}{3},\quad \det M=18.
\]

Now we use the intersection theory on surface. Recall that $K_S^2=3,4$ and $\rho(S)=10-K_S^2$. Then we consider:
\begin{itemize}
    \item If $K_S^2=4$, then $\rho(S)=6$. The five curves and $K_S$ have Gram determinant
\[
\left|\det\begin{pmatrix}-M&k\\k^T&4\end{pmatrix}\right|
=(\det M)\cdot (4+q_\Gamma)=18(4+4/3)=96.
\]
Since these six classes span a full-rank sublattice of the unimodular lattice $\mathrm{NS}(S)$, their determinant must equal the square of their index, contradiction!
\item If $K_S^2=3$, thus $\rho(S)=7$. Denote by $N_\Gamma=\sum a_i C_i$ and consider
\[
v=3(-K_S-N_\Gamma).
\]
By our computation of coefficients above, we see that $v$ is an integral divisor. Moreover, it is orthogonal to all five curves, and has
\[
v^2=9(K_S^2+q_\Gamma)=9(3+4/3)=39.
\]
Therefore $v$ has square zero modulo $13$, but its reduction itself is non-zero.

The five curves have determinant $-18$, which is non-zero modulo $13$. Thus their orthogonal complement $W$ over $\mathbb F_{13}$ is a non-degenerate plane. The ambient lattice has determinant $+1$, so $-\det W=1/18\equiv 8\pmod{13}$. Consequently it is a non-square modulo $13$. However, a nondegenerate binary form has a nonzero vector of square zero precisely when its negative determinant is a square, contradicting to the choice of $v$. Therefore this case will also not happen.
\end{itemize}

\noindent--\textbf{Case 2.2.2}. A four-leaf star.

Denote by $C_0$ the center and $C_1,\cdots, C_4$ its leaves. We apply Artin's genus inequality \cite[Proposition~1]{artin66} to the cycle
\[
T=2C_0+C_1+\cdots+C_4.
\]
By adjunction formula, $p_a(T)=1+(T^2+K_S\cdot T)/2=3-b_0$. Since $p_a(T)\leq 0$, the center must have weight at least three. Using \eqref{equa:case 2.2, s leq 2}, we now do a case-by-case check:
\begin{itemize}
   \item $b_0=3$ and leaf weights are $[3],[2],[2],[2]$.

One can compute that $q_\Gamma=13/7$ and $\det M=28$, so the five curves and $K_S$ have absolute Gram determinant
\[
\left|\det\begin{pmatrix}-M&k\\ k^T&4\end{pmatrix}\right|
=\det M\,(4+q_\Gamma)
=28\left(4+\frac{13}{7}\right)=164.
\]
Since $K_S^2>2q_\Gamma>3$, we must have $K_S^2=4$. Consequently, $\rho(S)=10-K_S^2=6$, thus being spanned by $K_S$ and these exceptional curves. Since $\rho(S)=6$, this must be a square, contradiction!
   \item $b_0=4$ and leaf weights are all equal to $2$.

   One can compute that $q_\Gamma=2$, contradicting to $q_\Gamma<K_S^2/2= 2$.

    \item $b_0=3$ and leaf weights are all equal to $2$.  

    If $K_S^2=4$, then $\rho(S)=6$. We can again compute $\det M=16$ and $q_\Gamma=1$, so the six curves Gram determinant is
    \[
\det M(K_S^2+q_\Gamma)=16(4+1)=80,
\]
which is not a square, contradiction!
    
    If $K_S^2=3$, we use a blow-down argument. This time $\rho(S)=7>2$, so we can choose a $(-1)$-curve $E$. As in Lemma~\ref{lem:appendix.6},
\[
N_\Gamma\cdot E\le N_S\cdot E=1-P_S\cdot E<1.
\]
Consequently $E$ is either disjoint from the tree or meets exactly one leaf once.
\begin{itemize}
    \item If $E$ is disjoint, blowing it down gives a degree-four surface with the same five curves. Their Gram determinant with the new canonical class is the excluded value $80$ as above.
    \item If $E$ meets a leaf, blow down $E$. That leaf now has square $-1$, so blow it down too. The center curve changes from square $-3$ to $-2$. Now what remains is a $D_4$ tree of four $(-2)$-curves on a degree-five surface. The determinant is $4$, and the new canonical class is orthogonal to all four curves. Together they have full rank and Gram determinant $4\cdot5=20$, again impossible.
\end{itemize}
\end{itemize}

\noindent--\textbf{Case 2.3}. $r=6$.

In this case we have 
\[
1\le q_\Gamma<\frac{K_S^2}{2}\le\frac{9-6}{2}=\frac32,
\]
which forces $K_S^2=3$ and $\rho(S)=7$. Consequently, $K_S$ and all six exceptional curves $C_i$ should span a full-rank sublattice, so
\[
(\det M)\cdot(3+q_\Gamma)
\]
must be a square. On the other hand, by Lemma~\ref{lem:appendix.4} we also have
\[
s=\sum_i(b_i-2)\leq 2.
\]

\noindent--\textbf{Case 2.3.1}. Trees with higher valency or two branching vertices.

The possibilities are a four-armed star with lengths $(1,1,1,2)$, two adjacent trivalent vertices with two leaves each, and a five-leaf star.

We first show that $s=1$. Since $q_\Gamma<3/2$, it suffices to show $q_\Gamma\geq\frac34s$.

We choose a vector $x$ by assigning $x_i=2$ at each branching vertex and $x_i=1$ elsewhere. It is not hard to compute that for $H=2I-\mathrm{Adj}(\Gamma)$, $x^THx=0$ for first two configurations and $x^THx=-2$ for a five-leaf star. In all cases we have $-x^THx\geq 0$.

Now we take $y=x/2$. Since $M$ is positive definite, expanding
\[
(y-M^{-1}k)^TM(y-M^{-1}k)\ge0
\]
gives $q_\Gamma\ge 2k^Ty-y^TMy$. Using the fact that $M=H+\operatorname{diag}(k_i)$, we obtain
\[
q_\Gamma\ge -y^THy+\sum_i k_i(2y_i-y_i^2)\geq \sum_i k_i(2y_i-y_i^2).
\]
At a branching vertex, we have $y_i=1$, so $2y_i-y_i^2=1$; while at every other vertex we have $y_i=1/2$, so $2y_i-y_i^2=3/4$. Since $s=\sum_i k_i$, it follows that $q_\Gamma\geq\frac34s$. Consequently, there is exactly one vertex with weight $3$, and all others have weight $2$.

To further rule out these cases, we apply again Artin's genus inequality to $T=\sum x_i C_i$. It implies that
\[
2\le x^TMx-k^Tx
=x^THx+2\sum_{\text{branching }i}k_i.
\]
This immediately excludes the five-leaf star, where $x^THx=-2$. For the other two cases, the unique weight three must thus appear at a branching vertex.
\begin{itemize}
    \item Four arms of lengths $(1,1,1,2)$.

    The center has weight three and all others have weight two. One can then compute that $\det M=20$ and $q_\Gamma=6/5$, so the required square is $20(3+6/5)=84$, contradiction!
    \item Two adjacent trivalent vertices.

    One branching vertex has weight $3$, while all other vertices have weight $2$. The desired number is indeed a square here, so we need to use an alternative argument. Since $\rho(S)=7>2$, we can choose an external $(-1)$-curve $E$. Using a similar argument as before, one can see that $E$ must meet exactly one leaf at one single point. Then we claim that the leaf $i$ met by $E$ must satisfy $(M^{-1})_{ii}>1$.

    To see this, we solve the equation $Mv=e_i$ and consider
\[
F=E+\sum_j v_jC_j.
\]
Since $E\cdot C_j=\delta_{ij}$ and the intersection matrix of the curves is $-M$, we have $F\cdot C_j=0$ for every $j$. Moreover $P_S\cdot F=P_S\cdot E>0$, so $F$ is a nonzero vector on that positive line. Therefore
\[
0<F^2=-1+2v_i-v^TMv=-1+v_i.
\]
Thus $v_i=(M^{-1})_{ii}>1$. As one can compute now, all leaves satisfy $v_i\leq 1$, contradiction!
\end{itemize}

\noindent--\textbf{Case 2.3.2}. Remaining shapes $D_6$ and $E_6$.

Their arm lengths are $(1,1,3)$ and $(1,2,2)$, respectively. Now we must have $s=2$. In fact, if $s=1$, then there is exactly one vertex with the weight three. Denote it by $v$, so $H=M-e_ve_v^T$. As a result,
\[
\det H=\det M\bigl(1-(M^{-1})_{vv}\bigr)=(\det M)\cdot (1-q_\Gamma).
\]
But $\det H=4$ for $D_6$ and $3$ for $E_6$, which would both imply $q_\Gamma<1$, contradiction!

Next we determine the weights. Note that $s\leq 2$ by Lemma~\ref{lem:appendix.4}, so we have either one vertex of weight $4$ or two vertices of weight $3$, while all other vertices have weight $2$.

We first show that the center must have weight $2$. Suppose this is not the case, then at most one unit in $s$ remains for arms. 
\begin{itemize}
    \item On $D_6$, arm lengths are $(1,1,3)$. By the non-klt restriction $\sum_j 1/p_j\leq 1$, the short arms cannot both have weight $2$. Thus the weights of arms are $[2],[3],[2,2,2]$, whose determinants are $(2,3,4)$, still contradicting to $\sum_j 1/p_j\leq 1$.
    \item On $E_6$, are lengths are $(1,2,2)$. The only case satisfying the reciprocal condition is the weight distribution $[3],[2,2],[2,2]$, whose determinants are $(3,3,3)$. One can then compute that $a_{\mathrm{short\ leaf}}=(1+a_{\mathrm{center}})/3$ and $q_\Gamma=a_{\mathrm{short\ leaf}}+a_{\mathrm{center}}$. Since by Lemma~\ref{lem:appendix.7} we have $a_{\mathrm{center}}\geq 1$, we then have $q_{\Gamma}\geq5/3$, contradicting to the fact that $q_\Gamma< 3/2$.
\end{itemize}
Consequently, both excess units in $s$ go on the arms. 

Now we explore the restriction of $(-1)$-curve, which exists since $\rho(S)=7>2$. Since $b_o=2$ and $r=\rho(S)-1$, we can apply Lemma~\ref{lem:appendix.8} and follow the notation there. Note that in particular, $g_j+g_h>1$.
\begin{itemize}
    \item On $D_6$.

    The $(-1)$-curve $E$ cannot meet the long arm. If so, since the other two arms are single leaves, each has $g=1/b\leq1/2$, contradicting to the fact that $g_j+g_h>1$. Thus by Lemma~\ref{lem:appendix.8}, it must meet a short leaf of weight $2$.

    Now by the non-klt reciprocal condition, the other short leaf must have weight at least $3$. If it had weight $4$, then the long arm has weight $[2,2,2]$, so the non-intersecting arms contribute
    \[
    g_j+g_h=\frac{1}{4}+\frac{3}{4}=1,
    \]
    contradiction! Thus the other short leaf has exactly weight $3$. Moreover, there is exactly one weight-three vertex on the long arm and others have weight $2$. Since $g_{\mathrm{long}}>1-1/3=2/3$, one can check that it must be $[2,2,3]$ in the order outward from the center. This correspond to type $A$ in Table~\ref{tab:classification of weighted dual graph}.

    \item On $E_6$.

By Lemma~\ref{lem:appendix.8}, $E$ must meet an arm consisting entirely of weight-two vertices. We claim that it cannot meet the singleton.

Suppose this is the case, then the singleton would have weight $2$. Both excess units in $s$ will appear on two length-two arms.
\begin{itemize}
    \item If both arms start with $2$.

    Write their weights as $[2,v]$ and $[2,w]$, so $v+w=s+4=6$. However, we have
    \[
    p_jp_h(g_j+g_h-1)=v(2w-1)+w(2v-1)-(2v-1)(2w-1)=v+w-1=5,
    \]
    which is not a square, contradiction!
    \item One arm starts with weight at least $3$.

    If both arms carry excess units, then one is $[3,2]$ and the other is $[3,2]$ or $[2,3]$. Their $g$-values sum to at most $2/5+3/5=1$, contradiction! Thus the other arm must be $[2,2]$. Suppose the unknown arm has weight $[u,v]$ with $u\geq 3$ and $u+v=6$. Then the $g$-values sum inequality implies 
    \[
    \frac{v}{uv-1}>\frac13.
    \]
    Under these conditions we must have $[u,v]=[3,3]$. Now one can compute that
    \[
    q_\Gamma=1+\frac{a_0}{2}\geq\frac32,
    \]
    contradiction!
\end{itemize}
Consequently, $E$ must meet a length-two arm with weights $[2,2]$. Write the other arms as $[b]$ and $[u,v]$, so the $g$-values inequality gives
\[
\frac{1}{b}+\frac{v}{uv-1}>1.
\]
Since $v/(uv-1)\leq2/3$, we must have $b=2$. It follows that
\[
(u-2)v<1,
\]
so $u=2$. Thus $v=4$. This corresponds to type $B$ in Table~\ref{tab:classification of weighted dual graph}.
\end{itemize}

\

Finally we can finish the proof of Proposition~\ref{prop:classification of weighted dual graph}:
\begin{proof}[Proof of Proposition~\ref{prop:classification of weighted dual graph}]
    By the above discussion, the dual graph $\Gamma$ has at least $6$ vertices. Since $r\leq 9-K_S^2$, this forces $K_S^2\leq 3$.

    Let $t$ be the number of blow-ups for $X\to S$. Then by Lemma~\ref{lem:appendix.1} we have strict inequality:
    \[
0\leq -2N_S^2<K_S^2-3t\le 3-3t,
\]
so $t=0$, i.e. $X=S$. The calculation of numerical invariants $K_X^2, N^2$ and $a_i$ follows from all the discussion above.
\end{proof}

\subsection{Proof of Proposition~\ref{prop:ruled-models}}

In this subsection, we study the minimal model of $X$ and prove Proposition~\ref{prop:ruled-models}.

\begin{lemma}
    Let $D$ be an irreducible curve distinct from all the $C_i$. Suppose $D^2<0$, then $D$ is a smooth rational $(-1)$-curve.
\end{lemma}
\begin{proof}
    Since $\mathrm{Ext}(\pi)=\Null(P)=\bigcup C_i$ by Proposition~\ref{prop:classification of weighted dual graph}, we know that $P\cdot D>0$. On the other hand, since $N$ is effective and supported on the $\bigcup C_i$, we also have $N\cdot D\geq0$. Thus by adjunction we get
\[
0<(-K_X)\cdot D
  =D^2+2-2p_a(D).
\]
As $D^2$ is a negative integer and $p_a(D)\geq0$, we must have $D^2=-1$ and $p_a(D)=0$. It follows that $D$ is a smooth rational $(-1)$-curve.
\end{proof}

\begin{lemma}\label{lem:effective-cone-negative-curves}
Let $X$ be a smooth rational projective surface with $-K_X$ big
and $\rho(X)\geq3$. Then its effective cone is a rational polyhedral and is generated by negative curves.
\end{lemma}
\begin{proof}
The effective cone is finitely generated by
\cite[Proposition~2]{TVV}, so each extremal ray is generated by
an irreducible curve. Its dual facet in the nef cone has dimension $\rho(X)-1\geq2$ and contains two linearly independent nef classes. Their sum is big by Hodge index and has zero intersection with the curve. Hodge index therefore gives negative self-intersection.
\end{proof}

\begin{corollary}
    There exists at least one $(-1)$-curve for type $A,B,D,E,F$ and at least two $(-1)$-curves for type $C$.
\end{corollary}
\begin{proof}
    The existence of at least one $(-1)$-curve is easy, using the fact that $X$ is rational and $\rho(X)=10-K_X^2>2$. By Lemma~\ref{lem:effective-cone-negative-curves}, the negative curves generate $\overline{\mathrm{NE}}(X)$, so their classes span $N_1(X)_{\mathbb R}$. Since the $r$ null curves are independent, there must be at least $\rho(X)-r$ distinct $(-1)$-curves outside the tree. The type $C$ case now follows from Lemma~\ref{lem:appendix.2} and Proposition~\ref{prop:classification of weighted dual graph}.
\end{proof}

Now we are ready to prove Proposition~\ref{prop:ruled-models}:
\begin{proof}[Proof of Proposition~\ref{prop:ruled-models}]
    We first determine all negative curves for the type $A,B,D,E$ and $F$. In these cases, we know that $r=\rho(X)-1$ by Table~\ref{tab:classification of weighted dual graph}. 
    
    By Lemma~\ref{lem:appendix.6}, any $(-1)$-curve $E$ meets exactly one $C_i$ transversely at one point. To determine $i$, we apply Lemma~\ref{lem:appendix.8}, so $i$ is either the tip of an arm consisting entirely of weight-two vertices, or the middle vertex of an arm with weights $[3,2,2]$. If $j,h$ denote the two untouched arms, then there is a further restriction that
\[
p_jp_h(g_j+g_h-1)
\]
must be a positive integer square. Consequently by going through Table~\ref{tab:classification of weighted dual graph} we can determine the touching vertex for each case:

\begin{table}[htbp]
\centering\small
\begin{tabular}{@{}ccc@{}}
\toprule
Type & Diagram & Touching component \\
\midrule
A & \(D_6\) & \(C_2\)  \\
B & \(E_6\) & \(C_5\)  \\
C & \(E_6\) & \(C_6\)    \\
D & \(E_7\) & \(C_5\)   \\
E & \(E_7\) & \(C_5\)  \\
F & \(E_7\) & \(C_4\)    \\
\bottomrule
\end{tabular}
\caption{External $(-1)$-curve intersecting with exceptional tree}
\end{table}

It remains to explain why determining the touching component met also determines the curve. The curves $C_i$ span $P^\perp$, and $K_X\cdot P=-P^2\neq0$. Since $r=\rho(X)-1$, the curves $K_X,C_0,\cdots,C_{r-1}$ span $N^1(X)_{\mathbb Q}$. On the other hand, every $(-1)$-curve satisfies $K_X\cdot E=-1$, and we just determine all its intersections with the $C_i$. Thus its numerical class is unique. If there exist two different $(-1)$-curves, we would have two distinct irreducible curves in the same numerical class with intersection $E^2=-1$, which is impossible. This proves uniqueness of the $(-1)$-curve $E_*$.

\

Next we determine all negative curves for the type $C$. In this case, by Table~\ref{tab:classification of weighted dual graph} we know that $\rho(X)=8$ and $r=6$. 

As before, denote by $Z_f=\sum z_iC_i$ for the fundamental cycle. By defining property of $Z_f$ we have $Z_f\cdot C_i\leq 0$ for all $i$. Applying this at the center, we get:
\[
2z_1\geq z_0+z_2+z_3\geq3,
\]
so $z_1\geq2$. Similarly, applying this on the two length-two arms, we get:
\[
2z_2\geq z_1+z_5\geq3,\quad
2z_3\geq z_1+z_4\geq3.
\]
Now by the first assertion in Lemma~\ref{lem:appendix.6}, we know that $E\cdot Z_f\leq1$. It follows that $E$ can only meet one of $C_0,C_4$ and $C_5$, and any such intersection is transverse at one point. At this moment, it is possible that $E$ is completely disjoint with all $C_i$'s.

We claim that $E$ must intersect with the exceptional tree. Suppose not, then we can contract $E$ to get a new surface $X'$ without changing the intersection of all $C_i$'s. Moreover, $K_{X'}^2=3$ and $\rho(X')=7$. By adjunction, their intersections with $K_{X'}$ form the vector $e_0$, since only \(C_0\) has weight three. The absolute Gram determinant of the six curves together with $K_{X'}$ is therefore
\[
\left|\det
\begin{pmatrix}
-M&e_0\\
e_0^T&3
\end{pmatrix}\right|
=\det M\bigl(3+B_{00}\bigr)
=9\left(3+\frac23\right)=33.
\]
Since these seven classes generate a full-rank sublattice of the unimodular lattice $\operatorname{Pic}(X')$, its absolute determinant must be the square of its index, contradiction! Therefore every $(-1)$-curve has intersection vector $e_i$ for some $i\in\{0,4,5\}$.

 Denote by $B=M^{-1}$, so we can compute:
\begin{equation}\label{equa:appendix--B for 0,4,5}
B_{\{0,4,5\},\{0,4,5\}}
=\frac13
\begin{pmatrix}
2&1&1\\
1&3&1\\
1&1&3
\end{pmatrix}.
\end{equation}
Here $B_{\{0,4,5\},\{0,4,5\}}$ denotes the principal submatrix of $B$ obtained by keeping rows $0,4,5$ and columns $0,4,5$ in that order.

Denote by $\bar E=\pi(E)\subset Y$ the image of $E$. Its pullback is then numerical equivalent to:
\[
\pi^*\bar E\equiv E+\sum_k B_{ki}C_k.
\]
Suppose $F$ is another $(-1)$-curve that meets $C_j$ for some $j\in\{0,4,5\}$, then by \eqref{equa:appendix--B for 0,4,5} we have:
\begin{equation}\label{equa:appendix--type C, -1-curve intersection}
\pi^*\bar E^2=-1+B_{ii}\leq0,\quad
\pi^*\bar E\cdot\pi^*\bar F=E\cdot F+B_{ij}>0.
\end{equation}
The images of the $(-1)$-curves generate $\overline{\mathrm{NE}}(Y)$, since the negative curves generate the cone on $X$ and all the $C_i$ are contracted. Thus \eqref{equa:appendix--type C, -1-curve intersection} implies that each image generates a distinct extremal ray. Since $\rho(Y)=8-6=2$, the cone has exactly two extremal rays. Thus $X$ has exactly two $(-1)$-curves.

Now we determine their intersecting curves. By Table~\ref{tab:classification of weighted dual graph}, we know that $k=e_0$, so $a=Be_0$. In particular,
\[
a_0=\frac23,\quad a_4=a_5=\frac13,\quad P^2=\frac83.
\]
On the other hand, we have $P\cdot\pi^*\bar E=P\cdot E=1-a_i$. Applying Hodge index to $\pi^*\bar E+\pi^*\bar F$, we get:
\[
\pi^*\bar E\cdot\pi^*\bar F
\leq
\frac{(2-a_i-a_j)^2}{2P^2}
-\frac{\pi^*\bar E^2+\pi^*\bar F^2}{2}
\leq\frac5{12},
\]
so
\[
E\cdot F+B_{ij}\leq\frac{5}{12}.
\]
Since $B_{ij}>0$ according to \eqref{equa:appendix--B for 0,4,5} and $E\cdot F$ is a nonnegative integer, we must have $E\cdot F=0$. Moreover, we also know $i\neq j$, since $B_{ii}\geq2/3>5/12$. Thus the two curves are disjoint and meet different components. Exchanging the two length-two arms if necessary, we may label them $C_6,C_7$ so that their intersection vectors are
\[
(e_4,e_5)\quad\text{in type }\mathrm C_0,
\qquad
(e_0,e_5)\quad\text{in type }\mathrm C_1.
\]

\

Finally we study the minimal model of $X$. After first blowing down a $(-1)$-curve, we look for another $(-1)$-curve on the new surface. A curve that originally had square $-2$, or even $-3$, can become the next curve to contract. In fact, suppose $\sigma:T\to T'$ contracts a $(-1)$-curve $G$. For any surviving curves $D,H$, denote by $D'=\sigma_*D$ and $H'=\sigma_*H$ their images. Then by standard theory we know:
\[
(D')^2=D^2+(D\cdot G)^2,\quad
D'\cdot H'=D\cdot H+(D\cdot G)(H\cdot G).
\]
We can thus track the entire process on the weighted graph. In the end we get a smooth rational surface with Picard rank two, thus being a Hirzebruch surface $\mathbb F_m$. The surviving curves determine the integer $m$. In this way we obtain Table~\ref{tab:ruled-contractions}. We leave details for readers.
\end{proof}

\bibliographystyle{alpha}
\bibliography{ref.bib}

\end{document}